\documentclass[10pt,a4paper,reqno]{amsart}
\usepackage{iftex}
\ifPDFTeX
  \usepackage[T1]{fontenc}\usepackage[utf8]{inputenc}\usepackage{lmodern}
\else
  \usepackage[no-math]{fontspec}
\fi
\usepackage{amsmath,amssymb,mathtools,enumitem,needspace,booktabs,xcolor}
\usepackage{tikz}
\usetikzlibrary{arrows.meta,calc}
\usepackage[centering,textwidth=162mm,textheight=252mm,headheight=14pt,headsep=18pt,footskip=24pt]{geometry}
\definecolor{ink}{gray}{0}
\usepackage[unicode,colorlinks,linkcolor=ink,citecolor=ink,urlcolor=ink,
 bookmarksnumbered,bookmarksopen,bookmarksopenlevel=1,bookmarksdepth=2,
 hypertexnames=false,pdfdisplaydoctitle]{hyperref}
\hypersetup{pdfauthor={Ruiqi Zhao, Zhiyuan Gan, Sijin Yu}}
\AtBeginDocument{%
  \setlength{\abovedisplayskip}{5.5pt plus 2pt minus 1.5pt}%
  \setlength{\belowdisplayskip}{5.5pt plus 2pt minus 1.5pt}%
  \setlength{\abovedisplayshortskip}{4pt plus 2pt minus 1pt}%
  \setlength{\belowdisplayshortskip}{4.5pt plus 2pt minus 1pt}}
\setlist{leftmargin=2em,topsep=4pt,itemsep=1.5pt,parsep=0.5pt}
\setlist[enumerate,1]{label=\textup{(\roman*)}}
\numberwithin{equation}{section}
\numberwithin{table}{section}
\allowdisplaybreaks[1]
\newtheorem{theorem}{Theorem}[section]
\newtheorem{lemma}[theorem]{Lemma}
\newtheorem{corollary}[theorem]{Corollary}
\newtheorem{proposition}[theorem]{Proposition}
\theoremstyle{definition}

\newtheorem{example}[theorem]{Example}
\theoremstyle{remark}
\newtheorem{remark}[theorem]{Remark}
\newcommand{\stage}[1]{\par\Needspace{4\baselineskip}\smallskip\noindent\textit{#1.}\enspace\ignorespaces}
\newcommand{\CP}{\mathbb{CP}}
\newcommand{\Gr}{\operatorname{Gr}}
\newcommand{\Z}{\mathbb Z}
\newcommand{\R}{\mathbb R}
\newcommand{\C}{\mathbb C}
\newcommand{\F}{\mathbb F}
\newcommand{\B}{\mathcal B}
\newcommand{\M}{\mathcal M}
\newcommand{\W}{\mathcal W}
\newcommand{\T}{\mathcal T}
\newcommand{\Arg}{\operatorname{Arg}}
\newcommand{\supp}{\operatorname{supp}}
\newcommand{\sgn}{\operatorname{sgn}}
\newcommand{\tr}{\operatorname{tr}}
\newcommand{\lcm}{\operatorname{lcm}}
\newcommand{\FillRad}{\operatorname{FillRad}}
\newcommand{\VR}{\operatorname{VR}}
\newcommand{\eps}{\varepsilon}
\newcommand{\ol}{\overline}
\newcommand{\wt}{\widetilde}
\newcommand{\ang}[2]{\langle #1,#2\rangle}
\newcommand{\norm}[1]{\lVert #1\rVert}

\newcommand{\dd}{\,\mathrm d}
\DeclareMathOperator{\Span}{span}

\DeclareMathOperator{\diag}{diag}
\DeclareMathOperator{\SO}{SO}

\makeatletter
\AddToHookNext{cmd/@settitle/before}{\global\topskip\normaltopskip}
\AddToHookNext{cmd/@maketitle/after}{\unskip}
\renewcommand{\@setauthors}{%
  \begingroup
  \trivlist\centering\footnotesize
  \@topsep20\p@\relax \advance\@topsep by -\baselineskip
  \item\relax
  \begin{tabular}{@{}c@{\hspace{3.2em}}c@{\hspace{3.2em}}c@{}}
    {\normalfont\normalsize\firstauthor\rlap{\textsuperscript{\fontsize{6}{7}\selectfont 1st,\kern0.1em\textreferencemark}}} & {\normalfont\normalsize\secondauthor\rlap{\textsuperscript{\fontsize{6}{7}\selectfont 2nd}}} & {\normalfont\normalsize\thirdauthor\rlap{\textsuperscript{\fontsize{6}{7}\selectfont 3rd}}}\\[2pt]
    {\scshape\firstshortaffiliation} & {\scshape\secondshortaffiliation} & {\scshape\thirdshortaffiliation}
  \end{tabular}\par
  \vspace{6pt}
  {\normalfont\footnotesize \textreferencemark\,Corresponding author.\par}%
  \vspace{-11pt}
  \endtrivlist
  \endgroup}
\newenvironment{openingfigure}
  {\par\smallskip\noindent\begin{minipage}{\linewidth}\centering
   \def\@captype{figure}\setlength{\abovecaptionskip}{4pt}}
  {\end{minipage}\par\addvspace{7pt}}
\makeatother
\title[The integral filling radius of complex projective space]{The integral filling radius of complex projective space}
\author{Ruiqi Zhao}
\address{College of Arts and Sciences, The University of Tokyo, 3-8-1 Komaba, Meguro-ku, Tokyo 153-8902, Japan}
\email{richard-zhao@g.ecc.u-tokyo.ac.jp}
\author{Zhiyuan Gan}
\address{Department of Mathematical Sciences, Tsinghua University, Haidian District, Beijing 100084, China}
\email{ganzy22@mails.tsinghua.edu.cn}
\author{Sijin Yu}
\address{Ocean College, Zhejiang University, 1 Zheda Road, Dinghai District, Zhoushan 316021, Zhejiang, China}
\email{yusijin@zju.edu.cn}
\newcommand{\firstauthor}{Ruiqi Zhao}
\newcommand{\firstshortaffiliation}{The University of Tokyo}
\newcommand{\secondauthor}{Zhiyuan Gan}
\newcommand{\secondshortaffiliation}{Tsinghua University}
\newcommand{\thirdauthor}{Sijin Yu}
\newcommand{\thirdshortaffiliation}{Zhejiang University}
\date{20 December 2026}
\subjclass[2020]{Primary 53C23, 55N10. Secondary 55N31, 55R40, 52B11, 55U10}
\keywords{Filling radius, complex projective space, integral persistence, Vietoris--Rips complex, characteristic classes}
\hypersetup{pdftitle={The integral filling radius of complex projective space},
 pdfsubject={Characteristic periods and persistent integral homology},
 pdfkeywords={Filling radius, complex projective space, integral persistence,
 Vietoris--Rips complex, characteristic classes}}
\begin{document}
\begin{abstract}
We scale each projective line to be isometric to the unit sphere \(S^2\). The integral filling radius \(\FillRad_{\Z}(X)\) of a Riemannian product \(X=\CP^{n_1}\times\cdots\times\CP^{n_r}\) depends only on \(g=\gcd(n_1,\ldots,n_r)\). If \(g\ge3\), let \(Q\) be the largest prime power dividing \(g\). Then the filling radius is half the diameter of the vertex set of a regular spherical pyramid with \(2Q+1\) rim vertices and lateral edges as long as the longest rim chord. For \(g=1\) or \(2\) it is half the diameter of the vertex set of a regular spherical tetrahedron. In particular, \(\FillRad_{\Z}(\CP^6)<\FillRad_{\Z}(\CP^5)\), so \(\FillRad_{\Z}(\CP^n)\) is not monotone. As \(n\to\infty\) it tends to \(\pi/3\). When \(n=2^a3^b\ge3\), it exceeds the tetrahedral filling radius over every field. We also determine, for any abelian group \(C\), the image of \(H_*(X;C)\) under inclusion into the homology of each open \(t\)-neighborhood of the Kuratowski embedding. Under coordinatewise Segre multiplication the stable image over \(\Z\) is a quotient of a divided power algebra. Certain families of projective lines realize the binomial coefficients of a divided difference as periods. To show that no further relations are needed, we encode four-point charge tables as signed tricolor words and bound the number of rim rows of an odd wheel that can occur at each scale.
\end{abstract}
\maketitle
\section{Introduction and main results}\label{sec:intro}

\subsection{Filling radii}\begingroup\setlength{\abovedisplayskip}{4.5pt}\setlength{\belowdisplayskip}{4.5pt}
For the Fubini--Study metric we normalize so that each projective line is isometric to the round \(2\)-sphere of radius \(1\),
\[
  X_n=\CP^n,\qquad d([z],[w])=2\arccos|\ang zw|\qquad (\norm z=\norm w=1).
\]
For any closed oriented Riemannian manifold \(X\), let \(U_t(X)\) be the open \(t\)-neighborhood of its image under the Kuratowski embedding into \(L^\infty(X)\). Then the integral filling radius \cite{G} is defined by
\[
  \FillRad_{\Z}(X)=\inf\{t>0:(i_t)_*[X]=0\},\qquad
  i_t(x)=d(x,-)\in U_t(X).
\]
For odd \(j\ge3\), put
\[
  b_j=2\arccos\frac{1}{2\cos(\pi/(2j))},\qquad
  Q(n)=\max_{p\mid n}p^{v_p(n)}\quad(n>1),
\]
the maximum being taken over all primes dividing \(n\). So, for example,
\(Q(12)=Q(4)=4\). Let \(P_j\subset S^2\) be the union of a pole \(P\)
with \(j\) equally spaced points on the circle of spherical radius \(b_j\)
about \(P\). Then the longest base chords also have length \(b_j\).
In particular, \(P_3\) is the vertex set of a regular spherical
tetrahedron. Along the odd indices the sequence \(b_j\) is increasing,
with limit \(2\pi/3\) (see Figure~\ref{fig:pyramids}).

If \(b_{2h+1}<2t\le b_{2h+3}\), then the pyramids of diameter less
than \(2t\) are precisely the first \(h\). Appropriate families of
measures supported on projective lines then show that
\(\binom ni(i_t)_*[X_n]=0\) for \(1\le i\le\min\{n,\max(2,h)\}\).
We shall see that, provided \(n\ge3\), the filling radius depends only
on the largest prime power dividing \(n\).

\vspace*{-7pt}\begin{openingfigure}
\begin{tikzpicture}[font=\small,line join=round]
  \def\cutdegrees{{109.471221,116.565051,118.291167,118.976732,%
                    119.318493,119.513482,119.635239}}
  \def\rad{0.70}
  \def\el{11}
  \newcommand{\drawpyramid}[4]{%
    \begin{scope}[shift={(#1,0)}]
      \pgfmathsetmacro{\bj}{\cutdegrees[(#2-3)/2]}
      \pgfmathsetmacro{\cb}{cos(\bj)}
      \pgfmathsetmacro{\sb}{sin(\bj)}
      \pgfmathsetmacro{\az}{90*(#2-1)/#2}
      \pgfmathsetmacro{\limb}{acos(-\cb/\sb*tan(\el))}
      \pgfmathsetmacro{\df}{(-\cb*cos(\el)+\sb*cos(\az)*sin(\el))/cos(\bj/2)}
      \coordinate (P) at (0,{\rad*cos(\el)});
      \draw[black!45,thin] (0,0) circle (\rad);
      \draw[black!50,thin,dashed,samples=44,domain=\limb:{360-\limb}]
        plot ({\rad*\sb*sin(\x)},{\rad*(\cb*cos(\el)-\sb*cos(\x)*sin(\el))});
      \draw[black!72,thin,samples=40,domain=-\limb:\limb]
        plot ({\rad*\sb*sin(\x)},{\rad*(\cb*cos(\el)-\sb*cos(\x)*sin(\el))});
      \pgfmathtruncatemacro{\jmax}{#2-1}
      \foreach \k in {0,...,\jmax}{
        \pgfmathsetmacro{\rawlon}{\az + \k*360/#2}
        \pgfmathsetmacro{\lon}{mod(\rawlon+540,360)-180}
        \pgfmathsetmacro{\abslon}{abs(\lon)}
        \pgfmathparse{abs(\abslon-\az)<0.2 ? 1 : 0}
        \ifnum\pgfmathresult=1
          \draw[line width=1.0pt,samples=36,domain=0:\bj]
            plot ({\rad*sin(\x)*sin(\lon)},
                  {\rad*(cos(\x)*cos(\el)-sin(\x)*cos(\lon)*sin(\el))});
        \else
          \pgfmathparse{\abslon>90.01 ? 1 : 0}
          \ifnum\pgfmathresult=1
            \pgfmathsetmacro{\past}{atan(-tan(\el)/cos(\lon))}
            \draw[black!55,thin,samples=8,domain=0:\past]
              plot ({\rad*sin(\x)*sin(\lon)},
                    {\rad*(cos(\x)*cos(\el)-sin(\x)*cos(\lon)*sin(\el))});
            \draw[black!45,thin,dashed,samples=24,domain=\past:\bj]
              plot ({\rad*sin(\x)*sin(\lon)},
                    {\rad*(cos(\x)*cos(\el)-sin(\x)*cos(\lon)*sin(\el))});
          \else
            \draw[black!60,thin,samples=24,domain=0:\bj]
              plot ({\rad*sin(\x)*sin(\lon)},
                    {\rad*(cos(\x)*cos(\el)-sin(\x)*cos(\lon)*sin(\el))});
          \fi
        \fi
      }
      \draw[line width=1.0pt,samples=36,domain={-\bj/2}:{\bj/2}]
        plot ({\rad*sin(\x)},{-\rad*\df*cos(\x)});
      \foreach \k in {0,...,\jmax}{
        \pgfmathsetmacro{\rawlon}{\az + \k*360/#2}
        \pgfmathsetmacro{\lon}{mod(\rawlon+540,360)-180}
        \pgfmathsetmacro{\abslon}{abs(\lon)}
        \pgfmathparse{\abslon>\limb ? 1 : 0}
        \ifnum\pgfmathresult=1
          \node[circle,draw=black!65,fill=white,semithick,inner sep=0.85pt]
            at ({\rad*\sb*sin(\lon)},{\rad*(\cb*cos(\el)-\sb*cos(\lon)*sin(\el))}) {};
        \else
          \node[circle,draw=black,fill=white,thick,inner sep=0.95pt]
            at ({\rad*\sb*sin(\lon)},{\rad*(\cb*cos(\el)-\sb*cos(\lon)*sin(\el))}) {};
        \fi
      }
      \node[circle,fill=black,inner sep=1.2pt] at (P) {};
      \node[right=1.5pt,font=\footnotesize] at ({\rad*sin(48)*sin(\az)+0.08},
            {\rad*(cos(48)*cos(\el)-sin(48)*cos(\az)*sin(\el))+0.05}) {#4};
      \node[below=1.5pt,font=\footnotesize] at (0,-\rad) {#3};
    \end{scope}
  }

  \drawpyramid{-4.20}{3}{\(P_3\)}{\(b_3\)}
  \drawpyramid{0}{5}{\(P_5\)}{\(b_5\)}
  \drawpyramid{4.20}{7}{\(P_7\)}{\(b_7\)}

  \node[anchor=south east,font=\footnotesize] at (-4.27,{\rad*cos(\el)-0.03}) {\(P\)};
  \node[anchor=south east,font=\footnotesize] at ({-4.20+\rad*cos(142)-0.02},{\rad*sin(142)+0.01}) {\(S^2\)};

  \begin{scope}[yshift=-1.26cm]
    \def\xL{-5.15}
    \def\xR{5.15}
    \pgfmathsetmacro{\scale}{(\xR-\xL)/12.0}
    \draw[black!75,semithick] (\xL,0) -- (\xR,0);
    \foreach \x in {-5.06,-4.96}
      \draw[semithick,preaction={draw=white,line width=1.8pt}]
        (\x,-0.07) -- ({\x+0.055},0.07);
    \node[left=3pt,font=\footnotesize] at (\xL,0) {\(2t\)};
    \foreach \j/\lbl in {3/b_3, 5/b_5, 7/b_7}{
      \pgfmathsetmacro{\bj}{\cutdegrees[(\j-3)/2]}
      \pgfmathsetmacro{\xpos}{\xL + (\bj-108)*\scale}
      \draw[thick] (\xpos,-0.065) -- (\xpos,0.065);
      \fill (\xpos,0) circle (1.2pt);
      \node[below=1.5pt,font=\footnotesize] at (\xpos,0) {\(\lbl\)};
    }
    \foreach \j in {9,11,13,15}{
      \pgfmathsetmacro{\bj}{\cutdegrees[(\j-3)/2]}
      \pgfmathsetmacro{\xpos}{\xL + (\bj-108)*\scale}
      \draw[black!55,thin] (\xpos,-0.045) -- (\xpos,0.045);
    }
    \draw[thick] (\xR,-0.075) -- (\xR,0.075);
    \node[circle,draw=black,fill=white,thick,inner sep=1.0pt] at (\xR,0) {};
    \node[below=1.5pt,font=\footnotesize] at (\xR,0) {\(2\pi/3\)};
  \end{scope}
\end{tikzpicture}
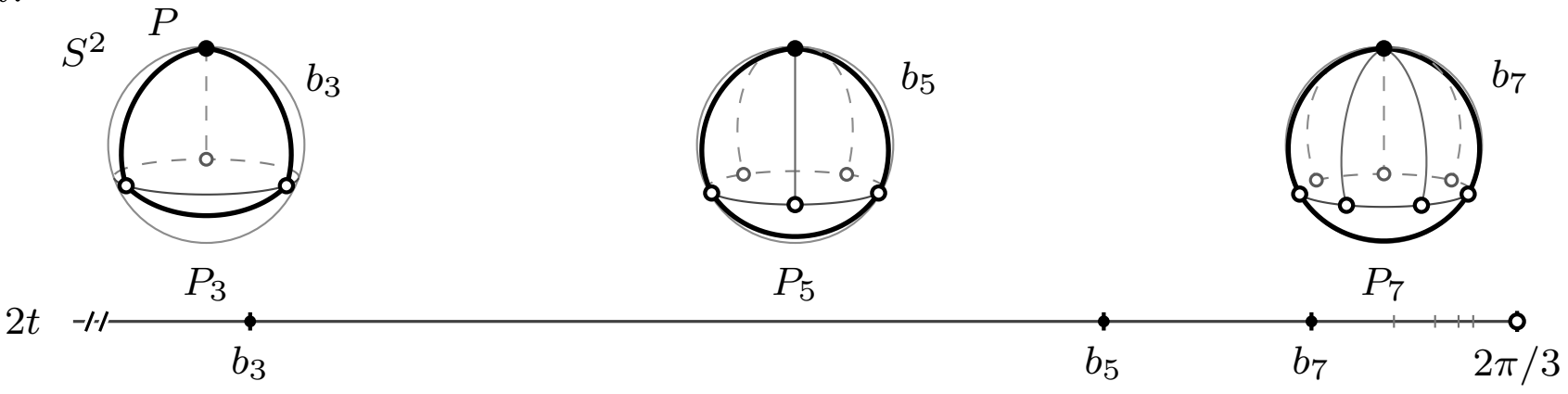
\caption{Bold arcs have length \(b_j\) on \(P_j\), with \(b_3<b_5<b_7<\cdots\to2\pi/3\); \(P_5\) marks the entry of the \(5\)-wheel, though \(b_5/2\) is not \(\FillRad_{\Z}(X_n)\) for any \(n\).}\label{fig:pyramids}
\end{openingfigure}\vspace*{-4pt}

\begingroup
\setlength{\abovedisplayskip}{4.5pt}
\setlength{\belowdisplayskip}{4.5pt}
\begin{theorem}[Filling radii]\label{thm:radius}
For all positive integers \(n,n_1,\ldots,n_r\),
\[
  \rho_n=\FillRad_{\Z}(X_n)=
  \begin{cases}
    \tfrac{1}{2}b_3 & n=1,2,\\
    \tfrac{1}{2}b_{2Q(n)+1} & n\ge3
  \end{cases}
  \quad\text{and}\quad
  \FillRad_{\Z}\Big(\prod_{i=1}^r X_{n_i}\Big)=\rho_{\gcd(n_1,\ldots,n_r)}
\]
for the Riemannian product metric. In each case the integral fundamental class is nonzero at this open radius, and zero at all larger radii.
\end{theorem}
\endgroup
\newpage
\endgroup

Thus, for example, \(X_3\times X_4\) has a smaller filling radius than either factor. Even with identical factors the metric on the product matters. If \(b_3<2t\le b_7\), then the image of the fundamental class of \(X_3\) has order \(3\) in \(H_6(U_t(X_3))\) and is divisible there by \(3\). For \(X_3\times X_3\) with the Riemannian product metric the image of the fundamental class has order \(3\), but with the maximum metric it vanishes. Theorem~\ref{thm:graph} explains this in terms of independent sets in a graph.

It was shown by Katz in \cite{K83} that \(\rho_n\ge b_3/2\), with equality for \(n=1\) (see also \cite[p.~202]{K91}). The upper bound \(\rho_n\le b_{2n+1}/2\) was announced in \cite[p.~120]{K89}, where he suggested that equality should hold. In \cite[Theorems~0.1 and~0.2]{K91} he determined the rational filling radius for every \(X_n\) and the integral filling radius for \(X_2\), obtaining \(b_3/2\) in both cases. In complex dimension three he showed that
\(\lambda_2/2\le\rho_3\le b_7/2\), where \(\lambda_2>b_3\) is the second positive critical value of the diameter functional. Our result \(\rho_3=b_7/2\) thus gives equality in the upper bound of \cite[Proposition~0.3]{K91}.

Thus \(\rho_n=b_{2n+1}/2\) if and only if \(n=1\) or \(n\ge3\) is a power of a prime. In particular, \(\rho_6=\rho_3<\rho_5\) and \(\rho_{12}=\rho_4\). However, since \(n\mid\lcm(1,\ldots,Q(n))\), we see that \(Q(n)\to\infty\) and so \(\rho_n\to\pi/3\). This answers a question in \cite[p.~203]{K91}.

Other work on the filling radius includes rigidity under positive curvature \cite{Wilhelm92,Yokota13}, as well as dimension-dependent universal bounds on the filling radius, and related results on the length of short closed geodesics and Urysohn width \cite{BB21,Brunnbauer08,Guth11,LLNR22,Nabutovsky22,Papasoglu20,Sabourau04}. Various applications to positive scalar curvature and quantitative \(K\)-theory are also known \cite{CLL23,WXYZ26}.

\subsection{Extension and divisibility}
Let \(X=X_{n_1}\times\cdots\times X_{n_r}\) with the product Riemannian metric. We write \(H_i\) for the pullback under projection to \(X_{n_i}\) of the hyperplane class on \(X_{n_i}\). For each multi-index \(K=(k_1,\ldots,k_r)\) with \(0\le k_i\le n_i\), we set
\[
  H^K=\prod_i H_i^{k_i},\qquad
  e_K=[\textstyle\prod_i\CP^{k_i}],\qquad x_K=(i_t)_*e_K,\qquad |K|=\sum_i k_i.
\]
Throughout we use the standard complex orientations, and all homology and cohomology groups will have coefficients in \(\Z\) unless stated otherwise. We write \(H^k,e_k,x_k\) when there is only one factor. If \(C\) is an abelian group we write \(C[H]=C\otimes_\Z\Z[H]\), and similarly with other variables. Polynomial congruences will always be taken in these modules. Every element of \(H^*(X;C)\) can be written uniquely as a polynomial \(F(H)\in C[H]\) with the exponents in the ranges indicated above. We say that \(F\) \emph{extends} if it lies in the image of \(i_t^*\).

Set \(s=2t\). The sequence \((b_j)\) is strictly increasing to \(2\pi/3\). Thus for any \(s\) in \((b_3,2\pi/3)\) there is a unique odd integer \(N\) such that
\begin{equation}\label{eq:stage}
  b_N<s\le b_{N+2},\quad
  N=2h+1,\quad d=\max(2,h),\quad
  L_h=3\cdot5\cdots N,\quad A=2L_h.
\end{equation}
Here \(d\) governs orders and \(A\) governs divisibility. We write \(C[b]=\{c\in C:bc=0\}\).

\begin{theorem}[Extension and homology image]\label{thm:main}
Let \(C\) be any abelian group, and \(s=2t>0\).
\begin{enumerate}
\item In the range \eqref{eq:stage}, \(F\) extends over \(U_t(X)\) if and only if
\begin{equation}\label{eq:translation}
  F-F(0)\in A\cdot C[H],\qquad
  F(H+Z)-F(H)\equiv0\pmod{(Z_1,\ldots,Z_r)^{d+1}}.
\end{equation}
The first condition means that the coefficients of all positive-degree terms of \(F\) lie in \(AC\). In the second, one expands \(F(H+Z)-F(H)\) first as a formal polynomial in independent variables \(H\) and \(Z\), and then imposes the relations on \(H\).
\item For \(s\) in \eqref{eq:stage} and coefficients in \(C\), \(\ker((i_t)_*)\) is the direct sum over all \(K\) with \(|K|>0\) of
\begin{equation}\label{eq:kernel}
  (m_K C+C[A])e_K,\qquad
  m_K=\frac{g_K}{\gcd(g_K,\lcm(1,\ldots,d))},\qquad
  g_K=\gcd\{k_i:k_i>0\}.
\end{equation}
\item Over \(\Z\) in \eqref{eq:stage}, all \(x_K\) (\(|K|>0\)) are of order \(m_K\), independently of \(n_1,\ldots,n_r\). Let \(D_K=\prod_{p\mid m_K}p^{v_p(A)}\). Then there are simultaneous cyclic direct summands in \(H_*(U_t(X);\Z)\) of orders \(m_K D_K\), generated by \(y_K\) such that \(x_K=D_K y_K\). So if \(m_K=1\), this is a trivial summand and \(y_K=x_K=0\).
\item For \(0<s\le b_3\), all classes extend and \((i_t)_*\) is split injective on integral homology. For \(s\ge 2\pi/3\), only constants extend and all positive-degree homology classes map to \(0\). As \(t\) increases, the maps between the various images of \((i_t)_*\) are induced by the identity on \(H_*(X;C)\).
\end{enumerate}
\end{theorem}

\begin{proof}[Deduction of Theorem~\ref{thm:radius}]
Write \(K=(n_1,\ldots,n_r)\) and \(g=g_K\). Part (iv) of Theorem~\ref{thm:main} deals with \(s\le b_3\) and \(s\ge 2\pi/3\). In between we use \eqref{eq:kernel} to count the remaining prime powers. For each prime \(p\),
\[
 v_p(\operatorname{ord} x_K)
   =\#\{a\ge1:p^a\mid g,\ p^a>d\}.
\]
All these counts vanish for \(g=1,2\). If \(g\ge3\), they vanish simultaneously if and only if \(d\ge Q(g)\), that is, if and only if \(s>b_{2Q(g)+1}\). If \(s=b_{2Q(g)+1}\), then \(d=Q(g)-1\), so just one term remains, namely \(Q(g)=p^a\), and \(x_K\) has order \(p\).
\end{proof}

\stage{The role of the coefficients}
In the range given by \eqref{eq:stage}, the conditions in \eqref{eq:translation} say precisely that for every \(K\ne0\) the coefficient \(c\) of \(H^K\) lies in \(AC\cap C[m_K]\). In Section~\ref{sec:products} we show that for this monomial the translation coefficients occurring in the congruence have greatest common divisor \(m_K\). Thus if \(C\) is torsion-free, only constants extend once \(s>b_3\).

On crossing \(b_5\) divisibility changes while orders stay the same. For \(X_5\) we have \(d=2\) and \(m_5=5\) at both stages \(h=1,2\). As \(s\) crosses \(b_5\), \(A\) increases from \(6\) to \(30\), and \(D_5=5^{v_5(A)}\) from \(1\) to \(5\). By Theorem~\ref{thm:main}(iii), \(x_5\) initially generates a direct summand of order \(5\) and then becomes five times a generator of a direct summand of order \(25\). Its image modulo \(5\) thus vanishes at this stage.

For \(X_4\) and \(b_3<s\le b_5\) we find \(A=6\) and \(m_4=2\). Thus \(6H^4\) extends over \(\Z/12\). Over \(\Z/2\), however, \(H^4\) satisfies the translation test but is not divisible by \(6\). The image of the integral fundamental class continues to have order \(2\) up to and including \(s=b_9\).

Dually, the image of \(ce_K\) has the same order as \(c\) in \(C/(m_K C+C[A])\). If \(C=\Z/l\) and \(c=1\), this is \(\gcd(m_K,l/\gcd(l,A))\). For \(X_3\) and \(b_3<s\le b_7\) we have \(m_3=D_3=3\), so \(x_3=3y_3\) in a cyclic direct summand of order \(9\). Thus the image of the fundamental class has order \(3\) over \(\Z\) and over \(\Z/9\), but vanishes over every field.

More generally, if \(1\le k\le n\), then over a field of characteristic \(p>0\) the image of \(e_k\) survives precisely up to and including
\[
 s=\begin{cases}
 b_p & p\ge5\text{ and }p\mid k,\\
 b_3 & \text{otherwise}.
 \end{cases}
\]
For in the range \eqref{eq:stage} we need \(p\mid m_k\) and \(p\nmid A\). The second condition is equivalent to \(p>2h+1\), and then the first is equivalent to \(p\mid k\). Over fields of characteristic zero the cutoff is at \(b_3\). So in particular, provided \(n=2^a3^b\ge3\), the filling radius over any field is \(b_3/2<\rho_n\).

For each prime \(p\) dividing \(m_K\) we may choose a normalized
generator \(g_{K,h,p}=(D_K/p^a)(y_K)_p\) of the corresponding primary
component of the direct summand in Theorem~\ref{thm:main}(iii), where
\(a=v_p(A)\). We may choose these compatibly so that
\(g_{K,h,p}\mapsto p^{a'-a}g_{K,h',p}\) whenever \(p\mid m'_K\)
at the larger scale (Proposition~\ref{prop:coherent} and the paragraph
following it). However, there are no compatible retractions even for
\(X_9\) as the scale passes \(b_7\) (Proposition~\ref{prop:nosplit}).

\subsection{Products and divided powers}
Let \(\mathcal I_t(X;C)\) be the image of the natural map \(H_*(X;C)\to H_*(U_t(X);C)\). If \(X\) and \(Y\) are both finite products of complex projective spaces, with the normalized Fubini--Study metric on each factor, and if \(X,Y\) and \(X\times Y\) carry their Riemannian product metrics, then for every commutative ring \(R\) with identity the exterior product on representatives induces a natural isomorphism
\[
  \mathcal I_t(X;R)\otimes_R\mathcal I_t(Y;R)
  \ \xrightarrow{\ \cong\ }\ \mathcal I_t(X\times Y;R).
\]
However, the natural map \(\mathcal I_t(X;R)\otimes_R\mathcal I_t(Y;R)\to H_*(U_t(X);R)\otimes_R H_*(U_t(Y);R)\) need not be injective. See Section~\ref{sec:stable}.

If \(R=\Z\), we may embed each factor \(X_{n_i}\) linearly in \(\CP^M\) for \(M\) large, and multiply via coordinatewise Segre embeddings. We identify the source of the stable image with the divided power algebra \(\Gamma(L)\) over \(\Z\), where \(L\) is the free abelian group of rank \(r\) generated by the line classes. We write \(\gamma_k(v)\) for the \(k\)th divided power of \(v\). Thus \(\gamma_k(v)\) has weight \(k\) and degree \(2k\). In particular, in rank \(1\) we have \(e_k=\gamma_k(e_1)\), and \(e_i e_j=\binom{i+j}{i}e_{i+j}\).

\begin{theorem}[Stable image]\label{thm:stable}
For \(s\) as in \eqref{eq:stage}, the stable image of the integral homology is naturally isomorphic to
\begin{equation}\label{eq:stable}
  \frac{\Gamma(L)}{(\text{weights }1,\ldots,d)}
  \ \cong\ \Z\oplus\bigoplus_p \Gamma^+(L/pL)\langle q_p\rangle,
  \qquad q_p=\min\{p^a:p^a>d\}.
\end{equation}
That is, we quotient out by the ordinary ideal generated by the indicated weights. Here \(\Gamma(L/pL)\) is the divided power algebra over \(\Z\) on the \(\Z\)-module \(L/pL\), \(+\) means restrict to positive weights, and \(\langle q\rangle\) means multiply all weights by \(q\). In particular, for any \(v\in L\) and \(k>0\), \(\gamma_k(v)\) has \(p\)-component equal to \(\gamma_{k/q_p}(\bar v)\) if \(q_p\) divides \(k\), and \(0\) otherwise. It follows that the finite images with \(0\le k_i\le n_i\) embed naturally into the stable image as graded abelian groups,
with weights preserved.

If \(f:X\to Y\) is any continuous map between finite products as above with their Riemannian product metrics, then for any abelian coefficient group \(C\) the map \(f_*\) takes the kernel of the map to tube homology into the corresponding kernel for the target. Thus there is an induced map
\[
 f_t:\mathcal I_t(X;C)\longrightarrow\mathcal I_t(Y;C),
 \qquad (i_t)_*z\longmapsto(i_t)_*f_*z,
\]
natural in \(t\) and \(C\), even if \(f\) does not induce a map of
tubes. Over \(\Z\) this map on positive \(p\)-primary summands is the
restriction of \(\Gamma^+(f_{*,2}\bmod p)\langle q_p\rangle\) to
the source rectangle, with image in the target rectangle. Here
\(f_{*,2}\) denotes the induced map on integral \(H_2\).

\end{theorem}

So in particular the effect on each primary summand of the image
depends only on \(f_{*,2}\bmod p\), whatever the orders of the elements
of that summand. For example, in the integral divided power
algebra on \(\Z/p\), \(\gamma_j(\bar 1)\) has order \(p^{1+v_p(j)}\)
for \(j>0\) (see Section~\ref{sec:stable}).

\subsection{Proof strategy}
In \cite{KP}, Katz considers pyramids over a projective line in \(X_2\) as critical points of the diameter functional. The first such attachment corresponds to coning off the projective line of each regular tetrahedron \cite[\S8]{KFM}, \cite[\S6]{KS}, \cite[Corollary~7.10]{LMO}. It follows from his spectral sequence that the order of \(e_k\) (\(k>0\)) in the homology of the partial join is \(k/\gcd(k,2)\) (see Remark~\ref{rem:katz}). For larger \(t\), there are in principle more attaching sets and their intersections to consider. For the circle the homotopy types of the Vietoris--Rips complexes are known \cite{AA17}. For critical diameters on round spheres see \cite{MW26}. The homotopy types for projective spaces remain open in general \cite[Question~8]{ABV}. Here we determine the image of the homology of \(X_n\) in that of each open neighborhood \(U_t(X_n)\).

Fix \(1\le k\le n\) and a scale as in \eqref{eq:stage}. We wish to
find the smallest positive multiple of \(e_k\) which bounds in the
tube. In Section~\ref{sec:charge} we replace the tube by the
simplicial complex of all finite subsets of the projective space
that have diameter less than \(s=2t\). To each
ordered quadruple of points in a simplex we associate an integer,
its \emph{charge}. The subcomplex of simplices
all of whose charges are zero is homotopy equivalent to \(X_n\).
Any other simplex intersects this subcomplex in a homotopy \(2\)-sphere.

These spheres form a family parametrized by flags of charged simplices. The pullback \(\xi\) of \(H\) to the total space satisfies \(\xi^2=u\xi-v\), where \(u,v\) are classes on the base. It follows from the Mayer--Vietoris sequence that \(H^k\) extends if and only if the coefficient of \(\xi\) in the linear remainder of \(\xi^k\) modulo this quadratic relation is zero. Evaluating this class on integral cycles of the base gives precisely the integers \(c\) such that \(c x_k=0\). If \(X,X+Z\) are the formal roots of \(T^2-uT+v\), then this coefficient is the divided difference
\[
 \frac{(X+Z)^k-X^k}{Z}
   =\sum_{i=1}^k\binom ki X^{k-i}Z^{i-1},
 \qquad Z^2=P=u^2-4v.
\]

Various families of projective lines (see Section~\ref{sec:harmonics}) realize the first \(\min(d,k)\) binomial coefficients as integral periods. Hence their greatest common divisor \(m_k\) annihilates \(x_k\). Also, from the period \(1\) modulo \(A\) we see that \(x_k\) is divisible by \(A\) in the tube. The tetrahedron already realizes the first integral period and, when present, the second. This accounts for the change in divisibility on crossing \(b_5\), although the orders for a single factor remain unchanged.

To show that \(m_k\) is the exact order, we extend \(AH^k\) modulo \(Am_k\). This extension takes the value \(A\bmod Am_k\) on \(x_k\), and this value has order \(m_k\). Now in the divided difference above, the terms with \(i\le d\) vanish modulo \(Am_k\) on multiplying by \(A\). Each factor of \(P\) corresponds to two powers of \(Z\). If \(d\) is odd, one more coefficient would make up a complete pair. Since \(d+1\) is even, this coefficient can change the greatest common divisor only if its index is a power of two, in which case we have the additional divisibility from Theorem~\ref{thm:jet}. In fact this theorem determines all integral relations between \(u,v\) of weight less than \(n\). In this range the ideal of relations is generated by \(A P^{\lceil d/2\rceil}\) (Proposition~\ref{lem:diagonal}). In Section~\ref{sec:translation} we deduce from these bounds the results stated in the introduction.

The remainder of the paper is devoted to proving Theorem~\ref{thm:jet}. In Sections~\ref{sec:words}--\ref{sec:circle} we show that charge tables can be represented by signed tricolor words (Theorem~\ref{thm:colors}). After identifying equal rows in a nonzero table, we take as vertices of a graph the letters which may occur last. This graph is a path or a claw for a reduced nonwheel, and a cycle for a wheel with at least five rim rows (Theorem~\ref{thm:roots}). Keeping track of one named color as we go round the boundary determines the integral generator (Theorem~\ref{thm:circle}). Only certain nonwheels can obstruct the extension of classes from the wheels. It suffices, by deletion (Corollary~\ref{cor:delete}), to rule these out in a single arity (Theorem~\ref{thm:metric}).

This is done in Sections~\ref{sec:wheel}--\ref{sec:poles}. As we go round an odd rim, the directions at successive vertices turn through a semicircle (Theorem~\ref{thm:sharpsteps}). By a suitable rotation of an ordered arc we can control its projected width (Theorem~\ref{thm:radial} and Lemma~\ref{lem:curvedwidth}). The second eigenvalue of a weighted Gram matrix gives the greatest amount by which the bounds on three squared spokes may be simultaneously increased. With six given lower bounds the test reduces to a quadratic form. Fixing one face increases the form by a positive multiple of the corresponding Gram determinant, giving bounds on opposite edges and on phases (Lemmas~\ref{lem:compress}--\ref{lem:phase}).

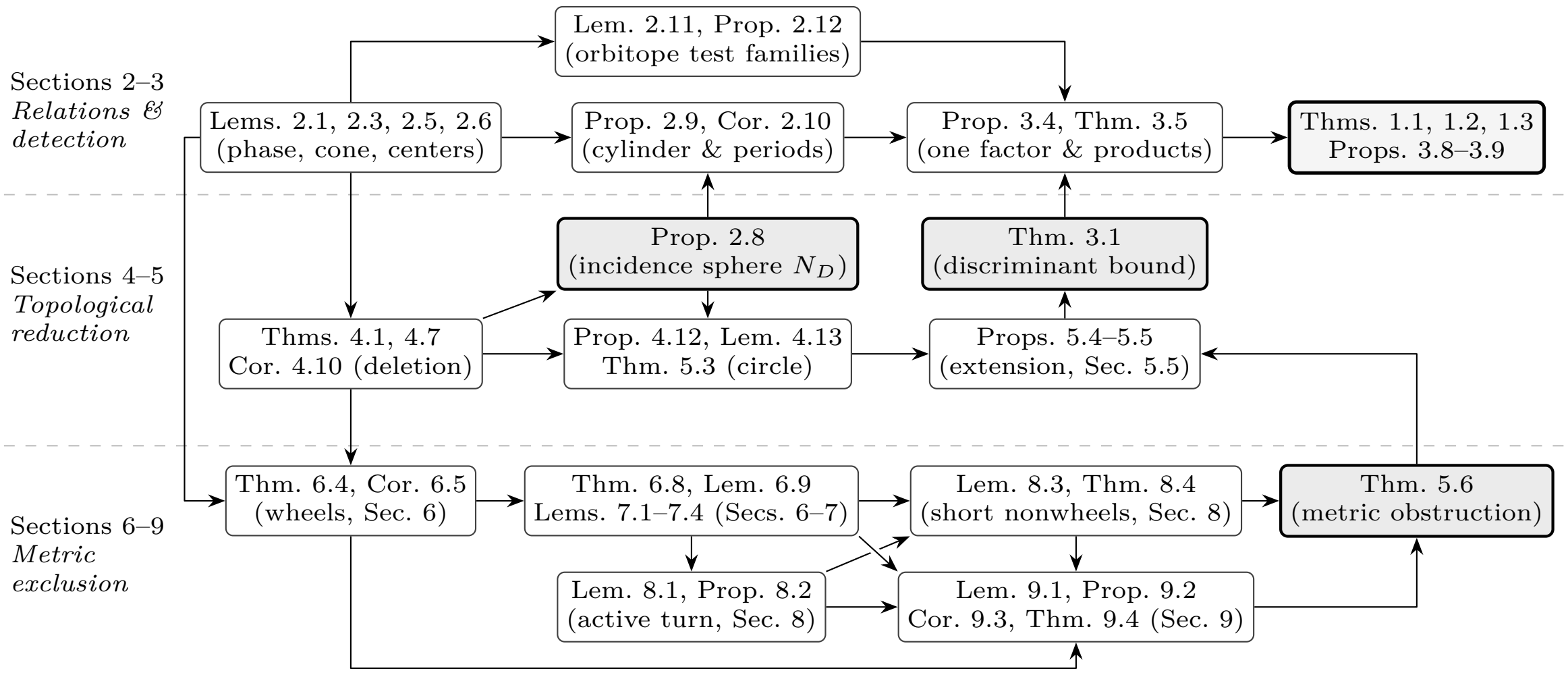
\begin{figure}[htbp]
\centering
{\hypersetup{linkcolor=black}%
\begin{tikzpicture}[>=Stealth,font=\scriptsize,line join=round,
  box/.style={draw=black!75,rounded corners=2pt,fill=white,inner sep=2.4pt,align=center},
  key/.style={draw=black,thick,rounded corners=2pt,fill=black!8,inner sep=2.6pt,align=center},
  main/.style={draw=black,line width=0.95pt,rounded corners=2pt,fill=black!4,inner sep=2.8pt,align=center}]

  \node[anchor=west,align=left,inner sep=1.5pt,font=\scriptsize] at (-7.95, 2.25) {Sections~\ref{sec:charge}--\ref{sec:translation}\\{\itshape Relations \&}\\{\itshape detection}};
  \node[anchor=west,align=left,inner sep=1.5pt,font=\scriptsize] at (-7.95, 0.35) {Sections~\ref{sec:words}--\ref{sec:circle}\\{\itshape Topological}\\{\itshape reduction}};
  \node[anchor=west,align=left,inner sep=1.5pt,font=\scriptsize] at (-7.95,-2.10) {Sections~\ref{sec:wheel}--\ref{sec:poles}\\{\itshape Metric}\\{\itshape exclusion}};

  \draw[black!25,dashed] (-7.95, 1.42) -- (7.35, 1.42);
  \draw[black!25,dashed] (-7.95,-1.04) -- (7.35,-1.04);

  \node[box]  (up)   at (-1.05, 2.92) {Lem.~\ref{lem:sample}, Prop.~\ref{prop:upper}\\(orbitope test families)};
  \node[box]  (ch)   at (-4.55, 1.98) {Lems.~\ref{lem:projection}, \ref{lem:cone}, \ref{lem:local}, \ref{lem:center}\\(phase, cone, centers)};
  \node[box]  (att)  at (-1.05, 1.98) {Prop.~\ref{prop:attachment}, Cor.~\ref{cor:period}\\(cylinder \& periods)};
  \node[box]  (one)  at ( 2.45, 1.98) {Prop.~\ref{prop:one}, Thm.~\ref{thm:graph}\\(one factor \& products)};
  \node[main] (main) at ( 5.90, 1.98) {Thms.~\ref{thm:radius}, \ref{thm:main}, \ref{thm:stable}\\Props.~\ref{prop:coherent}--\ref{prop:nosplit}};

  \node[key]  (sph)  at (-1.05, 0.84) {Prop.~\ref{prop:sphere}\\(incidence sphere \(N_D\))};
  \node[key]  (jet)  at ( 2.45, 0.84) {Thm.~\ref{thm:jet}\\(discriminant bound)};
  \node[box]  (col)  at (-4.55,-0.14) {Thms.~\ref{thm:colors}, \ref{thm:roots}\\Cor.~\ref{cor:delete} (deletion)};
  \node[box]  (circ) at (-1.05,-0.14) {Prop.~\ref{prop:gysin}, Lem.~\ref{lem:disc}\\Thm.~\ref{thm:circle} (circle)};
  \node[box]  (idx)  at ( 2.45,-0.14) {Props.~\ref{prop:index}--\ref{prop:primitive}\\(extension, Sec.~\ref{sec:jet})};

  \node[box]  (wh)   at (-4.55,-1.58) {Thm.~\ref{thm:sharpsteps}, Cor.~\ref{cor:wheel}\\(wheels, Sec.~\ref{sec:wheel})};
  \node[box]  (tri)  at (-1.21,-1.58) {Thm.~\ref{thm:radial}, Lem.~\ref{lem:curvedwidth}\\Lems.~\ref{lem:compress}--\ref{lem:phase} (Secs.~\ref{sec:wheel}--\ref{sec:triangle})};
  \node[box]  (fan)  at ( 2.56,-1.58) {Lem.~\ref{lem:chord}, Thm.~\ref{thm:short}\\(short nonwheels, Sec.~\ref{sec:fan})};
  \node[key]  (met)  at ( 5.90,-1.58) {Thm.~\ref{thm:metric}\\(metric obstruction)};
  \node[box]  (chk)  at (-1.21,-2.62) {Lem.~\ref{lem:large-modulus}, Prop.~\ref{cor:length}\\(active turn, Sec.~\ref{sec:fan})};
  \node[box]  (pol)  at ( 2.56,-2.62) {Lem.~\ref{lem:three-columns}, Prop.~\ref{prop:bisector}\\Cor.~\ref{cor:oneedge}, Thm.~\ref{thm:aggregate} (Sec.~\ref{sec:poles})};

  \draw[->] (ch) -- (att);
  \draw[->] (ch.north) |- (up.west);
  \draw[->] (up.east) -| (one.north);
  \draw[->] (att) -- (one);
  \draw[->] (one) -- (main);

  \draw[->] (ch) -- (col);
  \draw[->] (col.north east) -- (sph.south west);
  \draw[->] (sph) -- (att);
  \draw[->] (sph) -- (circ);
  \draw[->] (col) -- (circ);
  \draw[->] (circ) -- (idx);
  \draw[->] (idx) -- (jet);
  \draw[->] (jet) -- (one);

  \draw[->] (ch.west) -- (-6.18, 1.98) -- (-6.18,-1.58) -- (wh.west);
  \draw[->] (col) -- (wh);
  \draw[->] (wh) -- (tri);
  \draw[->] (tri) -- (fan);
  \draw[->] (fan) -- (met);
  \draw[->] (fan) -- (pol);
  \draw[->] (wh.south) -- (-4.55,-3.22) -| (pol.south);
  \draw[->] (tri) -- (chk);
  \draw[->] (chk) -- (pol);
  \draw[->] (chk.north east) -- (fan.south west);
  \draw[white,line width=2.4pt] (tri.south east) -- (pol.north west);
  \draw[->] (tri.south east) -- (pol.north west);
  \draw[->] (pol.east) -| (met.south);
  \draw[->] (met.north) |- (idx.east);

\end{tikzpicture}}
\caption{Dependencies among the main results. The metric obstruction enters the proof of Theorem~\ref{thm:jet} through Section~\ref{sec:circle}.}\label{fig:dependency-map}
\end{figure}

The active turn is less than \(\pi/3\) (Proposition~\ref{cor:length}).
For short configurations we add the three phase estimates
(Theorem~\ref{thm:short}). If there is just one active pair,
a balanced projection of three vectors controls the loss at the two
contacts and the gain elsewhere (Proposition~\ref{prop:bisector}).
For longer intervals one chord controls both the number of steps
and the gain from moving the pole (Theorem~\ref{thm:aggregate}).
Figure~\ref{fig:dependency-map} indicates the dependencies.

\section{Four-point charges and the attachment of projective lines}\label{sec:charge}

Let \(X=X_n\), \(n\ge1\), and suppose \(0<s=2t\le2\pi/3\).
Then the strict Vietoris--Rips complex \(V_s=\VR_{<s}(X)\) is the collection of all finite subsets of diameter less than \(s\).
As described in Section~\ref{sec:periods}, this is a model for the open tube \(U_t(X)\).
Even at the endpoint, each edge of any simplex has overlap modulus greater than \(1/2\).
We can therefore associate an integer to any ordered quadruple of vertices of the simplex.
If all these integers vanish, then the vertices have a strict common center.
If not, then the uncharged faces form a homotopy \(2\)-sphere, and the integer associated to each tetrahedron is the value of the hyperplane class on its boundary.

We will allow repeated entries in our finite lists of rays. A ray and any unit lift \(v\) will be denoted by the same letter, and we write \(P_v=vv^*\) for the corresponding projector. All inner products will be linear in the second variable.

\subsection{A four-point obstruction}
We define the cyclic phase (see~\cite{Brehm,Goldman99})
\[
  \phi(x,y,z)=\Arg\big(\ang xy\ang yz\ang zx\big)\in(-\pi,\pi)
\]
as long as the cyclic product does not belong to \((-\infty,0]\). If the moduli of the three edges are \(t_1,t_2,t_3>0\), then the Gram determinant gives
\begin{equation}\label{eq:gram}
  1-\sum_{i=1}^3 t_i^2+2t_1t_2t_3\cos\phi\ \ge\ 0,
\end{equation}
where the cosine is well defined even if the cyclic product lies on the cut. Indeed, on the cut we would have
\[
  (t_1+t_2t_3)^2\le(1-t_2^2)(1-t_3^2).
\]
In particular, if all three moduli exceed \(1/2\), the cyclic product avoids the cut.

The value of the cyclic phase does not depend on which unit vectors we choose to represent the rays. If all four phases are defined for a given quadruple, we set
\[
  \omega=\frac{1}{2\pi}\delta\phi,\qquad
  \delta\phi(v_0,v_1,v_2,v_3)
  =\sum_{a=0}^3(-1)^a\phi(v_0,\ldots,\widehat{v_a},\ldots,v_3).
\]
Since each edge appears once with each orientation in the sum around the boundary, \(\exp(i\delta\phi)=1\). Thus the \emph{four-point charge} \(\omega\) is alternating and locally constant, and takes values in \(\{0,\pm1\}\). Also, \(\delta\omega=0\) for any list for which all phases are defined. We say that a set of four positions is a \emph{basis} if its charge is nonzero, and that a list is \emph{charged} if it contains a basis.

Ng, Kibble and Vachaspati \cite[arXiv version, (21)--(22)]{NgKibbleVachaspati2008} also consider the sum of phases around the boundary of a tetrahedron in \(\CP^2\). They order the vertices as \(i,k,j\) where we use \(i,j,k\). So their product is the complex conjugate of ours, and the phases differ by a sign away from the cut. We will use these four-point charges on overlapping sets to describe the attachments of the various projective lines.

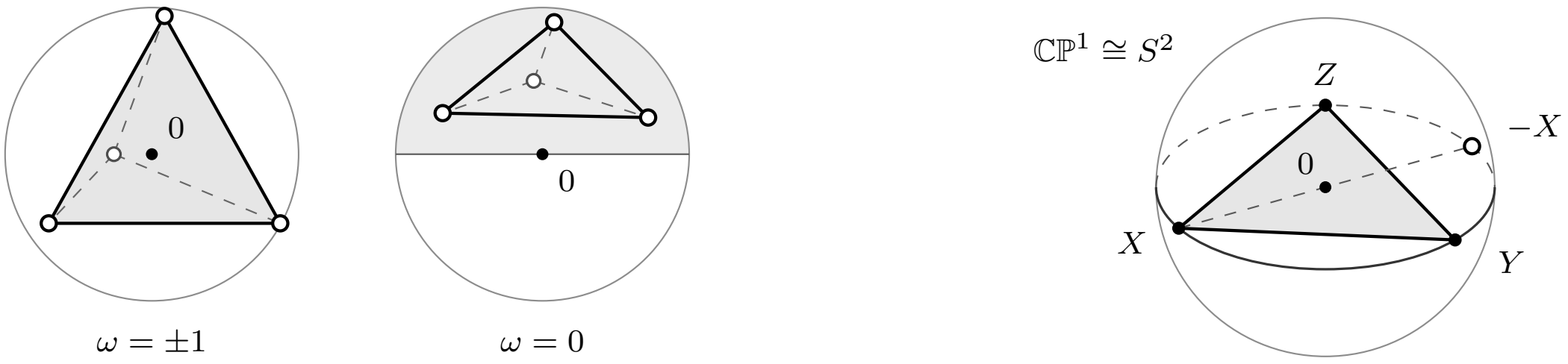
\begin{figure}[htbp]
\centering
\begin{minipage}[c]{0.49\textwidth}
\centering
\begin{tikzpicture}[font=\small,line join=round]
  \def\r{1.30}
  \begin{scope}[xshift=-1.73cm]
    \draw[black!45,thin] (0,0) circle (\r);
    \foreach \pt/\t in {A/90,B/210,C/330}{
      \coordinate (\pt) at
        ({\r*(sqrt(8)*cos(\t)*cos(15)+sin(15))/3},{\r*sqrt(8)*sin(\t)/3});
    }
    \coordinate (D) at ({-\r*sin(15)},0);
    \fill[black!10] (A)--(B)--(C)--cycle;
    \draw[black!60,thin,dashed] (D)--(A) (D)--(B) (D)--(C);
    \draw[thick] (A)--(B)--(C)--cycle;
    \fill (0,0) circle (1.5pt);
    \node[above right=0.5pt,font=\footnotesize] at (0,0) {\(0\)};
    \node[circle,draw=black!70,fill=white,semithick,inner sep=1.2pt] at (D) {};
    \foreach \pt in {A,B,C}{
      \node[circle,draw,fill=white,thick,inner sep=1.35pt] at (\pt) {};
    }
    \node[below=4pt,font=\footnotesize] at (0,-\r) {\(\omega=\pm1\)};
  \end{scope}

  \begin{scope}[xshift=1.73cm]
    \fill[black!8] (\r,0) arc[start angle=0,end angle=180,radius=\r] -- cycle;
    \draw[black!45,thin] (0,0) circle (\r);
    \draw[thin,black!65] (-\r,0) -- (\r,0);
    \coordinate (A) at (-0.68*\r,0.28*\r);
    \coordinate (B) at (0.08*\r,0.90*\r);
    \coordinate (C) at (0.72*\r,0.25*\r);
    \coordinate (D) at (-0.06*\r,0.50*\r);
    \draw[black!60,thin,dashed] (D)--(A) (D)--(B) (D)--(C);
    \draw[thick] (A)--(B)--(C)--cycle;
    \fill (0,0) circle (1.5pt);
    \node[below right=0.5pt,font=\footnotesize] at (0,0) {\(0\)};
    \node[circle,draw=black!70,fill=white,semithick,inner sep=1.2pt] at (D) {};
    \foreach \pt in {A,B,C}{
      \node[circle,draw,fill=white,thick,inner sep=1.35pt] at (\pt) {};
    }
    \node[below=4pt,font=\footnotesize] at (0,-\r) {\(\omega=0\)};
  \end{scope}
\end{tikzpicture}
\end{minipage}\hfill
\begin{minipage}[c]{0.47\textwidth}
\centering
\begin{tikzpicture}[font=\small,line join=round]
  \def\r{1.50}
  \pgfmathsetmacro{\h}{\r*sin(29)}
  \draw[black!45,thin] (0,0) circle (\r);
  \foreach \pt/\t in {X/-60,Y/50,Z/180,AX/120}{
    \coordinate (\pt) at ({\r*sin(\t)},{-\h*cos(\t)});
  }
  \fill[black!10] (X)--(Y)--(Z)--cycle;
  \draw[black!65,thin,dashed] (-\r,0)
    arc[start angle=180,end angle=0,x radius=\r,y radius=\h];
  \draw[black!80,semithick] (-\r,0)
    arc[start angle=180,end angle=360,x radius=\r,y radius=\h];
  \draw[thick] (X)--(Y)--(Z)--cycle;
  \draw[black!65,thin,dashed] (X)--(AX);
  \fill (0,0) circle (1.5pt);
  \node[anchor=south east,inner sep=1.2pt,font=\footnotesize] at (-0.05,0.07) {\(0\)};
  \node[circle,draw,fill=white,thick,inner sep=1.35pt] at (AX) {};
  \foreach \pt in {X,Y,Z}{\fill (\pt) circle (1.65pt);}
  \node[font=\footnotesize] at (196:1.78) {\(X\)};
  \node[font=\footnotesize] at (-22:1.78) {\(Y\)};
  \node[above=1.5pt,font=\footnotesize] at (Z) {\(Z\)};
  \node[font=\footnotesize] at (16:1.93) {\(-X\)};
  \node[above left=1pt,font=\footnotesize] at (141:\r) {\(\CP^1\cong S^2\)};
\end{tikzpicture}
\end{minipage}
\par\smallskip
\makebox[0.49\textwidth]{\footnotesize (a) Projection test (Lemma~\ref{lem:projection})}\hfill
\makebox[0.47\textwidth]{\footnotesize (b) A great circle and an antipodal pair}
\caption{On the Bloch sphere, (a) distinguishes a tetrahedron enclosing \(0\) from one in an open hemisphere. In (b) the product in \eqref{eq:pauli} is negative on \(X,Y,Z\) and zero on \(X,Y,-X\).}
\label{fig:charge-bloch}
\end{figure}

It is convenient to identify a projective line with the unit sphere in the space of traceless \(2\times2\) Hermitian matrices, with inner product \(\tr(AB)/2\). In coordinates the map is
\[
  v\longmapsto 2P_v-I
  \longleftrightarrow
  \big(2\Re(\ol v_1 v_2),\,2\Im(\ol v_1 v_2),\,|v_1|^2-|v_2|^2\big).
\]
So spherical angle is the same as projective distance. If \(X,Y,Z\) are points on this sphere, then their cyclic product is the trace of the product of their projectors and hence equals
\begin{equation}\label{eq:pauli}
  (1+X\cdot Y+Y\cdot Z+Z\cdot X+i\det(X,Y,Z))/4.
\end{equation}
This lies in \((-\infty,0]\) if and only if \(0\) belongs to the convex hull of the three points. Either condition implies that the determinant with the three points as rows vanishes, so that the three points lie on a great circle. Suppose the successive gaps on this circle are \(\alpha,\beta,\gamma\), with sum \(2\pi\). Then the real part in \eqref{eq:pauli} equals
\(-\cos(\alpha/2)\cos(\beta/2)\cos(\gamma/2)\).
This is nonpositive if and only if none of the gaps exceeds \(\pi\), that is, if and only if the three points do not all lie in any open semicircle (Figure~\ref{fig:charge-bloch}).

\begin{lemma}[Projection]\label{lem:projection}
Suppose all six moduli exceed \(1/2\). Fix two distinct rays of the quadruple and project the other two orthogonally onto the complex \(2\)-plane spanned by the fixed rays. Normalize the images. The original quadruple is a basis if and only if the resulting tetrahedron on the unit \(2\)-sphere contains \(0\) in its interior. In that case all four original boundary phases, with incidence signs, have the same strict sign as the charge.
\end{lemma}
\begin{proof}
Multiply the components normal to the plane by \(\sqrt{\lambda}\) and normalize, letting \(\lambda\) decrease from \(1\) to \(0\). The two phases involving the fixed edge do not change. Consider either remaining face. Phase the moving lifts to have positive coordinates \(s,t>1/2\) along its fixed ray. Then, up to positive factors, the cyclic product in a suitable order is
\[
 st+z+\lambda w,
\]
where \(z\) and \(w\) are the inner products of the remaining in-plane components and of the normal components, respectively. If this were \(-l\) for some \(l\ge0\), the original modulus would satisfy
\[
 |st+z+w|\le l+(1-\lambda)|w|\le |z|+|w|-st
 \le\sqrt{(1-s^2)(1-t^2)}-st<1/2.
\]
The second inequality follows from \(l+st\le |z|+\lambda|w|\), and the third from Cauchy--Schwarz. This contradicts our assumption on the original moduli. So none of the cyclic products can lie on the cut, and hence the charge is unchanged even if some modulus drops below \(1/2\).

After projection, \(0\) does not lie in any of the four triangular faces. If \(0\) is outside the convex hull, all four points lie in some open hemisphere. Contract them to its center. No cyclic product meets the cut during this deformation, so the charge is zero. Otherwise \(0\) is in the interior of the convex hull, for the faces cover the boundary (and in the degenerate case the whole convex hull). Expansion by minors gives the four signed face determinants which, divided by their sum, are the barycentric coordinates of \(0\). Since these coordinates are strictly positive, all four determinants have the same strict sign, and hence, by \eqref{eq:pauli}, so do the four signed phases. In particular the charge is nonzero. To compare signed phases on two original faces sharing an edge, it suffices to keep that edge fixed when projecting.
\end{proof}

\subsection{Winding and the two-ray test}
Suppose we wish to compare charges at two poles \(x,y\) by travelling along the projective line between them. For any two other positions we can choose a path from pole to pole satisfying both overlap inequalities. So given three positions we have three such paths, one for each pair. The discrepancy between the three paths is given by a winding number.

Suppose \(x,y\) are distinct rays, phased so that \(R=\ang yx\ge0\). Let the rays \(v_i\) form a list with all pairwise moduli greater than \(1/2\). Set \(p_i=|\ang x{v_i}|^2\) and \(q_i=|\ang y{v_i}|^2\). Note that the moduli at either pole may be smaller. Let \(0<d_i\le\min(p_i,q_i)\) and suppose
\begin{equation}\label{eq:gapcut}
  |\ang{v_i}{v_j}|>\sqrt{(1-d_i)(1-d_j)}-\sqrt{d_i d_j}\qquad(i\ne j).
\end{equation}
The right-hand side decreases if either bound is increased. So by \eqref{eq:gram} the phase \(\phi(u,v_i,v_j)\) is defined as long as \(|\ang u{v_i}|^2\ge d_i\) and \(|\ang u{v_j}|^2\ge d_j\), in particular at both poles. We set
\[
  A_i=\ang y{v_i}\ang{v_i}x,\qquad t_i=A_i-Rd_i.
\]
The displacement \(t_i\) will control the linear term in the slack
\begin{equation}\label{eq:slack}
  |\ang{v_i}{x+hy}|^2-d_i\norm{x+hy}^2
  =p_i-d_i+2\Re(\ol h t_i)+|h|^2(q_i-d_i).
\end{equation}

\begin{lemma}[Winding]\label{lem:winding}
Each \(t_i\) is nonzero, and no two point in opposite directions. Also,
\[
  \omega(x,v_i,v_j,v_k)-\omega(y,v_i,v_j,v_k)
  =-\operatorname{wind}_0(t_i,t_j,t_k,t_i)
\]
for the triangle with straight edges.
\end{lemma}
\begin{proof}
Since \(|A_i|=\sqrt{p_iq_i}\ge d_i>Rd_i\), we have \(\Re(\ol{A_i}t_i)>0\). So \(t_i\ne0\), and \(\eps_i=\Arg(A_i/t_i)\) belongs to \((-\pi/2,\pi/2)\).

Given \(i,j\), choose a unit complex number \(e\) with
\(\Re(\ol e t_i),\Re(\ol e t_j)\ge0\). This can be done even if the displacements point in opposite directions. Let \(\beta_a=\Arg(\ol e t_a)\in[-\pi/2,\pi/2]\) for \(a=i,j\). Then along \(u_r=[x+re y]\), \(0\le r<\infty\), both slacks are nonnegative by \eqref{eq:slack}. Also,
\[
  \frac{\ang{v_a}{x+re y}}{e\ang{v_a}y}
  =r+\ol e A_a/q_a.
\]
Its argument starts at \(\beta_a+\eps_a\in(-\pi,\pi)\) and tends continuously to zero as the quotient moves horizontally to the right. Subtracting the argument for \(i\) from that for \(j\) gives \(\phi(u_r,v_i,v_j)-\phi(y,v_i,v_j)\) modulo \(2\pi\). Both sides are continuous and tend to zero, so at \(r=0\) we obtain the following equality of real numbers
\[
  \phi(x,v_i,v_j)-\phi(y,v_i,v_j)
  =\beta_j-\beta_i+\eps_j-\eps_i.
\]
In particular, \(\beta_j-\beta_i\) does not depend on the choice of \(e\). Opposite displacements would admit both perpendicular directions, giving \(+\pi\) and \(-\pi\) respectively, a contradiction. So \(\beta_j-\beta_i=\Arg(t_j/t_i)\). Summing the phase differences cyclically cancels out the \(\eps\)'s and gives \(2\pi\) times the winding number. In cyclic order, the three faces through each pole appear with a minus sign in \(\delta\phi\).
\end{proof}

Now suppose all pairwise moduli, including those at the poles, are at least \(c\), where \(1/2<c<1\). Take \(c^2\le d_i\le\min(p_i,q_i)\). Then \eqref{eq:gapcut} holds since \(1-2c^2<c\). The cyclic product \(RA_i\) for \((x,y,v_i)\) avoids the cut. Subtracting \(Rd_i<|A_i|\) from \(A_i\) preserves the sign of its argument, including zero.

\begin{lemma}[Cone test]\label{lem:cone}
Write \(\theta_i=\Arg t_i\). Then
\begin{equation}\label{eq:cone}
  xyij\text{ is a basis}\quad\Longleftrightarrow\quad
  -1\in\R_{\ge0}t_i+\R_{\ge0}t_j
  \quad\Longleftrightarrow\quad|\theta_i-\theta_j|>\pi.
\end{equation}
In any basis, all four boundary phases, with their incidence signs, have the same strict sign as the charge.
\end{lemma}
\begin{proof}
Since \(\theta_i\) and \(\Arg A_i\) have the same sign, we have \(\phi(x,y,v_i)=\Arg A_i=\theta_i+\eps_i\) with \(\eps_i\) as in the proof of Lemma~\ref{lem:winding}. Substituting the pairwise difference of phases just established gives
\[
  2\pi\omega(x,y,v_i,v_j)
  =\theta_j-\theta_i-\Arg(t_j/t_i).
\]
As we have seen, these two vectors cannot point in opposite directions. So the charge is nonzero if and only if the shorter arc joining their directions crosses the negative real axis. But this is just the cone condition. The statement about the sign follows from Lemma~\ref{lem:projection}.
\end{proof}

In other words, \(\omega(x,y,v_i,v_j)\) is minus the winding number of the triangle \(1,t_i,t_j\) round \(0\) (see Figure~\ref{fig:wheel-winding}(a)).

\begin{corollary}[Merging and contact]\label{cor:contact}
If there is no basis containing both \(x\) and \(y\), we may move \(x\) continuously to \(y\). Otherwise we may choose a new \(x\) on the line \(xy\) so that two positions completing \(x,y\) to a basis both have modulus \(c\) against \(x\). If the completing pair \(i,j\) is unique, we may then choose a new \(y\) on the same line so that all four cross moduli between \(\{x,y\}\) and \(\{i,j\}\) equal \(c\). Each step leaves the other positions unaltered, preserves the signed table and keeps all moduli at least \(c\).
\end{corollary}
\begin{proof}
For coincident rays the first assertion is immediate, so assume \(x\ne y\) and let \(d_i=c^2\). For any subset of the remaining positions containing no completing pair, the corresponding angles together with \(0\) span an interval of length less than \(\pi\) by Lemmas~\ref{lem:winding} and~\ref{lem:cone}. Let \(e\) be the unit vector pointing along the bisector of this interval. Then \(\Re e>0\) and \(\Re(\ol e t_i)>0\) for every position in the subset. Along the path \([x+re y]\), \(r>0\), the corresponding slacks are positive and the squared modulus against \(y\) exceeds \(R^2\) by
\[
  \frac{(1-R^2)(2rR\Re e+r^2)}{\norm{x+re y}^2}.
\]
If the remaining positions all lie in this subset, let \(r\) tend to infinity, so that the two rays coincide. The table does not change, as it is locally constant.

Suppose a pair of the other positions, together with the poles, forms a basis. Fix \(y\) and vary the other pole along their line so as to maximize the modulus of its overlap with \(y\), subject to the overlap inequalities and the signed table. By local constancy of the table the feasible set is closed, hence compact. The poles cannot coincide at a maximum, since both belong to the same basis. Now consider those positions other than \(y\) whose modulus of overlap with the varying pole equals \(c\). At least one pair of these must complete the current poles to a basis. Otherwise, for small \(r>0\), moving the pole in the direction determined by these positions alone would decrease the distance between the poles while preserving all the other, strict, inequalities. If there is only one completing pair, repeat with \(x\) fixed and \(y\) varying.
\end{proof}

\subsection{Incidence and centers}
\begin{lemma}[Local incidence]\label{lem:local}
There are either zero or exactly two bases among five positions, all pairwise overlaps having modulus greater than \(1/2\). There are at most five bases among six such positions.
\end{lemma}
\begin{proof}
Delete \(v_a\) from \(v_0,\ldots,v_4\) to get \(F_a\), and set \(s_a=(-1)^a\omega(F_a)\). Any two nonzero \(s_a\) are negatives of one another. For the common triangular face appears with opposite signs on taking boundaries twice, and by Lemma~\ref{lem:cone} the phase of this triangle with either incidence sign has the strict sign of the corresponding term. So at most two of the \(s_a\) are nonzero, and \(\delta\omega=0\) implies that their sum is zero.

Given six positions, draw an edge between each pair whose complement is a basis. By the first assertion, every vertex has degree zero or two. Six edges would form a \(6\)-cycle or two triangles. Delete two vertices \(x,y\), opposite in the cycle or one from each triangle. This leaves two disjoint edges. So among the remaining four vertices, exactly two disjoint pairs complete \(x,y\) to a basis, each being the complement of the other. Apply \eqref{eq:cone} at the necessarily distinct rays \(x,y\), choosing \(c>1/2\) less than all the moduli and setting all \(d_i=c^2\). The largest of the four angles differs by more than \(\pi\) from the smaller angle of the other pair. This gives a third completion, a contradiction.
\end{proof}

One moment estimate yields both sides of a gap around \(1/2\) in the projective Jung inequality \cite{K85}.

\begin{lemma}[Centers]\label{lem:center}
Let a nonempty finite list of rays be given with all pairwise moduli at least \(c\), where \(1/2<c<1\). Set
\[
  v=\max_{\norm{V}=1}\ \min_i |\ang{V}{v_i}|^2 .
\]
If the list consists of \(m\) rays in \(\CP^n\) and contains no basis, then
\[
     v>c,\qquad v^2-c^2\ge
        \frac{(2-1/v)(1-c^2)}{\min\{m,2n+1\}} .
\]
A charged list satisfies
\[
       c^2\le v\le v_*=\frac12\left(1-\sqrt{\frac{4c^2-1}{3}}\right)
       <1-c .
\]
The upper bound is achieved for every \(1/2<c\le1/\sqrt3\).
\end{lemma}
\begin{proof}
If \(v\ge1/2\), choose a maximizing \(V\). For any pair let
\(r=|\ang{v_i}{v_j}|\) and \(\mu=|\ang V{v_i}||\ang V{v_j}|\ge1/2\).
Then by~\eqref{eq:gram},
\[
 \cos\phi(V,v_i,v_j)\ge\frac{r^2+2\mu-1}{2r\mu}\ge r>1/2 .
\]
In particular, in any quadruple containing \(V\), the sum of the absolute values of the three phases at \(V\) is less than \(\pi\). The fourth phase has absolute value less than \(\pi\), so the charge is zero. The cocycle identity then precludes any basis in the list.

\stage{One moment estimate}
Choose a maximizing \(V\) and assume \(v<1\), since the case \(v=1\) is immediate.
Each tight lift, suitably phased, can be written as \(\sqrt v\,V+\sqrt{1-v}\,z\) with \(z\perp V\) and \(\norm z=1\).
The real convex hull of the corresponding directions contains \(0\).
If not, perturbing \(V\) slightly towards a separating direction would increase all the tight moduli and leave the other constraints slack. Here \(v\ge c^2>0\) by taking one vertex as center.

Sample \(z,z'\) independently from any mean-zero distribution on these directions. Let \(w=\ang z{z'}\) and \(S=\mathbb E|w|^2>0\). Then \(\mathbb E w=0\) and
\[
 \mathbb E(w^a\ol w^{\,b})
  =\norm{\mathbb E(z^{\otimes a}\otimes\ol z^{\otimes b})}^2\ge0
       \qquad(a,b\in\Z_{\ge0}).
\]
In particular, \(2\mathbb E((\Re w)^2)\ge S\) and \(\mathbb E(|w|^2\Re w)\ge0\). For \(0\le t\le1\) we have, on expanding,
\[
 0\le\mathbb E\big[(1-t\Re w)(|v+(1-v)w|^2-c^2)\big]
 \le v^2-c^2+(1-v)(1-v-tv)S .
\]
If \(v\le1/2\), set \(t=1\) and use \(S\le1\). This gives
\(c^2\le1-3v+3v^2\), or equivalently \(v\le v_*\).
The strict inequality \(v_*<1-c\) follows on squaring.

For \(v>1/2\), take \(t=(1-v)/v\) so that the term in \(S\) drops
out. By Carath\'eodory's theorem we can use at most
\(\min\{m,2n+1\}\) directions. The event \(z=z'\) has probability
at least the reciprocal of this number and contributes
\((2-1/v)(1-c^2)\) each time. This proves the stated lower bound.

For a charged list, \(v<1/2\) by the first paragraph of this proof. By Corollary~\ref{cor:contact} any uncharged list can be merged continuously into a single ray. Since the maximum varies continuously, eventually equals \(1\) and cannot cross the gap, it must exceed \(c\) at the outset.

\stage{Sharpness}
Place four points on the unit sphere, the north pole and three others equally spaced on the parallel at height \(z=2v_*-1<0\). Any two of the latter have dot product \((3z^2-1)/2=2c^2-1\). Their squared overlap moduli with the north pole are \(v_*\ge c^2\) if \(c\le1/\sqrt3\). So Lemma~\ref{lem:projection} applies, and since the origin lies inside the tetrahedron they span, the list is charged and the north pole attains the bound.
\end{proof}
\subsection{The uncharged complex}\label{sec:periods}
We give the realizations of the Vietoris--Rips complexes \(V_s\) the weak topology \cite{Gromov87,H95,Vietoris27}. They are homotopy equivalent to \(U_t(X)\) \cite[Theorem~4.1]{LMO}, and we describe the construction so as to keep track of the map from \(X\) and of the effect of varying the scale (compare~\cite{CdSO14}). The same comparison applies to the product metrics considered later. The volume measures all have full support, so the supremum and essential supremum coincide for continuous functions.

The nerve of the collection of open balls of radius \(t\) about the distance functions \(d(x,-)\) is \(V_s\). In any collection of balls with nonempty intersection, the pairwise distances between centers are less than \(2t\). Conversely, for any simplex \(\sigma\), the midpoint of the pointwise maximum and minimum of the distance functions associated to its vertices belongs to all the corresponding balls and is at distance at most \(\operatorname{diam}(\sigma)/2\) from each center. Assigning this midpoint to the barycenter of \(\sigma\) and extending linearly over flags gives a map
\[
  b_s:|V_s|\longrightarrow U_t(X).
\]
Each flag maps into the intersection of all the balls corresponding to vertices of its minimum face. The construction commutes with increases in scale.

A locally finite partition of unity subordinate to the balls defines a map \(\lambda_t:U_t(X)\to|V_s|\). On the tube the composite is homotopic to the identity by straight lines, for a point and its image lie in a common ball. On \(|V_s|\) both maps, the composite and the identity, carry each flag into the closed star of its least face. Each star is contractible, and on passing to a subflag we obtain a star contained in it. So we can extend the homotopy over prisms of increasing dimension. (This is the standard carrier argument, applicable also to infinite complexes since the product of a CW complex with a closed interval has the weak topology on prisms.)

Take a finite triangulation of \(X\) with mesh less than \(t\). Define \(a_s:X\to|V_s|\) on vertices by inclusion, and extend linearly over each simplex. Then for any \(x\), both its image and \(\lambda_t i_t(x)\) are supported in the open ball of radius \(t\) about \(x\), hence in a common simplex in which we can interpolate linearly. Since the partition of unity is locally finite, this defines a continuous homotopy. Interpolating similarly in the target shows that up to homotopy this construction is natural with respect to nonexpanding maps, and independent of the triangulation once the mesh is sufficiently small. In particular \(b_s a_s\simeq i_t\).

For sufficiently small scales there is a well-known homotopy equivalence between a compact Riemannian manifold \(X\) and its Vietoris--Rips complex \cite[Theorem~3.5]{H95} (see also \cite{Latschev01}). There is a natural bijection from \(|V_s|\) to the open Wasserstein thickening \cite{AAF18}, and this too is a homotopy equivalence \cite[Corollary~3.2]{AKV}, strengthening \cite{Gillespie24}. We may interpolate linearly in the thickening between the measure assigned by \(a_s\) to a point and the Dirac measure at that point, giving a homotopy to the Dirac inclusion.

Now assume \(X=X_n\) and \(0<s\le2\pi/3\). Then, even at the endpoint, all edges of any simplex have modulus strictly greater than \(1/2\). Let \(V_s^0\) denote the subcomplex consisting of the uncharged simplices and \(B_s\) the order complex of the charged faces, identified with its geometric realization. Define
\[
  g:|V_s^0|\longrightarrow X,\qquad
  (\lambda_i)\longmapsto\text{leading eigenline of }\sum_i\lambda_i P_{v_i}.
\]
Lemma~\ref{lem:center} gives a common center at which the Rayleigh quotient is greater than \(1/2\). The trace of the matrix is \(1\), so the largest eigenvalue is simple and \(g\) is well defined and continuous on each simplex, and hence on the realization.

\begin{lemma}[The uncharged part]\label{lem:zero}
If the triangulation is sufficiently fine, then \(a_s:X\to|V_s^0|\) is a homotopy equivalence with homotopy inverse \(g\). Furthermore, for \(H=c_1(\mathcal O(1))\) and every ordered basis \(F\) spanning a simplex at the current scale, we have
\[
  \ang{g^*H}{\partial F}=\omega(F).
\]
\end{lemma}
\begin{proof}
\stage{Common centers}
Set \(c=\cos(s/2)\) and \(R=2\arccos\sqrt c<s\). For any simplex \(\sigma\) of \(V_s\) apply Lemma~\ref{lem:center} with a lower bound strictly between \(c\) and the minimum edge modulus (taken to be \(1\) for a single vertex). This shows that
\[
 \sigma\in V_s^0\quad\Longleftrightarrow\quad
 U(\sigma)=\bigcap_{v\in\sigma}B_R(v)\ne\varnothing,
\]
where each of these balls is open. A point lies in \(B_R(v)\) if and only if its squared overlap with the center is greater than \(c\ge1/2\). To see that each ball is geodesically convex, take any two distinct points in it, necessarily at distance less than \(2R\le\pi\). Project \(v\) orthogonally onto the plane spanned by the two points, and normalize. On their projective line this divides the squared-overlap threshold by the square of the length of the projection. The new cutoff is therefore at least \(1/2\), so that the intersection with the line is a convex spherical cap.

Over each flag the intersections of balls form a nested family of contractible sets. So we may define \(b:|V_s^0|\to X\) inductively, mapping the simplex corresponding to each flag into \(U(\sigma)\) for \(\sigma\) minimal in the flag. Choose the mesh less than some \(\eps<\min(t,R,s-R)\). Then each vertex of a simplex of the triangulation is a center for the whole simplex, so \(a_s\) maps into \(|V_s^0|\). Since \(ba_s\) moves each point less than \(R+\eps<s<\pi\), we may return to the identity along geodesics.

Conversely, let \(\sigma\) be minimal in a flag. At any point of the corresponding simplex, all vertices supporting \(a_s b\) lie within \(\eps\) of the center assigned to that point in \(U(\sigma)\). Adjoin the vertices of \(\sigma\). The resulting set still has diameter less than \(s\) and the same center. Hence the closed star of \(\sigma\) in \(V_s^0\) carries both \(a_s b\) and the identity, providing the required homotopy. Thus \(a_s\) is a homotopy equivalence. Finally, for \(x\in X\) the mixture corresponding to \(a_s(x)\) has Rayleigh quotient greater than \(1/2\) at \(x\). This holds throughout the segment joining the mixture to \(P_x\), so taking leading eigenlines gives \(ga_s\simeq1\).

\stage{An integral representative}
Lift each vertex to a unit vector. For each edge let \(\alpha(v,w)\) be a real argument of \(\ang vw\) in one direction, and its negative in the reverse direction. First take \(s=2\pi/3\). Then the 2-cochain on the full complex
\[
  \kappa=\frac{\phi-\delta\alpha}{2\pi}
\]
is integer-valued, since the two arguments in the numerator differ by an integral number of full turns. Also \(\delta\kappa=\omega\). Thus \(\kappa\) is a cocycle on the uncharged subcomplex, and \(\ang{\kappa}{\partial F}=\omega(F)\) for every ordered basis spanning a simplex at this scale. On the uncharged subcomplex \(H^2\cong\Z\) is generated by \(g^*H\), so it suffices to find one such tetrahedron on whose boundary both classes take the value one.

Take four points spanning a positively oriented regular tetrahedron on a projective line. The maximum distance between vertices is \(b_3\), strictly less than the current scale. All signed face determinants are positive, so by \eqref{eq:pauli} and Lemma~\ref{lem:projection} the charge is \(+1\). On the boundary \(g\) is simply radial projection from the affine tetrahedron spanned by the vertices onto the unit sphere. Indeed, \(2\sum_i\lambda_i P_{v_i}-I\) is the corresponding barycentric combination of unit vectors on the Bloch sphere. This projection has degree \(+1\) with respect to the complex orientation, since \(v_2/v_1\) gives the outward orientation at the north pole. Hence \([\kappa]=g^*H\) on the uncharged subcomplex at scale \(2\pi/3\), and restriction gives the same conclusion at all smaller scales.
\end{proof}

For any charged simplex \(D\) set \(N_D=\Delta^D\cap V_s^0\). An independent proof of the following combinatorial assertion will be given in Section~\ref{sec:words}.

\begin{proposition}[Incidence sphere]\label{prop:sphere}
For any basis \(F\subset D\) there is a sequence of elementary simplicial collapses from \(N_D\) to \(\partial\Delta^F\). Under the connecting isomorphism \(H^2(N_D;\Z)\cong H^3(\Delta^D,N_D;\Z)\), the class of \(\omega\) corresponds to a generator of \(H^2(N_D;\Z)\). Any map of labels pulling back the signed table preserves this generator.
\end{proposition}

\subsection{The attachment and its periods}
Each charged simplex \(\Delta^D\) intersects the uncharged complex
in \(N_D\). If \(D\subset D'\) are charged faces, then both incidence
spheres collapse simplicially onto the boundary of any basis contained
in \(D\). So \(N_D\hookrightarrow N_{D'}\) is a homotopy equivalence.
It is convenient to assemble these inclusions along flags as follows.
Define \(S_s\) by gluing the blocks
\[
  |N_{D_0}|\times\Delta^a,\qquad D_0\subsetneq\cdots\subsetneq D_a\quad\text{in }B_s.
\]
If we omit \(D_0\) we use the inclusion \(N_{D_0}\hookrightarrow N_{D_1}\), whereas if we omit any other \(D_i\) the first factor is unchanged. Give the union the topology of a CW complex with cells the products of cells in the factors. Let \(p\) denote projection to \(B_s\) via the second factor, and let \(j\) apply \(g\) to the first factor.

\begin{proposition}[Double mapping cylinder]\label{prop:attachment}
For \(0<s=2t\le2\pi/3\) the open tube \(U_t\) is homotopy equivalent under \(X\) to the double mapping cylinder of
\begin{equation}\label{eq:attachment}
  X\xleftarrow{\ j\ } S_s\xrightarrow{\ p\ }B_s.
\end{equation}
This equivalence is compatible up to homotopy with inclusions as the scale increases. Let \(\xi=j^*H\). Then for any abelian group \(C\) the following two homomorphisms are isomorphisms.
\[
\begin{gathered}
 H^a(B_s;C)\oplus H^{a-2}(B_s;C)\longrightarrow H^a(S_s;C),
 \qquad (x,y)\longmapsto p^*x+p^*y\smile\xi,\\
 H_a(S_s;C)\longrightarrow H_a(B_s;C)\oplus H_{a-2}(B_s;C),
 \qquad \alpha\longmapsto (p_*\alpha,p_*(\xi\frown\alpha)).
\end{gathered}
\]
\end{proposition}
\begin{proof}
\stage{Splitting flags}
First take the left-hand end to be \(|V_s^0|\), with projection from \(S_s\) given by the first factor. Subdivide each \(N_{D_0}\) barycentrically. In any mixed flag in \(V_s\) the uncharged prefix is a flag in \(N_{D_0}\), where \(D_0\) is the first charged face in the flag. Let the cylinder parameter be the total weight of the charged suffix. Normalize each part of positive weight separately and omit the part of weight zero at each end. These are precisely the identifications made in forming the double mapping cylinder. So by the join description on each flag and the weak topologies, this cylinder is homeomorphic to \(|V_s|\).

By homotopy invariance of double mapping cylinders, replacing the left-hand end by \(X\) via \(g\) gives a homotopy equivalence. Precomposing with \(\lambda_t\) gives a homotopy equivalence from \(U_t\). Set \(c=\cos t\). Then all vertices with nonzero \(\lambda_t\)-coefficient at \(i_t(x)\) lie at distance less than \(t\) from \(x\). Since
\[
  \cos^2(t/2)=(1+\cos t)/2>\cos t=c,
\]
these vertices all have \(x\) as a strict common center. So at this point the composite equals \(g\lambda_t i_t\). Following the leading line along the segment from this mixture to \(P_x\) gives a homotopy to the identity, as in Lemma~\ref{lem:zero}.

To fix \(X\), take the mapping cylinder of \(i_t\) as common source. Use the retraction of this cylinder to \(U_t\), and extend the previous equivalence over the cylinder by the homotopy just constructed. Both maps are then homotopy equivalences under \(X\). In both cylinders the inclusions of the ends are cofibrations, being pushouts of cylinder endpoint inclusions. The compact manifold embedded in \(U_t\) admits a retraction of a neighborhood. On a smaller neighborhood the straight segment from each point to its image under the retraction lies in \(U_t\), so the inclusion of the manifold is also a cofibration. Thus both equivalences under \(X\) admit homotopy inverses relative to \(X\).

Provided \(t'\ge t\) and both scales are in our range, interpolate between \(\lambda_t\) and \(\lambda_{t'}|_{U_t}\) as maps to \(|V_{2t'}|\). For any point in the smaller tube, all centers receiving positive weight from either partition lie at distance less than \(t'\) from the point. So applying the previous estimate at \(i_t(x)\), with radius \(t'\), we obtain a family of cylinder homotopies varying continuously with the interpolation parameter. This proves compatibility under \(X\) and independence of the partition of unity at a fixed scale.

\stage{The two generators}
By Lemma~\ref{lem:zero} and Proposition~\ref{prop:sphere}, \(\xi\) restricts to the oriented generator on each \(N_D\). Filter \(B_s\) by skeleta and the total space by inverse images of skeleta. The relative groups for successive skeleta decompose over the open cells of the base, as products in cohomology and direct sums in homology. Namely, the block over an \(r\)-cell contributes the pair
\[
  |N_{D_0}|\times(\Delta^r,\partial\Delta^r).
\]
Under suspension the two homomorphisms in the proposition become the corresponding isomorphisms for each incidence sphere over a point. Cup and cap products with the integral class of even degree commute with the boundary homomorphisms, so the long exact sequences of pairs establish both assertions by induction. In degree \(a\) we need only consider the \((a+1)\)-skeleton, since all remaining product cells have dimension at least \(a+2\).
\end{proof}

Suppressing pullbacks along \(p\), we have unique integral classes \(u,v\) of weights \(1,2\) (degrees \(2,4\)) on \(B_s\) such that \(\xi^2=u\xi-v\). Uniqueness implies naturality in \(s\).
Set \(h_{-1}=0,\ h_0=1,\ h_i=uh_{i-1}-vh_{i-2}\) for \(i\ge1\), so that \(\sum_{i\ge0}h_i z^i=(1-uz+vz^2)^{-1}\).
Multiplying by \(\xi\) gives the first identity below for \(k\ge1\). In the polynomial ring on the formal roots \(X,X+Z\) the linear remainder agrees with the \(k\)-th power at each root, so we get the second identity.
\begin{equation}\label{eq:divdiff}
 \xi^k=h_{k-1}\xi-vh_{k-2},\qquad
 h_{k-1}(2X+Z,X(X+Z))=\frac{(X+Z)^k-X^k}{Z}
 =\sum_{i=1}^k\binom ki X^{k-i}Z^{i-1}.
\end{equation}

\Needspace{6\baselineskip}
\begin{corollary}[Characteristic periods]\label{cor:period}
For \(1\le k\le n\) and \(c\in C\), \(cH^k\) extends over the open tube if and only if \(c h_{k-1}=0\) in \(H^{2k-2}(B_s;C)\). Identifying \(H_{2k}(X;C)\) with \(C\) via \(e_k\), we obtain
\begin{equation}\label{eq:period}
  \ker(i_t)_*=
  \{\ang{h_{k-1}(u,v)}{\beta}:\beta\in H_{2k-2}(B_s;C)\}.
\end{equation}
The same statements hold for the double mapping cylinder \(\mathcal J(Y,F)\) of \(X\leftarrow\mathbb P(F)\to Y\), where \(F\subset Y\times\C^{n+1}\) is a complex \(2\)-plane bundle and the left-hand map evaluates lines. In this case \(u=c_1(F^*)\) and \(v=c_2(F^*)\).
\end{corollary}
\begin{proof}
Here \(c\) acts on integral classes via the coefficient map \(1\mapsto c\). By Mayer--Vietoris for \eqref{eq:attachment}, \(cH^k\) extends if and only if \(c\xi^k\) comes from the base. By Proposition~\ref{prop:attachment} this is equivalent to the vanishing of its \(\xi\)-coefficient \(c h_{k-1}\).

In homology, Mayer--Vietoris gives \(\ker(i_t)_*=j_*(\ker p_*)\). For \(\alpha\in\ker p_*\) the constant term of \eqref{eq:divdiff} pairs trivially with this class, so
\[
 \ang{H^k}{j_*\alpha}
 =\ang{\xi^k}{\alpha}
 =\ang{h_{k-1}}{p_*(\xi\frown\alpha)}.
\]
By the homology isomorphism, as \(\alpha\) ranges over this kernel, \(p_*(\xi\frown\alpha)\) ranges over the whole group.

For \(\mathbb P(F)\), \(\xi\) is the first Chern class of the dual tautological line bundle. The tautological exact sequence gives \(\xi^2=c_1(F^*)\xi-c_2(F^*)\). Both isomorphisms of Proposition~\ref{prop:attachment} hold on trivializing open sets by the product with \(\CP^1\), and hence globally by Mayer--Vietoris on a finite trivializing cover pulled back from the Grassmannian. The same proof therefore applies.
\end{proof}

Every basis has a face whose phase has magnitude at least \(\pi/2\). By \eqref{eq:gram} the sum of the three squared moduli on this face is at most \(1\). For \(s\le b_3\) each modulus is strictly greater than \(\cos(b_3/2)=1/\sqrt3\). Thus no simplex is charged, so \(B_s\) is empty and \(i_t\) is a homotopy equivalence.
\subsection{Sampling a family of projective lines}\label{sec:columns}

To obtain a period on \(B_s\), we require a cycle of charged faces.
A continuous family of tetrahedra on a projective line does not in itself give rise to a continuous map to \(B_s\), whose vertices form a discrete set.
So we sample the moving configuration at a fixed finite set of points.
The following lemma applies equally well to families of measures, as required in Section~\ref{sec:harmonics}.

Let \(F\subset Y\times\C^{n+1}\) be a complex \(2\)-plane bundle over a compact Hausdorff space \(Y\). A probability measure on \(\mathbb P(F_y)\) will be called \emph{centered} if the average of the corresponding projectors is \(\tfrac12 P_{F_y}\), or equivalently if the average of the corresponding Bloch vectors is zero.

\Needspace{8\baselineskip}
\begin{lemma}[Sampling centered laws]\label{lem:sample}
Let \(y\mapsto\nu_y\) be a weakly continuous family of centered probability measures on \(\mathbb P(F_y)\), each supported on a set of diameter at most \(b<s\le2\pi/3\). Then there exists a map under \(X_n\) from \(\mathcal J(Y,F)\) to the cylinder of \eqref{eq:attachment}, with base map \(f:Y\to B_s\) such that
\[
  f^*(u,v)=(c_1(F^*),c_2(F^*)).
\]
The homotopy class of the cylinder map under \(X_n\) commutes with pullback and with inclusions as \(s\) increases within the present range. A homotopy of the measures leaves this class unchanged provided the diameters of their supports have a common upper bound strictly below \(s\).
\end{lemma}
\begin{proof}
\stage{A finite sample}
Choose \(\delta>0\) small enough so that
\[
 b+2\delta<s,\qquad
 \sin(\delta/2)<1/2-\tau,\qquad
 c=\cos((b+2\delta)/2),\quad \tau=1-c.
\]
This is possible since \(\cos(b/2)>1/2\). Take a partition of unity on \(X_n\) subordinate to a covering by open \(\delta\)-balls centered at distinct points \(z_1,\ldots,z_N\). Integrating each function of the partition against \(\nu_y\) gives continuous weights \(w_i(y)\). If \(w_i(y)>0\), then \(z_i\) is within \(\delta\) of a point of the support of \(\nu_y\), so the centers of positive weight have diameter less than \(s\) and all pairwise moduli at least \(c\). Since restriction to the span of any two lines gives \(\norm{P_z-P_{z'}}_{\mathrm{op}}=\sin(d(z,z')/2)\), we conclude that
\[
  \Big\|\sum_i w_i(y)P_{z_i}-\tfrac12 P_{F_y}\Big\|_{\mathrm{op}}
  \le\sin(\delta/2).
\]

Choose \(\eta>0\) with \(N\eta+\sin(\delta/2)<1/2-\tau\). Discarding all weights at most \(\eta\) changes the weighted sum of projectors by at most \(N\eta\) in norm. So at each point \(x\in\mathbb P(F_y)\) the remaining sum has Rayleigh quotient greater than \(\tau\). As the sum of the remaining weights is at most \(1\), some \(i\) must satisfy
\[
  w_i(y)>\eta,\qquad |\ang x{z_i}|^2>\tau.
\]
This also shows that the remaining sample is charged. If not, by Lemma~\ref{lem:center} there exists a unit vector \(V\) whose squared overlaps with the remaining lines all exceed \(c\). Let \(x\in F_y\) be a unit vector orthogonal to \(V\). Then all squared overlaps of \(x\) with these lines would be less than \(1-c=\tau\), a contradiction.

\stage{The two maps}
For each \(y\) we need a charged flag and, for each \(x\in\mathbb P(F_y)\), an uncharged face contained in the smallest member of the flag. We cap the weights at \(\eta\), so that all those reaching the cap are tied for first place. The excess above the cap allows us to choose a point of the uncharged complex continuously. Normalize the following lists to give probability vectors.
\begin{equation}\label{eq:sample}
  f_i(y)\propto\min(w_i(y),\eta),\qquad
  r_i(y,x)\propto(w_i(y)-\eta)_+\big(|\ang{x}{z_i}|^2-\tau\big)_+.
\end{equation}
The smallest face of the barycentric flag at \(f(y)\) is the set \(D_y\) of indices with \(w_i(y)\ge\eta\), that is, those whose capped coordinate is maximal. This set contains the retained sample, so it is charged and hence the whole flag lies in \(B_s\). Also, the support of \(r\) lies in \(D_y\) and is uncharged by Lemma~\ref{lem:center} with center \(x\). So \((r,f)\) gives a map from \(\mathbb P(F)\) to \(S_s\) over \(f\). Over the finite set of centers, the glued blocks of \(S_s\) embed in the product of the two realizations, since they are compact and intersect exactly as prescribed. Thus the map is continuous even at points where the flag changes.

By the uncharged bound, the mixture corresponding to \(r\) has top eigenvalue greater than \(c\). Its Rayleigh quotient at \(x\) is greater than \(\tau=1-c\). Since the trace is one, the top eigenspace cannot be orthogonal to \(x\). The unique shortest geodesic from \(x\) to this line gives a homotopy from evaluation to \(j(r,f)\). Inserting this homotopy at the left end of the cylinder gives the desired map under \(X_n\). Thus \(\xi\) pulls back to the hyperplane class on \(\mathbb P(F)\), and the stated identities follow from uniqueness of the coefficients in the quadratic relation.

To see that the homotopy class is independent of the choices, first decrease \(\eta\) continuously as needed. If we used two different diameter bounds \(b\) for the same family, decrease the larger to the smaller, varying \(c,\tau\) accordingly in \eqref{eq:sample}. This only improves the error estimate. Now increase the smaller value of \(\delta\) to the larger, varying \(c,\tau\) continuously and choosing \(\eta\) small enough to work for the larger radius and the union of the two sets of centers. Interpolate between the two partitions of unity on this union, adding zero functions and combining functions with common centers. The inequalities continue to hold, giving a homotopy under \(X_n\). The construction commutes with pullback and works unchanged at larger scales. Applying it over a compact homotopy with a common diameter bound proves the final assertion.
\end{proof}

\subsection{Odd harmonics and binomial periods}\label{sec:harmonics}
The following family of planes has a distinguished line \(L\subset F\), hence a pole on each sphere. To complete the pole to a regular pyramid we would like to choose a tangent direction continuously. The tangent line \(J=\operatorname{Hom}(L,F/L)\) may well be nontrivial, but we can prescribe several odd moments of a probability measure on the circle of directions, up to a common positive multiple. The relevant tensor powers of \(J\) account for the factors \(3,5,\ldots,2h+1\) in \(L_h\).

Identify the Bloch sphere bundle with the unit sphere bundle of
\(\R\oplus J_\R\), taking the pole to \((1,0)\). For \(l=2h+1\ge3\) set
\[
  V_l(J)=J^3\oplus J^5\oplus\cdots\oplus J^l,\qquad E_h=S(V_l(J)),
\]
where the powers denote tensor powers. Each nonvanishing section of \(V_l(J)\) yields a family of centered measures with supports of diameter at most \(b_l\).

\stage{Circle measures}
In a unit frame of \(J\) consider the convex hull \(O_l\) of the curve
\(\gamma_l(z)=(z,z^3,\ldots,z^l)\), \(|z|=1\), in \(J\oplus V_l(J)\).
This is the Barvinok--Novik orbitope \cite{BN}. We spell out the construction of the boundary measure and the diameter estimate (cf.~\cite[Corollary~12 and Lemma~20]{ABF}).

By independence of the Fourier modes, every nonzero real linear functional restricts to a nonzero trigonometric polynomial on the curve. It takes opposite values at antipodal points. Hence \(0\) lies in the interior of \(O_l\). Normalize the restriction to have maximum \(1\) and write it as \(T(\theta)\) for \(z=e^{i\theta}\). The maximum set contains no antipodal pair and has at most \(l\) points, since the zeros of \(1-T\) all have even order and total multiplicity at most \(2l\). For the zero count, multiply by \(e^{il\theta}\) to obtain a polynomial of degree at most \(2l\) in \(e^{i\theta}\). The moment vectors at the maxima are linearly independent over \(\R\). Indeed, a real linear dependence would also annihilate the conjugate coordinates. The powers from \(-l\) to \(l\) in steps of two give a Vandermonde matrix in the distinct \(z^2\) after factoring \(z^{-l}\) out of each column.

How close together can a maximum and a minimum lie on the circle? Suppose the shorter arc has length less than \(\pi/l\). Orient it from the maximum to the minimum and choose a decreasing half-wave of \(a\cos(l(\theta-\theta_0))\) containing the arc strictly in its interior. Take \(a>1\) so close to \(1\) that the scaled cosine takes values in \((-1,1)\) at both ends of the arc. The scaled cosine minus \(T\) has signs \(+,-,+,-\) at the left endpoint of the half-wave, the maximum and minimum of \(T\), and the right endpoint, respectively. So it changes sign at least three times over this half-wave and at least once over each other half-wave, since \(|T|\le1\). That is more than the \(2l\) zeros allowed in one period. Since the antipode of each maximum is a minimum, the set of maxima has diameter at most \(\pi-\pi/l\).

At each boundary point, every representing measure is supported on the set of maxima of a fixed supporting functional, so linear independence gives uniqueness. By compactness of the space of probability measures on the circle, the inverse of the moment map on the boundary is weakly continuous. Projecting \((0,v)\), \(v\ne0\) in \(V_l(J)\), radially onto \(\partial O_l\) thus gives a circle measure of mean zero. Uniqueness ensures that this construction is independent of the choice of unit frame.

\stage{From the circle to the sphere}
Set \(\alpha=\cos b_l=-\cos(\pi/l)/(1+\cos(\pi/l))\). Assign mass \(1/(1-\alpha)\) to the circle measure placed at latitude
\(z\mapsto(\alpha,\sqrt{1-\alpha^2}\,z)\) and mass \(-\alpha/(1-\alpha)\) to the pole. This gives a measure of mean zero. The cosine of the angle between any two rim points in its support is at least
\[
   \alpha^2-(1-\alpha^2)\cos(\pi/l)=\alpha,
\]
which is also the cosine of the angle between either point and the pole. So we obtain the required diameter bound.

Over \(E_h\) use the tautological section of unit length. For \(h'\ge h\) form the vector of odd moments of the circle measure from order \(3\) through \(2h'+1\). Normalizing gives a map \(E_h\to E_{h'}\) over \(Y\). Prior to normalization, the initial block of moments is a positive multiple of the original section. Extending the supporting functional by zeros shows that the full moment vector, including the zero first moment, still lies on the boundary of the larger orbitope. So the larger construction recovers the same circle measure, and the maps compose by uniqueness. Shrinking the added moments to zero and renormalizing gives a homotopy over \(Y\) to the standard inclusion. Linearly decreasing the latitude from \(\cos b_{2h+1}\) to \(\cos b_{2h'+1}\) increases \(\alpha^2\), so no rim distance increases and distances to the pole remain at most \(b_{2h'+1}\). Thus Lemma~\ref{lem:sample} compares the two cylinder maps whenever \(b_{2h'+1}<s\).

\begin{proposition}[Test families]\label{prop:upper}
Let \(1\le k\le n\). For \(s\) in the range \eqref{eq:stage}, the periods of \(h_{k-1}\) in \eqref{eq:period} include \(\binom{k}{i}\) over \(\Z\) for \(1\le i\le\min(d,k)\) and \(1\) modulo \(A\). For \(s=2\pi/3\) they include \(1\) over \(\Z\).
\end{proposition}
\begin{proof}
\stage{Isolating a coefficient}
Let \(\mathcal P_a\) denote the space of polynomials of degree at most \(a\) with the coefficient metric. For \(1\le i\le k\) set
\[
 Y_i=\mathbb P(\mathcal P_{k-i})\times\mathbb P(\mathcal P_{i-1})
 \cong\CP^{k-i}\times\CP^{i-1}
\]
and define the family of planes by
\begin{equation}\label{eq:polynomials}
  F_{a,b}=\Span\{a(w),w a(w)b(w)\}\subset \mathcal P_k\subset\C^{n+1},
  \qquad ([a],[b])\in Y_i.
\end{equation}
The second polynomial has degree \(\deg a+\deg b+1\). Since this is strictly greater than \(\deg a\) and at most \(k\), multiplication defines a fiberwise injection of \(L_a\oplus(L_a\otimes L_b)\) with image \(F\). Here \(L_a,L_b\) denote the two tautological lines. Taking \(L_a\) as pole yields
\[
  J=\operatorname{Hom}(L_a,F/L_a)\cong L_b,\qquad
  F^*\cong\mathcal O(1,0)\oplus\mathcal O(1,1).
\]
Let \(X,Z\) denote the two hyperplane classes. Then the roots of \(F^*\) are \(X,X+Z\), exactly as in \eqref{eq:divdiff}. Among the monomials \(X^{k-j}Z^{j-1}\), only \(X^{k-i}Z^{i-1}\) survives in
\(\Z[X,Z]/(X^{k-i+1},Z^i)\), and its integral is \(1\). Thus
\[
   \ang{h_{k-1}(F^*)}{[Y_i]}=\binom ki.
\]
Suppose \(\pi:T\to Y_i\) carries a family as in Lemma~\ref{lem:sample} on \(\pi^*F\). For any lift of \([Y_i]\) along \(\pi_*\), its pushforward under \(f:T\to B_s\) gives this period on \(B_s\) with the same coefficients.

\stage{Sphere bundles}
For \(E_h\to Y_i\) the tautological section yields measures of diameter at most \(b_{2h+1}<s\). Since \(c_1(J)=-Z\), the Euler class is \(\prod_{r=1}^h(-(2r+1)Z)=L_h(-Z)^h\). By the exact sequence of the disk and sphere bundles and the Thom isomorphism, a lift exists if and only if capping with this Euler class gives zero. Thus we obtain integral lifts for \(i\le h\) and lifts modulo \(L_h\) for all \(i\). For \(s=2\pi/3\) we may take \(h=i=k\), since \(b_{2k+1}<s\).

To obtain the factor \(2\), take \(E_*=S(J^{\otimes2})\) with Euler class \(-2Z\). Locally choose a unit vector \(v\) whose square is the tautological section. In the orthonormal frame \(1,v,iv\) of \(\R\oplus J_\R\), normalize the four sign vectors for which the product of the signs is \(+1\). These form a regular tetrahedron invariant under \(v\mapsto-v\). The uniform distribution on its vertices is centered and has diameter \(b_3<s\). So we also obtain lifts modulo \(2\) for all \(i\). For \(i=k\) we now have period \(1\) over both \(\Z/L_h\) and \(\Z/2\). As \(L_h\) is odd, the two cycles on \(B_s\) combine under \(\Z/A\cong\Z/L_h\oplus\Z/2\) to give period \(1\) modulo \(A\).

\stage{The first two integral periods}
For \(i=1,2\) with \(i\le k\), regular tetrahedra always suffice. For \(i=1\) the tangent line \(J\) is trivial, so we may take a constant tetrahedron in a fixed frame. For \(i=2\) normalize the isomorphism \(J\cong L_b\) to an isometry, so that \(\R\oplus J_\R\) comes from the \(\CP^1\) factor. The bundle of regular tetrahedra in its unit spheres has fiber \(\SO(3)/A_4\). We claim that the fundamental class of this \(\CP^1\) lifts in integral homology.

Trivialize the oriented frame bundle over a characteristic disk for the \(2\)-cell and choose a fixed tetrahedron in this frame. Its restriction to the boundary over the \(0\)-cell is the image of a loop of rotations. Every such loop maps to zero in \(H_1(\SO(3)/A_4;\Z)\). Indeed, in the universal cover by unit quaternions, the generator of \(\pi_1(\SO(3))\) lifts from the identity to \(-1\). This is the commutator of the quaternion units \(\mathbf i,\mathbf j\), both in the preimage of \(A_4\) since the two coordinate half-turns preserve the sign tetrahedron above. Thus the loop bounds an integral chain in the fiber. Capping the disk with this chain yields a cycle projecting to the fundamental class, as seen relative to the \(0\)-cell. Crossing with \([\CP^{k-2}]\) gives the lift over \(Y_2\). The uniform laws on these tetrahedra then supply the first two periods even for \(h=1\).
\end{proof}

\begin{remark}\label{rem:katz}
These families also compute the exact integral order of \(e_k\) in Katz's partial join \cite[\S\S3--6]{K91}. Let \(T\) be the bundle of regular tetrahedra over \(\Gr_2(\C^{n+1})\), and let \(F\) be the pulled-back tautological plane. The maps to \(T\) classifying the planes with their tetrahedra give the first two periods above in \(\mathcal J(T,F)\). Their greatest common divisor is \(k/\gcd(k,2)\), using only the first for \(k=1\).

Conversely, \(u^2-4v=0\) rationally on \(T\). On the finite cover ordering the vertices, use the first vertex to write \(F=L\oplus L^\perp\). Since the second line is distinct from \(L\) and nonorthogonal to it, it is the graph of an isomorphism \(L\to L^\perp\). Thus \(F\cong L\oplus L\) there, and transfer yields the rational identity on \(T\). At a repeated root, \eqref{eq:divdiff} gives \(h_{k-1}=k(u/2)^{k-1}\) rationally, that is,
\[
 h_{k-1}=
 \begin{cases}
 k v^{(k-1)/2},&k\text{ odd},\\
 (k/2)u v^{(k-2)/2},&k\text{ even}.
 \end{cases}
\]
The right-hand sides are integral classes, so every integral period is divisible by \(k/\gcd(k,2)\). The claim follows from \eqref{eq:period}.
\end{remark}
\section{Integral relations, products and divided powers}\label{sec:translation}

For the roots \(X,X+Z\) in~\eqref{eq:divdiff}, the discriminant
\(P=u^2-4v\) is \(Z^2\). Thus multiplication by \(P\) shifts the
expansion in \(Z\) by two places. We use the following bound,
established in Section~\ref{sec:jet} using the coloring circle of
Section~\ref{sec:circle}.

\begin{theorem}[Discriminant bound]\label{thm:jet}
In the range \eqref{eq:stage} set \(a=\lceil d/2\rceil=\lceil h/2\rceil\).
Then \(A P^a=0\) in \(H^{4a}(B_s;\Z)\).
If \(d+1\) is a power of two, we also have
\begin{equation}\label{eq:jet}
  A uP^{a-1}\in 2A H^{4a-2}(B_s;\Z).
\end{equation}
\end{theorem}

For \(d\) even, \(P^a\) accounts for exactly \(d\) powers of \(Z\).
For \(d\) odd, it accounts for \(d+1\), and the coefficient of
\(Z^d\) may still matter. The second assertion applies already
on \(X_4\) with \(h=d=3\), \(a=2\) and \(m_4=2\). Indeed,
\[
  Ah_3=A(u^3-2uv)=AuP+2Auv.
\]
Modulo \(2A\) we need only control \(AuP\). In the expansion through \(Z^2\), the term \(uP\) contributes \(2XZ^2\), so the expansion records only twice its coefficient. The divisibility in \eqref{eq:jet} supplies exactly this factor of two.

\subsection{One factor}
For an abelian group \(C\), write \(C[U,V]\) for the polynomials with coefficients in \(C\). Give weights \(1,2\) to \(U,V\), respectively, and write \(D=U^2-4V\). We use evaluation at \(u,v\) and substitution of the two roots,
\[
 \mathcal E_s:C[U,V]\longrightarrow H^{\rm even}(B_s;C),\qquad
 \sigma G=G(2X+Z,X(X+Z)).
\]
For evaluation we use the coefficient maps \(\Z\to C\). Write \(J_b(C)\) for the set of polynomials \(G\) such that \(\sigma G\in Z^b(AC)[X,Z]\). So on substituting the roots, all coefficients lie in \(AC\) and those of \(Z^0,\ldots,Z^{b-1}\) vanish.

\begin{proposition}[Characteristic relations]\label{lem:diagonal}
Write \(a=\lceil d/2\rceil\). In weights less than \(n\),
\[
 J_{2a}(C)\subseteq\ker\mathcal E_s\subseteq J_d(C).
\]
If \(d+1\) is a power of two, we may strengthen the left inclusion to \(J_d(C)\subseteq\ker\mathcal E_s\). Both lower bounds apply in every weight. For \(C=\Z\), a homogeneous polynomial of weight less than \(n\) evaluates to zero if and only if it is divisible by \(A D^a\).
\end{proposition}
\begin{proof}
\stage{Reading off a coefficient}
Suppose \(G\) has weight \(k-1<n\) and evaluates to zero. On the space \(Y_i\) of~\eqref{eq:polynomials}, pairing the formal value \(\sigma G\) with \([Y_i]\) gives the coefficient of \(X^{k-i}Z^{i-1}\). For \(i\le d\) this must vanish, since the fundamental class lifts integrally to a test family and Lemma~\ref{lem:sample} identifies the two characteristic classes there. For all \(i\) it must vanish modulo \(AC\). Indeed, the proof of Proposition~\ref{prop:upper} gives lifts of the fundamental class modulo \(L_h\) and modulo \(2\). As \(C/AC\) is a \(\Z/A\)-module, the two lifted cycles give the required pairing by the Chinese remainder theorem. This proves necessity.

\stage{Two powers at a time}
Recall that \(\sigma D=Z^2\). In weight \(2w+\eps\), where \(\eps=0,1\), write
\[
 G=U^\eps\sum_{i=0}^w c_i D^i V^{w-i}.
\]
The change of basis is unitriangular. On substituting the roots, the \(i\)-th summand begins at \(Z^{2i}\). When \(\eps=0\) its coefficient there, omitting the power of \(X\), is \(c_i\). When \(\eps=1\), the first two coefficients are
\[
       2c_i,\qquad (2w-2i+1)c_i .
\]
These determine \(c_i\) over any abelian group. Reading off the terms in turn shows that all \(c_i\) lie in \(AC\) if \(G\in J_b(C)\). Each complete pair of zero coefficients removes one further term. A single zero at the end may leave a coefficient killed by two. So in every weight we have
\[
 \begin{aligned}
 J_{2j}(C)&=D^j(AC)[U,V],\\
 J_{2j+1}(C)&=D^{j+1}(AC)[U,V]+UD^j\big((AC)[2]\big)[V].
 \end{aligned}
\]

By Theorem~\ref{thm:jet}, \(AP^a=0\), so all elements of \(J_{2a}(C)\) evaluate to zero. If \(d+1\) is a power of two, then \(d=2a-1\) and we must also consider the additional summand in \(J_d(C)\). But by the same theorem we can write \(AuP^{a-1}=2Aw\). If \(Ab\in(AC)[2]\), then the coefficient map \(1\mapsto b\) sends this equality to \((Ab)uP^{a-1}=0\). Finally, \(J_d(\Z)=J_{2a}(\Z)\), since \(A\Z\) has no \(2\)-torsion.
\end{proof}

\stage{All weights away from two}
For a finite-dimensional version set
\[
  R_n=\Z[U,V]/(h_n,h_{n+1}),\qquad R_n(C)=C\otimes_\Z R_n,\qquad
  a=\lceil h/2\rceil=\lceil d/2\rceil.
\]
Here the \(h_i\) are the complete symmetric polynomials of \eqref{eq:divdiff}. As \(\xi^{n+1}=0\), comparing the two coefficients gives \(h_n=vh_{n-1}=0\) on \(B_s\), and hence \(h_{n+1}=0\). So \(\mathcal E_s\) factors through \(R_n(C)\). Let \(K_n(C)\) be the kernel there. Then in each weight
\[
 A D^a R_n(C)\subseteq K_n(C),\qquad
 2K_n(C)\subseteq L_h D^a R_n(C).
\]
In particular, if multiplication by two on \(C\) is bijective, then \(K_n(C)=L_h D^a R_n(C)\).

The first inclusion is immediate from Theorem~\ref{thm:jet}. For the second, consider the flag manifold parametrizing ordered pairs of orthogonal lines in \(\C^{n+1}\), with dual line classes \(x,y\). Let \(F\) denote the sum of the two lines before dualizing. The projective bundle formula gives the cohomology ring
\[
 \Z[x,y]/(x^{n+1},h_n(x+y,xy))
  =R_n[x]/(x^2-Ux+V),\qquad U=x+y,\quad V=xy,
\]
since \(h_{n+1}-yh_n=x^{n+1}\). This ring is free as a \(\Z\)-module, so with coefficients in \(C\) we obtain \(R_n(C)\oplus xR_n(C)\). Set \(z=y-x=U-2x\), so \(z^2=D\). With the first line as pole, the Euler class of the bundle defining \(E_h\) is \(L_h(-z)^h\). So by Lemma~\ref{lem:sample} each \(G\in K_n(C)\) pulls back to zero on this sphere bundle. The Gysin sequence then gives
\[
   G=L_h z^h(b+xc),\qquad b,c\in R_n(C).
\]
For even \(h\), comparing constant terms already gives \(G=L_hD^a b\). For odd \(h\), adding the displayed equation to the one obtained by interchanging \(x,y\) gives \(2G=-L_hD^a c\). The second inclusion follows. If multiplication by two is bijective on \(C\), it is also bijective on \(R_n(C)\) and \(H^*(B_s;C)\), giving the asserted equality.

\stage{The first binomial coefficients}
The gcd of the initial binomial coefficients can change only at powers of primes. We set \(\binom ki=0\) for \(i>k\).

\begin{lemma}\label{lem:binomial}
For \(k,d\ge1\),
\[
  \gcd_{1\le i\le d}\binom ki=
  k/\gcd(k,\lcm(1,\ldots,d)).
\]
\end{lemma}
\begin{proof}
For a prime \(p\), the identity \(i\binom ki=k\binom{k-1}{i-1}\) shows that the valuation of the gcd is at least \(\max(0,v_p(k)-\lfloor\log_p d\rfloor)\). Take \(i=p^{\min(v_p(k),\lfloor\log_p d\rfloor)}\). For \(0<j<i\) we have \(v_p(j)<v_p(k)\), so each factor \((k-j)/j\) in \(\binom{k-1}{i-1}\) is a unit at \(p\). Thus this bound is attained.
\end{proof}

\begin{proposition}[One factor]\label{prop:one}
Fix \(1\le k\le n\), assume \eqref{eq:stage} and set \(m=m_k\). Then
\begin{equation}\label{eq:one}
  m x_k=0,\qquad x_k\in A H_{2k}(U_t;\Z),\qquad
  A H^k\ \text{extends over } U_t \text{ modulo } A m.
\end{equation}
In other words, \(AH^k\bmod Am\) lies in the image of \(i_t^*:H^{2k}(U_t;\Z/(Am))\to H^{2k}(X_n;\Z/(Am))\).
\end{proposition}
\begin{proof}
By Proposition~\ref{prop:upper} and \eqref{eq:period}, each of the first \(d\) binomial coefficients kills \(x_k\). Thus Lemma~\ref{lem:binomial} gives \(mx_k=0\). The period \(1\) modulo \(A\) shows that \(x_k\) reduces to zero in \(H_{2k}(U_t;\Z/A)\). Exactness of the coefficient sequence for multiplication by \(A\) then gives \(x_k\in A H_{2k}(U_t;\Z)\).

With \(C=\Z/(Am)\), the same gcd yields
\[
 \sigma(Ah_{k-1})
   =A\sum_{i=1}^k\binom ki X^{k-i}Z^{i-1}
   \in Z^d(AC)[X,Z].
\]
If \(d\) is even or \(d+1\) is a power of two, this already shows
that \(Ah_{k-1}\) lies in the kernel of \(\mathcal E_s\) by
Proposition~\ref{lem:diagonal}. Otherwise \(d+1\) is even with
an odd prime factor. Every prime power dividing \(d+1\) is then
at most \(d\), so the lcm in Lemma~\ref{lem:binomial} is unchanged
at \(d+1\). Hence \(m\mid\binom{k}{d+1}\) as well, and the expansion
is divisible by \(Z^{d+1}=Z^{2\lceil d/2\rceil}\).
Proposition~\ref{lem:diagonal} therefore applies again.
In all cases Corollary~\ref{cor:period} gives the extension.
\end{proof}

For any abelian group \(C\), the same two tests show that
\[
 c h_{k-1}(u,v)=0\quad\Longleftrightarrow\quad
 c\in AC\cap C[m].
\]
If the class vanishes, then membership in \(J_d(C)\) shows that the final coefficient \(c\) lies in \(AC\), and the first \(d\) coefficients give \(mc=0\). Conversely, write \(c=Ab\). Then \(Amb=0\), so the coefficient map \(\Z/(Am)\to C\) sending \(1\) to \(b\) gives the required vanishing by~\eqref{eq:one} and Corollary~\ref{cor:period}. The periods with coefficients in \(C\) are exactly \(mC+C[A]\). The test cycles give the inclusion from right to left. Conversely, the exact coefficient sequence for multiplication by \(Am\) on \(\Z\) gives \(A h_{k-1}(u,v)\in Am H^{2k-2}(B_s;\Z)\). So every period \(z\) satisfies \(Az\in AmC\), that is, \(z\in mC+C[A]\).
\subsection{Which coordinates can fill together?}\label{sec:products}

For a product space, two questions suffice. How many coordinates may we divide by \(A\) simultaneously? When we use the order relation in a specified factor, how many other coordinates may we divide? We use a graph to record which coordinates can be used together. Give \(X\) the distance function
\[
 d_X(x,y)=\nu\big((d_i(x_i,y_i))_i\big),
\]
where \(\nu\) is an absolute norm, nondecreasing in each coordinate on the positive orthant. For \(v\ge0\) we assume
\begin{equation}\label{eq:graph}
  \nu(v)\ge\tfrac23(v_i+v_j)\text{ on edges }ij,\qquad
  \nu(v)=\norm{v}_\infty\text{ if }\supp v\text{ is independent}.
\end{equation}
For example, take the maximum of the Euclidean norms over all cliques. This gives the Riemannian distance for a complete graph and the maximum metric for an empty graph. For a complete graph we may also take any \(\ell_p\) norm with \(1\le p\le\log 2/\log(4/3)\), by convexity.

\begin{theorem}[Metric products]\label{thm:graph}
In the range \eqref{eq:stage}, suppose \(I=\{i:k_i>0\}\) is nonempty. Among the independent subsets of \(I\), let \(\alpha\) be the size of the largest and \(\alpha_i\) that of the largest one containing \(i\). Set
\begin{equation}\label{eq:graphval}
  B_K=A^\alpha,\qquad
  m=\gcd_{i\in I}\frac{m_{k_i}}{\gcd(m_{k_i},A^{\alpha_i-1})}.
\end{equation}
Then \(x_K\) has order \(m\), and the simultaneous splitting of
Theorem~\ref{thm:main}(iii) holds with \(B_K,m\) replacing \(A,m_K\).
For any abelian group \(C\), the kernel on \(Ce_K\) is
\((mC+C[B_K])e_K\), and \(cH^K\) extends exactly when
\(c\in B_K C\cap C[m]\). Both tests apply coefficientwise.
Theorem~\ref{thm:main}(iv) holds as stated.
\end{theorem}

The difference between \(\alpha\) and \(\alpha_i\) already matters
for the graph with edges \(12,13\). Take \(h=1\) and \(K=(3,9,9)\).
Then \(A=6\), \(\alpha=2\) and \((\alpha_1,\alpha_2,\alpha_3)=(1,2,2)\).
Thus \(m=\gcd(3,9/3,9/3)=3\). Using \(\alpha\) for every vertex
would incorrectly give \(m=1\).

\Needspace{5\baselineskip}
In the Riemannian product, a simplex of diameter less than \(2\pi/3\)
has at most one charged projection. For the maximum metric, the product
of two regular tetrahedra has diameter \(b_3\) with both projections
charged. See Figure~\ref{fig:products-lattice}.

\begin{figure}[htbp]
\centering
\begin{minipage}[c]{0.47\textwidth}
\centering
\begin{tikzpicture}[font=\small,>=Stealth,line join=round]
  \def\unit{1.48}
  \pgfmathsetmacro{\halfpi}{pi*\unit/2}
  \pgfmathsetmacro{\cut}{2*rad(acos(1/(2*cos(90/7))))*\unit}
  \pgfmathsetmacro{\top}{2.75*\unit}
  \pgfmathsetmacro{\low}{pi*\unit-\top}
  \fill[black!11] (\low,\top) -- (\top,\top) -- (\top,\low) -- cycle;
  \draw[black!60,thin] (\low,\top) -- (\top,\low);
  \draw[black!85,thick,dashed] (0,\cut) -- (\cut,\cut) -- (\cut,0);
  \draw[line width=1.1pt] (\cut,0) arc[start angle=0,end angle=90,radius=\cut];
  \draw[->,semithick] (0,0) -- ({\top+0.20},0) node[right,font=\footnotesize] {\(d_1\)};
  \draw[->,semithick] (0,0) -- (0,{\top+0.20}) node[above,font=\footnotesize] {\(d_2\)};
  \foreach \pos/\ticktext in {\halfpi/{\pi/2},\cut/s}{
    \draw[thin] (\pos,-0.065) -- (\pos,0.065);
    \node[below=2pt,font=\footnotesize] at (\pos,0) {\(\vphantom{\pi/2}\ticktext\)};
    \draw[thin] (-0.065,\pos) -- (0.065,\pos);
    \node[left=2pt,font=\footnotesize] at (0,\pos) {\(\vphantom{\pi/2}\ticktext\)};
  }
  \coordinate (corner) at (\halfpi,\halfpi);
  \draw[black!60,thin,densely dotted] (0,0)--(corner);
  \fill (corner) circle (1.45pt);
  \node[font=\footnotesize] (clbl) at ({1.36*\unit},{2.50*\unit}) {\((\pi/2,\pi/2)\)};
  \draw[->,black!75,thin,shorten >=2.6pt] (clbl) -- (corner);
  \node[font=\footnotesize] at (61:{\cut-0.38}) {\(\ell_2\)};
  \node[right=2pt,font=\footnotesize] at (\cut,{0.72*\unit}) {\(\ell_\infty\)};
\end{tikzpicture}
\end{minipage}\hfill
\begin{minipage}[c]{0.50\textwidth}
\centering
\begin{tikzpicture}[font=\small,line join=round]
  \def\cw{0.66}
  \def\ch{0.48}

  \newcommand{\orderrow}[2]{%
    \pgfmathtruncatemacro{\r}{#1-3}
    \node[left=4pt,font=\footnotesize] at (0,{-(\r+0.5)*\ch}) {\(#1\)};
    \foreach \m [count=\c from 0] in {#2}{
      \ifnum\m=1
        \node[font=\footnotesize,black!70] at ({(\c+0.5)*\cw},{-(\r+0.5)*\ch}) {\(\cdot\)};
      \else
        \fill[black!10] ({\c*\cw},{-\r*\ch}) rectangle ({(\c+1)*\cw},{-(\r+1)*\ch});
        \node[font=\footnotesize] at ({(\c+0.5)*\cw},{-(\r+0.5)*\ch}) {\(\m\)};
      \fi
    }
  }
  \orderrow{3}{3,1,1,1,1,1,1,1}
  \orderrow{4}{2,2,1,1,1,1,1,1}
  \orderrow{5}{5,5,5,1,1,1,1,1}
  \orderrow{6}{3,1,1,1,1,1,1,1}
  \orderrow{7}{7,7,7,7,7,1,1,1}
  \orderrow{8}{4,4,2,2,2,2,1,1}
  \orderrow{9}{9,3,3,3,3,3,3,1}
  \draw[black!35,thin] (0,0) grid[xstep=\cw,ystep=\ch] ({8*\cw},{-7*\ch});
  \draw[semithick] (0,0) rectangle ({8*\cw},{-7*\ch});

  \foreach \r/\c in {
    0/1, 1/2, 2/3, 3/1, 4/5, 5/2, 5/6, 6/1, 6/7
  }{
    \draw[line width=1.45pt] ({\c*\cw},{-\r*\ch}) -- ({\c*\cw},{-(\r+1)*\ch});
  }

  \foreach \d/\ispp [count=\c from 0] in {2/1,3/1,4/1,5/1,6/0,7/1,8/1,9/1}{
    \ifnum\ispp=1
      \node[above=2.5pt,font=\footnotesize] at ({(\c+0.5)*\cw},0) {\textbf{\d}};
    \else
      \node[above=2.5pt,font=\footnotesize,black!72] at ({(\c+0.5)*\cw},0) {\(\d\)};
    \fi
  }
  \node[above=14pt,font=\footnotesize] at ({4*\cw},0) {stage \(d\) (prime powers in bold)};
  \node[left=18pt,font=\footnotesize] at (0,{-3.5*\ch}) {\(k\)};
\end{tikzpicture}
\end{minipage}
\par\smallskip
\makebox[0.47\textwidth]{\footnotesize (a) Product metrics at \(s=b_7\)}\hfill
\makebox[0.50\textwidth]{\footnotesize (b) Orders \(m_k\) in one factor, from \eqref{eq:kernel}}
\caption{In (a), two charged projections force some pair of vertices
to have projected distances in the shaded region \(d_1+d_2\ge\pi\).
Its closest point to the origin lies outside the \(\ell_2\) disk
but inside the \(\ell_\infty\) square. In (b), dots denote order \(1\)
and bars mark drops at prime powers \(d\ge3\) dividing \(k\).
For a single factor or a Riemannian product,
\(d\) determines the orders in~\eqref{eq:stage}, while \(A\)
determines divisibility at primes dividing those orders.}
\label{fig:products-lattice}
\end{figure}

\begin{proof}
The two conditions in \eqref{eq:graph} yield complementary maps.
Independent sets let us map products of tubes into \(U_t(X)\).
The edge bounds allow us to map back to a union of products indexed
by the same independent sets.

\stage{Simultaneous fillings}
Identify each \(X_{n_i}\) with its Kuratowski image and set
\(U_i=U_t(X_{n_i})\). For each independent set \(J\), use the map
\begin{equation}\label{eq:actualproduct}
  \begin{aligned}
    \mathcal F:\prod_{i\in J}U_i\times\prod_{i\notin J}X_{n_i}
    &\longrightarrow U_t(X),\\
    \mathcal F(u)(z)&=\nu\big((\norm{u_i-d_i(z_i,-)}_\infty)_i\big).
  \end{aligned}
\end{equation}
Indeed, \(\mathcal F(u)\) is the distance function from \(u\) in the
ambient normed product, restricted to \(X\). Thus \(\mathcal F\)
extends \(i_t\) and is \(1\)-Lipschitz. Every \(u\) in this domain
lies at distance \(<t\) from \(X\), since we need only approximate
the coordinates in \(J\), where the norm is the maximum. The formula
is independent of \(t\).

In \eqref{eq:stage}, let \(J\subseteq I\) be independent. Form the
exterior product with \(x_{k_i}\) in each tube factor and \(e_{k_i}\)
elsewhere. Its image is \(x_K\). By \eqref{eq:one} we can divide each
tube factor by \(A\). Choosing \(|J|=\alpha\) gives \(B_K\mid x_K\).
For fixed \(i\), choose an independent set with \(i\in J\) and
\(|J|=\alpha_i\). Divide all tube factors except \(i\). Then
\(x_K=A^{\alpha_i-1}w\) with \(m_{k_i}w=0\). Thus the order of \(x_K\) divides
\(m_{k_i}/\gcd(m_{k_i},A^{\alpha_i-1})\), so \(mx_K=0\).

At \(s=2\pi/3\), take \(J=\{i\}\) for any \(i\in I\).
By Proposition~\ref{prop:upper} and \eqref{eq:period},
\(x_{k_i}=0\) and hence \(x_K=0\). Vanishing persists at all
larger scales and with arbitrary coefficients, since the \(e_K\)
form an integral basis and \(H_*(X;C)=H_*(X;\Z)\otimes_\Z C\).
Pairing with these classes shows that only constants extend.

\stage{Separation of charged projections}
For \(s\le2\pi/3\), each projection is nonexpanding by monotonicity
and \eqref{eq:graph} applied to singletons. Suppose the projection
of a simplex to coordinate \(i\) is charged. Choose four vertices
whose projections form a basis. Some convex combination of the
rank-one projectors of these rays has a repeated largest eigenvalue.
Otherwise the leading line would extend over the tetrahedron, whereas
the hyperplane class evaluates to \(\pm1\) on its boundary by
Lemma~\ref{lem:zero}.

The trace shows that the repeated eigenvalue is at most \(1/2\). Draw a
vertex \(a\) with the weights of this combination. For any fixed vertex
\(b\), let \(d_i=d_i(a_i,b_i)\) be the distance between the projected
points. The Rayleigh quotient at \(b_i\) gives
\[
 \mathbb E_a\cos d_i
 =2\mathbb E_a|\ang{a_i}{b_i}|^2-1\le0 .
\]
If coordinate \(j\) is also charged, draw \(b\) independently with
the weights for \(j\). Both cosines now have nonpositive expectation,
so for some pair \(\cos d_i\le-\cos d_j=\cos(\pi-d_j)\).
Hence \(d_i+d_j\ge\pi\). If the two coordinates formed an edge,
we would have \(d_X(a,b)\ge2(d_i+d_j)/3\ge2\pi/3\).

Write \(V_i=|\VR_{<s}(X_{n_i})|\) and let \(V_i^0\) denote its
uncharged subcomplex. The coordinate projections thus give a map
\[
 \mu:|V_s|\longrightarrow
 W=\bigcup_{J\text{ independent}}
 \prod_{i\in J}V_i\times\prod_{i\notin J}V_i^0.
\]
Give the product the CW topology. Each simplex maps continuously
into a finite product of simplices in \(W\). On a sufficiently fine
triangulation of \(X\), \(\mu a_s\) takes values in \(\prod_i V_i^0\)
and is homotopic there to the product of the factor maps \(a_s\).
Indeed, in each coordinate all vertices used by either map lie
arbitrarily close to the same point, so the interpolation of
Section~\ref{sec:periods} stays uncharged by Lemma~\ref{lem:center}.
For \(s\le b_3\) we have \(V_i=V_i^0\). Composing with the homotopy
inverses of Lemma~\ref{lem:zero} then gives a left homotopy inverse
under the nerve comparison. This proves the claims for small scales.
At all scales the identity on representatives induces the maps on
images, since the inclusions commute with \(i_t\).

\stage{Product cocycles}
Return to \eqref{eq:stage} and fix \(K\) with \(m>1\).
To detect \(x_K\), we look for a modular class restricting to a
multiple of \(H^K\). In a product of factor cochains, each uncharged
factor contributes a known divisor. On \(W\), at most \(\alpha\)
factors in the support of \(K\) can be charged, so we can divide
the whole cochain by the common contribution of the remaining factors.
For the primes dividing \(m\), retain their full powers in \(A\) and set
\[
 D=\prod_{p\mid m}p^{v_p(A)},\qquad D_K=D^\alpha,\qquad
 N_K=mD_K .
\]
For every \(i\in I\), \eqref{eq:graphval} implies
\[
 mD^{\alpha_i-1}\mid m_{k_i}.
\]
Indeed, for each \(p\mid m\), removing the gcd in \eqref{eq:graphval}
must leave at least \(v_p(m)>0\) factors of \(p\). It therefore
removes exactly \((\alpha_i-1)v_p(A)\).

So \(mD^{\alpha_i}\mid A m_{k_i}\). Reducing the extension in \eqref{eq:one} modulo this divisor and dividing by the unit \(A/D\) gives an extension of \(D H_i^{k_i}\). Using the nerve comparison and Lemma~\ref{lem:zero}, choose integral cellular cochains \(f_i\) on \(V_i\) with
\[
 f_i|_{V_i^0}=D\zeta_i,\qquad
 \delta f_i\equiv0\pmod{mD^{\alpha_i}},
\]
where \(\zeta_i\) is an integral cocycle representing \(H_i^{k_i}\)
on \(V_i^0\). The modular restriction agrees with \(D\zeta_i\)
up to a coboundary. Extend the correcting cochain by zero, subtract
its coboundary and then lift with the indicated values on \(V_i^0\).

Let \(\ell=|I|\) and set \(G=\boxtimes_{i\in I} f_i\) on \(W\),
using \(1\) in the omitted coordinates. We claim that over the integers
\[
 D^{\ell-\alpha}\mid G,\qquad mD^\ell\mid\delta G .
\]
On a product cell, let \(J\subseteq I\) index the charged factors in
\(I\). The uncharged factors contribute \(D^{\ell-|J|}\),
and \(|J|\le\alpha\). In the cellular product rule, only terms with
\(i\in J\) can contribute, since \(\delta f_i\) vanishes on \(V_i^0\). Each such
term has the additional factor \(mD^{\alpha_i}\), and
\(\alpha_i\ge |J|\) because \(J\) is independent and contains \(i\).

Thus \(G/D^{\ell-\alpha}\) is an integral cochain, closed modulo
\(N_K\). On the uncharged product it represents \(D_K H^K\).
Pulling back along \(U_t(X)\to |V_s|\xrightarrow{\mu} W\) therefore
extends \(D_K H^K\) modulo \(N_K\). The coefficient injection
\[
 \Z/N_K\longrightarrow\Z/(mB_K),\qquad [u]\longmapsto[(B_K/D_K)u]
\]
then gives an extension of \(B_K H^K\) modulo \(mB_K\).

\stage{Simultaneous splitting}
Fix a degree \(2j>0\). For each index with \(|K|=j\) and \(m=m(K)>1\),
choose \emph{any} \(y_K\) with \(D_K y_K=x_K\). This is possible
since \(D_K\mid B_K\). As \(N_K y_K=0\), we have maps
\[
 \bigoplus_K(\Z/N_K)u_K
 \xrightarrow{\ u_K\mapsto y_K\ } H_{2j}(U_t(X);\Z)
 \xrightarrow{\ \mathrm{ev}\ } \bigoplus_K(\Z/N_K)u_K,
\]
where the second map evaluates the extensions of \(D_K H^K\).
By duality the composite fixes each \(D_K u_K\). These elements
generate a subgroup containing all elements of prime order, since
\(p\mid N_K\) implies \(p\mid m(K)\) and hence \(D_K\mid N_K/p\).
A nonzero kernel would contain an element of prime order. Thus the
composite is an automorphism of the finite group, giving the splitting
and the exact orders. For \(m=1\) we already have \(x_K=0\).

\stage{Arbitrary coefficients}
Suppose \(\sum_L c_L e_L\) maps to zero. Pair the extension of \(B_K H^K\) modulo \(mB_K\) with this image. For \(m=1\) take the zero class. Since the pairing takes values in \((\Z/(mB_K))\otimes C\cong C/(mB_K)C\), for each \(K\) we obtain
\[
 B_K c_K\in mB_K C,\qquad\text{equivalently}\qquad c_K\in mC+C[B_K].
\]
Conversely, change of coefficients shows that both subgroups map to zero, since \(mx_K=0\) and \(B_K\mid x_K\).

Dually, evaluating any extending class on \(x_K\) gives a coefficient
in \(B_K C\cap C[m]\). For any such coefficient \(B_K c\), the map
\(\Z/(mB_K)\to C\) sending \(1\) to \(c\) takes the modular extension
to the desired extension. In degree zero the result follows from
connectedness.
\end{proof}

\begin{remark}
The constant \(2/3\) in~\eqref{eq:graph} is sharp for separating
charged projections. On two factors take
\(\nu(v)=\max\{\norm{v}_\infty,\gamma\norm{v}_1\}\) with \(0<\gamma<2/3\).
On a projective line take the north pole \(P\) and three equally
spaced points just south of the equator. These four points form
a basis by Lemma~\ref{lem:projection}. If the polar distance is \(r>\pi/2\), any two
of the three points have dot product \((3\cos^2 r-1)/2>-1/2\).
Place a copy of this tetrahedron on each coordinate axis through
\((P,P)\). Both projections of the union are charged, yet its diameter
is less than \(2\pi/3\) for \(r\) sufficiently close to \(\pi/2\),
since the largest cross distance is \(\max\{r,2\gamma r\}\).
\end{remark}

\begin{proof}[Completion of the proof of Theorem~\ref{thm:main}]
For the complete graph, \(\alpha=\alpha_i=1\), so \(B_K=A\) and
\(m=\gcd_{i\in I}m_{k_i}=m_K\). The last equality follows by taking
valuations in \eqref{eq:kernel}. To express the extension test as
\eqref{eq:translation}, note that
\[
 \gcd_{\substack{0\le J\le K\\1\le |J|\le d}}
 \binom KJ = m_K,\qquad \binom KJ=\prod_i\binom{k_i}{j_i}.
\]
The terms supported in a single coordinate have this gcd by
Lemma~\ref{lem:binomial}, and every other term is a multiple of
one of them. For \(F=\sum_K c_K H^K\), the coefficient of
\(H^{K-J}Z^J\) in the difference is \(c_K\binom KJ\).
The two exponents determine \(K\), and no such monomial is truncated.
Thus the congruence says precisely that \(m_K c_K=0\) for each \(K\ne0\).
Together with \(c_K\in AC\), this is the extension test above.
\end{proof}

Under the supremum metric every subset of factors is independent. Thus by Theorem~\ref{thm:graph}, \(x_K\) has order \(m_K/\gcd(m_K,A^{|I|-1})\). In particular, this gives the answer for \(X_3\times X_3\). Gromov proved the minimum formula over \(\F_2\) \cite[pp.~8--9]{G}, and Lim--M\'emoli--Okutan proved the formula for maximum products over a field \cite[Theorem~6.1 and Remark~9.31]{LMO}. Over \(\Z\), one must determine which collections of factors can be filled simultaneously and also account for divisibility in the target.
\subsection{Products and the stable quotient}\label{sec:stable}

Let \(X,Y\) be finite products of the \(X_n\) with no point factors, and equip \(X,Y\) and \(X\times Y\) with their Riemannian product metrics. Let \(R\) be any commutative ring with \(1\). Then taking exterior products of representatives defines an isomorphism
\begin{equation}\label{eq:tensor}
  \mathcal I_t(X;R)\otimes_R\mathcal I_t(Y;R)
  \longrightarrow \mathcal I_t(X\times Y;R).
\end{equation}
In fact the \(e_K\) form a free basis before we pass to the images. If two basis elements have relation ideals \(I,J\), then the concatenation of their tuples has relation ideal \(I+J\). For if both have positive weight, then \(m_{(K,L)}=\gcd(m_K,m_L)\), and the result follows from \eqref{eq:kernel}. A tuple of weight zero always has zero relation ideal, and outside the range \eqref{eq:stage} the result follows from Theorem~\ref{thm:main}(iv). So the induced map between the corresponding summands is
\[
 (R/I)\otimes_R(R/J)\xrightarrow{\ \cong\ } R/(I+J),\qquad
 [a]\otimes[b]\longmapsto[ab].
\]
The unit, associativity and symmetry are immediate on representatives. Naturality will follow once we know that the maps descend to the quotients, as we shall show below. If \(R\) is an associative ring with identity, the isomorphism itself continues to hold with the first factor a right module and the second a left module, since the relation ideals are two-sided.

The tensor product of the two inclusion maps into tube homology need not be injective. For example, take \(X=Y=X_3\) and \(b_3<s\le b_7\). Then the tensor of the two integral fundamental classes has order \(3\) in the source of \eqref{eq:tensor}. In the tensor square of \(H_6(U_t(X_3);\Z)\), however, its image is \(3y\otimes3y=y\otimes9y=0\) by Theorem~\ref{thm:main}(iii).

\stage{Segre multiplication}
At unit lifts \(z,y\) the differential of the Segre embedding
\(\CP^m\times\CP^n\to\CP^{(m+1)(n+1)-1}\) sends horizontal vectors
\(v,w\) to \(v\otimes y+z\otimes w\). The two terms are orthogonal
and both horizontal, with squared norms \(\norm{v}^2,\norm{w}^2\).
Since horizontal speeds have the same factor \(2\) on both sides,
the map preserves lengths of paths and in particular is nonexpanding.
It therefore acts on the strict complexes and on the images in
\eqref{eq:tensor}.

Under the Segre embedding the tautological line bundle pulls back to the exterior tensor product of the two tautological line bundles. So the pullback of the hyperplane class is \(H_1+H_2\), and pairing powers of this sum with \(e_i\times e_j\) gives
\[
 e_i e_j=\binom{i+j}{i}e_{i+j}.
\]
Since linear isometric embeddings preserve all the \(e_k\), this formula and the corresponding products in each coordinate are independent of the ambient projective spaces chosen for stabilization.

\begin{proof}[Proof of Theorem~\ref{thm:stable}]
Let \(M\) be an abelian group. The algebra \(\Gamma(M)\) is described by the power series
\[
 E_v(T)=\sum_{j\ge0}\gamma_j(v)T^j,\qquad v\in M
\]
(see for example \cite{EM54,Roby,Roby69,BMT}). It is generated as a commutative graded \(\Z\)-algebra by the coefficients of these series, subject to
\[
 E_v(0)=1,\qquad E_{v+w}(T)=E_v(T)E_w(T),\qquad
 E_v(T+U)=E_v(T)E_v(U).
\]
The last relation is the binomial product rule. Together these relations imply \(E_{av}(T)=E_v(aT)\) for any integer \(a\), using the inverse series for negative integers. We identify \(\gamma_1(v)\) with \(v\). Applying the sum rule shows that \(\Gamma(M\oplus N)=\Gamma(M)\otimes_\Z\Gamma(N)\) via the map taking \(E_{(v,w)}(T)\) to the product of the two series in the respective factors, with inverse induced by the two inclusions. In \(\Gamma(\Z)\) the elements \(e_j=\gamma_j(1)\) span by the product rule, and the homomorphism \(e_j\mapsto T^j/j!\) over \(\mathbb Q\) proves their linear independence. So if \(L=\Z^r\) with line basis \(v_i\), then \(\Gamma(L)\) is the stable source, with basis \(e_K=\prod_i\gamma_{k_i}(v_i)\).

\stage{The relation ideal}
For scales in the range \eqref{eq:stage}, let \(I_d(L)\) be the ordinary ideal generated by all elements of weights \(1,\ldots,d\). Then its intersection with the subgroup generated by each basis monomial of positive weight is
\[
 \sum_{\substack{0\le J\le K\\1\le |J|\le d}}\Z\,e_J e_{K-J}
 =m_K\Z\,e_K
\]
by the calculation of gcds in the proof of Theorem~\ref{thm:main}. Applying \eqref{eq:kernel} gives the quotient formula and in particular shows that each finite image injects into the stable image. The relation ideal is zero for \(s\le b_3\) and all of \(\Gamma^+(L)\) for \(s\ge2\pi/3\).

In rank one, taking \(d=k-1\) in Lemma~\ref{lem:binomial}, we see
that modulo products of elements of positive weight, \(e_k\) for
\(k>1\) has order \(p\) if \(k\) is a power of the prime \(p\), and vanishes
otherwise \cite[Th\'eor\`eme~1]{Roby}. Thus \(e_1\) and the \(e_{p^a}\)
with \(1<p^a\le d\) form a minimal set of generators for the ideal.
It matters that the ideal is ordinary, for although it contains
\(e_1\), the class of \(\gamma_p(e_1)\) has order \(p\) for every
prime \(p>d\).

\stage{The primary decomposition}
Fix a prime \(p\) and set \(q=q_p\). Observe that in
\(\Gamma(L/pL)\)
\[
 E_{\bar v}(pT)=E_{p\bar v}(T)=1 .
\]
Thus if \(U,V\) are integral power series with zero constant terms,
we have \(E_{\bar v}(U+pV)=E_{\bar v}(U)E_{\bar v}(pV)=E_{\bar v}(U)\).
The value depends only on the argument modulo \(p\), even when
the coefficients have order greater than \(p\). In particular,
\[
 E_{\bar v}((T+U)^q)=E_{\bar v}(T^q+U^q)
                   =E_{\bar v}(T^q)E_{\bar v}(U^q),
\]
since \(q\) is a power of \(p\). The sum rule in \(v\) is immediate, and so we get a natural algebra map
\[
 \Gamma(L)/I_d(L)\longrightarrow\Gamma(L/pL)\langle q\rangle,
 \qquad E_v(T)\longmapsto E_{\bar v}(T^q),
\]
since \(q>d\). The effect in positive weights is to divide the indices by \(q\) and send all nonmultiples to zero.

The orders can be determined as follows. Replacing \(\Z\) by \(\Z/p\) in the above presentation gives the additional relation \(E_p(T)=1\). Hence \(E_v\) depends only on the congruence class \(v\bmod p\) (see \cite[\S6]{Roby69}). It follows that the ideal of relations is generated by \(p^i e_i\), \(i>0\). Therefore \(\gamma_j(\bar1)\), \(j>0\), has order
\[
 \gcd_{1\le i\le j}p^i\binom ji=p^{1+v_p(j)}.
\]
The term with \(i=j\) shows that no other primes are possible. By the identity \(i\binom ji=j\binom{j-1}{i-1}\), the valuation of each term is at least \(i-v_p(i)+v_p(j)\ge 1+v_p(j)\), with equality at \(i=1\).

By \eqref{eq:kernel}, if \(K\ne0\) then \(p\mid m_K\) if and only if \(q\) divides each entry. Precisely in this case \(e_K\) maps to the tensor of cyclic generators indexed by \(K/q\). The order of this element is
\[
 p^{\min_{k_i>0}(1+v_p(k_i/q))}=p^{v_p(m_K)}
\]
by the direct sum rule and the formula for the tensor product of cyclic groups. These tensors generate distinct direct summands and span all positive weights in the target. Combining these homomorphisms, one for each prime and all with the same unit, gives \eqref{eq:stable}. Only finitely many primes contribute to any given positive weight, and elements of summands for different primes multiply to zero by coprimality. Increasing \(d\) by one to reach \(q_p\) multiplies \(q_p\) by \(p\). Thus on this summand the transition map sends \(\gamma_j(\bar v)\) to \(\gamma_{j/p}(\bar v)\) if \(p\mid j\), and to zero otherwise. The summands for all other primes remain unchanged.

\stage{Induced maps}
For a finite product \(X\), let \(L_X=H_2(X;\Z)\). Then the integral homology of the product can be viewed as the rectangle \(R_X\subset\Gamma(L_X)\) spanned by the \(e_K\) with \(k_i\le n_i\). This is dual to the polynomial algebra modulo the ideal generated by the \(H_i^{n_i+1}\). For any polynomial \(F\) and any lattice vectors \(w_i\), the monomial pairing before truncation gives
\[
 \Big\langle F,\prod_i E_{w_i}(T_i)\Big\rangle
   = F\Big(\sum_i T_i w_i\Big).
\]
This is clear from the definition for basis vectors. In general, write \(w_i=\sum_j a_{ji}v_j\) and use the identities for products of generating series. The product on the left is then \(\prod_j E_{v_j}(\sum_i a_{ji}T_i)\). Thus transposition of a linear substitution on polynomials gives the map on divided powers induced by the dual linear map.

For any map \(f:X\to Y\), substitution on the hyperplane classes preserves the truncations, since it induces \(f^*\). So dualizing gives
\[
 \Gamma(f_{*,2})(R_X)\subset R_Y,\qquad
 f_*=\Gamma(f_{*,2})|_{R_X}.
\]

Since \(I_d\) is functorial and the kernel of the map to the integral image is \(R_X\cap I_d(L_X)\), this descends to give a map between the images. On \(p\)-primary parts in positive weights it is just the restriction of \(\Gamma^+(f_{*,2}\bmod p)\langle q_p\rangle\) by naturality of \eqref{eq:stable}, and the preceding inclusion shows that the image lies in the target rectangle.

For any abelian group \(C\), the homology groups of \(X,Y\) with coefficients in \(C\) are obtained from the corresponding integral homology groups by tensoring with \(C\). So for scales as in \eqref{eq:stage}, change of coefficients gives an isomorphism in positive degrees
\[
 \mathcal I_t^+(X;C)
 \cong \mathcal I_t^+(X;\Z)\otimes_\Z(C/C[A]).
\]
This is immediate from \eqref{eq:kernel}, since both sides give \(C/(m_K C+C[A])\) on each tuple. Thus in positive degrees \(f_t\) is just the map on integral images tensored with the identity on \(C/C[A]\). For coefficients in any commutative ring \(R\), the ideal of stable relations in \(\Gamma_R=R\otimes_\Z\Gamma(L)\) is \(I_d(L)\Gamma_R+R[A]\Gamma_R^+\). Below this range of scales the image is the full homology, and above it only \(H_0\) remains. Naturality under changes of scale and coefficients follows by applying the corresponding maps to representatives.
\end{proof}
\subsection{Divisions along the filtration}\label{sec:division}

In the tube the equation \(Ay=x_k\) determines a solution only modulo \(A\)-torsion. We therefore divide first over the test families. On these families a natural kernel is free abelian, so uniqueness there ensures compatibility in the tubes.

Let \(1\le i\le k\le n\). Define \(Y_i,F\) as in \eqref{eq:polynomials}, and let \(c_i=\binom ki\). For any map \(T\to Y_i\), set \(\mathcal J_T=\mathcal J(T,F|_T)\) and let \(x\) denote the image of \(e_k\) in \(H_{2k}(\mathcal J_T)\). For the complex vector bundle defining \(E_h\) or \(E_*\), let \(E\subset B\) be the associated sphere and disk bundles, respectively. The rank of the complex bundle is \(a\) and its Euler class is \(D(-Z)^a\), where \((a,D)=(h,L_h)\) or \((1,2)\), respectively.

\begin{lemma}[Division by the Euler coefficient]\label{lem:divide}
There is a unique class \(y\) in
\(K_E=\ker[H_{2k}(\mathcal J_E)\to H_{2k}(\mathcal J_{Y_i})]\)
such that
\begin{equation}\label{eq:divide}
  D y=c_i x.
\end{equation}
Furthermore, if \(a\ge i\) then \(y=0\), and if \(i=k>a\) then \(y\) generates \(H_{2k}(\mathcal J_E)\cong\Z\).
\end{lemma}
\begin{proof}
Taking \(T=\varnothing,E\), with \(\mathcal J_\varnothing=X_n\), and applying the calculation of Corollary~\ref{cor:period} to pairs, we obtain
\[
 H_j(\mathcal J_B,\mathcal J_T)
 \cong \ker\big[H_{j-1}(\mathbb P(F|_B),\mathbb P(F|_T))
                \xrightarrow{p_*} H_{j-1}(B,T)\big]
 \cong H_{j-3}(B,T).
\]
Splitting each of the two cylinders in half, we see from the relative Mayer--Vietoris sequence that the left end contributes only \(H_*(X_n,X_n)=0\) and that the map to the right end is induced by the bundle projection \(p\). Comparing the long exact sequences shows that the projective bundle isomorphism \((p_*,p_*(\xi\frown-))\) holds for pairs as well. It follows that \(p_*\) is surjective in all degrees, with kernel the second summand. Both identifications are natural with respect to \(T\).

Hence the two boundary maps fit into a commutative square
\[
 \begin{array}{ccc}
 H_{2k-2}(B)&\xrightarrow{\ \partial\ }&H_{2k}(X_n)\\
 \downarrow &&\downarrow\\
 H_{2k-2}(B,E)&\xrightarrow{\ \partial\ }&H_{2k}(\mathcal J_E).
 \end{array}
\]
The top left group is generated by the zero-section class \([Y_i]\), and the image of the top boundary map is \(c_i\Z e_k\) by \eqref{eq:period} and \eqref{eq:polynomials}. We choose the common sign so that \([Y_i]\) maps to \(c_i e_k\). As this boundary is injective and \(H_{2k+1}(X_n)=0\), we see by exactness that \(H_{2k+1}(\mathcal J_B)=0\). Also \(H_{2k}(\mathcal J_B)=\Z/c_i\), since \(H_{2k-3}(B)=0\).

The fiberwise contraction of \(B\) gives a deformation retraction
of \(\mathcal J_B\) onto \(\mathcal J_{Y_i}\), so by exactness
the bottom boundary is an isomorphism onto \(K_E\).
Under the Thom isomorphism we thus obtain
\[
 K_E\cong H_{2k-2-2a}(Y_i),\qquad
 c_i x\longleftrightarrow D\,\big((-Z)^a\frown[Y_i]\big),
\]
since the left vertical arrow is cap product with the Euler class.
This group is free, and the class in parentheses is zero for
\(a\ge i\) and otherwise the signed fundamental class of
\(\CP^{k-i}\times\CP^{i-1-a}\). This proves existence and uniqueness.
If \(i=k>a\), then \(c_i=1\), so \(K_E=H_{2k}(\mathcal J_E)\)
and the indicated class is a generator.
\end{proof}

Write \(y_{h,i}\) and \(y_{*,i}\) for the images of these divisions
in the tube via Lemma~\ref{lem:sample} and
Proposition~\ref{prop:attachment}. For \(h'\ge h\) the moment map
\(E_h\to E_{h'}\) of Section~\ref{sec:harmonics} is over \(Y_i\),
so the induced map of cylinders preserves the kernel condition.
In \(K_{E_{h'}}\) the image of the old division and \(L_{h'}/L_h\)
times the new one both satisfy \(L_h y=c_i x\) and hence coincide
by freeness. The homotopy of sampled families at the larger scale
now shows that under tube inclusion
\begin{equation}\label{eq:changefamily}
 y_{h,i}\longmapsto (L_{h'}/L_h)y_{h',i},\qquad
 y_{*,i}\longmapsto y_{*,i}.
\end{equation}
In particular, \(y_{h,i}\) maps to zero once \(h'\ge i\).

\begin{proposition}[Compatible divisions]\label{prop:coherent}
For \(1\le k\le n\) we can choose classes \(z_h\in H_{2k}(U_t;\Z)\)
throughout \eqref{eq:stage} so that for every inclusion in this range
\[
 A z_h=x_k,\qquad z_h\longmapsto (A'/A)z_{h'} .
\]
If \(p\mid m_k\), let \(a=v_p(A)\) and \(e=v_p(m_k)\). Then the
\(p\)-primary component of \((A/p^a)z_h\) generates a cyclic direct
summand of order \(p^{a+e}\). If \(p\mid m'_k\), inclusion sends
this generator to \(p^{a'-a}\) times the corresponding generator.
\end{proposition}
\begin{proof}
Since \(L_h y_{h,k}=2y_{*,k}=x_k\) and \(L_h\) is odd, we obtain
the unique simultaneous solution
\[
 2z_h=y_{h,k},\qquad L_h z_h=y_{*,k},\qquad
 z_h=y_{*,k}+\frac{1-L_h}{2}y_{h,k}.
\]
The displayed formula solves both equations, and any two solutions
differ by an element killed by \(2\) and \(L_h\). Thus \(A z_h=x_k\).
By \eqref{eq:changefamily} the image of \(z_h\) and
\((L_{h'}/L_h)z_{h'}\) solve the same two equations in the larger
tube and hence coincide.

Since \(Am_k z_h=0\), we can work in each primary component.
The splitting argument of Theorem~\ref{thm:graph} applies to
\emph{any} division by \(D_K\), so take \(y=(A/D_K)z_h\) for
\(K=(k)\). Then \((A/p^a)z_h=(D_K/p^a)y\), which is a unit
multiple of \(y\) on the \(p\)-primary summand of order \(p^{a+e}\).
For \(p\mid m'_k\) we obtain the transition by taking
\(p\)-primary components in
\[
 (A/p^a)z_h\longmapsto
 p^{a'-a}(A'/p^{a'})z_{h'} .\qedhere
\]
\end{proof}

\stage{Products}
For each \(K\ne0\) in Theorem~\ref{thm:graph}, fix a maximum
independent subset of its support for all stages in \eqref{eq:stage}.
In \eqref{eq:actualproduct} use the divisions of
Proposition~\ref{prop:coherent} on this subset and the original
classes on the complement. The resulting class \(z_{K,h}\) satisfies
\[
 B_K z_{K,h}=x_K,\qquad
 z_{K,h}\longmapsto (B'_K/B_K)z_{K,h'}
\]
by naturality of exterior products and the formula for
\(\mathcal F\), which is independent of scale. In the simultaneous
splitting set \(y_K=(B_K/D_K)z_{K,h}\). If \(p\mid m\), put
\(a=v_p(B_K)\). Then the normalized generator
\[
  g_{K,h,p}=(D_K/p^a)(y_K)_p=((B_K/p^a)z_{K,h})_p
\]
satisfies \(p^a g_{K,h,p}=(x_K)_p\) and maps to
\(p^{a'-a}g_{K,h',p}\) whenever \(p\mid m'\).
The unit \(D_K/p^a\) may vary with the scale.

\stage{An obstruction to compatible retractions}
For \(X_9\) at \(s=b_7\) we have \(h=2\) and
\(15y_{2,3}=\binom93 x_9=84x_9\ne0\), since \(x_9\) has order \(9\).
Just above \(b_7\), at \(h=3\), the order of \(x_9\) drops to \(3\)
and \(y_{2,3}\) maps to zero by \eqref{eq:changefamily}.
On the chosen summands the map is reduction \(\Z/27\to\Z/9\).
Its kernel is killed by \(15\) and so cannot contain the projection
of \(y_{2,3}\), whose \(15\)-fold multiple is the nonzero class \(84x_9\).

\begin{proposition}[Failure of compatible retractions]\label{prop:nosplit}
Let \(1\le k\le n\) and \(i=p^b\), where \(p\) is an odd prime and
\(1\le b<v_p(k)\). Let \(\iota_*\) denote the map on \(H_{2k}\)
induced by inclusion from stage \(h=i-1\) to \(h=i\), and
\(\tau\) its restriction to the \(p\)-primary summands of
Proposition~\ref{prop:coherent}. Then no retractions \(r_{i-1},r_i\)
onto these summands satisfy \(r_i\iota_*=\tau r_{i-1}\).
\end{proposition}
\begin{proof}
Set \(e'=v_p(k)-b>0\). By \eqref{eq:kernel} the exponent
\(v_p(m_k)\) decreases from \(e'+1\) to \(e'\), while \(v_p(A)\)
is unchanged since \(p\nmid 2i+1\). Thus \(\tau\) is reduction
in the chosen generators, with kernel of order \(p\).

By \eqref{eq:changefamily}, compatibility would force
\(r_{i-1}(y_{i-1,i})\) into this kernel. Since \(p\) is odd and
\(p\le 2i-1\), we have \(p\mid L_{i-1}\), which would give
\[
 0=L_{i-1}r_{i-1}(y_{i-1,i})
   =\binom ki (x_k)_p ,
\]
where \((x_k)_p\) denotes the \(p\)-primary component at stage \(i-1\).
Indeed, this component lies in the chosen summand, and a retraction
kills all other primary components. But \((x_k)_p\) has order
\(p^{e'+1}\), and \(v_p\binom ki=e'\) by the equality case in the
proof of Lemma~\ref{lem:binomial} with \(d=i=p^b\).
\end{proof}
\section{Three colors and the universal discriminant}\label{sec:words}

As noted above, the charges of any metric simplex satisfy two counting conditions (Lemma~\ref{lem:local}), and these together with the cocycle identity suffice to encode all the charges in a single signed word. Furthermore, the word realizes the charged subsets as faces of a polytope and the complex of uncharged subsets as the nerve of certain open hemispheres. This will prove Proposition~\ref{prop:sphere}.

We refer to the rightmost letter of a word as its \emph{root}. Once we know which letters can occur as roots, we can track what happens under deletion (Corollary~\ref{cor:delete}) and exchange (Theorem~\ref{thm:roots}). It will also be useful to have a description of the exchange graph in terms of partial colorings, one that behaves well under pullback (Lemma~\ref{lem:partial}). Sections~\ref{sec:discriminant} and~\ref{sub:arity} exploit this point of view to compare diagrams of spheres and define a filtration of the table category by arity.

A \emph{charge table}, or just a \emph{table}, on a finite set \(D\) is an alternating integral \(3\)-cocycle \(\omega\) taking values in \(\{0,\pm1\}\). We call a set of four letters a \emph{basis} if its charge is nonzero. In addition we require that no set of five letters contain more than two bases, and no set of six more than five. These conditions are satisfied by all metric tables (Lemma~\ref{lem:local}) and are preserved under pullback along any map of labels. It suffices to check the pullback assertion for restriction and duplication of a single letter. A basis can involve at most one of the duplicated pair, so a \(5\)-set containing both can have at most two bases, and a \(6\)-set containing both at most two lifts of each of at most two bases. A smallest nonzero table is the tetrahedron \(W_3\) on four letters, and a smallest table with five bases is the wheel \(W_5\) on six letters (Example~\ref{ex:w5}).

A \emph{signed tricolor word} on \(D\) is a linear ordering together with an assignment of a color from \(\{1,2,3\}\) and a sign \(\eps_i\in\{+,-\}\) to each element \(i\). We say it \emph{represents} a given table if the charges of the table satisfy~\eqref{eq:word}.

\begin{theorem}[Tricolor representation]\label{thm:colors}
Every charge table on a finite set \(D\) can be represented by a signed tricolor word, and conversely every such word determines a charge table. Set \(\chi(i,j,k)\) equal to \(+1\) if the colors of \(i,j,k\) in that order form a positively oriented 3-cycle, \(-1\) if they form a negatively oriented one, and \(0\) if any two colors coincide. Then the charges are given by
\begin{equation}\label{eq:word}
  \omega(i,j,k,l)=\chi(i,j,k)
  \big([\,\eps_l=+\,]-[\,\eps_k=+\,]\big)
\end{equation}
for \(i<j<k<l\), and in all other cases by alternation. Here there is no restriction on the signs of the first two letters.
\end{theorem}

\subsection{A hyperplane section of a product of simplices}\label{sub:hyperplane}
Set \(\beta(i,j,k)\) equal to one or zero according as the last of these letters in word order has positive or negative sign. Since \(\chi\) is the pullback of the orientation cocycle under the map sending each letter to its color, \(\delta\chi=0\). The first three terms of the coboundary of \(\chi\beta\) for \(i<j<k<l\) all involve the factor \([\eps_l=+]\), and their coefficients sum to \(\chi(i,j,k)\). So \(\omega=\delta(\chi\beta)\) in~\eqref{eq:word}.

All three colors occur \emph{before} the last letter in each basis. Hence, if a color appears only once among the letters preceding the rightmost letter of a charged subword, that occurrence must belong to every basis of the subword. With five letters there are two such colors, so there are at most three possible bases, and by the cocycle identity their number is even, hence at most two. With six letters there is still a letter common to all bases. Together the five \(5\)-sets containing it count each basis twice, so there are at most five bases.

Number the letters in word order, assign them heights \(\eta_i=\eps_i3^i\), and let \(D_r\) denote the set of letters of color \(r\). Then on \(D_1\times D_2\times D_3\) the bit \(\beta\) is one or zero according as the sum of the three heights is positive or negative, since the last height dominates. In particular it is nondecreasing with respect to each height. A \(4\)-set containing all three colors has exactly two tricolor triples differing in one coordinate, and these occur in \(\delta(\chi\beta)\) with opposite coefficients. Hence the bases correspond precisely to the coordinate edges across which the bit changes.

Given a nonzero table as in \eqref{eq:word}, consider the hyperplane section
\begin{equation}\label{eq:section}
  K_D=\left\{(\lambda_i)\in
  \Delta^{D_1}\times\Delta^{D_2}\times\Delta^{D_3}:
  \sum_i \eta_i\lambda_i=0\right\}.
\end{equation}
Then a product of nonempty faces \(\prod_r\Delta^{S_r}\) intersects this hyperplane if and only if it contains vertices of both signs. By connectedness of its edge graph this is equivalent to \(S=\bigcup_r S_r\) being charged. In this case the hyperplane meets the relative interior of the product, so the active equations \(\lambda_i=0\) for \(i\notin S\) identify the nonempty faces of \(K_D\) with the charged subsets of \(D\). Since the product of simplices is simple and no vertex lies on the hyperplane, \(K_D\) is itself simple of dimension \(|D|-4\), with vertices corresponding to bases and edges to charged \(5\)-sets. Along each edge one charge determines the other by the two-term cocycle identity, so by connectivity all signs can be recovered from one, up to reversing the cyclic order of the colors.

\begin{figure}[htbp]
\centering
\begin{minipage}[c]{0.45\textwidth}
\centering
\begin{tikzpicture}[font=\small,>=Stealth,line join=round]
  \node[font=\scriptsize,black!65] at (2.30,2.00) {color class};
  \foreach \x/\lbl/\col/\sg in {0.00/P/1/-, 0.78/B_1/2/-, 1.56/C_2/3/-, 2.34/B_2/2/+, 3.12/C_1/3/+, 3.90/o/1/-}{
    \draw[semithick] (\x,0.62) rectangle (\x+0.70,1.28);
    \node[font=\footnotesize] at (\x+0.35,0.95) {\(\lbl^{\sg}\)};
    \node[above=2pt,font=\scriptsize,black!65] at (\x+0.35,1.28) {\col};
  }
  \draw[->,semithick,black!65] (0.00,0.34) -- (4.60,0.34);
  \node[below=2pt,font=\scriptsize,black!65] at (2.30,0.34) {order \(i=1,\ldots,6\),\quad \(\eta_i=\eps_i 3^i\)};
\end{tikzpicture}
\end{minipage}\hfill
\begin{minipage}[c]{0.52\textwidth}
\centering
\begin{tikzpicture}[font=\small,line join=round]
  \coordinate (FLB) at (0,0);
  \coordinate (FRB) at (2.70,0);
  \coordinate (FLT) at (0,2.04);
  \coordinate (FRT) at (2.70,2.04);
  \coordinate (BLB) at (2.90,0.89);
  \coordinate (BRB) at (5.60,0.89);
  \coordinate (BLT) at (2.90,2.93);
  \coordinate (BRT) at (5.60,2.93);

  \coordinate (V1) at ($(FLT)!{77/90}!(FRT)$);
  \coordinate (V2) at ($(FRB)!{17/30}!(FRT)$);
  \coordinate (V3) at ($(FRB)!{17/242}!(BRB)$);
  \coordinate (V4) at ($(FLB)!{107/242}!(BLB)$);
  \coordinate (V5) at ($(FLT)!{7/22}!(BLT)$);

  \draw[black!45,thin,dashed] (FLB)--(BLB) (BLB)--(BRB) (BLB)--(BLT);
  \draw[black!55,thin] (BLT)--(BRT)--(BRB) (FLT)--(BLT) (FRT)--(BRT) (FRB)--(BRB);

  \fill[black!15] (V1)--(V2)--(V3)--(V4)--(V5)--cycle;
  \draw[very thick] (V1)--(V2)--(V3)--(V4)--(V5)--cycle;
  \draw[semithick,black!70] (FLB)--(FRB)--(FRT)--(FLT)--cycle;

  \foreach \p in {FLB,FRB,FLT}{
    \node[circle,fill=black,inner sep=1.65pt] at (\p) {};
  }
  \foreach \p in {FRT,BLB,BRB,BLT,BRT}{
    \node[circle,draw=black,fill=white,semithick,inner sep=1.55pt] at (\p) {};
  }
  \foreach \p in {V1,V2,V3,V4,V5}{
    \node[rectangle,rotate=45,fill=black!80,inner sep=1.45pt] at (\p) {};
  }

  \node[left=2pt,font=\scriptsize] at (FLB) {\(B_2C_1\)};
  \node[below=2pt,font=\scriptsize] at (FRB) {\(B_2C_2\)};
  \node[left=2pt,font=\scriptsize] at (FLT) {\(B_1C_1\)};
  \node[below right=1pt,xshift=7pt,font=\scriptsize] at (FRT) {\(B_1C_2\)};
  \node[above=2pt,font=\scriptsize,black!65] at (BRT) {\(o\)-face (all \(-\))};
  \node[font=\scriptsize,black!65] at (0.68,-0.42) {\(P\)-face in front};
  \node[font=\footnotesize] at (1.87,1.27) {\(K_D\)};

  \node[circle,fill=black,inner sep=1.45pt] at (-0.42,2.82) {};
  \node[right=1.5pt,font=\scriptsize] at (-0.42,2.82) {\(+\)};
  \node[circle,draw=black,fill=white,semithick,inner sep=1.35pt] at (0.14,2.82) {};
  \node[right=1.5pt,font=\scriptsize] at (0.14,2.82) {\(-\)};
\end{tikzpicture}
\end{minipage}
\par\smallskip
\makebox[0.45\textwidth]{\footnotesize (a) Signed tricolor word for Example~\ref{ex:w5}}\hfill
\makebox[0.52\textwidth]{\footnotesize (b) Pentagonal section \(K_D\subset[0,1]^3\)}
\caption{Hyperplane section \eqref{eq:section} for Example~\ref{ex:w5}. Vertices are marked by the sign of total height, and diamonds mark the five sign-changing edges cut by \(K_D\).}
\label{fig:three-color-cube}
\end{figure}
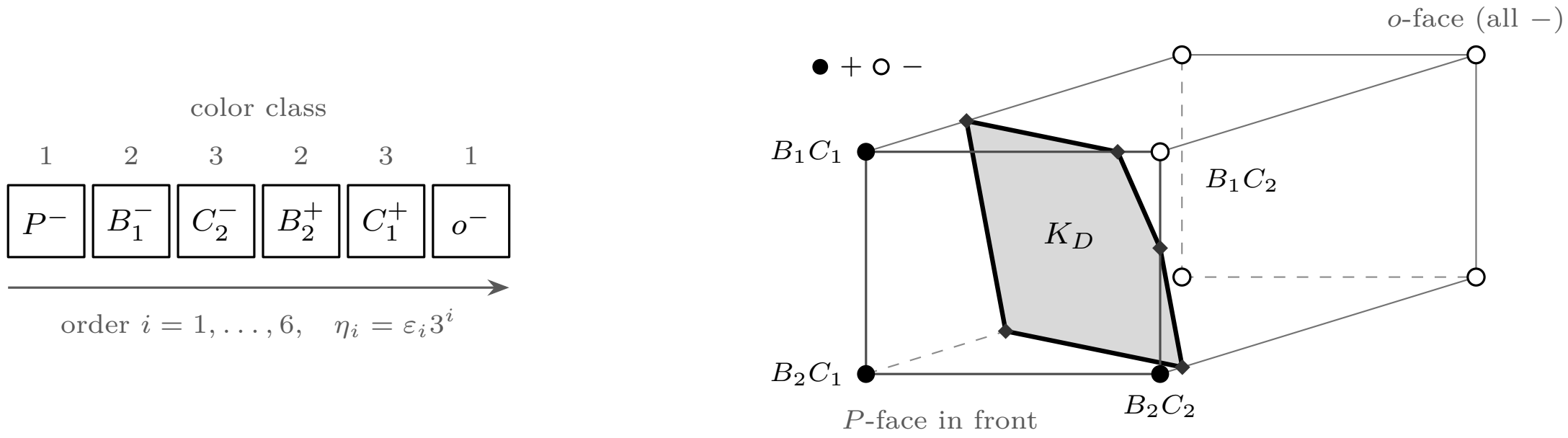

\begin{example}\label{ex:w5}
As in Section~\ref{sec:roots}, \(W_5\) has \(6\) elements, say a pole \(P\) and \(5\) rim elements \(o, C_1, B_1, C_2, B_2\), in cyclic order, with bases consisting of \(P\) and any \(3\) consecutive rim elements. Ordering them as \(P < B_1 < C_2 < B_2 < C_1 < o\) and assigning colors \(1, 2, 3, 2, 3, 1\) and signs \(-,-,-,+,+,-\) gives \(W_5\) by \eqref{eq:word}. Of the \(15\) increasing \(4\)-tuples only five have nonzero charge, all containing \(P\). Their values are
\[
  \omega(P,B_1,C_2,B_2)=\omega(P,B_1,C_2,C_1)=\omega(P,C_2,B_2,o)=+1,
  \qquad
  \omega(P,B_1,C_1,o)=\omega(P,B_2,C_1,o)=-1.
\]
The corresponding cube is \(\Delta^{\{P,o\}} \times \Delta^{\{B_1,B_2\}} \times \Delta^{\{C_2,C_1\}}\). The \(o\)-face consists entirely of \(-\) vertices, since \(o\) is the greatest element and has sign \(-\). The \(P\)-face has three \(+\) vertices and one \(-\) vertex, namely \((P, B_1, C_2)\). Hence \eqref{eq:section} intersects the \(5\) sign-changing edges corresponding to these bases, and so is a pentagon (Figure~\ref{fig:three-color-cube}). We may insert a further element \(P'\) adjacent to \(P\), with the same color and sign. Then \(\omega(P,-,-,-) = \omega(P',-,-,-)\) and there are no bases containing both \(P\) and \(P'\).
\end{example}

\subsection{Opposite pairs}
We would like to find two letters, say \(a,b\), which we call \emph{anchors}, such that every other letter appears in some basis with both. We call such a pair \emph{universal}. There are two steps to reconstructing the word. First, given the anchors, we encode the other letters in a matrix whose constant rows and columns determine the order of the letters in the word. Second, we prove inductively that any reduced nonzero table admits such a pair.

\emph{Row} \(i\) of the table is the function \(\omega(i,-,-,-)\). Letters \(i\) and \(j\) with identical rows are called \emph{twins}. By alternation and \(\delta\omega(i,j,u,v,w)=0\), this amounts to saying that no basis contains both \(i\) and \(j\). Keeping just one representative of each class of twins (\emph{reduction}) gives a reduced table, in which each pair of distinct letters appears in at least one basis. Repeating each letter consecutively with the same color and sign recovers all the twins, and assigning all letters the same color gives the zero table. We may therefore assume our table is nonzero and reduced. Let \(V\) denote the underlying set.

By \(\delta\omega=0\) and the \(5\)-position condition, every \(5\)-set contains \(0\) or \(2\) bases (the five-position rule). Thus the basis bit \([F]\in\F_2\) assigning \(1\) to each basis \(F\) and \(0\) otherwise is a \(3\)-cocycle with coefficients in \(\F_2\). For any \(6\)-set \(S\), define the complementary graph \(\ol B(S)\) with vertex set \(S\) and an edge joining \(u\) and \(v\) if and only if \(S\setminus\{u,v\}\) is a basis. Every vertex of \(\ol B(S)\) then has degree \(0\) or \(2\), and there are at most five edges, so \(\ol B(S)\) is empty or a single cycle of length \(3\), \(4\), or \(5\) (the six-position cycle rule).

Let \(a,b\) be two fixed letters. Define the directed \emph{completion graph} \(G(ab)\) with vertex set \(V\setminus\{a,b\}\) and an edge \(i\to j\) precisely when \(\omega(a,b,i,j)=+1\). If \(abij\) and \(abjk\) are both bases, then they are the only bases on these five letters, and so by the cocycle identity \(\omega(a,b,i,j)=\omega(a,b,k,j)\). Thus all nonisolated vertices are either sources or sinks. Denote the sets of these sources and sinks by \(R(ab)\) and \(C(ab)\), respectively.

On either side the neighborhoods are nested. If not, we could find \(i,i'\in R(ab)\), \(j,j'\in C(ab)\) with edges \(ij,i'j'\) but no cross edges. Then the complementary graph on \(\{a,b,i,j,i',j'\}\) would induce on the four chosen letters just two disjoint edges, each the complement of the other. This configuration does not occur as an induced subgraph of any cycle of length at most five. So \(G(ab)\) is a chain graph, and in particular is connected when restricted to its nonisolated vertices.

\begin{remark}\label{rem:rp2}
This can fail modulo two. On the six letters \(\{\infty\}\cup\Z/5\Z\) consider the ten triangles
\[
  \{\infty,i,i+1\},\qquad \{i,i+1,i+3\},\qquad i\in\Z/5\Z
\]
of the projective plane and cone over each from a seventh letter \(p\). Each of the six original letters occurs in five triangles, and each pair of them in two. So deleting one or two of the original letters leaves five or \(10-5-5+2=2\) triangles, respectively. The cones therefore give a mod~\(2\) cocycle satisfying both bounds. On the other hand, the completions of \(p,\infty\) form a \(5\)-cycle. Any integral cocycle with the same support and values in \(\{0,\pm1\}\) would require this completion graph to be bipartite.
\end{remark}

Until we come to recover the signs, the argument works for any collection of four-sets satisfying the two counting rules (zero or two on five letters and at most five on six), provided each completion graph is bipartite. Working modulo two with indicator rows gives the same parity test for twins, and we may label the two parts of each graph in either order. All three conditions pass to restrictions.

The pair \(ab\) is universal if and only if \(G(ab)\) has no
isolated vertices. Suppose \(abxy\) is a basis. By the five-position
rule, any further letter replaces exactly one member of this basis.
It replaces \(x\) or \(y\) precisely when it is adjacent to one
of them in \(G(ab)\), and otherwise it is adjacent to \(a\) or
\(b\) in \(G(xy)\).

Hence if \(ab\) is the unique completion of \(xy\), then \(ab\)
is universal. Conversely, if \(ab\) is universal, choose
\(y\in R(ab)\) and \(x\in C(ab)\) of maximum degree on their
respective sides. By nesting, each is adjacent to every vertex
on the opposite side. Thus \(ab\) is an isolated edge of \(G(xy)\)
and hence its only edge, since this graph has no induced \(2K_2\).
We call \((ab;xy)\) an \emph{opposite pair}. No reduction is needed here.

Fix such a pair \((ab;xy)\) and write \(R=R(ab)\), \(C=C(ab)\), \(R'=R\setminus\{y\}\), \(C'=C\setminus\{x\}\). If \(i\in R'\) and \(j\in C'\), then \(abxy,abix,abjy\) are all bases, so \((y,j,i,x)\) is a path in the complementary graph on \(a,b,x,y,i,j\). It closes either directly or via exactly one of \(a,b\). We record these three possibilities in a matrix \(M\) by setting
\begin{equation}\label{eq:matrix}
  M_{ij}=0\ \text{for }abij,\qquad
  M_{ij}=a\ \text{for }axij\text{ (and }ayij\text{)},\qquad
  M_{ij}=b\ \text{for }bxij\text{ (and }byij\text{)}.
\end{equation}
Extend \(M\) to have row \(y\) and column \(x\), with all entries \(M_{yj} = M_{ix} = 0\).

Now for any \(i, i' \in R'\), \(abxy\), \(abix\), \(abi'x\) give a triangle on \(\{y, i, i'\}\) in \(\ol B(\{a, b, x, y, i, i'\})\). Hence these are the only bases on these \(6\) elements. Similarly for any \(j, j' \in C'\). Thus both \(R'\) and \(C'\) are independent in each of \(G(ab)\), \(G(ax)\), \(G(bx)\). It follows that for each \(s \in \{0, a, b\}\), the \(s\)-entries of \(M\) restricted to \(R' \times C'\) form a \(2K_2\)-free bipartite graph, that is, a chain graph, hence nested and connected off isolated vertices.

For \(W_5\) in Example~\ref{ex:w5}, the complementary graph \(\ol B(V)\) consists of the rim \(5\)-cycle \(o\text{-}C_1\text{-}B_1\text{-}C_2\text{-}B_2\text{-}o\), leaving the pole \(P\) isolated. Taking \((a,b)=(P,o)\), we find that \(G(Po)\) has directed edges \(C_1\to B_1\), \(C_1\to B_2\), and \(C_2\to B_2\); thus \(R(Po)=\{C_1,C_2\}\) and \(C(Po)=\{B_1,B_2\}\) leave no isolated vertices, so \(Po\) is a universal pair. We see that \(y=C_1\) and \(x=B_2\) are the vertices of maximum degree, making \((Po;B_2C_1)\) an opposite pair (as \(PB_2C_1o\) is the unique basis containing \(B_2C_1\)). On \(R'\times C'=\{C_2\}\times\{B_1\}\), we then find \(M_{C_2,B_1}=P\) from the bases \(PB_2C_2B_1\) and \(PC_1C_2B_1\).

If three letters all lie in \(R\), then on adjoining \(a,b,x\) we get a triangle on the three letters in the complementary graph, as all three meet \(x\). The corresponding three bases are the only ones on this \(6\)-set, so neither of the anchors \(a,b\) can form a basis with any three rows or, dually, any three columns.

Let \(i,i'\in R\) be distinct, and let \(j\in C\). For either anchor \(c\in\{a,b\}\) we have
\begin{equation}\label{eq:oneanchor}
  [\,cii'j\,]=[\,\{M_{ij},M_{i'j}\}=\{0,c\}\,].
\end{equation}
If \(j=x\), then \(abix,abi'x\) are the only bases on this \(5\)-set.
Otherwise set \(\ol0=x,\ol a=b,\ol b=a\). For \(s=M_{ij}\),
removing \(\ol s\) from \(\{a,b,x\}\) leaves the pair completing
\(ij\) in~\eqref{eq:matrix}, even when \(i=y\). Applying the same
rule with \(s'=M_{i'j}\), we see that the complementary graph
on \(a,b,x,i,i',j\) contains
\[
  \ol s'\ \text{---}\ i\ \text{---}\ j\ \text{---}\ i'\ \text{---}\ \ol s .
\]
If the first and last vertices coincide, we have a \(4\)-cycle.
Otherwise the only remaining edge joins them. This proves
\eqref{eq:oneanchor}. Interchanging \((R,y)\) and \((C,x)\)
gives the dual formula for \([cijj']\).

We can now determine all bases containing \(b\) from \(M\). For any four-set \(S\) avoiding \(b\), parity on \(S\cup\{b\}\) gives
\[
  [S]\equiv\sum_{u\in S}[(S\setminus\{u\})\cup\{b\}]
   \pmod 2 .
\]
So \(i,i'\) are twins if their rows in the matrix agree. For no basis can contain \(b,i,i'\). By independence in \(G(ab)\) this is clear if the fourth letter is \(a\). If it lies in \(R\), the three-row exclusion applies, and if it lies in \(C\), we use~\eqref{eq:oneanchor}. Also \([biuv]=[bi'uv]\) whenever \(u,v\) avoid \(b,i,i'\), since both tests involve identical matrix entries. So the above sum gives \([ii'uv]=0\). The same argument applies if two columns agree.

If the table is reduced and has more than four letters, neither \(R'\) nor \(C'\) can be empty, as otherwise all rows or all columns of \(M\) would agree. Nor can any row or column of \(M|_{R'\times C'}\) be identically zero, as it would then duplicate the zero row \(y\) or the zero column \(x\) of \(M\). No two rows of this submatrix agree, nor do any two columns.

\begin{lemma}\label{lem:constant}
Any nonempty rectangular submatrix of \(M\) has a constant row or column. In particular, a reduced table with more than \(4\) elements and a universal pair has at least \(2\) such pairs sharing an element.
\end{lemma}
\begin{proof}
Suppose some nonempty rectangular submatrix had no constant row or column. Then it would have to be contained in \(R'\times C'\). So for each \(s\in\{0,a,b\}\) there is a row containing no \(s\). Otherwise every row would contain an \(s\), and any column in the smallest of the nested sets of columns carrying \(s\) would contain only \(s\)'s. Similarly there is a column containing no \(s\).

Any row or column missing two symbols must be constant, so we may choose three distinct rows and three distinct columns, with each symbol missing from one chosen row and one chosen column. Ordering the rows and columns by the missing symbols \(0,a,b\) then determines all off-diagonal entries.
\[
  \begin{pmatrix}
    *&b&a\\ b&*&0\\ a&0&*
  \end{pmatrix}.
\]
Let \(u,v,w\) be \(0,a,b\) in any order. The rectangle with rows \(u,v\) and columns \(u,w\) has \(M_{uu},v,u,w\) around its boundary, with \(M_{uu}\in\{v,w\}\). So one side is constant, and all three unordered pairs of distinct symbols occur once each on the other three sides. In particular there is exactly one \(0,b\)-change. By~\eqref{eq:oneanchor} and its dual, exactly one of the four triples of row and column letters forms a basis with \(b\). So by parity the four letters of the rectangle themselves form a basis. We can determine \(u\) as the common row and column index, and then \(v,w\) as the other row and column indices. Thus we get six distinct bases on six letters, a contradiction.

Suppose now that the table is reduced and \(|V|>4\). Then \(R'\times C'\) is nonempty and has no row or column of zeros. Ignoring edge directions for now, we may interchange \(a,b\), transpose the matrix or do both, and so assume there is an all-\(b\) row \(r_0\) on \(C'\). In \(G(bx)\), \(a\) is joined to every \(i\in R\) via \(abix\), and \(r_0\) is joined to every \(j\in C'\) via \(bxr_0j\). Hence \(bx\) is universal, and \(R\) is one side of each of the undirected graphs \(G(ab)\) and \(G(bx)\).
\end{proof}

\subsection{Changing one anchor}
For the inductive step we wish to know what happens to universal pairs when another letter is adjoined. Under the hypotheses below, some original pair remains universal.

\begin{lemma}\label{lem:anchorchange}
Suppose the table on \(V\) is reduced, \(|V|\ge6\), and there is at least one universal pair. Then if a further letter \(z\) is adjoined and the table remains reduced, some original universal pair remains universal.
\end{lemma}
\begin{proof}
Suppose \(z\) is in no basis containing an original universal pair.
Let \((ba;xy)\) be as in Lemma~\ref{lem:constant}, with an all-\(b\) row \(r_0\) on \(C'\). Let \(R,C\) denote the two sides, ignoring directions. Then \(ba\) and \(bx\) are both universal. The two sides for \(bx\) are \(R\) and \(C'\cup\{a\}\), with \(r_0\) a full row and \(a\) a full column.

\stage{A monochromatic set of changes}
As the extended table is reduced, \(E=G(bz)\) is nonempty. Its edges all avoid \(a,x\) and lie in \(R\times C'\). For if \(ii'\) were an edge within \(R\), then \(azii'\) would be a basis by the five-position rule on \(a,b,z,i,i'\). The four bases \(abix,abi'x\) and \(bzii',azii'\) would then give two disjoint paths of length two in the complementary graph on \(a,b,x,z,i,i'\), which is impossible. The same applies to \(C'\) with \(y\) in place of \(x\).

If \(ij\in E\), the complementary edges \(ax,zj\) on \(a,b,x,z,i,j\) cannot form an induced \(2K_2\). Since neither \(aj\) nor \(xj\) occurs, either \(az\) or \(xz\) must occur, and so \(M_{ij}\in\{0,b\}\). If adjacent edges of \(E\) had different entries, then by~\eqref{eq:oneanchor} or its dual we would get three bases on their three endpoints together with \(b,z\). So by connectedness off isolated vertices, \(E\) is monochromatic. It therefore shares no edge with one of \(G(ba),G(bx)\). Interchanging \((a,x,y)\) and \((x,a,r_0)\) if necessary, we may assume it shares no edge with \(G(ba)\). So \(E\) consists of \(b\)-entries and avoids \(y\).

Replace \(b\) by \(z\) on \(V\). Then by parity the new \(G(za)\) is the union of the old \(G(ba)\) and \(E\), and \(x,y\) still index full lines. If we rename the symbol \(z\) as \(b\), the positions of the \(a\)-entries are unchanged, since they are detected by \(axij\). So the only entries altered are those in \(E\), all from \(b\) to \(0\).

\stage{A surviving pair}
In any line containing an \(a\)-entry, comparison with that entry detects all zeros by~\eqref{eq:oneanchor} with anchor \(a\), or by the dual rule. Since this test avoids both \(b,z\), that line remains unchanged.

Fix a position \(ij\) whose entry is altered. For any \(a\)-entry \(kl\), the cross entries \(il,kj\) are unchanged and both lie in \(\{0,b\}\). If both were zero they would induce \(2K_2\) in the old zero graph, and if both were \(b\) they would induce \(2K_2\) in the new \(b\)-graph. So exactly one is zero. The choice is the same for all \(a\)-entries in a given row or column, and hence for all such entries by connectedness off isolated vertices. Transposing if necessary, we may assume \(M_{il}=b\) and \(M_{kj}=0\) for every \(a\)-entry \(kl\).

Now \(bi\) was universal on \(V\). Indeed \(abix,byij\) cover
\(a,x,y\), and \(abil\) or \(bxil\) covers each \(l\in C'\).
Every other row \(k\in R'\) differs from \(i\) by a
\(0,b\)-change, in column \(j\) if it meets \(a\), and
somewhere by reduction otherwise. The one-anchor rule covers
\(k\). Finally \(bzij\) covers \(z\), a contradiction.
\end{proof}

\begin{proposition}[Universal pair]\label{prop:universal}
Every nonzero reduced table has at least \(2\) universal pairs.
\end{proposition}
\begin{proof}
On four letters every pair is universal, so by Lemma~\ref{lem:constant} it suffices to exhibit one. Call a letter \emph{mandatory} if it belongs to every basis. Any pair including a mandatory letter is universal, since by reduction any two other letters appear together in some basis. This settles all tables with at most six letters, since with five letters the two bases intersect and with six the complementary cycle omits at least one vertex.

\stage{Twins after deletion}
So take a counterexample with as few letters as possible. No two letters can appear together in exactly one basis, for their completing pair would then be universal. Also, no letter can be mandatory. Hence deleting any letter \(z\) leaves a nonzero table. If this were reduced, then by minimality and Lemma~\ref{lem:anchorchange} there would be a universal pair in the original table. So deleting any letter leaves a pair of twins.

Draw an arrow \(z\to w\) if \(w\) has a twin \(p\) on deleting \(z\). We claim that every pair of twins on deleting \(w\) includes \(z\). For suppose \(u,v\) were such a pair, neither equal to \(z\). Then any basis containing \(u,v\) would have to contain \(w\) and in fact \(z\) too. Indeed, if it omitted \(z\), the twin \(p\) of \(w\) would be absent and so could replace \(w\), leaving a basis containing \(u,v\) but missing \(w\). So \(u,v\) can only be completed by \(wz\), a contradiction.

Since deleting \(w\) leaves a pair of twins, the claim gives the reverse arrow \(w\to z\). Hence all arrows are bidirectional. Moreover, each letter has at least two neighbors, namely the members of any pair of twins on deleting it. By the claim, every such pair contains all neighbors of the deleted letter. So each letter has exactly two neighbors, and the underlying graph is a disjoint union of cycles.

\stage{Odd gaps}
Let \(C\) be any of these cycles. Then for any basis meeting \(C\) in at least two letters, the gaps between successive members of the basis on \(C\) must each span an odd number of edges. A gap of length two is impossible, since deleting the middle letter would leave its two neighbors as twins. Given a longer gap, we can replace its first endpoint by its twin across the first intervening letter, thereby shortening the gap by two. Continuing, we could reduce any even gap to length two.

Thus the number of members of \(C\) in the basis has the same parity as \(|C|\). In a four-cycle, two diametrically opposite vertices force the other two into the basis, so there is a unique completion. If the cycle has even length at least six, number the vertices consecutively and take a basis containing \(0,2\). It must contain \(1\) and hence, by parity, a fourth member of the cycle. Successive replacements of this fourth member by its twin across the intervening letter move it back to position \(3\) in steps of two. Continuing with replacements involving the first six letters gives
\[
 0\,1\,2\,3\longrightarrow0\,1\,2\,5\longrightarrow0\,1\,4\,5
 \longrightarrow0\,3\,4\,5\longrightarrow2\,3\,4\,5 .
\]
The \(5\) complementary edges \(\{4,5\},\{3,4\},\{2,3\},\{1,2\},\{0,1\}\) form a \(5\)-edge path, which is not allowed by the six-position cycle rule.

So all cycles have odd length. Fix one, \(C\). By reduction some basis must meet it in at least two letters, and by parity every such basis meets it in exactly three. The fourth letter of our chosen basis must lie off \(C\), so there is at least one other cycle. Any letter off the cycle must complete the same three letters to a basis. For, if we adjoin any other outside letter to the basis, the five-position rule forces a replacement, and replacing one of the three on the cycle would leave exactly two members of \(C\) in the basis. So take such a triple in each of two cycles. Each triple forms a basis with each member of the other, giving six bases on six letters, a contradiction.
\end{proof}

\begin{proof}[Constructing the word in Theorem~\ref{thm:colors}]
Take an opposite pair \((ab;xy)\), using a universal pair supplied by Proposition~\ref{prop:universal}. By Lemma~\ref{lem:constant} we may peel off constant rows and columns of \(M\) until one side is empty, coloring each deleted letter by the common entry on its line and any remaining letters arbitrarily. Start with \(a,b\), colored \(b,a\) respectively, and adjoin rows and columns in order of deletion, the remaining ones last. Assign \(+\) to rows and \(-\) to columns. Then at each crossing \(ij\), the earlier letter determines \(M_{ij}\).

By parity it suffices to test \(4\)-sets containing \(b\). For \(a,b,u,v\) the test is that the last two letters lie on opposite sides with crossing color \(0\), exactly as in~\eqref{eq:word}. For \(b<u<v<w\), if \(v,w\) have the same sign there is no basis, since any relevant crossing has the color of \(u\). If \(v,w\) have opposite signs, then the two relevant crossings have the colors of \(u,v\). So there is a \(0,b\)-change if and only if \(b,u,v\) have three distinct colors, as required by \eqref{eq:oneanchor} or its dual.

So~\eqref{eq:word} realizes the support whenever all the completion graphs are bipartite. Since the \(1\)-skeleton of \(K_D\) is connected, the charges are unique up to sign. Reversing the cyclic order of the colors if necessary recovers the prescribed signs of the table.
\end{proof}

\subsection{Collapsing the uncharged complex}
Let \(e_1,e_2,e_3\) be the vertices of an equilateral triangle with centroid \(0\) in \(\R^2\), and set \(v_i=(e_{\mathrm{col}(i)},\eta_i)\in\R^3\). In any nontrivial relation \(\sum_{i\in S}\lambda_i v_i=0\) with nonnegative coefficients, the first two coordinates force the sums of the coefficients over the three colors to be equal, and the third gives \(\sum_{i\in S}\eta_i\lambda_i=0\). Dividing the coefficients by this common positive sum gives a point of~\eqref{eq:section} supported on \(S\). Conversely, any such point gives rise to a relation of this kind. So \(S\) is charged if and only if \(0\in\operatorname{conv}\{v_i:i\in S\}\). By the separation theorem, \(S\) is uncharged if and only if there exists \(u\in S^2\) with \(u\cdot v_i>0\) for all \(i\in S\). So \(N_D\) is isomorphic to the nerve~\cite{Borsuk48} of the open hemispheres \(\{u\in S^2:u\cdot v_i>0\}\). In particular, each basis strictly surrounds \(0\) in the sense that its four vectors admit a positive dependence but no proper subset admits a nontrivial nonnegative dependence. Their convex hull is therefore a tetrahedron with \(0\) in its interior.

\begin{proof}[Proof of Proposition~\ref{prop:sphere}]
Fix a basis \(F\subset D\), and delete elements \(j\notin F\) one at a time. At each stage, the link of \(j\) in the current subcomplex is the nerve of the collection of open sets \(W_i=\{u\in H_j: u\cdot v_i>0\}\) (for \(i\) in the current index set with \(i\ne j\)) in the affine plane \(H_j=\{u\in\R^3: u\cdot v_j=1\}\). Since the magnitudes \(|\eta_i|=3^i\) are all distinct and no two \(e_r\) are antipodal, no two \(v_i\) are proportional. Hence each \(W_i\) is a nonempty open half-plane, and in particular open and convex. Since \(F\) remains and surrounds \(0\) strictly, every point \(u\in H_j\) has \(u\cdot v_i>0\) for some \(i\in F\). Thus \(\bigcup_{i\ne j}W_i\) covers all of \(H_j\), which is nonempty and convex. So the link of \(j\) is collapsible, by \cite[Lemma~5.9]{CFS}.

Given a sequence of elementary collapses of the link of \(j\) down to a single vertex \(v\), adjoining \(j\) gives a corresponding sequence of elementary collapses, since cofaces containing \(j\) correspond one-to-one to cofaces in the link; one can then collapse the free pair \(\{j\},\{j,v\}\). Doing this for all \(j\notin F\) shows that \(N_D\) collapses onto \(\partial\Delta^F\). Since \(\omega\) is \(0\) on all uncharged \(3\)-simplices and \(\pm1\) on \(F\), it represents a generator of \(H^3(\Delta^D,N_D;\Z)\). Any label map \(f:D\to D'\) pulling \(\omega'\) back to \(\omega\) preserves charged and uncharged faces, and hence induces a map of pairs \((\Delta^D,N_D)\to(\Delta^{D'},N_{D'})\) preserving the orientation of \(H^2(N_D;\Z)\), by naturality of the connecting isomorphism.
\end{proof}
\subsection{Wheels and their roots}\label{sec:roots}
Let \(D\) be a non-zero table. To each letter that can occur last in a signed tricolor word for \(D\) we associate three ordered lists of the other letters, one for each color. These lists will allow us to determine which roots may be interchanged and to describe the space of partial colorings (Section~\ref{sub:partial}).

The number of distinct rows of a table \(D\) is its \emph{arity}. Until Section~\ref{sub:partial} it will be convenient to assume all tables reduced unless stated to the contrary, and to speak of their positions simply as \emph{letters}. A \emph{wheel} \(W_l\), \(l\ge3\) odd, has one letter, the pole, and \(l\) others arranged cyclically about a \emph{rim}. Its bases consist of the pole together with any 3 others at successive odd distances apart round the rim, distances being measured in numbers of steps. Any 2 of the latter occur together in some basis, since one distance between them is even and can therefore be split into 2 odd distances. So all wheels are reduced. For a regular pyramid successive letters round the rim correspond to furthest-apart vertices (Theorem~\ref{thm:circle}).

According to its reduction any nonzero table is either (i) the tetrahedron \(W_3\), (ii) a wheel \(W_l\), \(l\ge5\), or (iii) a \emph{nonwheel}. We say one table contains another if the latter can be obtained from the former by restricting to some subset of the letters.

A letter is called a \emph{root} of \(D\) if it appears last in some signed tricolor word representing \(D\). Given such a word with last letter \(o\) (whose color does not enter into~\eqref{eq:word}), let \(A,B,C\) denote the three color classes of the remaining letters and put
\[
  f:A\times B\times C\longrightarrow\{0,1\},\qquad
  f(a,b,c)=[\,oabc\text{ is a basis}\,].
\]
From~\eqref{eq:word} it follows that \(f(a,b,c)=1\) if and only if the last of \(a,b,c\) in word order has sign \(-\eps_o\). So in particular, writing signs as \(\pm1\),
\[
  \omega(a,b,c,o)=\eps_o\chi(a,b,c)f(a,b,c).
\]
If each class is listed in order of increasing \(-\eps_o\eta_i\), where \(\eta_i=\eps_i3^i\) as in Section~\ref{sub:hyperplane}, then \(f\) is nondecreasing in all 3 variables. In fact in any nonempty subbox there will be a rightmost letter in word order, and all entries involving this letter will be equal. This rules out, for example, majority on the binary cube.

We refer to \((A,B,C;f)\) as the \emph{chart} at \(o\). Write \(f_x\) for the 2-variable function obtained by setting one coordinate equal to \(x\). Such a level is \emph{full} if identically 1. What about sets of 4 letters avoiding \(o\)? By the five-position rule such a set is a basis if and only if all 3 colors occur and the 2 choices from the repeated color give different values of \(f\). Thus all bases can be read off from the chart, and the whole table recovered from the signed values at \(o\).

Without reducing we can already tell whether there are twins. A zero level corresponds to a twin of \(o\), and equal parallel levels to twins of one color. Conversely any letter with nonzero level occurs with \(o\) in some basis, and unequal parallel levels give a change along some coordinate line, so again the corresponding letters occur together in a basis. Finally take 2 letters of different colors with nonzero levels, say \(a\in A\) and \(b\in B\). Pick a triple with \(f(a,b_0,c_0)=1\). Then if \(f(a,b,c_0)=1\), \(oabc_0\) is a basis. If not, \(ab_0bc_0\) is. Thus the table is reduced if and only if no level vanishes identically and no two parallel levels agree.

Assume now that the table is reduced. Let \(S(x)\) be the collection of unordered pairs \(\{y,z\}\) such that \(oxyz\) is a basis. For 2 letters of one color one of the nonempty supports is properly contained in the other, whereas for 2 letters of different colors the pairs involved come from different pairs of classes. Thus \(x,y\ne o\) are of the same color if and only if \(S(x)\cap S(y)\ne\varnothing\). By listing the sets \(S(x)\) in order of containment we therefore obtain the 3 ordered classes up to permutation.

Fix \(P\in A\). Delete all zero rows and columns from \(f_P\), and all but one copy of each repeated row and column. Reading off the row supports in increasing order we find first only one column and then one extra column at each step. For the inclusions are strict and 2 columns first appearing together would be identical. So we can label the remaining \(h\ge1\) rows \(B_1<\cdots<B_h\) and \(h\) columns \(C_h<\cdots<C_1\) in such a way that
\begin{equation}\label{eq:stair}
  f_P(B_i,C_j)=[j\le i],\qquad 1\le i,j\le h.
\end{equation}
Restricting to the letters \(P,o,B_1,\ldots,B_h,C_1,\ldots,C_h\), we get \(W_{2h+1}\) with pole \(P\) and rim cyclically ordered as
\begin{equation}\label{eq:rimorder}
  o,C_1,B_1,\ldots,C_h,B_h.
\end{equation}
Label the rim vertices of \eqref{eq:rimorder} as \(v_0,\ldots,v_{2h}\), with subscripts in \(\Z/(2h+1)\Z\), so that \(v_0=o\), \(v_{2j-1}=C_j\) (\(1\le j\le h\)), and \(v_{2i}=B_i\) (\(1\le i\le h\)). Then \(P\) and three other vertices \(v_0,v_p,v_q\) (\(1\le p<q\le 2h\)) form a basis if and only if \(p\), \(q-p\), and \(2h+1-q\) are all odd, that is, if and only if \(p=2j-1\), \(q=2i\), and \(j\le i\). This agrees with \eqref{eq:stair}.

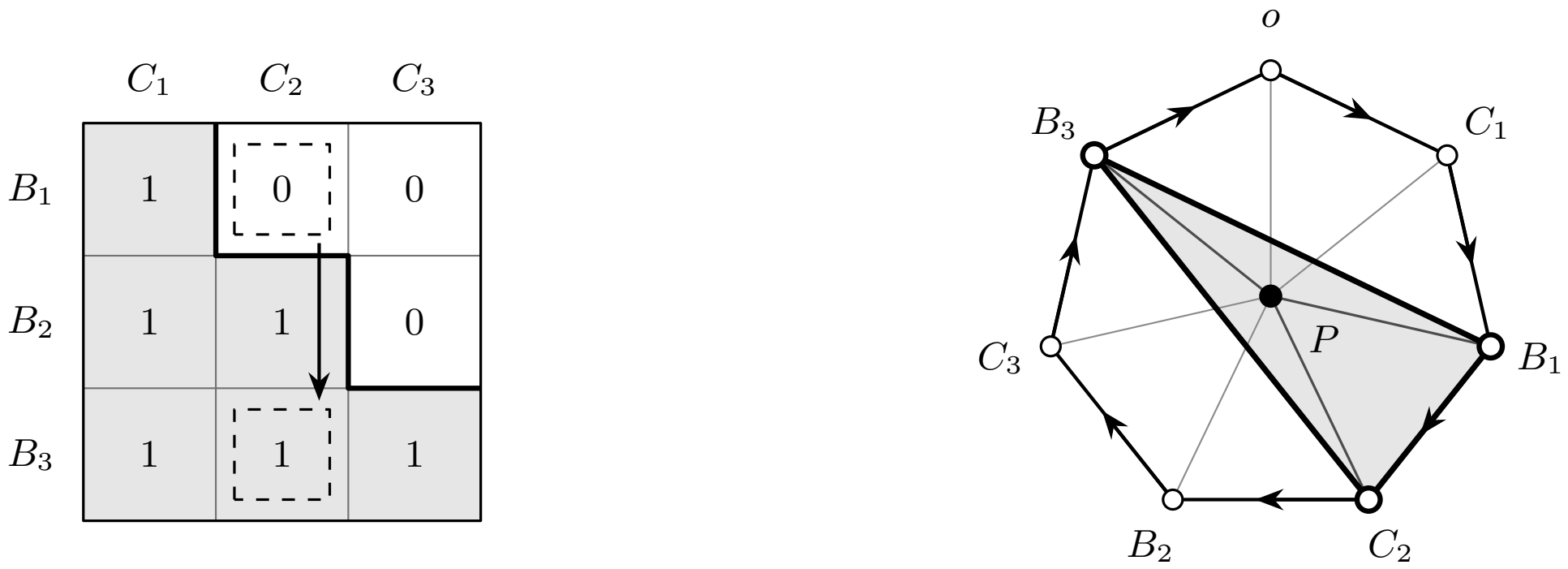
\begin{figure}[htbp]
\centering
\begin{minipage}[c]{0.47\textwidth}
\centering
\begin{tikzpicture}[>=Stealth,font=\small,line join=round]
  \def\s{1.08}
  \foreach \j in {1,2,3}{
    \fill[black!10] (0,{(3-\j)*\s}) rectangle ({\j*\s},{(4-\j)*\s});
    \node[left=3pt] at (0,{(3.5-\j)*\s}) {\(B_{\j}\)};
    \node[above=3pt] at ({(\j-0.5)*\s},3*\s) {\(C_{\j}\)};
    \foreach \k in {1,2,3}{
      \pgfmathtruncatemacro{\entry}{\k<=\j}
      \node at ({(\k-0.5)*\s},{(3.5-\j)*\s}) {\(\entry\)};
    }
  }
  \draw[black!55] (0,0) grid[step=\s] (3*\s,3*\s);
  \draw[semithick] (0,0) rectangle (3*\s,3*\s);
  \draw[very thick] (\s,3*\s)--(\s,2*\s)--(2*\s,2*\s)--(2*\s,\s)--(3*\s,\s);
  \foreach \j in {0,2}{
    \draw[semithick,dashed] (1.14*\s,{(\j+0.16)*\s}) rectangle (1.86*\s,{(\j+0.84)*\s});
  }
  \draw[thick,->,shorten >=2pt,shorten <=2pt] (1.78*\s,2.16*\s)--(1.78*\s,0.84*\s);
\end{tikzpicture}
\end{minipage}\hfill
\begin{minipage}[c]{0.49\textwidth}
\centering
\begin{tikzpicture}[>=Stealth,font=\small,line join=round]
  \def\rim{1.84}
  \coordinate (P) at (0,0);
  \foreach \k/\name in {0/o,1/C_1,2/B_1,3/C_2,4/B_2,5/C_3,6/B_3}{
    \coordinate (v\k) at ({90-360*\k/7}:\rim);
    \node at ({90-360*\k/7}:{\rim+0.42}) {\(\name\)};
  }
  \fill[black!10] (v2)--(v3)--(v6)--cycle;
  \foreach \k in {0,1,4,5}{\draw[thin,black!45] (P)--(v\k);}
  \foreach \k in {2,3,6}{\draw[semithick,black!70] (P)--(v\k);}
  \draw[thick] (v0)--(v1)--(v2)--(v3)--(v4)--(v5)--(v6)--cycle;
  \foreach \k/\kn in {0/1,1/2,2/3,3/4,4/5,5/6,6/0}{
    \draw[thick,->] (v\k)--($(v\k)!0.58!(v\kn)$);
  }
  \draw[line width=1.35pt] (v2)--(v3)--(v6)--cycle;
  \foreach \k in {0,1,4,5}{
    \node[circle,draw,fill=white,semithick,inner sep=1.6pt] at (v\k) {};
  }
  \foreach \k in {2,3,6}{
    \node[circle,draw,fill=white,very thick,inner sep=1.9pt] at (v\k) {};
  }
  \node[circle,fill=black,inner sep=1.9pt] at (P) {};
  \node at (-39:0.56) {\(P\)};
\end{tikzpicture}
\end{minipage}
\par\smallskip
\makebox[0.47\textwidth]{\footnotesize (a) The staircase \(f_P(B_i,C_j)=[j\le i]\)}\hfill
\makebox[0.49\textwidth]{\footnotesize (b) Rim order of \(W_7\)}
\caption{The change from \(B_1\) to \(B_3\) in column \(C_2\) gives the basis \(\{P,B_1,C_2,B_3\}\), with cyclic gaps \(1,3,3\). Arrows on the rim of \(W_7\) mark the cyclic order \eqref{eq:rimorder}, which follows longest-chord jumps on regular pyramids (Theorem~\ref{thm:circle}).}
\label{fig:staircase-wheel}
\end{figure}

For 3 rim letters avoiding \(v_0\), the condition that successive gaps be odd is simply that the indices in increasing order alternate in parity. So 2 \(C\)'s and 1 \(B\) form a basis with \(P\) if and only if \(2j_1-1<2i<2j_2-1\), that is, \(j_1\le i<j_2\). This is just the condition that row \(B_i\) changes value between the two columns. The argument is similar if there are 2 \(B\)'s and 1 \(C\) (Figure~\ref{fig:staircase-wheel}). \(P\) must occur in every basis, as it is the only letter of its color. Conversely, if we take the word \(P,C_1,B_1,\ldots,C_h,B_h,o\), assigning different colors to \(P\), the \(C\)'s and the \(B\)'s, and making only the \(B\)'s positive, we recover the staircase~\eqref{eq:stair} and hence the wheel.

A letter is mandatory if it occurs in every basis. A reduced nonzero table has a mandatory letter if and only if it is a wheel. For if \(P\ne o\) is mandatory, any other letter of the same color would occur in some basis containing \(o\) but missing \(P\). So \(P\) forms a singleton class, and by reduction \(f_P\) is a staircase. Conversely, the unique member of any singleton class is mandatory by the chart test. If \(o\) itself is mandatory, there are no changes along any coordinate line, so \(f\equiv1\) and on reduction we get \(W_3\). Hence every class in any chart for a nonwheel contains at least two members. As the pole occurs in every basis of any charged restriction of a wheel, such a restriction is again a wheel on reduction.

Let \(W_l\), \(l\ge 5\) odd, be a wheel and \(P\) its pole. Any 5 successive letters round the rim, together with \(P\), form \(W_5\), since shortening the rim by an even number of letters preserves the parity of the number of steps required to return. In particular each of the ten pairs occurs with \(P\) in some basis. If \(P\) were a root of a table containing this wheel, the other 3 letters of each such basis would have to be of 3 different colors. Hence 5 colors would be required for the 5 letters. It follows that no pole of a wheel of odd length at least \(5\) can be a root of any table containing it.

Any nonwheel contains \(W_5\). Otherwise the set of ones in each level would form a rectangle, for two distinct nonempty nested row supports would give a two-step staircase. By reduction and monotonicity a maximal level contains no row or column of zeros and so is full. Applying this in each of the three directions, we see that every level contains a full row and a full column, and hence is full. Reduction then gives \(W_3\).

\subsection{The root exchange graph}
We define the \emph{root exchange graph} \(\Gamma_D\) whose vertices are the roots of \(D\). In the chart at \(o\), \(o\) is joined to \(o'\) if and only if \(f_{o'}\) is full. We shall show this is symmetric, and these are just the pairs which can appear as the last 2 letters of a word representing the table.

Suppose \(o'\in A\) has full level. Then if we move this letter to second last place with sign \(-\eps_o\), we do not alter \(f\) or any signed value at \(o\), so we have the same table. Giving color \(A\) to \(o\) we can then interchange the last 2 signed letters. Clearly 4-sets missing either letter are unaffected. For \(i<j<o'<o\) the difference in~\eqref{eq:word} changes sign, and \(\chi(i,j,o)=\chi(i,j,o')\), so the change of sign compensates for the transposition. Hence \(o'\) is also a root, with chart
\begin{equation}\label{eq:changechart}
  A'=(A\setminus\{o'\})\cup\{o\},\qquad
  f'_o=1,\qquad f'_a=1-f_a\quad(a\in A\setminus\{o'\}),
\end{equation}
with \(B,C\) unchanged as sets. Now the level corresponding to \(o\) is full. On retained triples the sign of the last letter remains unchanged, while that of the root is reversed. The intrinsic orders of the retained letters are also reversed, and \(o=\max A'\). This proves symmetry. Since at most one level in each class can be full after reduction, each vertex has degree at most 3.

Conversely, if \(x,y,z\) are the last 3 letters of a word then \(\eps_y=-\eps_z\). Otherwise no basis would contain \(y,z\). So \(y\) is joined to \(z\). Interchanging and relabeling the last 2 letters if necessary we may suppose \(\eps_x=\eps_y=-\eps_z\). Then \(f_x\) is identically 1, since any tricolor triple containing \(x\) and preceding \(z\) ends in \(x\) or \(y\). Some vertex therefore has degree at least 2.

\begin{figure}[tbp]
\centering
\begin{minipage}[c]{0.30\textwidth}
\centering
\(\begin{array}{c|ccc}
    & b_1 & b_2 & b_3\\ \hline
a_1 & 0 & 0 & 1\\
a_2 & 0 & \ast & 1\\
a_3 & 0 & 1 & 1\\
a_4 & 1 & 1 & 1
\end{array}\)
\end{minipage}\hfill
\begin{minipage}[c]{0.67\textwidth}
\centering
\(L=(a_4,b_1,a_3)\qquad R=(b_3,a_1)\)
\par\medskip
\begin{tikzpicture}[x=1.43cm,font=\small]
  \draw[semithick] (0,0)--(5,0);
  \foreach \x/\name in {0/a_3,1/b_1,2/a_4,4/b_3,5/a_1}{
    \node[circle,draw,thick,fill=white,inner sep=1.55pt] at (\x,0) {};
    \node[above=3pt] at (\x,0) {\(\name\)};
  }
  \fill (3,0) circle (1.9pt);
  \node[above=3pt] at (3,0) {\(o\)};
  \draw (0,-0.16)--(0,-0.25)--(2,-0.25)--(2,-0.16);
  \draw (4,-0.16)--(4,-0.25)--(5,-0.25)--(5,-0.16);
  \node[below] at (1,-0.25) {\(\operatorname{rev}(L)\)};
  \node[below] at (4.5,-0.25) {\(R\)};
\end{tikzpicture}
\end{minipage}
\caption{Reading the path from~\eqref{eq:rectangles}. The star records
the values \(0,1\) at \(c_1,c_2\), respectively. The grid comes from
the word \(a_2^- b_2^- c_1^- c_2^+ a_1^- a_3^+ b_1^- b_3^+ a_4^+ o^-\),
with the three letter families as colors and any color for \(o\).}
\label{fig:nonwheel-grid}
\end{figure}
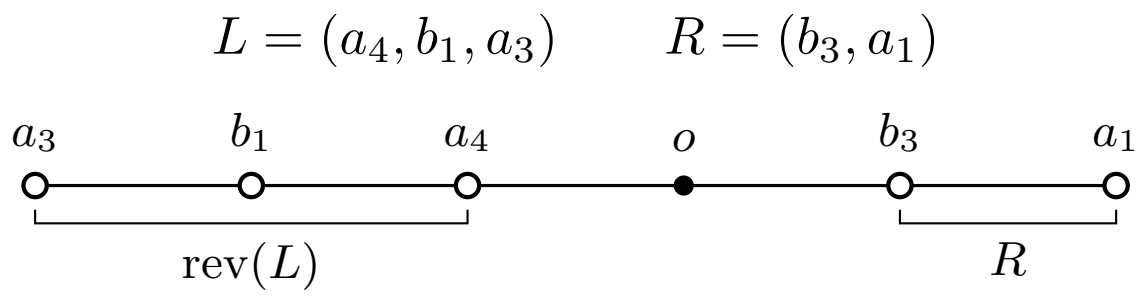

\begin{theorem}[Classification of root exchange graphs]\label{thm:roots}
A letter of a reduced nonzero table \(D\) is a root if and only if it is not the pole of any \(W_5\) contained in \(D\). The graph \(\Gamma_D\) and the group \(G_D\) of automorphisms preserving the signed cocycle are as follows (Figure~\ref{fig:roots-gluing}(a)).
\begin{itemize}
\item For \(W_3\) we get \(K_4\) and \(A_4\).
\item For \(W_l\) with \(l\ge5\) we get the rim cycle \(C_l\) and its rotation group \(C_l\).
\item For a nonwheel we get a path \(P_k\) with \(k\ge3\) or the claw \(K_{1,3}\). The group is trivial for a path and a subgroup of \(C_3\) for a claw.
\end{itemize}
\end{theorem}
\begin{proof}
The four letters of \(W_3\) are pairwise adjacent as roots, so \(\Gamma_{W_3}=K_4\). A permutation of the four letters preserves \(\omega\) exactly when it is even, so \(G_{W_3}=A_4\).

Let \(l\ge 5\) be odd and let \(P\) be the pole of \(W_l\). As shown above, \(P\) cannot be a root. Any rotation \(R\) of the rim preserves the support of \(\omega\) and so, by uniqueness of signs up to multiplication by \(\pm 1\) (Section~\ref{sub:hyperplane}), sends \(\omega\) to \(\pm\omega\). As the order of \(R\) divides the odd number \(l\), the rotation fixes \(\omega\). There is at least one root, so by transitivity on the rim all \(l\) rim letters are roots. For any such letter \(o\), \eqref{eq:stair} shows that \(B_h\) and \(C_1\) are the only levels identically \(1\), corresponding to the two letters adjacent to \(o\) in~\eqref{eq:rimorder}. Hence \(\Gamma_{W_l}=C_l\).

As the pole of any wheel with at least five rim letters is also the pole of some \(W_5\), this gives the root criterion for wheels. We determine the signed groups below.

\stage{Excluding poles}
Let \(D\) be any nonwheel, and let \(o\) be a root with full levels in \(A,B\) as above. If the ones in any level do not form a rectangle, then that level contains a two-step staircase. Select two rows with different nonempty supports and then, since the supports are nested, one column in the smaller support and one in the difference. By~\eqref{eq:rimorder} the letter indexing the level is the pole of a \(W_5\). Since every nonfull level in \(C\) contains a full row and a full column, this test rules out the corresponding letter as a root.

If there is also a full level in \(C\), then by the same test only \(o\) and its three neighbors can be roots. After exchanging \(o\) with the full letter in \(A\), the former full levels in \(B,C\) vanish on the retained rows by~\eqref{eq:changechart}. At least one such row remains. This row, together with the former full letter in \(C\), gives a zero in each level of \(B\), and similarly with these two classes interchanged. Hence only \(o\) is full, and we have the claw.

\stage{Two ordered lists}
We may therefore assume that no level in \(C\) is full. In the \(A\times B\) array place the common bit of each constant \(C\)-line and a star otherwise. At least one star must appear, as the levels in \(C\) are distinct. The staircase test rules out as a root the letter indexing any row or column containing a star, since such a row or column contains both a full \(C\)-line and a nonconstant one.

We may arrange that the remaining rows and columns immediately precede the root. Let \(d\) be the last letter of \(C\) in the word. All rows and columns after \(d\) are already star-free. Move the other star-free letters immediately after \(d\), giving them its sign. This does not alter \(f\). For if any affected triple contains a letter originally after \(d\), that letter still determines the bit. Otherwise the original \(C\)-line was constant, with value read at \(d\), and so the moved letter gives the same value.

Read the letters between \(d\) and \(o\) backwards. Call a letter positive if its sign is opposite to that of \(o\), and negative otherwise. Keeping this order, split the resulting sequence into
\begin{equation}\label{eq:rectangles}
  L\quad(A_+\text{ and }B_-),\qquad R\quad(B_+\text{ and }A_-).
\end{equation}
We are free to interlace these two lists arbitrarily, preserving their internal orders. As any two letters from different lists have either the same color or the same sign, commuting them does not alter \(f\). Hence either head can stand next to \(o\), and so must be positive, as a negative head would give a level of zeros. The signs alternate along each list, for two successive members with like sign could be made adjacent and would then be twins. The full letters are just the heads. A later positive loses to the immediately preceding negative, and any negative gives zero against any opposite row or column containing a star. Hence both lists are initially nonempty.

\stage{Following the exchanges}
Let \(L=(x,L_0)\). Place \(x\) next to \(o\) and interchange them. This complements the retained bits, leaving the stars unchanged. All retained letters change sign relative to the new root, so
\[
  L'=(o,R),\qquad R'=L_0 .
\]
Similarly, if \(R=(y,R_0)\) we have \(L'=R_0\), \(R'=(o,L)\). The letters of \(C\) all remain poles and so cannot become full. These rules apply even when one list becomes empty. At each step the previous root becomes one head, and the next letter on the other side, if any, is exposed. Proceeding in both directions we therefore get precisely the path
\[
  \operatorname{rev}(L),\ o,\ R
\]
from~\eqref{eq:rectangles} (see Figure~\ref{fig:nonwheel-grid}). Hence we obtain all possible roots and all edges.

\stage{Signed automorphisms}
As the orders within the three classes are intrinsic, the stabilizer of any root acts faithfully on these classes. By~\eqref{eq:word} any basis through the root orients them, and so the stabilizer embeds in \(C_3\). This is enough for a claw, as the center is fixed.

On a path or rim cycle, the exchange across an edge \(ox\) changes the membership of only one class. Of the other two, exactly one, say \(B\), contains a root. Indeed, at least one endpoint has degree two, and the remaining class \(C\) consists of poles (the singleton pole class for a wheel). Orient the edge from \(o\) to \(x\) if
\[
  \omega(o,x,b,c)=+1,\qquad b\in B,\quad c\in C .
\]
Fullness ensures that this charge is constant and nonzero. At a vertex of degree two apply the test to each edge in turn, with the other neighbor in the third slot. Alternation gives opposite signs, so the orientation runs along the entire path or cycle. The action on vertices is faithful, since an element fixing a root preserves the proper nonempty subset of classes containing its neighbors. Hence only the identity acts on a path, and only rotations act on a rim cycle. All rotations occur, as shown above.
\end{proof}

\subsection{Wheel extensions and deletion}\label{sec:extensions}

We use repeatedly the five-position rule and the facts about the chain graphs \(G(ab)\) and twins. Write \([ijkl]\) for 1 or 0 according as \(ijkl\) is or is not a basis. From Section~\ref{sec:roots}, a reduced nonzero table is a wheel if and only if some letter occurs in every basis, and any nonwheel contains \(W_5\).

\begin{lemma}\label{lem:block}
Adjoin a position \(Q\) to \(W_m\), \(m\ge3\), with pole \(P\). Let \(E_Q\) consist of all rim pairs \(ij\) such that \([PQij]=1\), oriented along the odd arc. With a suitable cyclic numbering of the rim we get
\begin{equation}\label{eq:block}
  i\longrightarrow j,\qquad
  0\le i<j<L,\qquad i\ \text{even},\quad j\ \text{odd},
\end{equation}
where \(L\) is even and \(0\le L\le m-1\). If \(L=0\) then \(Q\) copies \(P\), and if \(L=m-1\) then \(Q\) copies the rim letter \(m-1\). The extension is reduced if and only if \(2\le L\le m-3\).
\end{lemma}
\begin{proof}
Write \(m=2h+1\). Since all pairs of old letters occur in bases, any unreduced extension would force \(Q\) to copy \(P\) or a rim letter. These yield respectively the empty block and, if we number the copied letter \(m-1\), the full block by the odd-gap rule. In particular this disposes of \(m=3\), since on five letters the two bases omit one letter each, and the omitted letters are twins.

Suppose now that the extension is reduced. We may assume that the last letter of the word is a rim letter \(o\), since by Theorem~\ref{thm:roots} there are at least three roots. Restricting attention to the wheel, we get the classes \(\{P\},B,C\) with \(F=f_P\) as in~\eqref{eq:stair}. Now \(Q\) must be in the same class as \(P\). Otherwise \(P\) would still be mandatory, and so we would have a reduced wheel of odd arity \(m+2\), which is impossible. So \(E_Q\) consists of those pairs for which \(F\) and \(H=f_Q\) differ, none incident with \(o\).

\stage{A prefix cuts out an interval}
Stop at whichever of \(P,Q\) comes later, and let \(I\) denote the set of rim letters read so far. It meets both \(B,C\), since all changed pairs lie in \(I\) and at least one pair changes. In rim order
\[
   C_1,B_1,\ldots,C_h,B_h
\]
\(F(B_i,C_j)\) is one if and only if \(C_j\) precedes \(B_i\). Any \(B\)-letter after the prefix gives the same value for all retained \(C\)-letters. If this value is one, then that letter comes after all of them in rim order, and hence, by the intrinsic order of heights, after every retained \(B\)-letter. If the value is zero, that letter precedes all of them. The directions are reversed for a later \(C\)-letter. So \(I\) forms an interval.

The levels agree on every pair with at least one letter not in \(I\). If \(Q\) was the later letter, then \(H\) is constant on the interval, and so the changes consist of either all pairs in \(I\) with \(C\) preceding \(B\) or all those with \(B\) preceding \(C\). Trimming off any unused endpoints and numbering from zero gives~\eqref{eq:block}. If \(P\) was the later letter, then \(F\) is constant there, so the alternating interval consists of just two letters, forming the block.

Applying the five-position rule to any three rim letters, we find
\begin{equation}\label{eq:toggle}
  [Qijk]=[Pijk]+[PQij]+[PQik]+[PQjk]\pmod2.
\end{equation}
If the block is empty, then \(P,Q\) are twins. If it is full, then \(u=m-1\) is isolated, and \([PQij]=[Puij]\) for all \(i,j\ne u\), so by~\eqref{eq:toggle} we have \([Quij]=0\). This gives the reduction criterion.

\stage{A common staircase}
For a reduced extension take \(o=m-1,\ L=2k\) and \(C_j=2j-2,\ B_i=2i-1\). Toggling at \(o\) then gives precisely
\[
  F_{ij}=[j\le i],\qquad H_{ij}=[j\le i]\,[i>k].
\]
These are the levels obtained by inserting \(Q\), negative and of the same color as \(P\), immediately after \(B_k\) in the wheel word \(P,C_1,B_1,\ldots,C_h,B_h,o\) with only the \(B\)'s positive. The word and the extension agree in support on all \(4\)-sets through \(o\), so parity at \(o\) and a choice of cyclic order of the colors recover the whole table.
\end{proof}

Call the positions in the block \emph{active} and the rest \emph{ordinary}. In a reduced extension we may retain an initial segment of even positive length among the active positions and one of odd length at least three among the ordinary positions. As the omitted segments have even length, all gap parities of retained triples are preserved, and the retained edges still satisfy~\eqref{eq:block}. In particular we may take \(m=5,L=2\), and if \(L\ge4\) we may take \(m=7,L=4\).

\stage{A largest wheel}

\begin{lemma}\label{lem:extension}
Any reduced nonwheel contains a reduced one-letter extension of a wheel \(W_m\), where \(m\) is the largest rim size occurring in the table.
\end{lemma}
\begin{proof}
Write \(m=2h+1\), with \(h\ge2\) by Section~\ref{sec:roots}. Suppose every letter adjoined to any largest wheel copies some letter of that wheel. Fix a root \(o\). We may take a largest wheel containing \(o\), replacing the letter it copies if necessary. The pole, say in \(A\), has an \(h\)-step level at \(o\), and no level can have more steps by~\eqref{eq:rimorder}. Select \(P\) as high as possible in the intrinsic order of \(A\) subject to its level having \(h\) steps. Take any other letter \(Q\in A\) (there is one, since the table is a nonwheel) and set \(F=f_P\), \(H=f_Q\).

Select one representative of each distinct nonzero row and column of \(F\). Each selection gives a largest wheel containing \(o,P\). On the selected rows and columns \(H\) is zero or agrees with \(F\). For if \(Q\) has a nonzero level there, then by the twin test it can copy only \(P\). Changing one representative leaves at least \(h-1\) of the ones on the diagonal of the staircase unchanged, and so the alternative is the same for every selection. If we include the maximum row and column, then \(H=1\) at their intersection by reduction and monotonicity. So \(H\) agrees with \(F\) on every selection. In particular \(H\) has \(h\) steps and is one wherever \(F\) is one, so by reduction \(Q>P\), a contradiction.
\end{proof}

\begin{corollary}[Deleting an ordinary letter]\label{cor:delete}
If \(W_{m+2}\), \(m\ge5\), is contained in a table whose reduction
is not a wheel, then the table has a reduced nonwheel restriction
to \(m+3\) positions containing \(W_m\).
\end{corollary}
\begin{proof}
Pass to the reduction, since the given \(W_{m+2}\) occupies distinct
rows. Take the extension of a largest wheel provided by
Lemma~\ref{lem:extension} and write \(m+2=2h+1\). In the common
staircase of Lemma~\ref{lem:block}, retain \(h\) matching pairs
\(C_i,B_i\), at least one active and one ordinary, together with
\(o,P,Q\). This is possible since the largest rim has at least
\(2h+1\) positions. Renumbering gives
\[
  F_{ij}=[j\le i],\qquad H_{ij}=[j\le i]\,[i>k],
  \qquad 1\le i,j\le h,\quad 1\le k<h .
\]
The retained wheel has rim size \(m+2\), and by Lemma~\ref{lem:block}
its extension is still reduced.

Deleting \(C_{k+1}\) leaves its column in \(F\) as column \(1\)
of \(H\), since \(F_{i,k+1}=H_{i1}=[i>k]\). Thus the two levels
together still distinguish all rows. The remaining columns are
distinguished by \(F\) alone, and every level in every direction
is nonzero. Since \(F\ne H\), the twin test shows that the
restriction to \(m+3\) letters is reduced.

Deleting \(Q,B_k\) as well leaves \(W_m\), since \(B_k,C_{k+1}\)
are consecutive. Only its pole \(P\) could be mandatory in the
larger restriction, but \(H_{k+1,1}=1\) gives a basis missing \(P\).
\end{proof}

\subsection{A contravariant space of colorings}\label{sub:partial}

A restricted table may fail to contain the distinguished root of a given chart, so we extend our notion of chart to allow partial colorings without fixing a root.

Now allow repeated rows to appear any number of times in \(D\), and let \(\pi:D\to\ol D\) denote the natural reduction. For each root row \(o\) in \(\Gamma_{\ol D}\), name the three intrinsic color classes of \(\ol D\setminus\{o\}\) by \(\{1,2,3\}\) in one of six ways, and assign each non-root position the name of its color class. Assign each copy of \(o\) independently any value in \(\{1,2,3,*\}\).

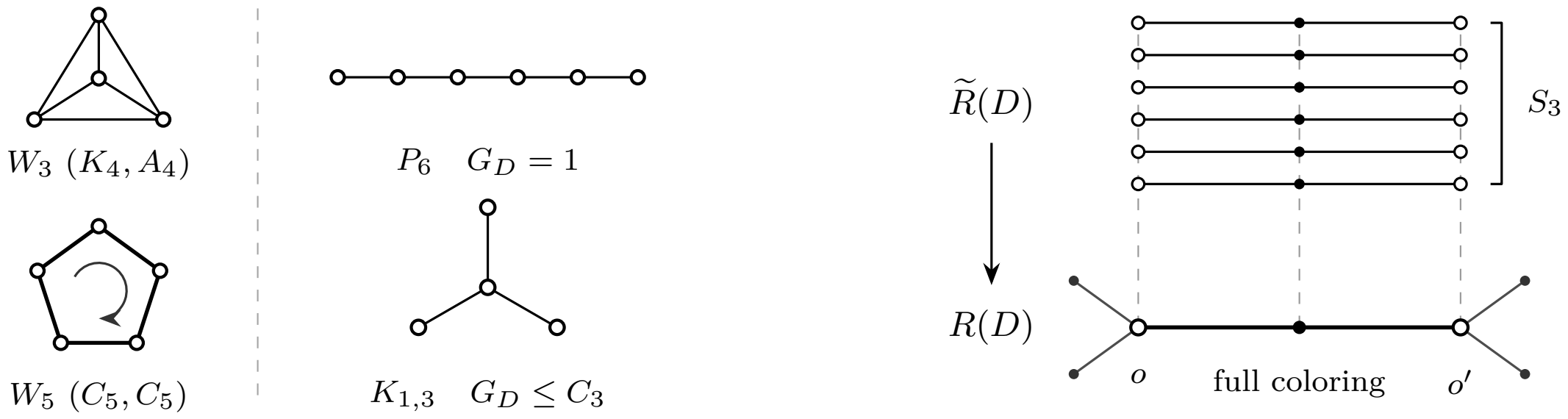
\begin{figure}[htbp]
\centering
\begin{minipage}[c]{0.49\textwidth}
\centering
\begin{tikzpicture}[font=\small,>=Stealth,line join=round]
  \begin{scope}[shift={(-2.38,0.88)}]
    \coordinate (a1) at (0,0.62);
    \coordinate (a2) at (-0.58,-0.32);
    \coordinate (a3) at (0.58,-0.32);
    \coordinate (a4) at (0,0.05);
    \draw[semithick] (a1)--(a2)--(a3)--cycle;
    \draw[semithick] (a4)--(a1) (a4)--(a2) (a4)--(a3);
    \foreach \p in {a1,a2,a3,a4}{
      \node[circle,draw=black,fill=white,thick,inner sep=1.2pt] at (\p) {};
    }
    \node[below=3pt,font=\footnotesize] at (0,-0.35) {\(W_3\ (K_4,A_4)\)};
  \end{scope}

  \begin{scope}[shift={(-2.38,-0.98)}]
    \foreach \i in {0,...,4}{
      \coordinate (c\i) at ({90-72*\i}:0.58);
    }
    \draw[line width=1.0pt] (c0)--(c1)--(c2)--(c3)--(c4)--cycle;
    \draw[black!80,semithick,->] (150:0.25) arc[start angle=150,end angle=-90,radius=0.25];
    \foreach \i in {0,...,4}{
      \node[circle,draw=black,fill=white,thick,inner sep=1.2pt] at (c\i) {};
    }
    \node[below=3pt,font=\footnotesize] at (0,-0.58) {\(W_5\ (C_5,C_5)\)};
  \end{scope}
  \draw[black!35,thin,dashed] (-0.95,-1.92) -- (-0.95,1.62);

  \begin{scope}[xshift=1.12cm]
    \draw[semithick] (-1.35,0.94)--(1.35,0.94);
    \foreach \x in {-1.35,-0.81,-0.27,0.27,0.81,1.35}{
      \node[circle,draw,fill=white,thick,inner sep=1.2pt] at (\x,0.94) {};
    }
    \node[below=3pt,font=\footnotesize] at (0,0.53) {\(P_6\quad G_D=1\)};
    \coordinate (centerroot) at (0,-0.95);
    \foreach \angle in {90,210,330}{
      \draw[semithick] (centerroot)--++(\angle:0.72)
        node[circle,draw,fill=white,thick,inner sep=1.3pt] {};
    }
    \node[circle,draw,fill=white,thick,inner sep=1.3pt] at (centerroot) {};
    \node[below=3pt,font=\footnotesize] at (0,-1.56) {\(K_{1,3}\quad G_D\le C_3\)};
  \end{scope}
\end{tikzpicture}
\end{minipage}\hfill
\begin{minipage}[c]{0.47\textwidth}
\centering
\begin{tikzpicture}[font=\small,>=Stealth,line join=round]
  \foreach \x in {-1.45,0,1.45}{
    \draw[black!40,thin,dashed] (\x,-1.22) -- (\x,1.56);
  }

  \begin{scope}[yshift=-1.22cm]
    \foreach \e in {-1,1}{
      \draw[black!70,semithick] ({2.03*\e},0.42)--({1.45*\e},0)--({2.03*\e},-0.42);
      \foreach \y in {-0.42,0.42}{\fill[black!80] ({2.03*\e},\y) circle (1.3pt);}
    }
    \draw[line width=1.05pt] (-1.45,0) -- (1.45,0);
    \foreach \x in {-1.45,1.45}{
      \node[circle,draw,fill=white,thick,inner sep=1.35pt] at (\x,0) {};
    }
    \fill (0,0) circle (1.7pt);
    \node[below=5pt,font=\footnotesize] at (-1.45,-0.08) {\(o\)};
    \node[below=5pt,font=\footnotesize] at (1.45,-0.08) {\(o'\)};
    \node[below=5pt,font=\footnotesize] at (0,-0.08) {full coloring};
    \node[font=\small] at (-2.77,0) {\(R(D)\)};
  \end{scope}
  \foreach \k in {0,...,5}{
    \pgfmathsetmacro{\yy}{0.29*\k+0.07}
    \draw[semithick] (-1.45,\yy) -- (1.45,\yy);
    \foreach \x in {-1.45,1.45}{
      \node[circle,draw,fill=white,semithick,inner sep=1.10pt] at (\x,\yy) {};
    }
    \fill (0,\yy) circle (1.35pt);
  }
  \node[font=\small] at (-2.77,0.82) {\(\wt R(D)\)};
  \draw[->,semithick] (-2.77,0.44) -- (-2.77,-0.84);
  \draw[semithick] (1.72,0.07) -- (1.82,0.07) -- (1.82,1.52) -- (1.72,1.52);
  \node[right=3pt,font=\footnotesize] at (1.82,0.80) {\(S_3\)};
\end{tikzpicture}
\end{minipage}
\par\smallskip
\makebox[0.49\textwidth]{\footnotesize (a) Root exchange graphs and signed groups}\hfill
\makebox[0.47\textwidth]{\footnotesize (b) Local sixfold cover in Lemma~\ref{lem:partial}}
\caption{The four cases of Theorem~\ref{thm:roots}, with \(W_5\)
representing higher wheels and the path from
Figure~\ref{fig:nonwheel-grid} representing nonwheel paths.
At right, the sixfold coloring cover \(\wt R(D)\to R(D)\)
over a single edge \(oo'\).}
\label{fig:roots-gluing}
\end{figure}

Let \(\mathcal P_{\wt R}(D)\) denote the set of all such partial functions, for all roots and namings. Partially order them by replacing values in \(\{1,2,3\}\) by \(*\): \(\phi\le\psi\) if and only if \(\psi(i)\) is \(\phi(i)\) or \(*\) for all \(i\). Write \(\wt R(D)\) for the associated order complex, and \(R(D)\) for its quotient by the action of \(S_3\) permuting \(\{1,2,3\}\) (Figure~\ref{fig:roots-gluing}(b)). Allowing \(*\)'s at copies of \(o\) provides canonical maxima contracting each chart; in Section~\ref{sec:circle} we construct a right adjoint functorially removing these \(*\)'s (Lemma~\ref{lem:contractions}).

\begin{lemma}[Restriction of colorings]\label{lem:partial}
Given a map of label sets \(\alpha:D\to D'\) with nonzero pullback \(\alpha^*\omega'=\omega\), precomposition with \(\alpha\) induces contravariant maps \(\wt R(D')\to\wt R(D)\) and \(R(D')\to R(D)\). Also, \(R(D)\) is homotopy equivalent to \(\Gamma_{\ol D}\). If the label map preserves arity, then the bijection of rows induces an isomorphism between \(\Gamma_{\ol D}\) and \(\Gamma_{\ol D'}\), and hence the map acts by a homotopy equivalence. Finally, \(\wt R(D)\to R(D)\) is a 6-fold cover.
\end{lemma}
\begin{proof}
We can realize any full assignment in a chart by a suitable representing word. Take a word on the reduction ending in the desired root, and permute the colors to agree with the names in the chart, reversing all signs if the permutation is odd (the combined operation leaves~\eqref{eq:word} unchanged). Write the copies of each other letter consecutively, with its own color and sign. Finally write all copies of the last letter with the prescribed colors, giving each the sign of that letter. Then in any four-set containing at least two of these copies, the last two signs agree.

Conversely, given a representing word, let \(o\) denote the row containing the last letter. All letters outside this row have nonzero level. So by the twin test twins outside \(o\) have the same color. Restriction to a transversal containing the last letter identifies these colors with an intrinsic naming in its chart.

Given a partial assignment, fill in all stars arbitrarily and place those copies last as above. Pull back the word along any map of labels, breaking ties arbitrarily. By~\eqref{eq:word} this gives the desired table, since a repeated label implies either a repeated color among the first 3 letters or equal last signs. Any surviving stars form a terminal run of like sign, and so duplicate the last row and may be starred again. Otherwise the previous paragraph applies even if no copy of the original root remains. Precomposition preserves order and commutes with renaming.

Given a full assignment \(g\), let \(\beta_g\) take value 1 or 0 on each tricolor triple according as the last letter has positive or negative sign. Then \(\delta(\chi\beta_g)=\omega\) by~\eqref{eq:word}. Over the union of two triples differing in one place only, two terms occur with opposite coefficients. Thus all differences along coordinate lines are determined, and since the grid is connected and both values occur for a nonzero table, so is the additive constant. Thus the bits are intrinsic. Any color-preserving label map that pulls back the signed cocycle of the target to that of the source also pulls back these bits.

If two distinct named charts have a common assignment, their roots must differ, as every nonroot class occurs. The assignment is full and constant on rows, each row being a nonroot row in at least one chart. Placing the copies of either root last, we see that all tricolor triples through it have the same bit. Select a basis containing both roots. One tricolor triple has bit 1 and the other 0, so neither root belongs to both. Thus the roots have the same color and opposite constant bits, and each has full level in the other chart. Conversely, by~\eqref{eq:changechart} each edge determines a unique such assignment up to naming, with both ends assigned the exchanged color. No three charts intersect, as three bits cannot be pairwise opposite.

As every assignment uses all three names, \(S_3\) acts freely on assignments and hence also on the realization, since every chain stabilized by an element is fixed pointwise by it. This gives the sixfold cover.

There is an explicit retraction. Fix all assignments occurring in two charts, and send all others to the maximum of their unique chart, starring all root copies. This preserves order, as shared assignments are minimal and any chain is contained in any chart containing its maximum. The map is equivariant, idempotent and pointwise above the identity, so the resulting order homotopy fixes its image pointwise throughout. Modulo names, the image is precisely \(\operatorname{sd}\Gamma_{\ol D}\), with chart maxima as vertices and shared assignments as edge midpoints.

Under such a map of labels, positions mapping to the same row are twins. So the number of rows in the source is at most the number of rows hit in the target, which in turn is at most the arity of the target. If arity is preserved, equality holds throughout and the row bijection identifies the reduced tables and their graphs. Pullback respects the embedded subdivisions and so is a homotopy equivalence. Only this inclusion needs to be natural. The retraction itself need not commute with selecting one of several differently colored copies of a root.
\end{proof}

\subsection{Diagrams and the universal discriminant}\label{sec:discriminant}
We shall henceforth distinguish a charged face from its table. Thus \(B_s\) records all the charged faces actually occurring in \(V_s\) and all inclusions between them. Many different faces may have the same table, and only these tables and the corresponding maps of labels will enter our cohomological estimate.

Let \(\B\) be a collection of nonzero tables closed under nonzero pullbacks. We regard it as a category with morphisms \(D\to D'\) given by maps of labels pulling the signed table on \(D'\) back to that on \(D\). Taking a skeleton of finite sets, we also write \(\B\) for the realization of its nerve \cite{Segal68}. Write \(\B^\infty\) for the collection of all nonzero tables and, for fixed \(n,s\), \(\B_s\) for those represented by lists in \(\CP^n\) of diameter \(<s\), allowing repeated entries. Associating to each enumerated charged face its table gives a functor from the poset of charged faces to \(\B_s\), and hence a map \(B_s\to\B_s\).

Under an arrow the incidence spheres map forward
(Proposition~\ref{prop:sphere}) and the spaces of colorings pull
back (Lemma~\ref{lem:partial}). So for a string
\(D_0\to\cdots\to D_k\) the relevant block of the two-sided bar
construction is
\[
 |N_{D_0}|\times\Delta^k\times R(D_k),
\]
where the first and last face maps use the covariant and contravariant
structure maps, respectively. We write \(\mathrm{Bar}(|N|,\B,R)\) for the
geometric realization, writing \(*\) for an omitted outer factor when
appropriate. These are all CW-complexes, with product cells corresponding to
non-degenerate strings, since all structure maps are cellular. The left factor
alone, over actual charged faces, is \(S_s\).

\stage{One cellular calculation}
We will repeatedly use the following observation. Suppose over the open
\(k\)-cells of a CW-complex \(Y\) we have a diagram of pairs, made up of blocks
\((F_\alpha,F'_\alpha)\times D^k\) glued together over the boundaries by
cellular maps of fibers, as in the bar construction. The product with any
compact finite CW-complex, such as \(D^k\), has the CW-topology. Work also
relative to all blocks lying over a subcomplex \(Y_0\) of \(Y\). Filtering by
dimension of base cell gives
\begin{equation}\label{eq:blockrow}
 E_1^{k,j}=\prod_{\alpha:\ e^k_\alpha\subset Y\setminus Y_0}
 H^j(F_\alpha,F'_\alpha;C),
\end{equation}
by excision and suspension. The first differential is the cellular coboundary,
with induced maps on cohomology of fibers, using naturality of boundary maps
for the attaching cells. This gives a first-quadrant spectral sequence, finite
in each total degree, so blockwise cohomology equivalences imply global
cohomology equivalence. If there is a single non-zero row \(j=d\), with
locally constant transition maps, we get precisely the cohomology of
\((Y,Y_0)\) with those coefficients, shifted by \(d\). For a diagram map giving
homotopy equivalences of blocks, gluing along the boundary cofibrations up to
each finite skeleton of \(Y\) gives a homotopy equivalence of unions, by
cellular approximation and Whitehead's theorem.

\begin{proposition}[Relative integration]\label{prop:gysin}
Let \(p:S\to Y\) be such a diagram of oriented finite CW-homology
\(n\)-spheres, \(n\ge1\), with transitions preserving generators
\(\mu_\alpha\in H^n(F_\alpha;\Z)\). Let \(r:M_p\to Y\) denote the
mapping cylinder retraction, and write \(S_0=p^{-1}Y_0\), \(M_0=r^{-1}Y_0\).
\begin{enumerate}
\item Then there is a unique class \(u_p\in H^{n+1}(M_p,S;\Z)\) restricting
to \(\delta\mu_\alpha\) on each cone pair, and
\[
 \tau_p(a)=r^*a\smile u_p:\quad
 H^{i-n-1}(Y,Y_0;C)\xrightarrow{\ \cong\ } H^i(M_p,S\cup M_0;C).
\]

\item Writing \(\operatorname{eu}(p)\) for the restriction of \(u_p\) to \(Y\),
and \(p_!\) for \(\tau_p^{-1}\delta\), we have an exact sequence
\begin{equation}\label{eq:relgysin}
 \cdots\to H^{i-1}(S,S_0;C)\xrightarrow{p_!}
 H^{i-n-1}(Y,Y_0;C)\xrightarrow{\smile\operatorname{eu}(p)}
 H^i(Y,Y_0;C)\xrightarrow{p^*} H^i(S,S_0;C)\to\cdots .
\end{equation}

\item This sequence is natural for orientation-preserving diagram maps,
and changes of coefficients. A degree-\(d\) map of fibers covering
\(\mathrm{id}_Y\) multiplies the Thom class, and hence the Euler class,
by \(d\) on pullback.
\item Integration commutes with cup product with even classes pulled
back from \(Y\), and maps the generator of the fiber to \(1\) over each
point. So over a commutative coefficient ring, any class \(x\)
integrating to \(1\), together with \(1\), forms a free basis over the
cohomology of \(Y\) in absolute cohomology.
\end{enumerate}
\end{proposition}
\begin{proof}
The relative groups of the cone pairs \((CF_\alpha,F_\alpha)\) involve
only row \(n+1\) of~\eqref{eq:blockrow}, which is constant, by
orientation. So in the absolute base case the unit in \(H^0(Y;\Z)\)
gives exactly \(u_p\). Relative cup product with \(u_p\) identifies the
base rows and the shifted cone rows over each cell. So the triple
\(M_0\subset S\cup M_0\subset M_p\) gives (ii), by excision.
Restricting to the cone pairs \((CF_\alpha,F_\alpha)\) gives (iii), by
uniqueness. Even classes pulled back from \(Y\) extend by \(r\), so they
commute with the connecting map \(\delta\), by the relative Leibniz
rule. Finally, any class integrating to \(1\) kills
\(\operatorname{eu}(p)\), by exactness, and so splits the integration
map in all degrees, by multiplication, with the factor from \(Y\) on the
left; in odd degrees the connecting map introduces a sign of \(-1\).
\end{proof}

Write \(S=\mathrm{Bar}(|N|,\B^\infty,*)\). Over \(B_s\) there is a natural cohomology class \(\xi=j^*H\) on the actual incidence spheres. A table alone gives no evaluation map to \(X_n\), so we have no reason to assume that such a class exists universally. There is, however, a quantity independent of the choice of lift. Replacing \(x\) by \(x+c\), where \(c\) is a class on the base, replaces \(u,v\) by \(u+2c,v+uc+c^2\) and so leaves \(u^2-4v\) unchanged. We can define this invariant integrally by comparing two copies of the incidence sphere over a given table.

\begin{lemma}[The universal discriminant]\label{lem:disc}
There is a canonical class \(P\in H^4(\B^\infty;\Z)\) for the universal sphere diagram \(p:S\to\B^\infty\). If a bar pullback admits an integral class \(x\) of degree two restricting to a generator on each fiber, with \(x^2=ux-v\) in the basis \(1,x\), then \(P\) pulls back to \(u^2-4v\).
\end{lemma}
\begin{proof}
Write \(W=\mathrm{Bar}(|N|\times |N|,\B^\infty,*)\), with projections \(\pi_1,\pi_2:W\to S\). Then over the product cells of \(S\), \(\pi_1\) is a sphere diagram with a preferred section, namely the diagonal, so \(\pi_1^*\) is injective and the Euler class vanishes. By Proposition~\ref{prop:gysin} there is therefore a unique class \(z\in H^2(W;\Z)\) integrating to \(1\) and vanishing on the diagonal. Namely, take any lift of the fiber generator and subtract the pullback of its restriction to the diagonal. In the basis \(1,z\), restriction to the diagonal shows that the constant term of \(z^2\) vanishes, so
\[
   z^2=\pi_1^*E\,z,\qquad E\in H^2(S;\Z).
\]
Where \(x\) exists, we can choose its sign on each component so that \(p_!x=1\) without affecting \(u^2-4v\). Then \(z=\pi_2^*x-\pi_1^*x\), so subtracting the two quadratic relations gives \(E=u-2x\).

We claim that \(E^2\) descends to an integral class on the base. For over any point the preceding calculation gives \(p_!E=-2\), so \(\pi_2^*E\) integrates to \(-2\) on each fiber of \(\pi_1\) and restricts to \(E\) on the diagonal. Hence
\[
   \pi_2^*E=\pi_1^*E-2z,\qquad \pi_2^*(E^2)=\pi_1^*(E^2).
\]
Since \(\pi_2\) covers \(p\), identifying the fibers of \(\pi_1\) with those of \(p\), we have by naturality and exactness
\[
   p^*p_!(E^2)=(\pi_1)_!\pi_2^*(E^2)=(\pi_1)_!\pi_1^*(E^2)=0.
\]
Since \(p^*\) is injective in degree two, it now follows from the exact sequence~\eqref{eq:relgysin} that \(E^2=p^*P\).

The uniqueness of \(P\) follows from \(H^1(\B^\infty;\Z)=0\). To see this vanishing, we use the independent calculation by arity in Lemma~\ref{lem:layers} below. The first layer is \(BA_4\). There are no reduced five-letter tables (the two omitted positions are twins), and all further shifts are at least two. On any pullback admitting \(x\), pulling back from the base is injective by Proposition~\ref{prop:gysin}(iv), and \(E^2=(u-2x)^2=u^2-4v\).
\end{proof}

Realizing \(R\) and \(\wt R\) over \(\B\) gives spaces \(\B_R\) and \(\wt\B_R\). Since pullbacks involve all names, \(S_3\) acts freely on interiors of cells of \(\wt\B_R\). We therefore have a sixfold cover \(\wt\B_R\to\B_R\), and hence a sign class \(\theta\in H^1(\B_R;\F_2)\).

\subsection{The arity calculation}\label{sub:arity}
If \(f:D\to D'\) is a morphism, let \(I\) be the set of rows of \(D'\) hit by the map on positions. Since the preimage of each must lie in a single row of \(D\), we obtain a surjection \(I\to\operatorname{Rows}(D)\), so the arity cannot decrease. If the arities are equal, this gives a bijection of rows. In general, restricting the target to \(I\) and identifying any resulting twins recovers the reduced source.

We therefore consider the subcomplex \(\B_{\le r}\) of \(\B\) consisting of tables of arity at most \(r\). Similarly, let \(Y_{hG}=EG\times_G Y\) be the homotopy quotient.

\Needspace{6\baselineskip}
\begin{lemma}[Arity layers]\label{lem:layers}
If \(D\) is a reduced signed type of arity \(r\), let \(G_D\) denote its signed automorphism group. The contribution of \(D\) to \(H^i(\B_{\le r},\B_{\le r-1};\Z)\) is then
\begin{equation}\label{eq:arity}
  H^{i-r+4}(BG_D;\mathfrak o_D),
\end{equation}
where \(\mathfrak o_D\) is the orientation line of the \((r-4)\)-disk of charged subsets of \(D\). For \(\B_R\), under the same filtration the analogous statement holds, except that \(BG_D\) is replaced by \((\Gamma_D)_{hG_D}\), where \(\Gamma_D\) is the root exchange graph, with orientation line pulled back from \(BG_D\).

These form a direct sum over the finitely many reduced types of arity \(r\). Hence \(H^i(\B_{\le r})\) stabilizes for \(r\ge i+6\), and so \(H^i(\B)\xrightarrow{\cong}\varprojlim_r H^i(\B_{\le r})\cong H^i(\B_{\le i+5})\); the same holds for \(\B_R\). We may also work with coefficients \(\Z/2\), omit a subfamily closed under all nonzero pullbacks in a relative calculation, or consider the family of wheels with one mandatory row marked, and corresponding mark-preserving groups and arrows.
\end{lemma}
\begin{proof}
Fix a type \(D\) and let \(\mathcal A_D\) be the full subcategory
reducing to \(D\). Naming the rows by an isomorphism \(\bar W\to D\)
gives a free \(G_D\)-cover of its nerve. The named category has a terminal
object \((D,\mathrm{id})\), by row collapse, so models \(EG_D\).

For \(W\in\mathcal A_D\) consider the incoming category \(J(W)\) of arrows
of smaller arity into \(W\), with morphisms over \(W\). Sending an arrow to
the set of rows it intersects gives
\[
 |J(W)|\ \xrightarrow{\ \sim\ }\
 |\{\text{proper charged subsets of }\bar W\}|=\partial K_{\bar W}.
\]
Indeed an image intersecting every row must have full arity. The displayed
functor is left adjoint before realization to taking inclusion of all
positions in the indicated rows, since factorization through that inclusion is
unique whenever possible. The forward maps are natural under postcomposition.
For marked wheels all these inclusions inherit the pole, which remains a
separate row on any charged subset.

Split each string at the first object of arity \(r\). Its suffix lies in a
unique \(\mathcal A_D\), and its prefix, including the incoming arrow, is a
simplex of the incoming category. Using the total prefix weight as cone
parameter, as in Proposition~\ref{prop:attachment}, gives by excision the
contribution of the pair
\[
 \mathrm{Bar}\big((C|J|,|J|),\mathcal A_D,R\big),
\]
with empty cone interpreted as a point, and \(R\) omitted when appropriate.
Again the factor \(\Delta^k\times R(W)\) in a block is a compact finite
CW-complex. At prefix weight one the attaching map restricts the coloring along
the incoming arrow. By~\eqref{eq:blockrow} we may replace the cone pairs by
\((K_{\bar W},\partial K_{\bar W})\), and \(R\) by the subdivided root exchange graphs
using the natural inclusions of Lemma~\ref{lem:partial}. Here we take the barycentric subdivisions of the disks and their
boundaries. The group acts by permuting charged subsets, so no choice
of invariant affine heights is needed. Both diagrams become constant
under row naming. So we have the Borel pair of the disk
\((K_D,\partial K_D)\) times the graph, or just the disk pair. At arity four
there is no attaching part, so the homotopy comparison
following~\eqref{eq:blockrow} gives the space itself up to homotopy. Its single
relative row in degree \(r-4\) over the indicated homotopy quotient
gives~\eqref{eq:arity}, including the orientation line.

A string ending in an omitted type lies entirely in the omitted subfamily. The
remaining types contribute independently, and the pair sequence gives
stabilization, since the shift exceeds \(i+1\) for \(r\ge i+6\). For clarity,
compatible cellular cochains form the kernel of \(1-\mathrm{shift}\) on the
product of the stage complexes. This difference map is surjective by successive
extension of cochains, and surjective on cohomology by stabilization (solve
forward on the stable tail, then backward). Its exact sequence gives the
asserted limit.
\end{proof}
\section{The coloring circle and the discriminant bound}\label{sec:circle}

We would like to control \(A P^j\) on \(B_s\). As a preliminary step we work over the category of all tables. On forgetting the coloring, the fiber over a nonwheel is contractible, while over a wheel with at least five rim rows it has the homotopy type of a circle, with one chart for each rim row. A tetrahedron has four possible poles, so marking one singles out the opposite triangle in \(K_4\), giving a circle in this case too.

Over marked wheels there is a class \(e\) of degree two with \(e^2\) equal to the discriminant. To normalize it integrally, we name the two rim colors and follow one around the perimeter. This identifies the named double cover, up to homotopy, with the circle of rim faces remaining uncharged when the pole is adjoined. So the Euler class of the coloring circle is \(2e\).

In Section~\ref{sec:index} we express \(A P^j\) in terms of \(L_he^{2j-1}\) on these marked wheels. One way to prove vanishing would be to produce a circle class integrating to \(L_he^{2j-1}\) and extend it over the nonwheels. Section~\ref{sec:jet} determines which nonwheels might obstruct such an extension.

\subsection{Separating the wheels}\label{sec:coloring-circle}
Let \(\B\) be any non-empty family of tables as in Section~\ref{sec:discriminant}, and let \(\W\) be the subfamily of wheels, \(\T\) the subfamily of tetrahedra. Let \(2h+1\), possibly infinite, be the supremum of the rim sizes. Deleting pairs of adjacent letters around a rim gives wheels with all odd numbers of rim points down to \(3\).

Write \(\M_h\) for the family of wheels in \(\W\) with one mandatory row marked, and set \(\T'=\M_1\). Under any morphism \(V\to W\) we require the marked row of \(V\) to be the full preimage of that of \(W\). This is always a single mandatory row. Each basis meets it in one position, and by the five-position rule every position outside it lies in some basis and so cannot be a twin of a copy of the pole. Thus marks pull back uniquely, and \(\M_h\) depends only on \(h\).

For any marked wheel \(W\in\M_h\), define \(R^0(W)\) to be the subcomplex of \(R(W)\) consisting of those colorings with one color appearing on all copies of the marked pole, and on no rim position. Clearly \(R^0(W)\) is preserved under pullback along any arrow preserving the marked row. As \(W\) varies, these circles fit together
to form a diagram \(D_h\to\M_h\). Note that \(D_h\) admits a double cover \(\wt D_h\to D_h\), corresponding to naming only the other two colors.

Consider any root vertex on a rim. By~\eqref{eq:rimorder}, the other two colors must alternate around the remaining positions of this rim. On each occurrence of this root vertex, either of the two colors appearing around the rim may occur, or a star. The corresponding chart therefore contracts onto its all-starred maximum, and as we saw in Lemma~\ref{lem:partial} these charts intersect at adjacent rim pairs. There is no chart corresponding to the marked vertex of any tetrahedron, since that would require three different colors on the rim. So \(R^0(W)\) has the homotopy type of a circle. This holds even if \(W=W_3\), and so in particular \(R^0(W)\hookrightarrow R(W)\) is a homotopy equivalence if there are at least five spokes.

\begin{lemma}[The tetrahedral pieces]\label{lem:squares}
We have \(\T\simeq BA_4,\ \T'\simeq BC_3,\ D_1\simeq S^1\) and
\(\T_R\simeq BC_3\vee BC_2\). Also
\((D_h,D_{b-1})\to(\W_R,(\W_{b-1})_R)\)
induces a relative cohomology isomorphism for \(2\le b\le h\), where
\(\W_i\) retains rims up to \(2i+1\).
\end{lemma}
\begin{proof}
Outside the smaller family a string ends at a higher wheel. Its unique
pole pulls back uniquely along the string, and the inclusion of
coloring spaces at the terminal wheel is a homotopy equivalence.
Apply~\eqref{eq:blockrow}.

At arity four use the homotopy comparison in the proof of
Lemma~\ref{lem:layers}. The tetrahedron has group \(A_4\), with
pole stabilizer \(C_3\). The rim charts give the equivariant
equivalence \(\operatorname{sd} C_3\hookrightarrow R^0(W_3)\)
as in Lemma~\ref{lem:partial}. Rotation acts freely, so
\(D_1\simeq(S^1)_{hC_3}\simeq S^1\).
In \(\operatorname{sd} K_4\) the vertices, edge midpoints and half-edges
each form one orbit, with stabilizers \(C_3,C_2,1\), respectively.
Taking homotopy quotients of this double mapping cylinder gives
\(BC_3\cup^h_{EA_4} BC_2\simeq BC_3\vee BC_2\).
The forgetful map uses the subgroup inclusions. On names the vertex
stabilizer cycles the three colors, and the midpoint stabilizer
\(\langle(12)(34)\rangle\) fixes the repeated color on \(1,2\)
and exchanges the other colors.
\end{proof}

\subsection{Two naming covers}
We can now name the three colors, and follow how various loops permute these names. Contracting the named spaces identifies the two permutation classes, and allows us to compute the cohomology ring for marked wheels.

\begin{lemma}\label{lem:contractions}
The classifying maps of the two naming covers give homotopy equivalences
\[
  (\B^\infty)_R\simeq BS_3,\qquad D_\infty\simeq BC_2.
\]
In the second expression, \(\theta\) is the generator.
\end{lemma}
\begin{proof}
For either category \(\mathcal C=\B^\infty,\M_\infty\), write \(F\)
for the named coloring poset (with realizations \(\wt R,\wt R^0\),
respectively), reserving \(a\) for the pole in the
marked case. Form the category \(\mathcal E\) of pairs \((V,f)\)
with arrows \(\alpha:V\to W\) satisfying \(f\le\alpha^*g\), and let
\(U\) forget the coloring.

Here is the elementary bar comparison. Realize strings
\[
 V_0\to\cdots\to V_i\to U(E_0),\qquad
 E_0\to\cdots\to E_j
\]
in both directions. For fixed \(E\)-string the first direction
contracts by the terminal object over \(U(E_0)\), giving
\(|N\mathcal E|\). For fixed \(V\)-string ending at \(V_i\) the
other direction gives \(V_i\downarrow U\), mapping naturally to
\(F(V_i)\) by pullback. Its section by identities is left adjoint
to this map, so realization gives the named bar space up to homotopy.
Glue over finite skeletal stages in the remaining direction
and pass to the union by Whitehead's theorem as above.

For full colorings arrows preserve names exactly. Their inclusion
in \(\mathcal E\) has a right adjoint. Replace each star by a copy
for each allowed name, keeping the other positions. These are
independent root copies by Lemma~\ref{lem:partial}, and every arrow
from a full coloring factors uniquely through the collapse by
following its names.

Finally append a fixed named tetrahedron to every full coloring.
In the unmarked case append \(a^-,b^-,c^-,a^+\) to the word.
In the marked case first duplicate the pole as \(a\), then append
\(b^-,c^-,b^+\), using the new pole copy and these three letters
as the tetrahedron. Every basis still meets the pole row, since that alone
has name \(a\). This is functorial without choosing compatible
words. The old triple bits are intrinsic and pull back, duplication
pulls them back as well, and on any rainbow triple meeting the
appended suffix the last new sign gives the bit. So arrows extend
by the identity on the four new letters. Both the identity functor
and the constant tetrahedron map naturally into this enlargement.
The named spaces are therefore contractible, by the nerve homotopies
of natural transformations \cite[\S1]{Quillen78}. Taking free
quotients gives the claimed equivalences, and the sign character
restricts to the non-trivial character of the rim transposition.
\end{proof}

\subsection{The marked class}
Over \(\M_\infty\) let \(B(W)\) be the simplex on the rim positions
and \(L(W)\subset B(W)\) the faces that remain uncharged on
adjoining the pole. As each basis meets the pole row exactly once,
\[
  |N_W|=A(W)\cup B(W),\qquad
  A(W)=\Delta_{\rm pole}*L(W),\qquad A(W)\cap B(W)=L(W),
\]
where \(\Delta_{\rm pole}\) is the simplex on the pole copies.
Marked arrows preserve these decompositions. Denote by \(A,B,L\)
the corresponding bar realizations and by
\(p:S_{\M_\infty}\to\M_\infty\) the projection.

The projections of \(A\) and \(B\) to the base are homotopy
equivalences by the comparison following~\eqref{eq:blockrow}.
In particular, \(p^*\) is split injective. By
Proposition~\ref{prop:gysin} the Euler class of \(p\) is zero
and there is a unique class \(x_0\) integrating to \(1\) with
\(x_0|_A=0\). Define
\(e\in H^2(\M_\infty;\Z)\) by requiring \(x_0|_B=p^*e\).
The two factors of \(x_0(x_0-p^*e)\) lift relative to \(A\) and
\(B\), respectively, so their product is zero. Hence
\(x_0^2=ex_0\), and so \(P|_{\M_\infty}=e^2\) by
Lemma~\ref{lem:disc}.

\Needspace{6\baselineskip}
\begin{theorem}[Marked wheels]\label{thm:circle}
Orient the coloring circles so that their Euler class is \(2e\). Then
\[
  H^*(\M_\infty;\Z)=\Z[e],\qquad H^*(\M_i;\Z)=\Z[e]/(L_i e^i).
\]
Write \(\pi:D_i\to\M_i\) for the projection. For \(1\le i<\infty\) we have \(H^{2i-1}(D_i;\Z) \cong \Z\), mapping via integration onto \(\Z L_i e^{i-1}\), and no cohomology in higher degrees. We also have
\begin{equation}\label{eq:dring}
  H^*(D_i;\F_2)=\F_2[\theta]/(\theta^{2i}),\qquad
  \theta^2=\pi^*\bar e,
\end{equation}
where the overbar denotes reduction mod~\(2\).
\end{theorem}

\begin{proof}
\stage{The perimeter}
Let \(v_t\) be the rim rows, numbered modulo \(\ell=2k+1\) in order around the rim. Define
\[
  w_j=v_{2j},\qquad I_j=\{w_j,\ldots,w_{j+k}\}.
\]
A nonempty set of rim positions belongs to \(L(W)\) if and only if its rows all lie in some \(I_j\). For the gaps between these rows in rim order have odd total length. If at least three gaps are odd, grouping them with the others into three consecutive runs, each of odd total length, gives three rows forming a basis together with the pole. Otherwise, cutting at the one odd gap leaves gaps all of even length, summing to at most \(2k\), which gives the interval condition.

Place the \(w_j\) in order around the perimeter of a regular polygon with center \(0\). Then the \(I_j\) are the maximal sets of vertices lying in an open semicircle. This realizes the odd-gap rule on a projective line. In the regular pyramid of diameter \(b_\ell\) with this perimeter order, chords of maximal length advance by \(k\) or \(k+1\) steps and so give the rim order \(v_t\), possibly reversed. Since the rim lies below the equator, three rim points together with the north pole enclose \(0\) if and only if the projection of the three points lies in no open semicircle. No set of four rim points encloses \(0\). The realization then follows from Lemma~\ref{lem:projection} and uniqueness of signs up to overall reversal (Section~\ref{sub:hyperplane}).

Fix one representative position for each rim row. Then \(L(W)\) deformation retracts onto the polygonal loop formed by these representatives. Map each position to the corresponding vertex, extend affinely, and project radially to the perimeter. The simplex on all copies of \(I_j\) maps into the edge path from \(w_j\) to \(w_{j+k}\) contained in it, since this arc subtends an angle less than \(\pi\). Straight interpolation in this simplex gives the deformation retraction.

\stage{Following one color}
Begin with the full coloring assigning all copies of \(I_j\) one rim name \(b\) and all other rim positions the other name. To change the set of rows named \(b\) to \(I_{j+1}\), first drop \(w_j\), then adjoin \(w_{j+k+1}\). At each step, between the two full colorings, star all positions in the row being altered. This is permissible since the other rim rows are alternately colored. So the two rows being starred are
\[
   w_j=v_{2j},\qquad w_{j+k+1}=v_{2j+1}.
\]
As \(j\) runs once around the circle, we go twice around the subdivided rim of root charts. After one complete circuit downstairs we have made \(\ell\) changes, an odd number, and the two rim names have been interchanged. For at successive full colorings the number of rows named \(b\) is alternately \(k+1\) and \(k\). So the named double cover is connected.

For each marked morphism \(\alpha:V\to W\) let \(J_\alpha\subset L(V)\times\wt R^0(W)\) be the subcomplex consisting of the cells
\[
    \sigma\times[f_0<\cdots<f_m]\qquad
    \text{with}\qquad\alpha(\sigma)\subset f_m^{-1}(b).
\]
The projection to the coloring factor is a homotopy equivalence. For the fiber over a coloring cell is the simplex on \((f_m\alpha)^{-1}(b)\). This is nonempty and lies in \(L(V)\), since the restriction of the pulled-back coloring to any basis uses both rim names (Lemma~\ref{lem:partial}). Deleting \(f_m\) can only enlarge this simplex. Apply the comparison following~\eqref{eq:blockrow}.

When \(\alpha=\mathrm{id}_W\), we can lift the loop of colorings to a loop in \(J_\alpha\) as follows. At \(I_j\) traverse the edge from \(w_j\) to \(w_{j+1}\) and stay at \(w_{j+1}\) during the two subsequent changes of coloring. The projection to \(L(W)\) then runs once around the perimeter. Hence this projection too is an equivalence of homotopy circles.

Finally, \(L(\alpha)\) preserves orientation. For by fiberwise Mayer--Vietoris, \(H^1(L(W);\Z)\) is naturally isomorphic to \(H^2(|N_W|;\Z)\) (Proposition~\ref{prop:sphere}). In particular, the map of homotopy circles is an equivalence. Pushing the simplex forward defines a map \(J_\alpha\to J_{\mathrm{id}_W}\), an equivalence since both spaces project by equivalences to \(\wt R^0(W)\). So \(J_\alpha\to L(V)\) is also an equivalence. Transporting orientations along these projections, we see that the other face map \(J_\alpha\to J_{\mathrm{id}_V}\), which pulls back the coloring but leaves the simplex unchanged, induces a map of degree \(+1\) on named circles. Requiring that each covering map have degree two fixes the quotient orientations. The quotient transitions then have degree \(+1\).

\stage{Integral normalization}
Taking \(J_\alpha\) over each string with composite \(\alpha\), we use these two face maps to obtain the compatible comparisons
\[
    L\ \xleftarrow{\ \sim\ }\ J\ \xrightarrow{\ \sim\ }\ \wt D_\infty
\]
by~\eqref{eq:blockrow} and the homotopy comparison following it.
Hence \(L\) is contractible by Lemma~\ref{lem:contractions}.
The space of marked wheels is connected, since a marked tetrahedron
maps to every marked wheel. Applying Mayer--Vietoris to \(A\cup B\) therefore gives an
isomorphism
\[
  H^2(S_{\M_\infty};\Z)\ \xrightarrow{\ \cong\ }\
  H^2(\M_\infty;\Z)\oplus H^2(\M_\infty;\Z),\qquad
  p^*a+n x_0\longmapsto(a,a+ne).
\]
By Proposition~\ref{prop:gysin}(iv) this shows that \(e\) is a
free generator. Since the named total space is contractible, its
Gysin sequence shows that \(H^*(\M_\infty;\Z)\) is a polynomial
ring generated by the Euler class upstairs, necessarily \(\pm e\).
Reversing both orientations if necessary, we obtain the Euler class
\(2e\) downstairs by Proposition~\ref{prop:gysin}(iii).

\stage{Finite stages}
Take \(\M_0=\varnothing\). For \(k\ge1\) the only new marked type
at stage \(k\) is \(W_{2k+1}\). Since its rotation group
\(C_{2k+1}\) has odd order, it acts trivially on the orientation
line. So by Lemma~\ref{lem:layers}
\[
  H^d(\M_k,\M_{k-1};\Z)=H^{d-2k+2}(BC_{2k+1};\Z).
\]
In the shifted grading the right-hand side is \(\Z\) in degree
zero, \(\Z/(2k+1)\) in positive even degrees and zero otherwise.
Hence there is no odd cohomology, and in each even degree the
restriction is onto, with kernel as indicated. Stabilizing, we
see that \(H^{2a}(\M_i;\Z)\) is a quotient of \(\Z e^a\).
For \(a<i\) all further kernels vanish, while for \(a\ge i\)
the quotient has order equal to the product of the first \(i\)
kernel orders, namely \(L_i\). This establishes the ring formula.

From~\eqref{eq:relgysin} we see that \(H^{2a+1}(D_i;\Z)\) and
\(H^{2a+2}(D_i;\Z)\) are the kernel and cokernel, respectively, of
\[
  2e\smile - : H^{2a}(\M_i;\Z)\longrightarrow H^{2a+2}(\M_i;\Z).
\]
This is multiplication by two between infinite cyclic groups for
\(a<i-1\), a surjection with kernel \(\Z L_i e^{i-1}\) for
\(a=i-1\), and an isomorphism thereafter, since \(L_i\) is odd.

There is no \(2\)-torsion in the base, so reduction mod two gives
\(H^*(\M_i;\F_2)=\F_2[\bar e]/(\bar e^i)\).
The naming cover is connected on each fiber, so \(\pi_!\theta=1\).
By Proposition~\ref{prop:gysin}(iv), \(1,\theta\) form a free
basis over the base, also at infinity. There
\(H^*(D_\infty;\F_2)=\F_2[\theta]\) by Lemma~\ref{lem:contractions},
so injectivity of \(\pi^*\) forces \(\pi^*\bar e=\theta^2\).
Restricting gives~\eqref{eq:dring}.
\end{proof}
\subsection{Relative integration and the two roots}\label{sec:index}
A wheel of higher arity has only one pole, and only over tetrahedra can forgetting the marking identify different choices of pole. So we work relative to the tetrahedra. If we restrict a relative class on the coloring space to the marked circles and then integrate along them, the resulting relative class on marked wheels maps to zero on the base. This follows from~\eqref{eq:integration} below.

Let \(\mathcal C\) be any small category with a functor to \(\B\),
and \(Y\) its classifying space. We work first with the universal
family \(Y=\B^\infty\), and then specialize to the metric tables
\(Y=\B_s\). Finally we take the actual charged faces, using the
map \(Y=B_s\to\B_s\) of Section~\ref{sec:discriminant}. In each
case we pull back the following constructions of
Section~\ref{sec:coloring-circle}.
\begin{center}
\footnotesize\setlength{\tabcolsep}{4.5pt}
\begin{tabular}{@{}llll@{}}
\toprule
Space & Tetrahedral subspace & Structure maps & Main cohomology classes \\
\midrule
\(Y\) (base: \(B_s\) or \(\B\)) & \(\T_Y\) (tetrahedra) & \(Y_R\to Y\xleftarrow{f_Y}\M_Y\) & \(P\) (and \(u,v\) if \(x\) lifts) \\
\(Y_R\) (partial colorings) & \((\T_Y)_R\) & \(D_Y\to Y_R\to Y\) & \(\theta,\ X_R\) \\
\(\M_Y\) (marked wheels) & \(\T'_Y\) (marked \(W_3\)) & \(D_Y\xrightarrow{\pi_Y}\M_Y\xrightarrow{f_Y}Y\) & \(e,\ X_M,\ 3e^a\in H^{2a}(\M_Y,\T'_Y)\ (a>0)\) \\
\(D_Y\) (marked circle) & \(D'_Y\) (over \(\T'_Y\)) & \(D_Y\xrightarrow{\pi_Y}\M_Y,\ D_Y\to Y_R\) & \((\theta|_{D_Y})^2=\pi_Y^*\bar e\) \\
\bottomrule
\end{tabular}
\end{center}
By Theorem~\ref{thm:circle}, \(\operatorname{eu}(\pi_Y)=2e\) on \(\M_Y\). The universal class \(P\) pulls back to every \(Y\) (Lemma~\ref{lem:disc}). The definitions of \(u,v,X_M,X_R\) all require a class \(x\) lifting the oriented generator of the fiber (Proposition~\ref{prop:index}). Such a class need not exist, even over the tetrahedra. Let \(V_4\subset A_4\) be the Klein four group consisting of the three double transpositions and the identity. Over \(BV_4\) radial projection from the center of the tetrahedron identifies its boundary with the sphere of the reduced real regular representation. This representation decomposes as the sum of the three nontrivial real characters. So if \(a,b\) form a basis of \(H^1(BV_4;\F_2)\), the Euler class reduces to the top Stiefel--Whitney class \(ab(a+b)\ne0\) in \(\F_2[a,b]\). Hence by exactness of~\eqref{eq:relgysin} there is no integral lift of the fiber generator.

\stage{The relative cone}
Let \(p:Y_R\to Y\) and take coefficients \(C=\Z\) or \(\F_2\). To compare \(p\) with \(\pi_Y\), we associate to each diagram \(g:E\to X\) over a pair \((X,X_0)\) the relative group
\[
  \mathcal H^i(g)=H^i(M_g,E\cup M_{g|X_0};C).
\]
If the fiber over a cell is \(F\), we use the cone pair \((CF,F)\) over that cell, so contractible spaces of colorings make no contribution. From the commutative square in Figure~\ref{fig:gysin-ladder}(a) we get
\[
 \iota^*:\mathcal H^i(p)\ \xrightarrow{\ \cong\ }\ \mathcal H^i(\pi_Y).
\]
Forgetting the mark does not change the underlying arity, so
\(f_Y(\M_Y\setminus\T'_Y)\subset Y\setminus\T_Y\).
Filtering each side by strings in \(Y\), relative to tetrahedra,
over a string not ending in a wheel the left-hand cone pair is
acyclic (Theorem~\ref{thm:roots} and Lemma~\ref{lem:partial}),
while the right-hand side has no block. Over a string ending in a
wheel of higher arity there is a unique marked string, namely that
obtained by pulling back its unique pole, and
\(R^0\hookrightarrow R\) induces an equivalence of cone pairs.
This proves the isomorphism by~\eqref{eq:blockrow}.

Write \(Z_Y=M_p\), \(Z_{\T_Y}=M_{p|\T_Y}\) and \(M_{\pi'_Y}=M_{\pi_Y|\T'_Y}\). Then the triple \(Z_{\T_Y}\subset Y_R\cup Z_{\T_Y}\subset Z_Y\) gives the exact sequence
\begin{equation}\label{eq:integration}
 H^{i-1}(Y_R,(\T_Y)_R)\xrightarrow{\ \pi_!\,\mathrm{res}\ }
 H^{i-2}(\M_Y,\T'_Y)\xrightarrow{\ \Phi_Y\ } H^i(Y,\T_Y)
 \longrightarrow H^i(Y_R,(\T_Y)_R).
\end{equation}
Here \((\iota^*)^{-1}\tau_{\pi_Y}\) is an isomorphism from \(H^{i-2}(\M_Y,\T'_Y)\) to \(\mathcal H^i(p)\). We define \(\Phi_Y\) by forgetting \(Y_R\) in this relative group and identifying the mapping cylinder with its base. In Figure~\ref{fig:gysin-ladder}(b), \(j_Z^*,j_M^*\) are the maps forgetting the respective total spaces, and \(q_Y,r\) retract the two cylinders. So \(\Phi_Y=(q_Y^*)^{-1}j_Z^*(\iota^*)^{-1}\tau_{\pi_Y}\). The first map in the sequence comes from naturality of the boundary homomorphism. Restricting the Thom class, we find \(f_Y^*\Phi_Y(a)=a\smile 2e\), as in Figure~\ref{fig:gysin-ladder}(b). All the maps defining \(\Phi_Y\) commute with left multiplication by elements of \(H^*(Y)\), since the retractions commute over \(f_Y\). The construction is natural with respect to functors over the table category. Write \(\psi_Y\) for the composite of \(\Phi_Y\) with the map to absolute cohomology.

\begin{figure}[htbp]
\centering
\begin{tikzpicture}[>=Stealth,font=\small,line join=round]
  \node (tl) at (0.00, 1.12) {\(D_Y/D'_Y\)};
  \node (tr) at (3.40, 1.12) {\(\M_Y/\T'_Y\)};
  \node (bl) at (0.00, 0.00) {\(Y_R/(\T_Y)_R\)};
  \node (br) at (3.40, 0.00) {\(Y/\T_Y\)};
  \draw[->,semithick] (tl) -- node[above,font=\footnotesize] {\(\pi_Y\)} (tr);
  \draw[->,semithick] (tl) -- node[left,font=\footnotesize] {\(\mathrm{inc}\)} (bl);
  \draw[->,semithick] (tr) -- node[right,font=\footnotesize] {\(f_Y\)} (br);
  \draw[->,semithick] (bl) -- (br);

  \node[anchor=west,align=left,font=\footnotesize,black!80] at (4.60,0.56)
    {Relative cone comparison\\\(\mathcal H^i(p)\cong\mathcal H^i(\pi_Y)\)};
\end{tikzpicture}
\par\smallskip
{\footnotesize (a) Comparison modulo tetrahedra}
\par\medskip
\makebox[0.96\textwidth]{%
\begin{tikzpicture}[>=Stealth,font=\small,line join=round]
  \node (t1) at (0.00, 1.75) {\(H^{i-1}(Y_R,(\T_Y)_R)\)};
  \node (t2) at (5.30, 1.75) {\(H^i(Z_Y,Y_R\cup Z_{\T_Y})\)};
  \node (t3) at (10.40, 1.75) {\(H^i(Y,\T_Y)\)};
  \node (t4) at (12.40, 1.75) {\(\cdots\)};

  \node[fill=black!10,rounded corners=2pt,inner sep=3.5pt]
        (th) at (5.30, 0.00) {\(H^{i-2}(\M_Y,\T'_Y)\)};

  \node (b1) at (0.00,-1.75) {\(H^{i-1}(D_Y,D'_Y)\)};
  \node (b2) at (5.30,-1.75) {\(H^i(M_{\pi_Y},D_Y\cup M_{\pi'_Y})\)};
  \node (b3) at (10.40,-1.75) {\(H^i(\M_Y,\T'_Y)\)};
  \node (b4) at (12.40,-1.75) {\(\cdots\)};

  \draw[->,semithick] (t1) -- node[above=1pt,font=\footnotesize] {\(\delta_Z\)} (t2);
  \draw[->,semithick] (t2) -- node[above=1pt,font=\footnotesize] {\((q_Y^*)^{-1}j_Z^*\)} (t3);
  \draw[->,semithick] (t3) -- (t4);

  \draw[->,semithick] (b1) -- node[below=1pt,font=\footnotesize] {\(\delta_M\)} (b2);
  \draw[->,semithick] (b2) -- node[below=1pt,font=\footnotesize] {\((r^*)^{-1}j_M^*\)} (b3);
  \draw[->,semithick] (b3) -- (b4);

  \draw[->,semithick] (t1) -- node[left=2pt,font=\footnotesize] {\(\mathrm{res}\)} (b1);
  \draw[->,semithick] (t3) -- node[right=2pt,font=\footnotesize] {\(f_Y^*\)} (b3);

  \draw[->,thick] (th) -- node[pos=0.56,left=2pt,font=\footnotesize] {\((\iota^*)^{-1}\tau_{\pi_Y}\)}
                          node[pos=0.56,right=2pt,font=\footnotesize] {\(\cong\)} (t2);
  \draw[->,thick] (th) -- node[pos=0.52,left=2pt,font=\footnotesize] {\(\tau_{\pi_Y}\)}
                          node[pos=0.52,right=2pt,font=\footnotesize] {\(\cong\)} (b2);

  \draw[->,semithick,dashed] (t1) -- node[pos=0.46,below=1pt,sloped,font=\footnotesize] {\(\pi_!\,\mathrm{res}\)} (th);
  \draw[->,semithick,dashed] (b1) -- node[pos=0.46,above=1pt,sloped,font=\footnotesize] {\(\pi_!\)} (th);
  \draw[->,thick] (th) -- node[pos=0.52,above=1pt,sloped,font=\footnotesize] {\(\Phi_Y\)} (t3);
  \draw[->,thick] (th) -- node[pos=0.52,below=1pt,sloped,font=\footnotesize] {\(\smile\,2e\)} (b3);
\end{tikzpicture}}
\par\smallskip
{\footnotesize (b) Commutative ladder for \eqref{eq:integration}}
\caption{Comparison modulo tetrahedra and the relative Thom--Gysin ladder for~\eqref{eq:integration} identifying the middle column with \(H^{i-2}(\M_Y,\T'_Y)\) via the relative isomorphism \(\iota^*\) and Thom isomorphism \(\tau_{\pi_Y}\).}
\label{fig:gysin-ladder}
\end{figure}

Restricting to \(\T'\simeq BC_3\), we find that for \(h\le\infty\) and \(a>0\)
\begin{equation}\label{eq:markedgroup}
  H^{2a}(\M_h,\T';\Z)=3\Z e^a\ \subset H^{2a}(\M_h;\Z).
\end{equation}
For \(e^a\) restricts to a generator and \(H^{2a-1}(\T';\Z)=0\). We shall use the same notation for these unique relative lifts and their pullbacks, the lifts always being taken before the change of base. Note that if \(a\ge h\), this subgroup has order \(L_h/3\).

In the universal case, restriction to marked wheels gives the isomorphism
\[
   \ker\big(H^{2a}(\B^\infty;\Z)\to H^{2a}(\T;\Z)\big)
       \ \xrightarrow{\ \cong\ }\ 6\Z e^a,\qquad a\ge2.
\]
Indeed, \(H^{2a}((\B^\infty)_R,\T_R;\Z)=0\). For, by Lemmas~\ref{lem:squares} and~\ref{lem:contractions}, restriction from \(BS_3\) to \(\T_R\simeq BC_3\vee BC_2\) detects integral cohomology classes by the transfer argument for the two Sylow subgroups, and the wedge has no odd cohomology. So by~\eqref{eq:integration} the kernel is the image under \(\psi_{\B^\infty}\) of \(3\Z e^{a-1}\). On further restriction to \(\M_\infty\) the composite is multiplication by \(2e\) on the source, giving the required result.

The integral cohomology of \(\T\simeq BA_4\) in positive degrees is annihilated by \(6\), as follows from transfer for the subgroups \(C_3\) and \(C_2^2\) and the split additive K\"unneth formula. Thus \(6P\) vanishes there, while its restriction to \(\M_\infty\) is \(6e^2\). Hence
\begin{equation}\label{eq:six}
   6P=\psi_{\B^\infty}(3e).
\end{equation}
For finite \(h\) we write \(A=2L_h=6(L_h/3)\).

\begin{proposition}[Marked roots]\label{prop:index}
Suppose \(h<\infty\). For any \(Y\) as above and any \(j\ge1\) the universal class \(P\) satisfies
\begin{equation}\label{eq:relativeformula}
  A P^j=\psi_Y(L_h e^{2j-1}).
\end{equation}
If \(x\) is a lift of the oriented integral generator of the fiber over \(Y\), with \(x^2=ux-v\), then \(T^2-uT+v\) has roots \(X_M\) and \(X_M+e\) when restricted to \(\M_Y\), and there exists a class \(X_R\in H^2(Y_R;\Z)\) with \(X_R|_{D_Y}=\pi_Y^*X_M\).
\end{proposition}
\begin{proof}
By~\eqref{eq:six} and naturality we have \(6P=\psi_Y(3e)\). Multiplying both sides by \((L_h/3)P^{j-1}\) and using linearity of \(\psi_Y\) over \(H^*(Y)\) and the identity \(P|_{\M_Y}=e^2\) gives~\eqref{eq:relativeformula}. Note that \(e^{2j-2}\cdot3e=3e^{2j-1}\) in relative cohomology, by uniqueness in~\eqref{eq:markedgroup} before pulling back.

Assume now that there exists a class \(x\) on the incidence sphere
diagram \(S_Y\to Y\) lifting the oriented generator of the fiber.
Then \(x-x_0\) integrates to zero over \(\M_Y\), so by
Proposition~\ref{prop:gysin} there is a unique class
\(X_M\in H^2(\M_Y;\Z)\) such that \(x_0=x-X_M\).
Substituting into \(x_0^2=ex_0\) gives
\[
    u|_{\M_Y}=2X_M+e,\qquad v|_{\M_Y}=X_M(X_M+e).
\]

Distinguish one name, say \(b\), and consider the threefold cover
\(\rho:\widehat Y_R\to Y_R\) obtained by dividing the naming cover
by the stabilizer of that name. As in Theorem~\ref{thm:circle}, for
a string with composite \(\alpha:V\to W\) and a lifted coloring
chain \(f_0<\cdots<f_m\) we take the simplex spanned by
\((f_m\alpha)^{-1}(b)\). This depends only on the distinguished
name, and deleting \(f_m\) can only enlarge it. It is nonempty
and uncharged, since each basis contains all three names
(Lemma~\ref{lem:partial}). Hence we get natural maps
\[
    \widehat Y_R\ \xleftarrow{\ \sim\ }\ J_b\longrightarrow S_Y,
\]
the arrow to the left being an equivalence since the chosen simplices
are contractible. Denote by \(t\in H^2(\widehat Y_R;\Z)\) the pullback
of \(x\) via these maps.

Since the rim transposition fixes the name of the pole and
interchanges the other two, the cover over \(D_Y\) splits as
\(D_Y\sqcup\wt D_Y\). The chosen simplices lie respectively in
the pole simplex and the rim simplex of the initial wheel.
So \(t\) is pulled back from \(X_M\) on the first part and
from \(X_M+e\) on the second. Hence, by naturality and additivity
of transfer,
\[
   (\tr_\rho t)|_{D_Y}
      =\pi_Y^*\big(X_M+2(X_M+e)\big)=\pi_Y^*(2u-X_M).
\]
Define \(X_R=2u-\tr_\rho t\), pulling \(u\) back to \(Y_R\).
\end{proof}
\subsection{Extending circle classes and the metric obstruction}\label{sec:jet}
It follows from exactness of~\eqref{eq:integration} that \(\psi_Y\)
kills any class obtained by integrating along \(\pi_Y\) a relative
circle class which extends to \((Y_R,(\T_Y)_R)\). We include all
wheels in the relative subspace before filtering by arity.
Note that the relative hypothesis is necessary here. The naming
class \(\theta\) already exists on \(\B_R\), but all its positive
powers are nonzero on the midpoint summand \(BC_2\) of \(\T_R\)
(Lemma~\ref{lem:squares}).

\begin{proposition}[Extension from the marked circle]\label{prop:primitive}
Suppose that \(\B\) contains \(W_l\), where \(l=2b+1\) and
\(2\le b\le h<\infty\), and contains no reduced nonwheel of arity
\(l+3\) with \(W_l\) as a restriction. Then the unique relative lift
of \(\theta^{2b-1}|_{D_h}\) in \(H^{2b-1}(D_h,D_1;\F_2)\) extends
to \((\B_R,\T_R)\). If \(b=h\), the top integral class extends as well.
\end{proposition}
\begin{proof}
Set \(k=l-2=2b-1\) and let \(C=\F_2\), or \(C=\Z\) if \(b=h\).
Let \(\mathcal U\) be the family of tables in \(\B\) with no \(W_l\)
restriction, and set \(X=\mathcal U_R\cup\W_R\). Both families are
closed under nonzero pullback. Indeed, every copy of the reduced \(W_l\)
maps injectively under any table arrow, and a wheel retains a mandatory
row. So any string ending in either family lies entirely in it.

We claim that \(H^{k+1}(\B_R,X;C)=0\). By Lemma~\ref{lem:layers},
only reduced nonwheels \(D\) containing \(W_l\) can contribute.
Such a \(D\) has at least one more letter than \(W_l\), so its arity
\(r\) is at least \(l+2\). If equality holds, the shift \(r-4\)
is \(k\). By Theorem~\ref{thm:roots}, \(\Gamma_D\) is a tree
and \(G_D\) has order one or three. So \((\Gamma_D)_{hG_D}\simeq BG_D\),
and the orientation line is trivial since \(G_D\) has odd order.
As \(C\) has no \(3\)-torsion, the contribution in degree \(k+1\) is
\[
  H^1(BG_D;C)=\operatorname{Hom}(G_D,C)=0.
\]
The hypothesis excludes arity \(l+3\), and all larger shifts exceed
\(k+1\). Stabilization now proves the claim.

Deleting adjacent rim pairs shows that \(\mathcal U\cap\W=\W_{b-1}\).
We now apply the triple sequence for \(\mathcal U_R\subset X\subset\B_R\),
excision and Lemma~\ref{lem:squares} to obtain
\[
  H^k(\B_R,\mathcal U_R;C)\twoheadrightarrow H^k(X,\mathcal U_R;C)
  \cong H^k(\W_R,(\W_{b-1})_R;C)
  \cong H^k(D_h,D_{b-1};C).
\]
By Theorem~\ref{thm:circle}, \(D_{b-1}\) and \(D_1\) have zero
cohomology in degrees \(k-1,k\). So passing to absolute cohomology
identifies both the last group and \(H^k(D_h,D_1;C)\) with
\(H^k(D_h;C)\). Since \(\T\subset\mathcal U\), passing from
\(\mathcal U_R\) to \(\T_R\) by naturality gives the desired extensions.
\end{proof}

We now return to the family \(\B_s\) of metric tables in \(\CP^n\) and to the stage~\eqref{eq:stage}. Once we have identified \(2h+1\) as the length of the longest metric rim, Proposition~\ref{prop:index} gives \(AP^a=\psi_Y(L_he^{2a-1})\) for \(Y=B_s\) and \(a=\lceil h/2\rceil\). The class on marked wheels which occurs on the right is already zero if \(h\) is odd, whereas if \(h\) is even it is the integral of a top class on \(D_h\). The table below lists all the extensions needed for Theorem~\ref{thm:jet}, in particular those for the divisibility statement. For each arity \(r\) in the final column we must exclude reduced nonwheels of that arity having \(W_{r-3}\) as a restriction (Proposition~\ref{prop:primitive}).
\begin{center}
\small
\begin{tabular}{@{}lll@{}}
\toprule
Stage & Class on \(D_h\) & Arity \(r\)\\
\midrule
\(h\) even & Integral top class in degree \(2h-1\) & \(2h+4\)\\
\(h\ge3\), \(h+1\) a power of two
 & Integral top class in degree \(2h-1\) & \(2h+4\)\\
 & Mod~\(2\) class \(\theta^{2h-3}\) & \(2h+2\)\\
\bottomrule
\end{tabular}
\end{center}
For the last two rows, Corollary~\ref{cor:delete} allows us to
reduce both exclusions to the smaller arity.

\begin{theorem}[Metric obstruction]\label{thm:metric}
Let \(q\ge3\) be an odd number or a power of two. Set \(M=2q+1\),
and let \(m_*=M-2\) if \(q\) is odd and \(m_*=M-4\) if it is a
power of two. Suppose we have a finite list of diameter
\(<s\le b_M\) in some complex projective space.
\begin{enumerate}
\item Then any wheel occurring as a restriction has rim length \(l\) with \(b_l<s\).
\item Also, no reduced nonwheel occurring as a restriction on \(m_*+3\) letters can have \(W_{m_*}\) as a restriction.
\end{enumerate}
\end{theorem}

Both statements continue to hold if the list has repeated entries. By Corollary~\ref{cor:delete} and (ii), all nonwheels containing \(W_{m_*+2}\) are also excluded.

\begin{proof}[Proof of Theorem~\ref{thm:jet} from the metric obstruction]
Under the charged-face functor \(Y=B_s\) maps to \(\B_s\). For part~(i) take any odd \(q>h\). Then \(s\le b_{2h+3}\le b_{2q+1}\), so the longest rim occurring in \(\B_s\) has length \(2h+1\). This is realized by the regular pyramid on a projective line (Lemma~\ref{lem:projection} and the odd-gap test of Theorem~\ref{thm:circle}). Apply Proposition~\ref{prop:index} with \(x=\xi\), which is the oriented generator by Lemma~\ref{lem:zero}. For \(i>0\) write \(\lambda_i=L_h e^i\) in the relative group~\eqref{eq:markedgroup} and use the same notation for its pullback to \((\M_Y,\T'_Y)\). Then by Theorem~\ref{thm:circle}, \(\lambda_i=0\) for \(i\ge h\).

\stage{The top integral class}
Suppose \(h\) is even, or \(h\ge3\) and \(h+1\) is a power of two. Take \(q=h+1\), so \(M=2h+3\) and \(s\le b_M\). If \(h\) is even then \(m_*=2h+1\) and part~(ii) gives the exclusion for arity \(2h+4\). In the second case \(m_*=2h-1\), so part~(ii) gives the exclusion for arity \(2h+2\), and Corollary~\ref{cor:delete} gives it for \(2h+4\). In either case, by Proposition~\ref{prop:primitive} with \(b=h\) we can extend the top integral class of \(D_h\) relative to the tetrahedra. Choose its sign so that it integrates to \(\lambda_{h-1}\) (Theorem~\ref{thm:circle} and injectivity in~\eqref{eq:markedgroup}). Pulling back and using exactness in~\eqref{eq:integration}, we find \(\psi_Y(\lambda_{h-1})=0\).

For any \(h\), write \(a=\lceil h/2\rceil\). By~\eqref{eq:relativeformula}, \(AP^a=\psi_Y(\lambda_{2a-1})\). If \(h\) is odd then \(2a-1=h\), so the argument of \(\psi_Y\) vanishes. If \(h\) is even then \(2a-1=h-1\), so the value is zero by the calculation of the top class. This completes the proof of the first statement.

\stage{The extra factor of two}
If \(d+1\) is a power of two then \(h=d=2a-1\ge3\). Multiplying~\eqref{eq:relativeformula} with \(j=a-1\) by \(u\) and using \(u|_{\M_Y}=2X_M+e\), we obtain
\[
   AuP^{a-1}=2\psi_Y(X_M\lambda_{h-2})+\psi_Y(\lambda_{h-1})
        =2\psi_Y(X_M\lambda_{h-2}).
\]

By part~(ii) of the metric obstruction and Proposition~\ref{prop:primitive} with \(b=h-1\), the relative lift of \(\theta^{2h-3}\) on \(D_h\) extends modulo \(2\). It integrates to \(\bar e^{h-2}=\bar\lambda_{h-2}\) by \eqref{eq:dring}, \(\pi_!\theta=1\) and the fact that \(L_h\) is odd. Since \(H^{>0}(\T';\F_2)=0\), this holds in relative cohomology as well. Pull the extension back to a class \(\eta\) on \((Y_R,(\T_Y)_R)\). By Proposition~\ref{prop:index} we have
\[
  (\pi_!\,\mathrm{res})(\bar X_R\eta)
     =\bar X_M\,\bar\lambda_{h-2}.
\]
By~\eqref{eq:integration} and the coefficient sequence for reduction
modulo \(2\), we have \(\psi_Y(X_M\lambda_{h-2})\in 2G\), where
\(G=H^{4a-2}(Y;\Z)\). So
\[
    AuP^{a-1}\in 4G\cap L_hG=4L_hG=2AG,
\]
by B\'ezout, since \(L_h\) is odd. We need no cancellation in \(G\).
\end{proof}

In particular, for \(X_4\) at \(h=d=3\) we get \(AuP\in 2A H^6(B_s;\Z)\).
Since \(m_4=2\), it follows from the expansion \(A h_3=2Auv+AuP\)
in Section~\ref{sec:translation} that the left side vanishes modulo
\(Am_4\).

\stage{The rim lengths to check}
For wheels the bound in each row follows from Corollary~\ref{cor:wheel}.
For the nonwheels to be excluded in Theorem~\ref{thm:metric}(ii),
the diameter bound \(<s\le b_M\) gives moduli strictly greater than
\(c_M=1/(2\cos(\pi/(2M)))\). Read the paired entries in order.
\begin{center}
\small
\begin{tabular}{@{}lllll@{}}
\toprule
\(q\)&\(M\)&\(m_*\)&\(c_M\)&Nonwheel exclusion\\
\midrule
\(3,4\)&\(7,9\)&\(5\)&\(c_7,c_9\)&Theorem~\ref{thm:short} at \(c_9\)\\
\(5\)&\(11\)&\(9\)&\(c_{11}\)&Corollary~\ref{cor:oneedge} at \(c_{11}\)\\
\(7,8\)&\(15,17\)&\(13\)&\(c_{15},c_{17}\)&Corollary~\ref{cor:oneedge} at \(c_{17}\)\\
\(\ge9\)&\(2q+1\)&\(M-k_0\)&\(c_{2q+1}\)&Corollary~\ref{cor:oneedge} and Theorem~\ref{thm:aggregate}, then Section~\ref{sec:final-comparison}\\
\bottomrule
\end{tabular}
\end{center}
In the final row \(k_0=2\) if \(q\) is odd, and \(k_0=4\) if \(q\)
is a power of \(2\). Since \(c_M\) decreases as \(M\) increases,
it suffices to check the exclusion for the larger index of each pair.
\section{An angular sum for wheels}\label{sec:wheel}

The total angle available around the rim of a wheel is \(\pi\). We will
estimate the contributions to this from individual steps around the rim,
and from the rotation and projected width of the rim arc corresponding to
one additional letter. Estimates on the turn of this arc are made in
Sections~\ref{sec:triangle} and~\ref{sec:fan}, by subdividing an
appropriate triangle into three sub-triangles. In
Section~\ref{sec:poles} we then vary \(P\) so that the arc corresponding
to the unchanged part of the rim alone requires an angle greater than
\(\pi\), which completes the proof of Theorem~\ref{thm:metric}. From here
on, Sections~\ref{sec:wheel}--\ref{sec:poles} reset notation independently
of Sections~\ref{sec:intro}--\ref{sec:circle}, so that for example
\(A,B,H,P\) all denote local metric or angular quantities, having no
relation to cohomology classes.

\begin{center}
\small
\begin{tabular}{@{}ll@{}}
\toprule
\multicolumn{2}{@{}l}{\textsc{Standing notation for Sections~\ref{sec:wheel}--\ref{sec:poles}}}\\
\midrule
\(1/2<c<1\) & Lower bound on rim moduli, with \(a=c^2,\ b=1-a\)\\
\(\delta=a-(1-c)/2,\quad\zeta=a/b\) & Margin in squared spoke and ratio of squared components\\
\(\Delta=2\arccos(1/(2c))\) & Step at equal tight spokes, \(\pi/M\) for \(c=c_M\)\\
\(K_{ij}=\ang{d_i}{d_j},\quad p_{ij}=\Arg K_{ij}\) & Normal product and argument in rim order (Section~\ref{sec:turn})\\
\(A(s,t),\quad\alpha(s)=A(s,s)\) & Step bound at squared spokes \(s,t\) and its diagonal\\
\(F(s)=\alpha(s)^2/\Delta^2\) & Normalized squared angle in Section~\ref{sec:poles}\\
\bottomrule
\end{tabular}
\end{center}
With the above exceptions, notation will be local to each argument.
In particular, in \(A(s,t)\) we treat \(s\) and \(t\) as the squares
of the spoke lengths. The scale \(s\) of Theorem~\ref{thm:metric}
reappears only when we come to bound the diameter. In the subdivision
arguments \(F\) is a phase, \(B\) a projected angle, and \(d\) their
weighted difference.

For odd \(m\ge3\), let \(\omega_m=\pi/m\),
\(H_m=\sin^2(\omega_m/2)\) and
\(c_m=1/(2\sqrt{1-H_m})=1/(2\cos(\omega_m/2))\).
Then \(2\arccos c_m=b_m\), and if \(c=c_M\) then \(\Delta=\pi/M\).

Let \(W\) be a wheel with pole \(P\) and rim vertices \(v_i\),
the indices taken modulo \(m\). We allow the lower bounds \(s_i\) on the
squared spoke lengths to vary from vertex to vertex, and ask what
can be deduced if
\[
  |\ang{v_i}{v_j}|\ge c\quad(i\ne j),\qquad
  |\ang P{v_i}|^2\ge s_i.
\]
From \(1/2<c<1\) and
\begin{equation}\label{eq:cut}
  0<s_i<1,\qquad \sqrt{(1-s_i)(1-s_j)}-\sqrt{s_i s_j}<c\quad(i\ne j)
\end{equation}
it follows that the phases of all triples avoid the cut. Select
three rays including \(P\), with representatives having positive
\(P\)-component. If the inner product of the other two were real
and nonpositive, the modulus of the third edge would be no greater
than the left-hand side of~\eqref{eq:cut}, a contradiction. A similar
argument applies if all three rays lie on the rim, using \(1-2c^2<c\).
Of course individual spoke moduli may well satisfy \(|\ang P{v_i}|<1/2\).

Define
\[
  A(s,t)=\arccos\frac{1-s-t+2st-c^2}{2\sqrt{st(1-s)(1-t)}}.
\]
If \(s,t\in(0,1/2)\) satisfy~\eqref{eq:cut} and \(c\le1/\sqrt2\),
then the angle is acute and strictly increasing in each variable.
We also have \(A_{st}<0\). Let \(u=1-2s\), \(v=1-2t\) and \(k=1-2c^2\).
Then
\[
 \cos A(s,t)=\frac{k+uv}{\sqrt{(1-u^2)(1-v^2)}}.
\]
By the cut condition this lies in \((0,1)\). Also, the first
partial derivatives with respect to \(u,v\) and the mixed partial
derivative are all positive. Indeed the two terms are obtained
by multiplying the increasing functions \(1/\sqrt{1-u^2}\) and
\(u/\sqrt{1-u^2}\) by their respective counterparts in \(v\),
with a nonnegative coefficient for the first product.
The assertions follow since \(\arccos\) is decreasing and
concave on \((0,1)\) and both changes of variable reverse order.
Write \(C_*(s)=\cos A(s,s)=b/(2s(1-s))-1\) for
\((1-c)/2<s<1/2\).

\begin{lemma}\label{lem:adjust}
If~\eqref{eq:cut} holds, we may tighten any chosen set of spokes in
a wheel, leaving \(P\), all other rays, all bounds and all charges
unchanged. If further \(|\ang P{v_i}|^2=s_i\) with \(s_i<c\)
at every rim vertex, then for a center \(V=(tP+e)/\sqrt{1+t^2}\)
with \(t\ge0\) and \(e\perp P\) we may take representatives
\[
  v_i=\sqrt{s_i}P+(-1)^i e^{i\lambda_i}\sqrt{1-s_i}(X_i e+u_i),
  \qquad X_i>0,\quad X_i^2+\norm{u_i}^2=1,\quad u_i\perp P,e,
\]
with \(\lambda_i\) strictly increasing in one sense around the rim,
by a total of \(\pi\) in one circuit.
\end{lemma}
\begin{proof}
Select one of the prescribed vertices, \(x\) say, and another rim
vertex \(y\). On the line \(xy\) maximize \(|\ang xy|\) as \(x\)
varies subject to all the bounds and charges. The feasible
set is compact by~\eqref{eq:cut} and excludes \(x=y\), since the
pair is part of a basis. If the spoke at \(x\) were slack, then
by beginning the merging motion on the uncharged rim
(Corollary~\ref{cor:contact}) we would increase the modulus.
So this spoke is tight. Repeat for the other prescribed vertices.

With all spokes tight and \(s_i<c\) throughout, choose \(V\) as
in Lemma~\ref{lem:center} so that \(|\ang V{v_i}|^2>c\) at every
rim vertex. In particular \(V\ne P\). Taking \(V\) itself as
center, we see by the same lemma that the rim together with \(V\)
is uncharged. Let \(V=(tP+e)/\sqrt{1+t^2}\) and take the above
lifts, with unit phases \(\eta_i\) in place of \((-1)^i e^{i\lambda_i}\),
initially allowing \(X_i=0\). For \(x=P\), \(y=V\) and \(d_i=s_i\),
Lemma~\ref{lem:winding} gives the displacements
\[
 t_i=\eta_i X_i\sqrt{s_i(1-s_i)/(1+t^2)}.
\]
These are all nonzero, so \(X_i>0\). Also, a rim triple completes
\(P\) if and only if the corresponding directions \(\eta_i\)
strictly surround \(0\).

Since each pair is part of such a triple, the directions are all
distinct modulo \(\pi\). Order the corresponding lines around a
half-turn and note the sign of each direction relative to the
representative of its line in this half-turn. Three directions
strictly surround \(0\) if and only if their signs alternate in
this order. So the sign changes from one direction to the next,
since each successive pair belongs to a completing triple.
As \(m\) is odd, this alternation continues across the half-turn
when all signs reverse.
Thus the completing triples are precisely those whose gaps are odd.
The order is determined up to reversal. A pair with even gap \(2j\)
belongs to \(j\) completing triples, one for each way of splitting
the gap into two odd parts. The pairs for which this number is largest
are precisely the neighbors around the rim.
\end{proof}

\subsection{Rotating the normals}

\begin{figure}[htbp]
\centering
\begin{tikzpicture}[x=1mm,y=1mm,font=\footnotesize,black,>=Stealth,
                    line cap=round,line join=round]
  \begin{scope}[scale=1.12]
    \draw[fill=black!4] (8,0) circle[radius=17mm];
    \draw[semithick,fill=black!12] (8,10) circle[radius=6mm];
    \draw[dashed,black!65] (0,0) circle[radius=15mm];
    \draw[thin] (-16,0)--(26,0);
    \draw[semithick] (0,15)--(0,0)--(12,9);
    \draw[thick] (0,0)--(8,10);
    \draw (4.8,0) arc[start angle=0,end angle={atan(5/4)},radius=4.8mm];
    \node at (6.7,2.6) {\(\rho\)};
    \fill (0,0) circle[radius=1pt] node[below left] {\(0\)};
    \fill (8,0) circle[radius=1pt] node[below] {\(\mu\)};
    \fill (8,10) circle[radius=1pt] node[above left] {\(h\)};
    \fill (12,9) circle[radius=1.2pt];
    \draw[thin] (12,9)--(16,11) node[right] {\(z\)};
    \fill (0,15) circle[radius=1.2pt] node[above left] {\(w\)};
  \end{scope}
  \node at (5,-25) {(a) The two disks and the circle \(|z|=|w|\)};
  \begin{scope}[shift={(77,-9)},scale=1.46]
    \fill[black!9] (0,0)--(16,0)--(8,10)--cycle;
    \draw (0,0)--(16,0) (0,0)--(8,10);
    \draw[thick] (0,15)--(12,9);
    \draw[dashed] (-1,-2)--(8.5,17);
    \draw (5.5,11)--(6.5,10.5)--(7,11.5);
    \draw[semithick,->] (0,0)--(14.4,6) node[right] {\(e^{i\psi}\)};
    \draw (5,0) arc[start angle=0,end angle={atan(5/12)},radius=5mm];
    \node at (6.9,1.25) {\(\psi\)};
    \fill (0,0) circle[radius=1pt] node[below left] {\(0\)};
    \fill (8,0) circle[radius=1pt] node[below] {\(\mu\)};
    \fill (8,10) circle[radius=1pt] node[below right=-1pt] {\(h\)};
    \fill (12,9) circle[radius=1.2pt] node[above right] {\(z\)};
    \fill (0,15) circle[radius=1.2pt] node[above left] {\(w\)};
  \end{scope}
  \node at (88,-25) {(b) The perpendicular bisector of \(zw\)};
\end{tikzpicture}
\caption{The two disks of Lemma~\ref{lem:polygon}.
The point \(z\) belongs to both disks, and \(w\) lies on the larger
boundary circle. Both centers are on the \(z\)-side of the bisector
in (b), so the direction of \(e^{i\psi}\) is on that side as well.}
\label{fig:two-disks}
\end{figure}
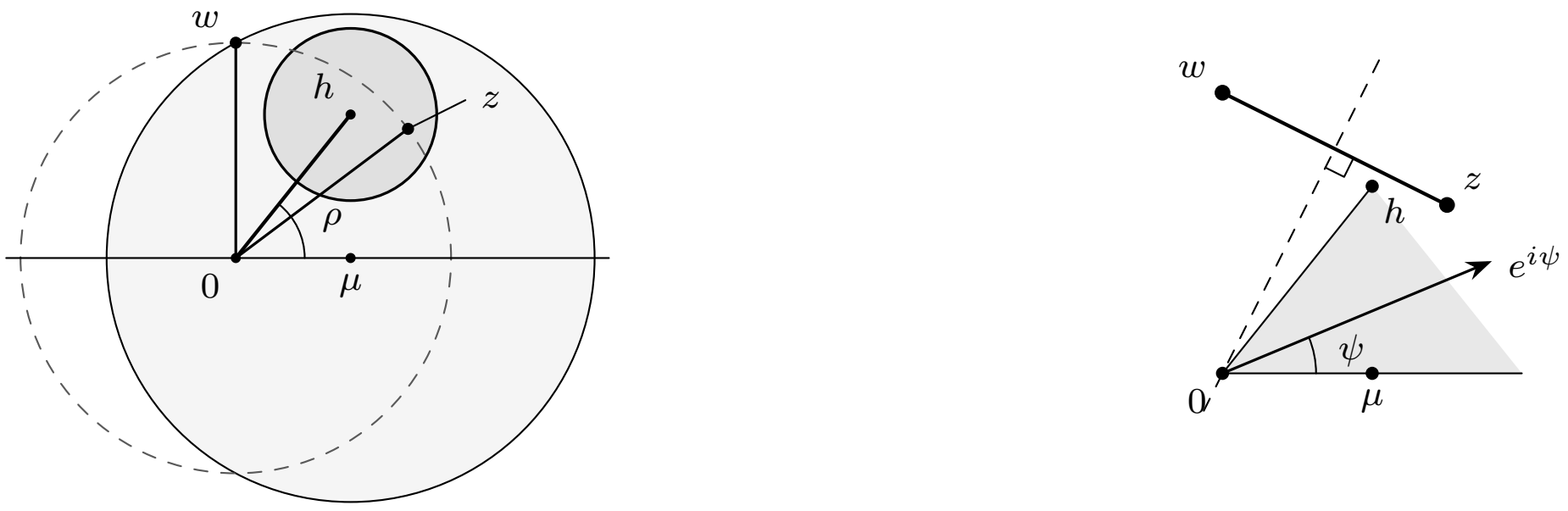

We measure distances on the real unit sphere by
\(d(u,v)=\arccos\Re\ang uv\). We wish to rotate the normal parts
of the rim vertices so that after one complete circuit the initial
normal points in the opposite direction. Any such path has length
at least \(\pi\). We first estimate the length of a single rotated
step (Figure~\ref{fig:two-disks}).

\begin{lemma}[Two disks]\label{lem:polygon}
Suppose \(u,v,e\) are unit vectors and \(\mu,\tau>0\). Define
\[
 z=\mu+\tau\ang uv,\qquad
 h=\mu+\tau\ang ue\ang ev,\qquad \rho=\Arg h .
\]
If now \(0<\rho<\pi\) and \(|\mu-\tau|<|z|<\mu+\tau\),
define \(0<\Theta<\pi\) by
\[
                  |\mu+\tau e^{i\Theta}|=|z|.
\]
Then we have \(\rho\le\Theta\) and
\[
             d(u,e^{-i\psi}v)\le\Theta-\psi
             \qquad(0\le\psi\le\rho).
\]
Equality for some \(\psi\) in the interior of its range implies
\(v=e^{i\Theta}u\).
\end{lemma}
\begin{proof}
The point \(z\) lies in the disk with center \(h\) and radius
\(R=\tau\norm{u-\ang eu e}\norm{v-\ang ev e}\).
By Cauchy--Schwarz, \(|h-\mu|+R\le\tau\), so this disk is contained
in the one with center \(\mu\) and radius \(\tau\).

Let \(w=\mu+\tau e^{i\Theta}\). On the circle of radius \(|z|\)
about the origin, the point nearest to \(h\) is \(|z|e^{i\rho}\),
which lies in the smaller disk. Since \(w\) is the upper point
of intersection of this circle with the boundary of the larger
disk, it follows that \(\rho\le\Arg w<\Theta\).

Also, since \(z\) is at least as close to both centers as \(w\)
is and \(|z|=|w|\), we have
\[
             \Re(z-w)\ge0,\qquad \Re(\ol h(z-w))\ge0 .
\]
Any direction \(e^{i\psi}\) between \(1\) and \(h\) may be written
as a nonnegative combination of the two. So
\(\Re(e^{-i\psi}(z-w))\ge0\), which gives the required distance bound.
If equality holds in an interior direction, both inequalities
above must be equalities, so \(z=w\) and \(\ang uv=e^{i\Theta}\).
\end{proof}

\begin{figure}[htbp]
\centering
\begin{tikzpicture}[x=1mm,y=1mm,font=\footnotesize,>=Stealth,line join=round]
 \coordinate (O) at (0,0);
 \coordinate (I) at (-14,14);
 \coordinate (J) at (-14,-14);
 \coordinate (A) at (9,0);
 \fill[black!9] (O)--(-17,17)--(-17,-17)--cycle;
 \draw[black!50,thin,->] (-19,0)--(19,0) node[below,black]{\(\Re\)};
 \draw[black!50,thin,->] (0,-16)--(0,17) node[above,black]{\(\Im\)};
 \draw[black!65,dashed] (-17,17)--(O)--(-17,-17);
 \draw[thick] (A)--(I)--(J)--cycle;
 \foreach \u/\v in {A/I,I/J,J/A}{
   \draw[->,thick] (\u)--($(\u)!0.56!(\v)$);
 }
 \fill (O) circle[radius=1.1pt] node[below right]{\(0\)};
 \fill (A) circle[radius=1.1pt] node[above right]{\(1\)};
 \fill (-9,0) circle[radius=1.1pt] node[above]{\(-1\)};
 \fill (I) circle[radius=1.1pt] node[left]{\(t_i\)};
 \fill (J) circle[radius=1.1pt] node[left]{\(t_j\)};
 \node at (0,-26) {(a) The displacement cone};

 \begin{scope}[shift={(56,0)}]
  \draw[fill=black!7,thick] (5,0) circle[radius=10mm];
  \draw[black!45,thin,->] (-9,0)--(18,0) node[below,black]{\(\Re z\)};
  \draw[black!45,thin,->] (0,-12)--(0,13) node[above,black]{\(\Im z\)};
  \foreach \u/\lab/\pos in {{90+44}/i/above left,30/{i+1}/above right,-90/{i+2}/below right}{
    \coordinate (p) at ($(5,0)+(\u:10mm)$);
    \draw[dashed,thin] (0,0)--(p);
    \fill (p) circle[radius=1pt] node[\pos]{\(z_{\lab}\)};
  }
  \fill (0,0) circle[radius=1pt] node[below left]{\(0\)};
  \node at (4,-19) {\(1+2t\Re z-B|z|^2\ge0\)};
  \draw[->,thick] (21,1) to[bend left=24] node[below=2pt]{\(z\mapsto z'\)} (32,1);
  \node at (24,-26) {(b) Centering the circle in Lemma~\ref{lem:circlephase}};
 \end{scope}
 \begin{scope}[shift={({2*52},0)}]
  \draw[fill=black!9,thick] (0,0) circle[radius=9mm];
  \draw[black!45,thin,->] (-12,0)--(12,0) node[below,black]{\(\Re z'\)};
  \draw[black!45,thin,->] (0,-12)--(0,13) node[above,black]{\(\Im z'\)};
  \foreach \u/\lab/\pos in {{90+26}/i/above left,21/{i+1}/above right,-71/{i+2}/below right}{
    \draw[dashed,thin] (0,0)--(\u:9mm);
    \fill (\u:9mm) circle[radius=1pt] node[\pos]{\(z'_{\lab}\)};
  }
  \fill (0,0) circle[radius=1pt] node[below left]{\(0\)};
  \node at (0,-19) {\(|z'|\le G^{-1/2}\)};
 \end{scope}
\end{tikzpicture}
\caption{In (a) the triangle \(1,t_i,t_j\) winds once around \(0\).
The shaded cone contains \(-1\). In (b) a real rotation centers the
circle and preserves its boundary orientation.}
\label{fig:wheel-winding}
\end{figure}
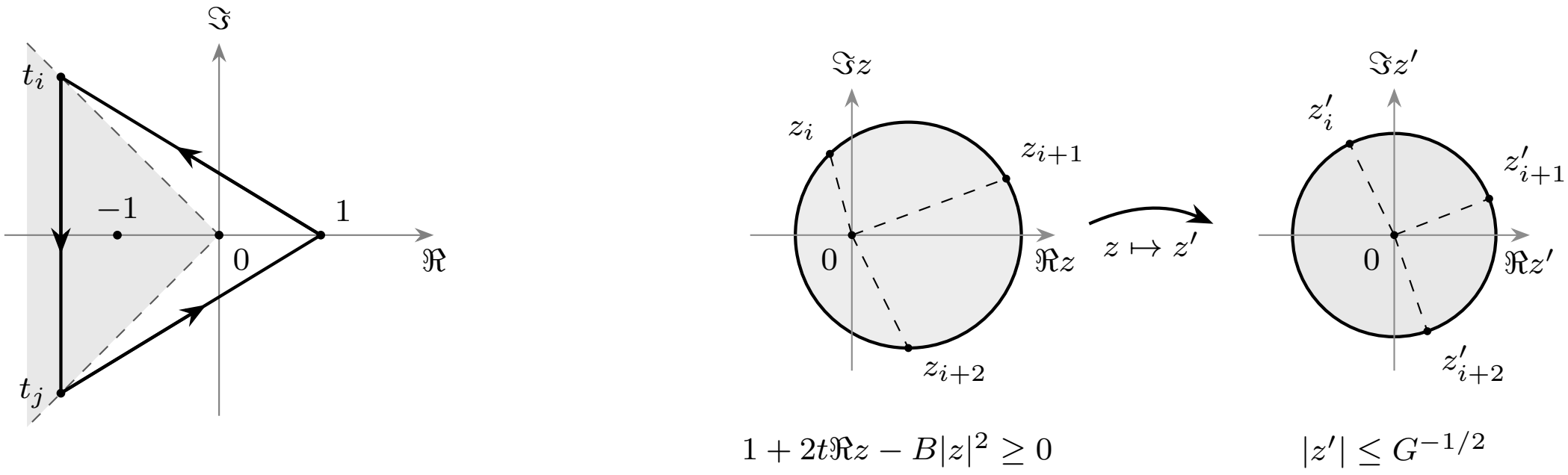

To apply the lemma we first bound from below the sum of
the available rotations \(\rho\) by varying the center of a disk
on a projective line (Figure~\ref{fig:wheel-winding}).

\begin{lemma}\label{lem:circlephase}
Suppose that \(\lambda_i\) is strictly increasing and satisfies \(\lambda_{i+m}=\lambda_i+\pi\), and set \(\theta_i=\lambda_{i+1}-\lambda_i\). Let \(d_i>0\) be \(m\)-periodic and satisfy, for some \(t\ge0\), \(g>1\), and \(g\ge 2\cos\omega_m\),
\[
  d_i^2+2t(-1)^i\cos\lambda_i\,d_i>B,\qquad B=g+(g-1)t^2.
\]
Then
\[
  \sum_i\Arg(d_i d_{i+1}-e^{-i\theta_i})<\pi.
\]
\end{lemma}
\begin{proof}
\stage{Move to the boundary}
Each term decreases strictly with \(d_i d_{i+1}\). Replace each
\(d_i\) by the positive root \(r_i\) of the corresponding equality
and set \(\gamma_i=\lambda_i-i\pi\),
\(z_i=e^{i\gamma_i}/r_i\). Then each \(z_i\) lies on the boundary
of the disk
\[
 1+2t\Re z-B|z|^2\ge0
\]
in Figure~\ref{fig:wheel-winding}(b). Since
\(1+\ol z_i z_{i+1}=1-e^{i\theta_i}/(r_i r_{i+1})\),
the enlarged sum is \(-\sum_i\Arg(1+\ol z_i z_{i+1})\).

\stage{Center the disk}
A suitable real rotation diagonalizes the defining Hermitian form
\(|X+tY|^2-(B+t^2)|Y|^2\), whose eigenvalues we denote by
\(b_0,-b_0G\), with \(b_0>0\). Since \(b_0\le1+t^2\), we see
from the trace that
\[
 G=1+(B-1)/b_0\ge g.
\]
Writing the rotated lift as \(a(z)(1,z')\), we obtain the new
disk \(|z'|\le G^{-1/2}\), with \(a(z)\ne0\) throughout the
original disk. Also, the induced holomorphic map preserves boundary
orientation. So the clockwise turns \(\delta_i\) from \(z_i'\)
to \(z_{i+1}'\) on the new boundary sum to \((m-1)\pi\), just as
the decrements \(\pi-\theta_i\) about \(0\) did on the original
disk. Any two consecutive turns still sum to less than \(2\pi\).

Define \(\theta_i'=\pi-\delta_i\) and \(p_G(u)=\Arg(G-e^{-iu})\).
We then have
\[
 -\sum_i\Arg(1+\ol z_i z_{i+1})=\sum_i p_G(\theta_i').
\]
For in the identity
\(1+\ol z_i z_{i+1}=\ol{a(z_i)}a(z_{i+1})(1-e^{i\theta_i'}/G)\)
the arguments of the factors \(a\) telescope if we choose any
continuous argument on the disk. It suffices to check edge by edge
that neither pairing crosses the branch cut. To do this, keep the
first endpoint fixed and move the second clockwise from the first
along the original boundary. Once the endpoints separate, the
original pairing has negative imaginary part, while the new pairing
has positive real part throughout.

\stage{Average adjacent turns}
The \(\theta_i'\) all lie in \((-\pi,\pi)\) and sum to \(\pi\).
Some may be negative, but each pair of consecutive terms has
positive mean. Now \(p_G'(u)=(G\cos u-1)/(G^2-2G\cos u+1)\) is
decreasing in \(|u|\). So \(p_G(v+w)+p_G(v-w)\) is decreasing in
\(w>0\) for \(v>0\) and \(v+w<\pi\). In particular, replacing each
of two consecutive terms by their mean cannot decrease the sum.
Since all the means are positive, concavity on \((0,\pi)\) gives
\[
 \sum_i p_G(\theta_i')\le
 \sum_i p_G\big((\theta_i'+\theta_{i+1}')/2\big)
 \le m p_G(\omega_m)\le\pi,
\]
since \(G-\cos\omega_m\ge\cos\omega_m\).
\end{proof}

\begin{theorem}\label{thm:sharpsteps}
Let \(1/2<c\le1/\sqrt2\). Suppose \(W\) is an odd wheel with all
rim moduli at least \(c\), and that the lower bounds \(0<s_i<1/2\)
on the squared spoke lengths satisfy~\eqref{eq:cut} and
\(2s_i\cos\omega_m\le c\). Write
\[
  \mu_i=\sqrt{s_i s_{i+1}},\qquad
  \tau_i=\sqrt{(1-s_i)(1-s_{i+1})},\qquad
  \alpha_i=\arccos\frac{\mu_i^2+\tau_i^2-c^2}{2\mu_i\tau_i}.
\]
Then \(\sum_i\alpha_i\le\pi\). Furthermore, equality holds if and only if
\[
  v_i=\sqrt{s_i}P+(-1)^i e^{i\lambda_i}\sqrt{1-s_i}\,e,
  \qquad \lambda_{i+1}-\lambda_i=\alpha_i,\qquad
  \lambda_{i+m}=\lambda_i+\pi,
\]
for appropriate lifts, some choice of direction around the rim
and a common unit vector \(e\perp P\). In the equality case all
spokes and all chords joining consecutive rim vertices are tight.
\end{theorem}
\begin{proof}
By Lemma~\ref{lem:center}, for every uncharged \(m\)-rim there
is a center \(V\) such that
\[
 |\ang V{v_i}|^2>c_0=\sqrt{c^2+(2-1/c)(1-c^2)/m}>c
 \qquad\text{for every }i.
\]

In fact we shall prove the sum bound with \(2s_i\cos\omega_m\le c\)
replaced by the weaker condition \(g\max_i s_i\le c_0\) for some
\(g>1\) with \(g\ge2\cos\omega_m\). In particular this covers
\(m=3\), with \(g\) close to \(1\). Since \(c_0>c\), we could
increase any originally slack bound slightly, thereby increasing
the sum. So all the original spokes must be tight if equality is
to hold.

Tighten all spokes as in Lemma~\ref{lem:adjust}. For the resulting
rim choose a center \(V\) as above and take the corresponding
lifts. Write \(\theta_i=\lambda_{i+1}-\lambda_i\), so that
\(\sum\theta_i=\pi\), and let
\[
 d_i=\sqrt{(1-s_i)/s_i}\,X_i,\qquad
 h_i=\Arg(d_id_{i+1}-e^{-i\theta_i}).
\]
Then by the inequality for the center
\[
 d_i^2+2t(-1)^i\cos\lambda_i\,d_i>
 c_0(1+t^2)/s_i-t^2\ge g+(g-1)t^2 .
\]
So \(\sum h_i<\pi\), by Lemma~\ref{lem:circlephase}.

\stage{The path to the antipode}
Conjugate all the above lifts and the reference vector \(e\).
Denote the resulting unit normals, including their phases, by
\(n_i\). Then \(n_m=n_0\), and their projections onto the conjugate
of \(e\) advance by \(\pi-\theta_i\). So on step \(i\) the two
centers of Lemma~\ref{lem:polygon} are \(\mu_i\) and
\[
 \mu_i\big(1+d_i d_{i+1}e^{i(\pi-\theta_i)}\big),\qquad
 \rho_i=\pi-\theta_i-h_i>0
\]
where \(\rho_i\) is the argument of the second center.
The step modulus is at least \(c>\tau_i-\mu_i\) and, since the
projected directions differ, strictly less than \(\mu_i+\tau_i\).
So the comparison angle satisfies \(\Theta_i\le\pi-\alpha_i\).

Since \(\sum\rho_i>(m-2)\pi\), we may select \(0<\psi_i<\rho_i\)
with sum \((m-2)\pi\). Rotate each \(n_i\) by
\(-\sum_{j<i}\psi_j\). The resulting path runs from \(n_0\)
to \(-n_0\) since \(m\) is odd. So
\[
 \pi\le\sum_i d(n_i,e^{-i\psi_i}n_{i+1})
 \le\sum_i(\Theta_i-\psi_i)
 \le 2\pi-\sum_i\alpha_i .
\]
If equality holds, then \(\Theta_i=\pi-\alpha_i\) and
\(n_{i+1}=e^{i\Theta_i}n_i\) for each step. Projecting onto the
center direction gives \(\Theta_i=\pi-\theta_i\). Undoing the
conjugation, we obtain the desired lifts with a common normal
and with all successive chords tight.

Conversely, if the lifts are as described with \(\sum_i\alpha_i=\pi\),
then they are \(m\)-periodic and all spokes and successive chords are
tight. Consider any other pair of rim vertices. Number the rim
so that the odd gap between them runs from \(0\) to \(h\), with
\(3\le h<m\). The sum of the first and last turns alone exceeds
the angle required by the chord. Let \(p=\min(s_0,s_{h-1})\) and
\(q=\min(s_1,s_h)\). Since the two index pairs are disjoint,
\((p,q)\) satisfies~\eqref{eq:cut}, as does the whole rectangle
up to \((s_0,s_h)\). Integrating \(A_{st}\le0\) and using
monotonicity gives
\[
 A(s_0,s_h)+A(p,q)\le A(s_0,q)+A(p,s_h)
 \le\alpha_0+\alpha_{h-1}.
\]
So the angle turned through over this gap lies strictly between
\(A(s_0,s_h)\) and \(\pi\). Since the signs at the two ends are
opposite, the chord modulus increases with the turn and so is
strictly greater than \(c\). Also
\(|\ang e{v_i}|^2=1-s_i>1/2\), so by Lemma~\ref{lem:center} the
rim together with \(e\) is uncharged. Applying Lemma~\ref{lem:winding}
with \(P,e\) and \(d_i=s_i\), we recover the wheel from the
directions \((-1)^i e^{i\lambda_i}\).
\end{proof}

\begin{corollary}\label{cor:wheel}
The largest attainable common lower bound on all pairwise moduli
of a wheel \(W_m\) is \(c_m\). Fix \(c\le c_m\) above one half.
If all rim moduli are at least \(c\), then the largest possible
value of the minimum squared spoke length is
\[
  s_*=\frac12\left(1-\sqrt{\frac{c^2-H_m}{1-H_m}}\right).
\]
Up to choice of phases and sense of traversal around the rim,
this maximum is attained only by the regular projective line model
with lifts \(v_j=\sqrt{s_*}P+(-1)^j e^{ij\pi/m}\sqrt{1-s_*}\,e\).
In particular, \(m\arccos C_*(s)\le\pi\) for any common lower bound
\(a\le s<1/2\) on the squared spoke lengths in such a realization.
\end{corollary}
\begin{proof}
For \(s<1/2\) the unique solution of \(A(s,s)=\pi/m\) is \(s=s_*\).
This decreases with \(c\) and equals \(c_m^2\) when \(c=c_m\),
so \(s_*\ge c^2\) and the cut condition holds. It remains to check
that \(2s_*\cos\omega_m\le c\), as required in
Theorem~\ref{thm:sharpsteps}. This is clear if \(m=3\).
Otherwise, by monotonicity, it suffices to check the case \(c=1/2\).
Let \(H=H_m<1/4\). We need only verify
\[
 \sqrt{\frac{1-4H}{1-H}}>\frac{1-4H}{1-2H},
 \qquad (1-2H)^2-(1-4H)(1-H)=H>0.
\]
Attainment and uniqueness follow from the equality statement in
Theorem~\ref{thm:sharpsteps}. In particular, taking \(c=c_m\), there can
be no strict improvement of all pairwise bounds simultaneously, and for
any \(c\le c_m\), monotonicity gives the final statement.
\end{proof}

\subsection{Rim lengths}\label{sub:spokegain}
We now consider rims whose odd length \(m\) lies just below
the odd index \(M\), in the range
\begin{equation}\label{eq:longrange}
  c=c_M,\qquad 2\le k_0=M-m\le 2(M-11)/7 .
\end{equation}
This includes \(k_0=2\) for \(M\ge19\) and \(k_0=4\) for \(M\ge25\).
We shall show that there are no reduced one-letter extensions of
such rims, and hence no nonwheels containing them.

\subsection{Two more letters}

First we describe the only seven-rim configuration we shall need.
It may arise by shortening the given rim or by moving the pole to
a rim vertex.

\begin{lemma}\label{lem:twoextra}
Suppose we have a reduced nonwheel on \(m+3\) letters containing
\(W_m\), with \(m\ge7\), but no reduced extension of \(W_7\) with
four active positions. Then some pair \(P,Q\) is completed to a
basis by a unique pair \(A,B\). The \(m-1\) letters other than
\(P,Q,A,B\), together with \(B\), form an \(m\)-rim about each
of \(P,Q\) and contain a common \((m-2)\)-rim avoiding \(A,B\).
\end{lemma}
\begin{proof}
No larger wheel can occur, since it would involve all the letters.
Furthermore, in any reduced one-letter extension of \(W_m\) the block
of active letters has length two. For otherwise, taking the first
four active and the first three ordinary letters gives the excluded
configuration by Lemma~\ref{lem:block}. Indeed, the new gaps
\(L-3\) and \(m-L-2\) are both odd. By Lemma~\ref{lem:extension}
we may select a wheel \(W\) with pole \(P\) admitting such an
extension by \(Q\). Let \(R\) be the remaining letter and write
\(m=2h+1\). Then by~\eqref{eq:toggle}, on deleting the marked pair
we obtain an \((m-2)\)-rim about each of \(P\) and \(Q\). Since
\(m-2\ge5\), neither pole can be a root. By Theorem~\ref{thm:roots}
there are at least three roots, at least two of them on the rim
of \(W\). Select one of these, \(o\) say, distinct from any letter
copied on \(W\) by \(R\).

Consider a word for the whole table ending in \(o\), and restrict
it to \(W\cup\{Q\}\). As in the proof of Lemma~\ref{lem:block},
it follows that \(P,Q\) are of the same color. On the rectangle of
the other two color classes, \(F=f_P\) is given by the
staircase~\eqref{eq:stair}, and \(H=f_Q\) differs from \(F\) only
in the marked entry. In particular, this entry does not involve \(o\).

\stage{An extra row or column}
If \(R\) is in one of the rim classes we may assume, interchanging
the two classes if necessary, that \(R\) provides an additional
row. This row is nonzero in \(F\), since otherwise \(R\) would
copy \(o\) on \(W\). So it duplicates an existing row, as all
nonempty final segments of the intrinsic column order already
occur in the staircase.

Either member of this duplicated pair yields a wheel \(W_m\) around
\(P\). Further, for either choice \(H\) differs from \(F\) in at most
one cell. At least one of the original diagonal entries must still
be one in \(H\), since \(h\ge3\). Thus \(Q\) either copies \(P\)
by the twin test or provides a reduced extension altering just
one cell.

These duplicated rows must differ in \(H\). A change elsewhere would
leave both unaltered. Nor can both change, since \(H,F\) are comparable
and there is only one way of altering a final segment by one cell in
a given direction. Thus the single alteration, say \(AB\), uniquely
completes \(P,Q\). Choosing the unchanged row yields an \(m\)-rim
common to both poles, with the copy of \(A\) adjacent to \(B\).
Removing these two neighbors gives the desired shorter common rim.

\stage{A third parallel level}
Otherwise \(f_R\) is a third distinct nonzero level on the original rectangle. By the twin test the extension of \(W\) by \(R\) is reduced, so \(f_R\) must differ from \(F\) in just one cell. No basis contains \(P,Q,R\). With \(o\) this follows from their common color. Without \(o\) it follows by parity at \(o\), since every triple from \(P,Q,R,i\) repeats a color. So \([QRij]=[PQij]+[PRij]\) modulo two on the rim. The two marks are distinct and are the only edges of \(G(QR)\), so they meet by the chain property. As both are rim edges, we may orient and number the rim so that \(Q\) marks \(01\) and \(R\) marks \(12\).

Take six consecutive rim letters \(u,v,w,0,1,2\).
For \(x=1,w\) define \(T_x=([uxsc])\) with rows \(s=Q,P,R\)
and columns \(c=v,0,2\). Then the odd-gap rule and~\eqref{eq:toggle}
yield
\[
  T_1=\begin{pmatrix}1&0&0\\1&1&0\\1&1&1\end{pmatrix},
  \qquad
  T_w=\begin{pmatrix}1&0&0\\1&0&0\\1&0&0\end{pmatrix}.
\]
Between them these matrices account for all the bases containing
\(u\) on the nine letters.
Since no mark involves \(u\), any such basis contains exactly one
old pole. For the pole \(P\) the two other rim letters lie at odd
and then even distances from \(u\). The marks remove \(01\) for
the pole \(Q\) and add \(12\) for \(R\).

If we omit \(w\), the first matrix is just the
staircase~\eqref{eq:stair}. Thus by parity at \(u\) we have \(W_7\)
with pole \(1\) and rim \((u,v,Q,0,P,2,R)\). By the same parity
rule, the pairs completing \(1,w\) to a basis are just
\(0P,0R,2R\), corresponding to the three entries altered in
passing from one matrix to the other. But this is the block
\(0,P,2,R\) in~\eqref{eq:block}, a contradiction.
\end{proof}

\subsection{Active spokes in a metric table}\label{sec:activespokes}

We return now to rays all of whose pairwise moduli are at least \(c>1/2\), and to a reduced one-letter extension. All active spokes at \(P\) may be made to have modulus \(c\) without altering the poles or the ordinary positions. Let \(i\) be an active even index. Then the only pair completing \(i,i+2\) to a basis is \(P,i+1\). The gaps determine the only possible completion via \(P\). Since the neighborhoods of \(i\) and \(i+2\) in~\eqref{eq:block} differ only at \(i+1\), rule~\eqref{eq:toggle} cancels the corresponding completion via \(Q\). This applies in particular if \(i+2=L\). For \(i\) odd the same argument applies to \(i,i-2\), taken cyclically. Apply Corollary~\ref{cor:contact} to the chosen pair, permitting only \(x_i\) to vary. The uniqueness of the completion then forces the spoke to \(i\) to have modulus \(c\). Repeating this for each of the other active indices leaves all previously tightened spokes unchanged.

In fact we can make all consecutive active chords tight as well.
For \(L\ge4\), any active pair \(i,i+2\) has the unique completion
\(P,i+1\), by the same argument in either parity. First move \(1\)
using \(3\), then \(2\) using \(0\), thus tightening the shared chord
\(12\). Then move \(0\) using \(2\), and \(i\) using \(i-2\) for
\(3\le i<L\). This leaves every spoke and chord previously tightened
unchanged. For \(L=2\) the original two moves both tighten \(01\).

\subsection{Subdivision and the order of angles}\label{sec:turn}

Write \(s_j=|\ang P{x_j}|^2\) for the actual squared modulus of
each spoke, including the slack ones. On any proper rim interval
select lifts
\[
 x_j=\sqrt{s_j}P+(-1)^j\sqrt{1-s_j}\,d_j,\qquad
 K_{ij}=\ang{d_i}{d_j},\qquad p_{ij}=\Arg K_{ij}\quad(i<j),
\]
where \(d_j\perp P\) has norm one. Write \(\phi_{ij}=\phi(P,x_i,x_j)\).
For odd \(j-i\), the triple \((i-1,i,j)\), read cyclically, completes
\(P\). Thus \(\phi_{i-1,i},\phi_{ij},-\phi_{i-1,j}\) all have the
same strict sign by Lemma~\ref{lem:cone}. Taking \(j=i+1\) first,
we may assume by conjugation that all successive phases are negative.
The general odd gap then gives both parities simultaneously,
\[
 \sgn\phi_{ij}=(-1)^{j-i},\qquad 0<p_{ij}<\pi,
\]
since the sign of \(\Im\ang{x_i}{x_j}\) is that of
\((-1)^{j-i}\Im K_{ij}\).

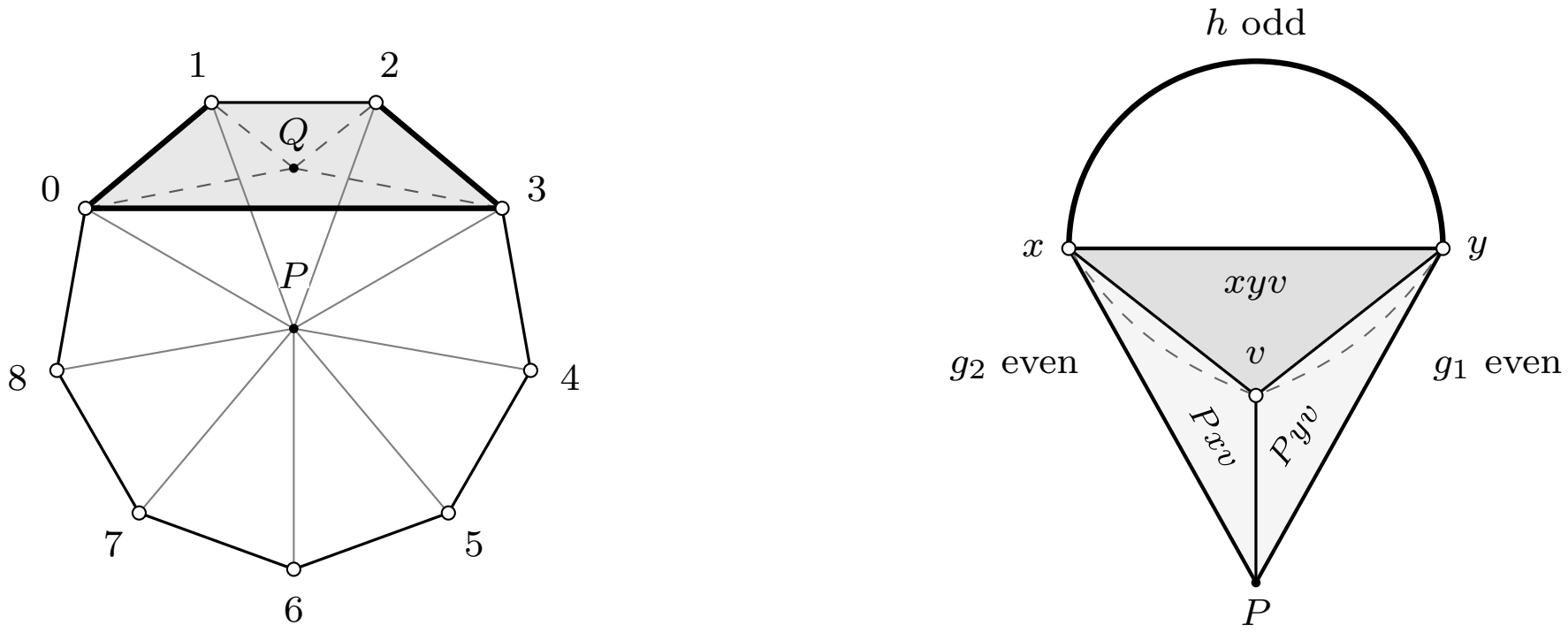
\begin{figure}[htbp]
\centering
\begin{tikzpicture}[x=1mm,y=1mm,font=\footnotesize,>=Stealth,line join=round]
 \foreach \k in {0,...,8}{
   \coordinate (v\k) at ({90+60-40*\k}:18mm);
   \node at ({90+60-40*\k}:21mm) {\(\k\)};
 }
 \fill[black!9] (v0)--(v1)--(v2)--(v3)--cycle;
 \coordinate (P) at (0,0);
 \coordinate (Q) at (0,12);
 \foreach \k in {0,...,8}{\draw[black!50,thin] (P)--(v\k);}
 \foreach \k in {0,...,3}{\draw[black!65,dashed] (Q)--(v\k);}
 \draw[semithick] (v1)--(v2) (v3)--(v4)--(v5)--(v6)--(v7)--(v8)--(v0);
 \draw[very thick] (v1)--(v0)--(v3)--(v2);
 \foreach \k in {0,...,8}{\node[circle,draw,fill=white,inner sep=1pt] at (v\k) {};}
 \fill (P) circle[radius=1pt];
 \node[fill=white,inner sep=0pt] at (0,4) {\(P\)};
 \fill (Q) circle[radius=1pt] node[above]{\(Q\)};
 \node at (0,-26) {(a) The block \(01,03,23\) on a nine-letter rim};
 \begin{scope}[shift={(72,0)}]
   \coordinate (X) at (-14,6);
   \coordinate (Y) at (14,6);
   \coordinate (V) at (0,-5);
   \coordinate (H) at (0,-19);
   \fill[black!12] (X)--(V)--(Y)--cycle;
   \fill[black!4] (X)--(H)--(Y)--(V)--cycle;
   \draw[thick] (X)--(Y)--(H)--cycle;
   \draw[semithick] (X)--(V)--(Y) (H)--(V);
   \draw[very thick] (Y) arc[start angle=0,end angle={2*90},radius=14mm];
   \draw[black!60,dashed] (X) to[bend right=17] (V) to[bend right=17] (Y);
   \fill (H) circle[radius=1pt] node[below]{\(P\)};
   \node[circle,draw,fill=white,inner sep=1pt,label=left:\(x\)] at (X) {};
   \node[circle,draw,fill=white,inner sep=1pt,label=right:\(y\)] at (Y) {};
   \node[circle,draw,fill=white,inner sep=1pt] at (V) {};
   \node[fill=black!12,inner sep=0pt] at (0,-2) {\(v\)};
   \node at (0,23) {\(h\) odd};
   \node[right] at (12,-3) {\(g_1\) even};
   \node[left] at (-12,-3) {\(g_2\) even};
   \node at (0,3) {\(xyv\)};
   \node[font=\scriptsize,rotate=-58,inner sep=0pt] at (-3,-8) {\(Pxv\)};
   \node[font=\scriptsize,rotate=58,inner sep=0pt] at (3,-8) {\(Pyv\)};
   \node at (0,-26) {(b) The three terms in~\eqref{eq:fan}};
 \end{scope}
\end{tikzpicture}
\caption{The active block and the three inner faces around \(v\).
In (b), \(xyv\) marks the face opposite \(P\), and the dashed arcs
indicate the even gaps.}
\label{fig:extensions-block}
\end{figure}

For active \(i<j\) with \(i\) even and \(j\) odd, select an ordinary
letter \(v\) with cyclic gaps as in Figure~\ref{fig:extensions-block}.
For example, \(v=x_{L+1}\) will do, since \(L\) is even and
\(L\le m-3\). Thus
\[
 x=x_i\ \xrightarrow{\ h\ \mathrm{odd}\ }\ y=x_j\
 \xrightarrow{\ g_1\ \mathrm{even}\ }\ v\
 \xrightarrow{\ g_2\ \mathrm{even}\ }\ x,\qquad h+g_1+g_2=m.
\]
Then we have the \emph{subdivision}
\begin{equation}\label{eq:fan}
 \alpha=|\phi(P,x,y)|=
 |\phi(P,x,v)|+|\phi(P,y,v)|+|\phi(x,y,v)|.
\end{equation}
For \(Pxyv\) is uncharged. Only \(xy\) is marked in this triple,
so \(PQxy\) and \(Qxyv\) are bases. Thus by coherence
\(\phi(P,x,y)<0\) implies \(\phi(Q,x,y)>0\) and hence
\(\phi(x,y,v)<0\). Together with \(\phi(P,x,v)<0<\phi(P,y,v)\)
this reduces \(\delta\phi(P,x,y,v)=0\) to~\eqref{eq:fan}.
All three inner faces are completable, the first two by rim
vertices and the third by \(Q\).

Extending a rim interval one step at either end strictly increases
its normal argument, provided both the old and the new spoke at
that end are tight. For the right end, apply
Lemma~\ref{lem:cone} at \((x_i,P)\) with bound \(a\).
For any later \(x_j\),
\begin{equation}\label{eq:displaced}
 \ol{t_j}=\sqrt{s_i}(s_j-a)
 +(-1)^{j-i}\sqrt{s_j(1-s_i)(1-s_j)}K_{ij}.
\end{equation}
If \(s_j=s_{j+1}=a\), then both real shifts vanish, so
\[
 |\Arg\ol{t_j}-\Arg\ol{t_{j+1}}|
 =\pi+(-1)^{j-i}(p_{ij}-p_{i,j+1}).
\]
By the odd-gap rule, \(Px_i x_j x_{j+1}\) is a basis if and only
if \(j-i\) is odd. Thus the left-hand side exceeds \(\pi\) when
\(j-i\) is odd and is less than \(\pi\) when \(j-i\) is even.
Either way \(p_{ij}<p_{i,j+1}\). Reversing the interval and
conjugating proves the analogous statement at the left end.

\subsection{Rotation of an odd arc}\label{sec:radial}

We wish to compare a spherical distance \(\theta\) with an argument
\(Y\) via a relation of the form \(B\cos\theta=A+t\cos Y\).
Here we require an upper bound on the distance after rotating
each step. In Sections~\ref{sec:triangle} and~\ref{sec:fan} we use
the same relation in the reverse direction to bound phases.

\begin{lemma}[Comparing two angles]\label{lem:convex-phase}
Let \(A,B,t\) be the lengths of the sides of a nondegenerate
Euclidean triangle, and set \(t^2=A^2+B^2-2AB\cos x\),
\(0<x<\pi\). Then the function
\[
 Y(\theta)=\arccos\frac{B\cos\theta-A}{t}
\]
is increasing and strictly convex on its domain in \([0,\pi]\).
The tangent line at \(x\) has slope one, with
\[
 Y(x)=x+\Arg(B-Ae^{-ix}).
\]
For \(\theta\ge x\), \(Y^2\) is strictly convex as a function
of \(\theta^2\).
\end{lemma}
\begin{proof}
In the interior of the domain we have
\begin{equation}\label{eq:convex-phase}
 Y'=\frac{B\sin\theta}{t\sin Y},\qquad
 Y''=\frac{AB^2}{t^3\sin^3Y}
      \big\{(\cos\theta-\cos x)^2+\sin^2 x\big\}.
\end{equation}
At \(\theta=x\) we have \(t e^{iY(x)}=Be^{ix}-A\). This gives
the tangent line and in particular \(Y>\theta\). For \(\theta\ge x\)
we have \(Y'\ge1\), so
\[
 \frac{\dd(Y^2)}{\dd(\theta^2)}
 =\frac Bt\,\frac{\operatorname{sinc}\theta}{\operatorname{sinc}Y}
\]
is strictly increasing. Indeed, the function
\(\operatorname{sinc} v=\sin v/v\) has logarithmic derivative
\(\cot v-1/v\), which is negative and strictly decreasing on
\((0,\pi)\).
\end{proof}

Write \(\zeta=a/b\). Any odd gap with tight spokes at its ends has normal product \(K\) satisfying
\[
 |K-\zeta|\ge\beta=c/b,\qquad |K|^2\ge\zeta(1+2\Re K)
\]
by the rim chord bound. The boundary circle intersects the upper
unit semicircle at \(e^{i\Delta}=\zeta+\beta e^{3i\Delta/2}\).
We measure each step by the argument about the disk center.
Rotating each step by a fixed multiple of this argument first
gives an upper bound on the sum of the arguments. Then using the
argument itself bounds the distance between the endpoints.

\begin{theorem}[Rotation of an arc]\label{thm:radial}
Let \(d_0,\ldots,d_h\) be unit vectors, with \(h\) odd, such that all
\(K_{ij}=\ang{d_i}{d_j}\) (\(i<j\)) have arguments in \((0,\pi/3]\).
Assume further that the disk inequality above holds for all odd gaps.
Put \(Z=K_{0h}\), \(G=h\Delta\), and \(T=\sum_i\Arg(K_{i,i+1}-\zeta)\).
Then
\begin{equation}\label{eq:holonomy}
 3G/2\le T<2\pi/3,\qquad
 \Re(e^{-iT}Z)\ge\cos\sqrt{T^2/3-G^2/2},\qquad \Arg Z\ge G.
\end{equation}
More precisely, we can compare all the steps with one step
at the mean rotation. For \(3\Delta/2\le t\le\pi\) set
\(g(t)=\arccos((c+a\cos t)/b)\). Then
\begin{equation}\label{eq:mean-step}
 \arccos\Re(e^{-iT}Z)\le h g(T/h)\le\sqrt{T^2/3-G^2/2}.
\end{equation}
\end{theorem}
\begin{proof}
\stage{One rotation variable}
For an odd gap write
\[
 K=r e^{iu}=\zeta+\eta e^{i\tau},\qquad 0<u\le\pi/3 .
\]
From the disk bound we have
\[
 \frac13<\zeta\le\frac{r^2}{1+2r\cos u}\le\frac{r^2}{1+r}
 \le r/2 .
\]
In particular \(r>3/4\), and \(r\cos u\ge\zeta\) implies
\(0<\tau\le\pi/2\). Also \(3\Delta/2\le\tau\). Indeed we have
\(\eta\ge c/b\), with the ratio on the right-hand side less than
one by the preceding bound on the disk center, and \(|K|\le1\). The two
circles meet at the stated angle. So \(T\ge3G/2\).

\stage{Two separating directions}
We wish to show that we do not rotate too far around the circle.
On one step we rotate by \(-k\tau\), with \(|k-1|\le1/4\). We have
\[
 \Re(e^{-ik\tau}K)>
       \tfrac13\cos(k\tau)+\tfrac23\cos((k-1)\tau).
\]
For \(\eta-\zeta\ge c/(1+c)>1/3\), so the excess in the second
coefficient is greater than that in the first. Also, the second
cosine exceeds \(1/2\), and the first exceeds \(-1/2\).

The right-hand side is the real part of the inner product of the
endpoints of the following curve on the unit sphere
\[
 x\longmapsto \frac{1}{\sqrt3}
           (e^{ikx},\sqrt2\,e^{i(k-1)x}),\qquad 0\le x\le\tau .
\]
So the distance after rotation is less than the length of this
curve. On any sequence of successive steps let \(s\) be the sum
of the \(\tau\)'s and \(z\) the inner product of the end vectors.
Set \(t=ks\) and add the lengths after cumulative rotation. This
gives
\[
 \arccos\Re(e^{-it}z)<\sqrt{t^2/3+2(s-t)^2/3}
               \qquad (|t-s|\le s/4).
\]
If \(2\pi/3\le s\le\pi\), set \(t=5\pi/6\). The left-hand side is
at least \(\pi/2\) by \(0<\Arg z\le\pi/3\), while the right-hand
side is at most \(\pi/2\). So no two successive steps sum to as
much as \(2\pi/3\). If \(\pi\le s\le4\pi/3\) for a sequence of
an odd number of steps, set \(t=7\pi/6\). Then
\(\Re(e^{-it}z)\le-\sqrt3\,|z|/2<-3\sqrt3/8\), so the distance
exceeds \(\pi/2+3\sqrt3/8>7\pi/10\). But the squared upper bound
is at most \(17\pi^2/36<(7\pi/10)^2\). So no odd prefix has sum
in \([2\pi/3,4\pi/3]\). Starting with one step and adding two at
a time gives \(T<2\pi/3\).

\stage{The mean rotation}
Rotate each successive vector by the sum of the preceding
\(-\tau\)'s. On one step
\[
 b\Re(e^{-i\tau}K)\ge c+a\cos\tau=b\cos g(\tau),
\]
so the distance after rotation is at most \(g(\tau)\).
In Lemma~\ref{lem:convex-phase} set \((A,B,t)=(c,b,a)\).
These are the side lengths of a triangle, since \(b-c<a\)
and \(c<b\). Now \(g\) is the inverse function of \(Y\) and
so is strictly concave. The spherical triangle inequality and
concavity therefore give
\[
 \arccos\Re(e^{-iT}Z)\le\sum g(\tau)\le h g(T/h).
\]
The circle intersection gives \(be^{i\Delta/2}=c+ae^{3i\Delta/2}\),
so the point of slope one is \(x=\Delta/2,\ Y(x)=3\Delta/2\).
In squared angles the slope there is three.
So \(t^2\ge3g(t)^2+3\Delta^2/2\). Setting \(t=T/h\) gives
\[
 h g(T/h)\le\sqrt{T^2/3-G^2/2}\le T-G .
\]

Subtracting the square of the middle term from that of the last
gives \((2T-3G)^2/6\). Since \(|T-\Arg Z|<\pi\) and the square root
is less than \(\pi/2\), the distance after rotation is at least
\(|T-\Arg Z|\). This establishes~\eqref{eq:holonomy}.

\end{proof}

\begin{lemma}[Projected width]\label{lem:curvedwidth}
Under the hypotheses of Theorem~\ref{thm:radial}, let \(e\) be a unit
vector and set \(r=|\ang{d_0}{d_h}|\). Suppose that the two end
coefficients \(z_j=\ang e{d_j}\), \(j=0,h\), satisfy
\[
 \frac{|z_0|^2+|z_h|^2}2\ge\frac\chi3,\qquad
 1<\chi\le3,\qquad w=\Arg(\ol{z_0}z_h)\in[0,\pi/3].
\]
Then
\begin{equation}\label{eq:pricewidth}
 \frac{w^2}{G^2}\ge\frac32\left(1-\frac{1+r}{2r\chi}\right)
      >\frac32\left(1-\frac{38}{33\chi}\right).
\end{equation}
\end{lemma}
\begin{proof}
Set \(Z=r e^{i\phi}\), \(p=\chi/3\). The odd-gap bound gives
\(3r^2>1+2r\cos\phi\ge1+r\), so \(r>33/43\).
Write \(A=|\phi-w|\), \(B=|T-\phi|\), \(D=\arccos(r\cos B)\).
By~\eqref{eq:holonomy}, \(B\le D<\pi/2\).

The projection cuts out a disk for \(Z\). Indeed, by
Cauchy--Schwarz on \(e^\perp\),
\[
 |Z-\ol{z_0}z_h|^2\le(1-|z_0|^2)(1-|z_h|^2).
\]
Expanding and using \(\cos A\ge0\), we get
\[
 1-r^2\ge (|z_0|^2+|z_h|^2)(1-r\cos A)
 \ge2p(1-r\cos A),
\]
that is, \(|e^{-iw}Z-p|\le1-p\).
Set \(t=2rp/(1+r)\). If \(t\le1/3\), both asserted lower bounds
are nonpositive. Otherwise we claim
\[
 \cos A\ge\frac1r-\frac{1-r}t
 \quad\Longrightarrow\quad \sqrt t\,(A+B)\le D .
\]
The hypothesis is the disk bound just established. If \(r=1\),
then \(A=0\).

\stage{A distance on the hemisphere}
For \(r<1\) set \(\rho=\max(r,\sqrt t)\) and define
\[
 f(u)=\arccos\left(\frac1u-\frac{1-u}t\right),\qquad
                          \rho\le u\le1 .
\]
On the positive half-line the expression inside the arccosine has
minimum \(1-(1/\sqrt t-1)^2>0\) at \(\sqrt t\), and equals one at \(1\).
Thus \(A\le f(\rho)\) and \(\arccos(\rho\cos B)\le D\).
It suffices to show that
\(\sqrt t\,(f(\rho)+B)\le\arccos(\rho\cos B)\).

Lift the unit disk to the upper hemisphere. In polar coordinates
\(u,\theta\) its metric is \(\dd u^2/(1-u^2)+u^2\dd\theta^2\).
The shorter great-circle arc from the lift of \(1\) to that of
\(\rho e^{iB}\) has length \(\arccos(\rho\cos B)<\pi/2\).
It remains in \(\rho\le u\le1\), since its height is proportional
to the sine of the distance from the starting point. On the open
arc the function \(f(u)+\theta\) has squared gradient at most \(1/t\).
Indeed the metric gives
\[
  \norm{\nabla(f+\theta)}^2=(1-u^2)f'(u)^2+1/u^2,\qquad
  -f'(u)=\frac{u^2-t}{t u^2\sin f(u)} .
\]
Since \(u^2>t\), the desired bound reduces to showing that
\[
 tu^2\sin^2 f(u)-(1-u^2)(u^2-t)
 =(1-u)^2u(2+u-u/t)\ge0 ,
\]
using \(t>1/3\). Integrating along the arc establishes the claim
by continuity at its endpoints.

Finally \(t>33p/38\), so by~\eqref{eq:holonomy}
\[
 \frac32G^2\le T^2-3t(T-w)^2
 \le\frac{w^2}{1-1/(3t)} .
\]
This proves~\eqref{eq:pricewidth}.
\end{proof}
\section{The cost of completing a triangle}\label{sec:triangle}

A ray \(P\) completes a triangle if the four rays form a basis. Call the three edges incident to \(P\) spokes. Given a triangle, how large can the spoke moduli be? A test for equality of the two largest eigenvalues reduces the problem to the three face weights. We need two consequences, an upper bound for the product of opposite moduli and a lower bound for the absolute value of the face phase.

\subsection{Raising the second eigenvalue}

Given probability weights \(q_i\) on the rays \(w_i\), set \(H_q=\sum_i q_i P_{w_i}\). List the eigenvalues in decreasing order, counting multiplicities and appending zeros as necessary. Assume throughout that all pairwise overlaps have modulus at least \(c\), where \(1/2<c<1/\sqrt2\), and write \(a=c^2\), \(b=1-a\) and \(h=1-2a\).

\stage{The spectral test}
Some choice of weights makes the top two eigenvalues equal if and only if the list is charged. For an uncharged list we always have \(\lambda_1>c\) by Lemma~\ref{lem:center}, so the top eigenvalue is simple. Conversely, on restricting to the boundary of the weight simplex of a basis, the top eigenline pulls the hyperplane class back to a generator by Lemma~\ref{lem:zero} with \(s=2\pi/3\). So this line cannot extend over the whole tetrahedron, and hence the top eigenvalue must be repeated at some interior point, with all four weights positive.

Suppose now that the original rays are uncharged. Adding a positive multiple of \(PP^*\) to a mixture can make the top eigenvalue double only if a lower eigenvalue rises to meet it. So we need to consider \(\lambda_2\).

\begin{lemma}[Charged completion]\label{lem:compress}
Suppose the rays \(w_1,\ldots,w_m\), \(m\ge3\), are uncharged, and fix squared spoke bounds \(s_i\ge a\). Consider the maximum
\[
 g=\max_q\left(\lambda_2(H_q)-\sum q_i s_i\right).
\]
Then some three of the rays can be completed to a basis with squared spoke moduli at least \(s_i\) if and only if \(g\ge0\). Only the three chosen indices impose bounds on the completing ray. When such a completion exists, \(g\) is the maximum amount by which all three bounds can be simultaneously raised for some triple. At the maximum all three raised bounds are tight, and we may take maximizing weights positive precisely on that triple.
\end{lemma}
\begin{proof}
Suppose \(P\) completes three rays to a basis satisfying the bounds, and let \(d_i=|\ang P{w_i}|^2\). Rescaling the mixture supplied by the spectral test gives \(H_q+tPP^*\), with \(q\) positive precisely on the triple and summing to one, and \(t>0\). The repeated top eigenvalue admits an eigenvector orthogonal to \(P\). It is an eigenvector of \(H_q\) with the same eigenvalue, necessarily \(\lambda_1(H_q)\) since the perturbation is positive semidefinite. So \(P\) is orthogonal to the simple top eigenspace of \(H_q\), and
\[
     \lambda_2(H_q)\ge\ang P{H_qP}=\sum q_i d_i .
\]
In particular \(g\ge\sum q_i(d_i-s_i)\), and hence the maximum is at least the minimum excess. For equality with this minimum all three excesses must be equal, and \(P\) must be an eigenvector for the second eigenvalue.

Conversely, suppose \(g\ge0\) and choose maximizing weights. Since \(\lambda_1>1/2\) and \(\lambda_2\ge a>1/4\), the second eigenvalue is simple. Let \(P\) be a corresponding unit eigenvector. Differentiating \(\lambda_2\) with respect to the individual weights gives the \(d_i\). Since we can increase any positive weight at the expense of any other positive weight, the excesses must all be equal on the support. Averaging gives \(d_i-s_i=g\) there. Now add \((\lambda_1-\lambda_2)PP^*\) to \(H_q\). The top eigenvalue is then double, so after normalization the spectral test gives a basis among the rays in the support together with \(P\). Since the support alone is uncharged, this basis must contain \(P\).
\end{proof}

\stage{Making all three bounds exact}
Suppose three rays admit a completion with squared spoke bounds \(s_i\) as above. We can achieve all three bounds simultaneously in a projective plane through the rays. Raise the bounds to \(k s_i\), increasing the factor from one until \(g=0\). This must happen, since the maximum decreases strictly and continuously with \(k\) and is eventually negative. The completing eigenvector then lies in the span of the three original rays, with squared overlaps \(k s_i\). Divide it by \(\sqrt k\) and restore unit length by adding a component orthogonal to all three rays. This leaves all phases unchanged.

Only if the original three rays are linearly independent might we need a fourth complex dimension. In this case vary one spoke phase, leaving all moduli unchanged. The three spoke inner products determine a unique vector in the span of the original rays, initially of norm at most one. Turning the phase far enough will make one of the cyclic products real and negative. The norm must then exceed one, or we could restore unit length as above and obtain a triangle on the cut with all three moduli greater than \(1/2\). Stop when the norm first reaches one. Up to this point the unit lifts vary continuously, and the charge is unchanged.

\subsection{Six prescribed bounds}

For a tetrahedron we may wish to prescribe six lower bounds or
to keep one face fixed. In the former case we can work entirely
on the unit sphere in \(\R^3\).

\begin{lemma}[Six bounds]\label{lem:six-bounds}
Let \(1/4<l_{ij}\le1\) be given lower bounds for the six pairwise squared moduli. Choose a common modulus threshold above one half whose square is strictly below both one half and the least prescribed bound. Form the symmetric matrix with \(X_{ii}=1\) and \(X_{ij}=X_{ji}=2l_{ij}-1\) for \(i<j\). Then there is a basis meeting all six bounds if and only if
\[
                         x^tXx\le0\quad\text{for some }x>0 .
\]
If so, we can achieve any five of the bounds on a projective line while meeting the sixth, and all six in a projective plane. For the actual squared moduli of a basis, the quadratic form has minimum zero on the probability simplex if and only if the four rays are collinear.
\end{lemma}
\begin{proof}
On the boundary of the simplex the form is strictly positive, since the diagonal entries are one and the off-diagonal entries exceed \(-1/2\). Given a basis satisfying all six bounds, use the spectral test to choose positive probability weights so that \(H=\sum x_i P_{v_i}\) has a repeated top eigenvalue. Then
\[
 x^tXx\le2\tr H^2-1\le 2\lambda_1(H)-1\le0 .
\]
Equality throughout leaves two nonzero eigenvalues, \(1/2,1/2\). Since all four weights are positive, the rays lie on a projective line. Conversely, on a line the actual matrix is positive semidefinite, being the Gram matrix of four unit vectors.

For sufficiency, increase one bound continuously towards \(1\). At the endpoint, replace the two entries from each remaining vertex to the ends of this edge by their minimum. We can then combine the two endpoint weights. By the three-position estimate even this smaller form is positive on the probability simplex. Stop increasing when the minimum first reaches zero. Any minimizing vector \(x\) then lies in the interior, so by stationarity \(Xx=0\). By minimality \(X\) is nonnegative on the tangent space, and hence on all of \(\R^4\) since the null vector is transverse to this space. A second independent null vector would give a zero on the boundary. Thus \(X\) has rank three and is the Gram matrix of four unit vectors in \(\R^3\) strictly surrounding the origin. By Lemma~\ref{lem:projection} these give a basis on a projective line. Taking either endpoint as completing ray, we can achieve the three original spoke bounds exactly, leaving the opposite face unchanged.
\end{proof}

For example, prescribe squared modulus at least \(a\) on each of the four edges between two pairs of rays and at least \(T^2,W\) within the two pairs, respectively. For fixed total weights \(u,v\) on the two pairs, equal weights within each give the minimum \(T^2u^2-2huv+Wv^2\). Thus the necessary and sufficient condition is \(WT^2\le h^2\).

\stage{The cost of fixing a face}
Take \(1/2<c<1/\sqrt2\) as in Lemma~\ref{lem:compress} and fix the first three rays with all pairwise moduli at least \(c\). Let \(G\) be their Gram matrix, \(D=\det G\), and \(t_i\) the modulus of the edge opposite vertex \(i\). Use the actual squared moduli on this face and prescribe lower bounds \(s_i=l_{i4}\ge a\) on the squared spoke moduli. The edge moduli do not in general determine the phase. Specifying it adds one term to the previous test. There exists a completion meeting the spoke bounds if and only if
\begin{equation}\label{eq:fixed-face}
 x^tXx+\frac{4D x_1x_2x_3}{\sum_{i=1}^3s_i x_i}\le0
 \qquad\text{for some }x>0 .
\end{equation}
If the rays are collinear the Gram determinant vanishes, and the two tests coincide.

By homogeneity we may normalize \(x=(q_1,q_2,q_3,z)\) so that \(\sum q_i=1\). Write \(m=\sum q_i s_i\). Completing the square in the fourth coordinate and taking indices cyclically, we get
\[
 x^tXx=(z-1+2m)^2+4\left(m(1-m)-\sum_i(1-t_i^2)q_jq_k\right).
\]
For a positive fourth coordinate, this can only be nonpositive if \(m<1/2\), since it is positive at \(z=0\). In that case the minimum is at \(z=1-2m\), so we require
\[
 \det(mI-G\diag q)=
 m\left(\sum_i (1-t_i^2)q_jq_k-m(1-m)\right)-q_1q_2q_3D\ge0 .
\]
Since \(G\diag q\) and \(H_q\) have the same nonzero eigenvalues and \(\lambda_1>1/2>m\ge a>\lambda_3\), this is equivalent to \(\lambda_2\ge m\). Conversely, if this holds then \(m<1/2\) and all three weights are positive, since with at most two positive weights \(\lambda_2\le(1-c)/2<a\). The criterion follows on applying Lemma~\ref{lem:compress}.

\subsection{The three pairs of opposite edges}

\begin{figure}[htbp]
\centering
\begin{tikzpicture}[x=1mm,y=1mm,font=\footnotesize,>=Stealth,line join=round]
  \coordinate (A) at (-23,0);
  \coordinate (B) at (23,0);
  \coordinate (C) at (5,-13);
  \coordinate (P) at (-5,17);
  \fill[black!7] (A)--(B)--(C)--cycle;
  \draw[semithick] (A)--node[below=1pt] {\(s\)} (C)--node[below right=1pt] {\(r\)} (B);
  \draw[very thick] (A)--node[pos=.73,above=1pt] {\(T\)} (B);
  \draw[dashed,semithick] (A)--node[above left] {\(\ge c\)} (P)
                      --node[above right] {\(\ge c\)} (B);
  \draw[white,line width=3pt] (P)--(C);
  \draw[dashed,very thick] (P)--node[pos=.38,right] {\(\ge\sqrt W\)} (C);
  \foreach \p in {A,B,C}{\node[circle,fill=black,inner sep=1.15pt] at (\p) {};}
  \node[circle,draw,fill=white,thick,inner sep=1.35pt] at (P) {};
  \node[left] at (A) {\(w_1,q_1\)};
  \node[right] at (B) {\(w_2,q_2\)};
  \node[below=1pt] at (C) {\(w_3,q_3\)};
  \node[above] at (P) {\(P\)};
  \node at (0,-22) {(a) A fixed face and a completing ray};
  \begin{scope}[shift={(74,1)}]
    \coordinate (O) at (0,0);
    \coordinate (U) at (57:15mm);
    \coordinate (L) at (-37:15mm);
    \coordinate (Q) at ({15*cos(47)/cos(10)},0);
    \coordinate (X) at (23,0);
    \draw[black!50] (O) circle[radius=15mm];
    \draw[black!60,->] (-18,0)--(28,0);
    \draw[black!60] (U)--(O)--(L);
    \draw[semithick,dashed] (U)--(X)--(L);
    \draw[very thick] (U)--(L);
    \draw (4,0) arc[start angle=0,end angle=57,radius=4mm];
    \draw (4,0) arc[start angle=0,end angle=-37,radius=4mm];
    \node at (29:6.3mm) {\(\theta\)};
    \node at (-20:6.7mm) {\(\sigma\)};
    \foreach \p in {O,U,L,Q}{\node[circle,fill=black,inner sep=1pt] at (\p) {};}
    \node[circle,draw,fill=white,semithick,inner sep=1pt] at (X) {};
    \node[below left] at (O) {\(0\)};
    \node[above right] at (U) {\(e^{i\theta}\)};
    \node[below right] at (L) {\(e^{-i\sigma}\)};
    \node[below right=0pt,fill=white,inner sep=1pt] at ($(Q)+(0.85,-0.7)$) {\(t_0\)};
    \node[below right] at (X) {\(t\)};
    \node at (4,-23) {(b) Reflection when \(W=a\)};
  \end{scope}
\end{tikzpicture}
\caption{The opposite pair and the two foci.
In (a) the solid edges carry actual moduli, the dashed spokes
carry lower bounds, and \(q_i\) is the weight at \(w_i\).
In (b) the chord meets the positive axis at \(t_0\) when
\(\theta+\sigma<\pi\). The broken line through \(t\) has length
\(D_\theta(t)+D_\sigma(t)\).}
\label{fig:opposite-foci}
\end{figure}
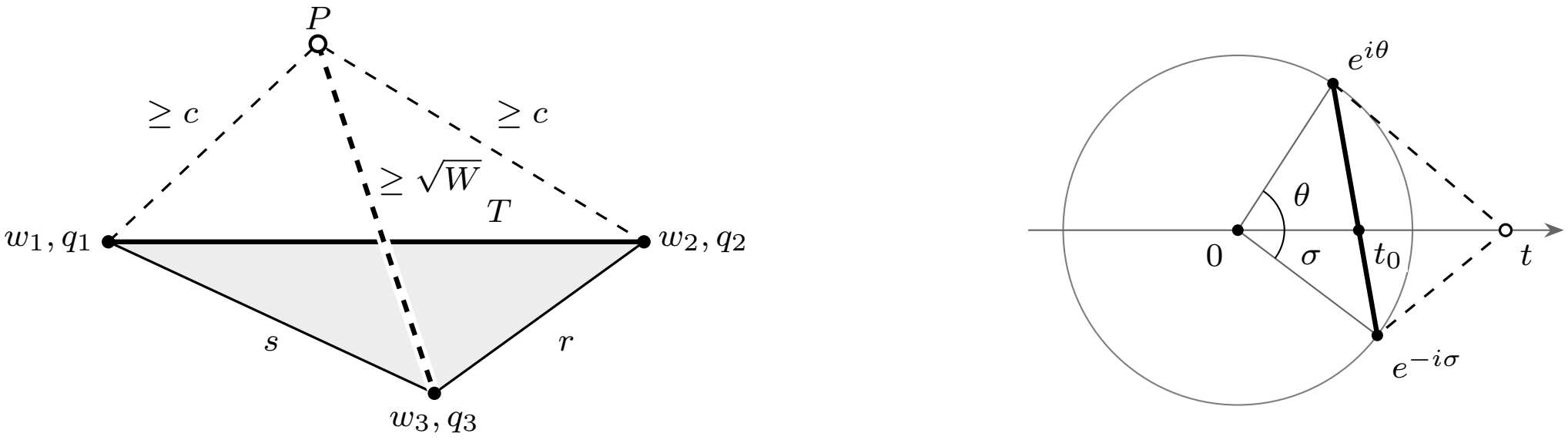

A completion can exist only if \(s_it_i^2\) is at most \(h^2\) for each pair of opposite edges. How does one of these products constrain the other two? The next result combines all three with the face determinant. In Figure~\ref{fig:opposite-foci}(a) we take \((t_1,t_2,t_3)=(r,s,T)\) and \((s_1,s_2,s_3)=(a,a,W)\). Let \(F\) denote the absolute value of the phase of the face.

\begin{lemma}[Opposite edges]\label{lem:opposite-edges}
Suppose we can complete the face to a basis with squared spoke moduli at least the respective \(s_i\ge a\). Then
\begin{equation}\label{eq:opposite}
             s_1t_1^2+s_2t_2^2+s_3t_3^2+\frac D{9a}
                   \le 2a^2+h^2 .
\end{equation}
For the actual squared moduli, the same three products together give an upper bound on the determinant of \emph{every} face.
\end{lemma}

\begin{proof}
Maximize the left side over all six squared bounds in the prescribed range and \(D\ge0\), subject only to~\eqref{eq:fixed-face}. Intermediate values need not correspond to an actual tetrahedron. As the bounds vary, hold a witness fixed in suitable coordinates. No bound can reach one, by the three-position estimate in the proof of Lemma~\ref{lem:six-bounds}.

\stage{Exchanging two edges}
First suppose \(D=0\) and fix a witness \(x>0\). Given two adjacent squared moduli greater than \(a\), exchange their excesses in the ratio leaving \(x^tXx\) unchanged, continuing in either direction until one reaches \(a\). The sum of opposite products is affine along this segment, so take the endpoint giving the greater sum, or either if they are equal. Repeat until all but possibly two opposite edges have squared modulus exactly \(a\). The product for this pair is at most \(h^2\) by the calculation following Lemma~\ref{lem:six-bounds}.

\stage{Exchanging an edge and the determinant}
If \(D>0\) we may vary any one squared modulus and the determinant simultaneously. Write \(p_i=s_iq_i/m\) and \(P=p_1p_2p_3\), where \(m,q_i\) are as in the proof of~\eqref{eq:fixed-face}. Dividing the determinant test by \(m^3/(s_1s_2s_3)\) gives
\begin{equation}\label{eq:opposite-profile}
 PD+\sum_i s_it_i^2p_jp_k\le P+\prod_i(s_i-p_i),\qquad
 m=\left(\sum_i p_i/s_i\right)^{-1}<1/2.
\end{equation}
Hold \(p\) fixed. As the spoke bounds vary, so does the original witness. Its face weights are \(q_i=mp_i/s_i\) and its fourth coordinate is \(1-2m\). The difference, left side minus right, is affine in \(D\) and any one squared modulus. Each squared modulus has a positive coefficient, since raising it to one, stopping earlier if \(m=1/2\), makes the test fail even with \(D=0\). At \(m=1/2\) we use \(\sum_i(1-t_i^2)q_jq_k\le b/3<1/4\).

Exchange any positive edge excess against \(D\), keeping the difference between the two sides constant. At one end the squared modulus reaches \(a\), and at the other \(D\) vanishes. The left side of~\eqref{eq:opposite} is affine along this segment, so we can take an endpoint without decreasing it. Repetition leaves either \(D=0\) or all six squared moduli equal to \(a\). In the latter case let \(e_2=\sum_i p_jp_k\) and \(w=1-3a\). We obtain
\[
 D\le ab\,\frac{e_2-a}{P}\le9abw.
\]
Indeed, Schur's cubic inequality and AM--GM give
\[
 9wP-e_2+a=\tfrac14(1+9P-4e_2)+(a-\tfrac14)(1-27P)\ge0.
\]
Here \(1+9P-4e_2=\sum_i p_i(p_i-p_j)(p_i-p_k)\) is nonnegative, as we see by grouping together the two terms with largest \(p_i\). So the required inequality follows from \(bw=h^2-a^2\).
\end{proof}

For example, if \(r=s=c\), then the unit normals of \(w_1,w_2\)
at \(w_3\) have inner product of modulus \(\rho\), so
\(D=b^2(1-\rho^2)\). Since \(b-3ch=(2c-1)(3c^2+c-1)>0\),
we have from~\eqref{eq:opposite}
\[
             WT^2\le h^2-D/(9a)\le h^2\rho^2 .
\]
This is the form of the inequality used in Proposition~\ref{cor:length}. Equality \(\sqrt W\,T=h\rho\) requires \(D=0\) and \(WT^2=h^2\). So no cross bound can be increased, and the four rays lie on a projective line by Lemma~\ref{lem:six-bounds}.

\subsection{The phase of a completable face}
When all three squared spoke bounds are \(a\), the weights in~\eqref{eq:opposite-profile} are just the original face weights. Optimizing over the ratio of two weights gives two planar distances. To parametrize the moduli by angles, write
\[
 T(d)=|b-ae^{id}|,\qquad
 \gamma=T^{-1}:[h,1]\longrightarrow[0,\pi],\qquad x_i=\gamma(t_i).
\]
So \(T(d)^2=1-4ab\cos^2(d/2)\) and \(x_i\ge\gamma(c)=\Delta\).

\begin{lemma}\label{lem:phase}
There is a completion with all three spokes of squared modulus at least \(a\) if and only if
\begin{equation}\label{eq:volume}
  \det G\le \mathcal V(t_1,t_2,t_3):=
  a\max_{\substack{q_i>0\\\sum q_i=1}}
   \left\{\sum_i\frac{1-t_i^2}{q_i}-\frac{ab}{q_1q_2q_3}\right\}.
\end{equation}
The maximum has the sign of \(\pi-X\), where \(X=\sum x_i\). If the triangle can be completed, then
\begin{equation}\label{eq:deficit}
  F\ge\frac{3\Delta}2.
\end{equation}
Equality is possible only if the three moduli are \(c,c,(1-2a)/c\) in some order.
\end{lemma}
\begin{proof}
With \(m=a\) in the determinant test following~\eqref{eq:fixed-face}, division by \(q_1q_2q_3\) gives~\eqref{eq:volume}. The maximum is interior. Indeed, on the boundary \(\sum_i(1-t_i^2)q_jq_k\le b/4<ab\), so the objective tends to \(-\infty\) there.

\stage{A pair of foci}
Write the three moduli as \(l,r,s\). Let \(\theta=\gamma(l)\) and
\(\sigma=\gamma(s)\), and set \(D_\theta(t)=|t-e^{i\theta}|\).
Then
\begin{equation}\label{eq:foci}
 \mathcal V(l,r,s)=a\max_{t>0}(1+t^{-1})
 \left\{1-r^2-ab\big(D_\theta(t)+D_\sigma(t)\big)^2\right\}.
\end{equation}
Fix the weight \(z\) opposite the edge of modulus \(r\). Write \(t=z/(1-z)\) and split \(1-z\) in the ratio \(v:(1-v)\) corresponding to \(l,s\), respectively. Then the objective in~\eqref{eq:volume} becomes
\[
 a(1+t^{-1})\left\{1-r^2-ab\left(\frac{D_\theta(t)^2}v
                             +\frac{D_\sigma(t)^2}{1-v}\right)\right\}
\]
using \(abD_\theta(t)^2=ab(1+t)^2-(1-l^2)t\), and similarly for \(s\). By Cauchy--Schwarz the split maximizing this expression is \(v:(1-v)=D_\theta(t):D_\sigma(t)\). To determine the sign it suffices to minimize the sum of the two distances.

Reflect the second focus in the real axis (Figure~\ref{fig:opposite-foci}(b)). If \(\theta+\sigma<\pi\), the chord joining \(e^{i\theta}\) and \(e^{-i\sigma}\) crosses the real axis at \(t_0>0\), where the sum of distances attains its minimum \(2\sin((\theta+\sigma)/2)\). Otherwise, projecting onto the two radial directions gives the lower bound \(2-t(\cos\theta+\cos\sigma)\ge2\). We determine the sign by comparing these bounds with \(\sqrt{(1-r^2)/(ab)}=2\cos(\gamma(r)/2)\).

In particular, if a completion exists then \(3\Delta\le X\le\pi\), and hence \(a\le1/3\). Substituting \(s_i=a\) in~\eqref{eq:opposite} gives the further restriction
\begin{equation}\label{eq:total-squares}
       \sum t_i^2+\frac{D}{9a^2}\le 2a+(h/c)^2 .
\end{equation}

\stage{The perimeter of a real triangle}
To pass from moduli to phase we compare the angles at a completing ray \(P\) with the side lengths of a spherical triangle. Choose lifts \(w_i\) with \(\ang P{w_i}\ge c\) and denote the absolute phase of \(P,w_j,w_k\) by \(G_i\), taking indices cyclically. Then by Lemma~\ref{lem:projection} we have \(F+\sum G_i=2\pi\). Take the supplementary angles \(y_i=\pi-G_i\) and define \(\theta_i\) by the first of the following relations
\begin{equation}\label{eq:real-perimeter}
 b\cos\theta_i=a+t_i\cos y_i,\qquad
           \sum\theta_i\ge\pi,\qquad F=\sum y_i-\pi .
\end{equation}
To bound the sum of the angles from below, consider the vectors \((w_i-cP)/\sqrt b\) in a real inner product space. They have length at most one, so we can make them unit vectors by adding mutually orthogonal components in new directions. Their pairwise inner products are then at most \((t_i\cos G_i-a)/b=-\cos\theta_i\). Thus \((t_i\cos G_i-a)/b\) lies in \([-1,1]\) by this comparison and \(t_i\le1\), so the angles \(\theta_i\in[0,\pi]\) are well defined. The triangle inequality via one vertex's antipode bounds the sum of spherical distances by \(2\pi\), proving~\eqref{eq:real-perimeter}.

\stage{The difference of the angles}
Omit the subscript on one side in~\eqref{eq:real-perimeter}. Since \(h<t<1\) implies \(|b-t|<a\), we have \(b(\cos\theta-\cos y)=a-(b-t)\cos y>0\), so \(y>\theta\). The real part of \(be^{i\theta}-te^{iy}\) is \(a\), so taking moduli and squaring gives
\[
 a\le|be^{i\theta}-te^{iy}|,\qquad
 \cos(y-\theta)\le\frac{h+t^2}{2bt}\le\frac1{2c}=\cos(\Delta/2).
\]
The second cosine inequality is equivalent to \((t-c)(ct-h)\le0\), which holds since \(c\le t\le h/c\) by~\eqref{eq:opposite}. Hence
\[
 F\ge\sum_i(y_i-\theta_i)\ge3\Delta/2.
\]
This also works for \(c=1/2\), provided all moduli are strictly larger, since then \(h<t_i<1\).

Equality requires each \(t_i\) to be \(c\) or \(h/c\), and \(t_i e^{iy_i}=be^{i\theta_i}-a\) forces \(\theta_i=x_i\). Thus \(\sum x_i=\pi\), and since \(T(\pi-2\Delta)=h/c\) by the double-angle formula, the moduli are as claimed.

\end{proof}
\Needspace{6\baselineskip}
\section{Subdivided triangles and short nonwheels}\label{sec:fan}

At a subdivision the sum of the three inner phases equals the
outer phase. From this and an induced \(5\)-wheel we deduce that
the active turn is strictly less than \(\pi/3\)
(Proposition~\ref{cor:length}). To deal with the short nonwheels
we make a further comparison. Projecting at the inner vertex gives
three angles summing to at least \(\pi\), each of which is related
to a phase and the opposite edge by Lemma~\ref{lem:chord}.
This suffices at \(c_9\). At \(c_{17}\) the rotation over three
consecutive steps gives a further lower bound on one opposite
modulus (Theorem~\ref{thm:short}).

\subsection{The angle at a tight side}

Take \(u\) as a threshold for the moduli in the three inner faces. Choose a phase threshold \(\omega\) so that twice this angle equals the upper bound on the outer phase at \(l=u\). That is, set
\[
     u=\frac45,\qquad \cos(2\omega)=2u-1/u=\frac7{20},
        \qquad k=\cos\omega=\sqrt{\frac{27}{40}}>\frac{41}{50},
        \qquad 0<\omega<\frac\pi4 .
\]

\begin{lemma}\label{lem:large-modulus}
In any basis with all moduli greater than \(1/2\), if the three
moduli of a face are at most \(u\), then the absolute phase of
that face is greater than \(\omega\).
\end{lemma}
\begin{proof}
Assign positive face weights summing to one, and define
\[
    V_q=\frac14\left\{\sum_i\frac{1-t_i^2}{q_i}
                  -\frac{3}{16q_1q_2q_3}\right\}.
\]
For an appropriate choice of weights the determinant test at
\(m=1/4\) gives \(D\le V_q\). In fact the spectral test gives
\(\lambda_2>1/4\) and \(\lambda_3<1/4\) for the weights in the
proof of Lemma~\ref{lem:compress}. So it suffices to establish that
\[
           V_q<1-\sum t_i^2+2kt_1t_2t_3 .
\]
The left-hand side is affine, and the right-hand side concave, in
each \(t_i^2\) separately. With the same positive face weights
throughout, we may therefore take each modulus equal to \(1/2\)
or \(u\). Two of the resulting three moduli will be equal.

Let the three moduli be \(r,r,T\). Let \(z\) be the weight at the
vertex opposite \(T\), and set \(y=z/(1-z)\). The coefficient of
\(1/(q_1q_2)\) in \(4V_q\) is
\((1-r^2)(1-z)-3/(16z)\le0\), since \(z(1-z)\le1/4\).
Hence from \(4q_1q_2\le(1-z)^2\) we get
\[
      V_q\le (1+y)\left(\frac58-r^2-\frac{3y}{16}
                              -\frac{T^2-1/4}{4y}\right).
\]
For \(T=1/2\) this is a quadratic in the weight ratio. For \(r=1/2\) and \(r=u\) its suprema are respectively
\[
 \frac{27}{64}<\frac{1+k}{4},\qquad
 \frac58-u^2<\frac34-(2-k)u^2 .
\]

If \(T=u\), the difference between this upper bound and the desired
right-hand side has slope \(1-y-2ku<0\) in \(r^2\). So we may take
\(r=1/2\). Since \(3/16<1/2-u^2+ku/2\), it suffices to establish
\[
             (1+y)\left(2-y-\frac{13}{25y}\right)<1 .
\]
In fact \(1/y\ge2v-v^2y\) with \(v=7/6\). Hence the left-hand
side is at most \((1+y)(A-By)\), where
\(A=2-26v/25,\ B=1-13v^2/25>0\) and \((A+B)^2<4B\).
\end{proof}

\begin{figure}[htbp]
\centering
\begin{tikzpicture}[x=1mm,y=1mm,font=\footnotesize,>=Stealth,line join=round]
  \coordinate (H)  at (0,15);
  \coordinate (I)  at (-18,-11);
  \coordinate (J)  at (18,-11);
  \coordinate (V)  at (0,-3);
  \coordinate (Di) at (-23,11);
  \coordinate (Dj) at (23,11);
  \fill[black!12] (V)--(H)--(I)--cycle;
  \fill[black!6]  (V)--(H)--(J)--cycle;
  \fill[black!2]  (V)--(I)--(J)--cycle;
  \draw[black!55,thin,densely dotted] (H)--(Di) (H)--(Dj);
  \draw[black!75,semithick,dashed] (I)--(Di) (J)--(Dj);
  \draw[thick,dashed] (Di) .. controls (-14,25) and (14,25) .. (Dj);
  \node[font=\scriptsize] at (0,24) {forced cross edge \(D_i D_j\)};
  \draw[black!85,thick] (H)--(I)--(J)--cycle;
  \draw[black!65,semithick] (V)--(I) (V)--(J);
  \draw[very thick] (V)--(H);
  \node[fill=white,inner sep=1pt,font=\scriptsize] at (0,5) {\(w>u\)};
  \node[font=\scriptsize] at (-13,3) {\(c\)};
  \node[font=\scriptsize] at (13,3) {\(s_1\)};
  \node[font=\scriptsize] at (0,-13) {\(s_2\)};
  \node[black!70,font=\scriptsize] at (-11,15) {\(c\)};
  \node[black!70,font=\scriptsize] at (11,15) {\(c\)};
  \node[font=\scriptsize] at (-6,-1) {\(vHi\)};
  \node[font=\scriptsize] at (6,-1) {\(vjH\)};
  \node[black!75,font=\scriptsize] at (0,-8) {\(vij\)};
  \foreach \pt in {H,I,J}{\node[circle,fill=black,inner sep=1pt] at (\pt) {};}
  \node[circle,draw=black,fill=white,thick,inner sep=1pt] at (V) {};
  \foreach \pt in {Di,Dj}{\node[rectangle,draw=black,fill=white,semithick,inner sep=1pt] at (\pt) {};}
  \node[above=2pt] at (H) {\(H\)};
  \node[below left=1pt] at (I) {\(i\)};
  \node[below right=1pt] at (J) {\(j\)};
  \node[below=2pt] at (V) {\(v\)};
  \node[left=2pt] at (Di) {\(D_i\)};
  \node[right=2pt] at (Dj) {\(D_j\)};
  \node[font=\scriptsize] at (0,-18) {\(\alpha=|\phi(v,H,i)|+|\phi(v,i,j)|+|\phi(v,j,H)|\)};
  \node at (0,-26) {(a) Subdivided triangle \((H,i,j)\) and completions};

  \begin{scope}[shift={(76,0)}]
    \coordinate (Hb)  at (0,5);
    \coordinate (Pv)  at ($(Hb)+(90:16mm)$);
    \coordinate (PDi) at ($(Hb)+({90+72}:16mm)$);
    \coordinate (Pi)  at ($(Hb)+({90+2*72}:16mm)$);
    \coordinate (Pj)  at ($(Hb)+({-90+36}:16mm)$);
    \coordinate (PDj) at ($(Hb)+(18:16mm)$);
    \fill[black!10] (Hb)--(PDi)--(PDj)--cycle;
    \draw[black!70,semithick] (PDi)--(Pi)--(Pj)--(PDj)--(Pv)--cycle;
    \draw[thick] (Hb)--(PDi) (Hb)--(PDj);
    \draw[black!65,semithick] (Hb)--(Pi) (Hb)--(Pj);
    \draw[very thick] (Hb)--(Pv);
    \draw[thick,dashed] (PDi)--(PDj);
    \draw[black!80,semithick,<->] ($(Hb)+({-90-22}:19.5mm)$) arc[start angle={-90-22},end angle=4,radius=19.5mm];
    \node[font=\scriptsize,right] at (19,-5) {\(p_{13}\)};
    \node at (0,1) {\(H\)};
    \node[fill=white,inner sep=1pt,font=\scriptsize] at (0,16) {\(w>u\)};
    \node[font=\scriptsize] at (-7,12) {\(p_{03}\)};
    \node[font=\scriptsize] at (-9,6) {\(c\)};
    \node[font=\scriptsize] at (9,6) {\(c\)};
    \node[black!75,font=\scriptsize] at (-7,-1) {\(c\)};
    \node[black!75,font=\scriptsize] at (7,-1) {\(s_1\)};
    \node[circle,fill=black,inner sep=1pt] at (Hb) {};
    \node[circle,draw=black,fill=white,thick,inner sep=1pt] at (Pv) {};
    \foreach \pt in {PDi,PDj}{\node[rectangle,draw=black,fill=white,semithick,inner sep=1pt] at (\pt) {};}
    \foreach \pt in {Pi,Pj}{\node[circle,fill=black!80,inner sep=1pt] at (\pt) {};}
    \node[above=2pt,font=\scriptsize] at (Pv) {\(4{:}v\)};
    \node[left=2pt,font=\scriptsize] at (PDi) {\(0{:}D_i\)};
    \node[right=2pt,font=\scriptsize] at (PDj) {\(3{:}D_j\)};
    \node[below left=1pt,font=\scriptsize] at (Pi) {\(1{:}i\)};
    \node[below left=1pt,font=\scriptsize] at (Pj) {\(2{:}j\)};
    \node[font=\scriptsize] at (0,-17) {Order forces \(p_{03}>p_{13}>p\ge\pi/3\)};
    \node[font=\scriptsize] at (0,-21) {Opposite edges force \(w<4/(3\sqrt3)<u\)};
    \node at (0,-26) {(b) The induced \(5\)-wheel at \(H\) and incompatible chord bounds};
  \end{scope}
\end{tikzpicture}
\caption{The tight side in Proposition~\ref{cor:length}. (a) Choose \(H\) at the largest inner spoke (\(w>u=4/5\)) and label the vertices so that \(Hi\) is tight, with \(\{s_1,s_2\}=\{c,l\}\) as multisets. The two completions force the cross edge \(D_i D_j\). (b) In the induced \(5\)-wheel \((D_i,i,j,D_j,v)\) at \(H\), tightening the spokes to \(D_i,D_j\) forces \(p_{03}>\pi/3\), whereas the opposite-edge inequality on \(H,v,D_i,D_j\) gives \(w<u\).}
\label{fig:five-wheel-subdivision}
\end{figure}
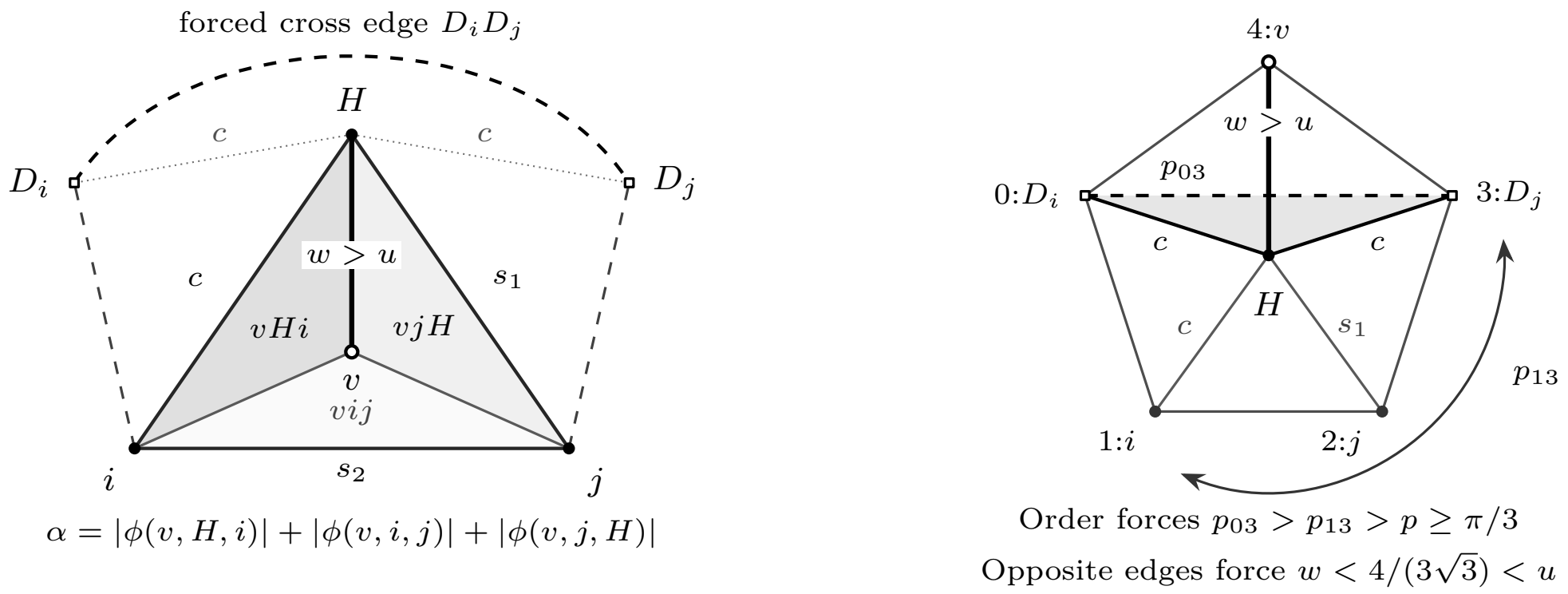

\begin{proposition}[Active turn]\label{cor:length}
Suppose that in a reduced one-letter extension we have tightened
all active spokes at \(P\). Then every active normal argument is
less than \(\pi/3\). In particular, \((L-1)\Delta<\pi/3\).
\end{proposition}
\begin{proof}
Apply \eqref{eq:fan} with \(x=x_0\), \(y=x_{L-1}\), \(v=x_{L+1}\).
Write \(l=|\ang xy|\) for the chord modulus and \(\nu=\pi-\alpha\)
for the supplement of the outer phase. Suppose that
\(p=p_{0,L-1}=\Arg(a+l e^{i\nu})\ge\pi/3\).
Now \(1+(l/a)e^{i\nu}\) has modulus at most \(b/a<3\).
Moving this point radially out to modulus \(3\) decreases its
argument as seen from \(1\). So \(\nu\ge\Arg(3e^{i\pi/3}-1)\),
and hence \(\cos\alpha\ge-1/\sqrt{28}\).

Choose \(H\in\{P,x,y\}\) with \(w=|\ang Hv|\) maximal.
We first show that \(w>u\). If not, then since \(c\le1/\sqrt3\)
(Corollary~\ref{cor:wheel}), the two inner faces opposite tight
edges would each have absolute phase greater than \(\omega\)
(Lemma~\ref{lem:large-modulus}). Thus \(\alpha>2\omega\).
But then the outer determinant would give
\[
       2l-1/l\le\frac{2a+l^2-1}{2al}\le\cos\alpha
                                <\cos(2\omega)=2u-1/u .
\]
Hence \(l<u\). Applying the lemma to the remaining face gives
\(\alpha>3\omega\), a contradiction since
\(\cos(3\omega)=-3k/10<-1/\sqrt{28}\).

Label the remaining two outer vertices \(i,j\) so that \(|\ang Hi|=c\).
Let \(D_i,D_j\) complete \(vHi,vHj\), respectively. Each of
\(D_i,D_j\) completes just its own face and the outer face, because
the outer charge is the sum of the three inner charges, which all
have the same weak sign by coherence. So in \(G(vH)\) there are
edges \(iD_i\) and \(jD_j\), but neither of the two edges obtained
by transposing the completing letters. There is also no edge between
the two remaining outer vertices, since the subdivided four-set is
uncharged. By the chain graph property there is therefore a cross
edge \(D_iD_j\). The five bases
\[
 vHiD_i,\quad vHjD_j,\quad vHD_iD_j,\quad HijD_i,\quad HijD_j
\]
exhaust all possibilities by Lemma~\ref{lem:local}. They form a
wheel with pole \(H\) and rim \((D_i,i,j,D_j,v)\)
(Figure~\ref{fig:five-wheel-subdivision}). We restrict to these
six positions. Since \(H,v\) uniquely complete the pair just joined,
Corollary~\ref{cor:contact} allows us to tighten the two \(D\)-spokes,
keeping the remaining four positions fixed. Conjugating if necessary
so that \(\phi(H,i,j)=-\alpha\) leaves the moduli unchanged.
We retain the positive quantity \(p=\Arg(a+l e^{i(\pi-\alpha)})\)
from the outer triangle. The other two outer moduli still have
product \(|\ang ij||\ang jH|=cl\). At \((i,H)\) the conjugated
displacement of \(j\) is \(cl e^{-i\alpha}-ca=-c(a+l e^{i\nu})\),
and that of \(D_j\) has argument \(p_{13}\) by~\eqref{eq:displaced}.
Since the basis \(HijD_j\) gives \(p_{13}-(p-\pi)>\pi\)
(Lemma~\ref{lem:cone}), we can extend the interval at its tight
left end to obtain \(p_{03}>p_{13}>p\).

\stage{Opposite edges}
Apply Lemma~\ref{lem:opposite-edges} to \(v,H,D_i,D_j\),
setting \(t=|\ang{D_i}{D_j}|=|a-bK_{03}|\), \(\rho=|K_{03}|\)
and \(h=1-2a\). The Gram determinant of \(H,D_i,D_j\) is
\(b^2(1-\rho^2)\), so \(wt\le h\rho\). But \(p_{03}>\pi/3\) implies
\[
 t^2>a^2-ab\rho+b^2\rho^2\ge3b^2\rho^2/4.
\]
Consequently \(w<2h/(\sqrt3\,b)<4/(3\sqrt3)<u\), a contradiction.

By the ordering of the active intervals, their arguments are all
bounded above by the one just considered. Hence by
Theorem~\ref{thm:radial} we have the final assertion.
\end{proof}

\subsection{The angles at a subdivision}\label{sec:subdiv-angles}

Order the outer vertices cyclically so that the three phases
\(F_i\) at \(v\) in~\eqref{eq:fan} are positive. We wish to compare
their sum \(\alpha\) with a sum of angles in \(v^\perp\).

Let \(u_1,u_2,u_3\) be unit vectors in cyclic order. Assume that
each \(K_i=\ang{u_i}{u_{i+1}}\) lies in the open upper half-plane,
with indices taken modulo three. Defining the angles as follows,
we have
\begin{equation}\label{eq:cartan-sum}
  B_i=\Arg(i(1-K_i))\in(0,\pi/2),\qquad \sum B_i\ge\pi.
\end{equation}
To prove this version of Cartan's angular inequality
\cite{Cartan32,Goldman99}, rotate the three normals as in the
proof of Theorem~\ref{thm:sharpsteps}. By definition
\(\Re(e^{-iB_i}K_i)=\cos B_i\), so on step \(i\) the rotation
by \(-B_i\) gives a spherical distance of exactly \(B_i\).
With \(S=\sum B_i\), the three rotations give
a path of length \(S\) from \(u_1\) to \(e^{-iS}u_1\).
If \(S<\pi\), our path must coincide with the unique shortest
arc, which lies on the circle of scalar multiples of \(u_1\).
Undoing the rotations would then give \(u_1=u_2=u_3\),
contrary to \(\Im K_i>0\).

In any inner triangle, let \(r,s\) be the moduli of the arms at \(v\), \(l\) the modulus of the opposite edge and \(F>0\) the phase. Since the triangle lies in a basis, \(r\) and \(s\) are less than \(1\). Lift the other rays to \(rv+\sqrt{1-r^2}\,u_i\) and \(sv+\sqrt{1-s^2}\,u_{i+1}\), and set \(m=rs\) and \(H=\sqrt{(1-r^2)(1-s^2)}\). Taking the inner product and using the definition of the projected angle gives
\begin{equation}\label{eq:cartan-angle}
  K_i=\frac{l e^{iF}-m}{H},\qquad
  \tan B_i=\frac{\lambda/l-\cos F}{\sin F},\qquad
  \lambda=m+H=\cos(\arccos r-\arccos s).
\end{equation}

\subsection{A phase bound from the opposite edge}\label{sec:chordproof}

For \(M=9\) or \(17\) set \(c=c_M\). In the formula for the projected angle, \eqref{eq:cartan-angle}, the arms appear only via \(\lambda\). To obtain an upper bound on \(\lambda\) in terms of the chord of the phase \(F\), introduce the quantities
\[
 h=1-2a,\qquad z_l=\sin(\gamma(l)/2),\qquad
 J_*(l)=\frac{1+l^2-2z_l}{2(l+z_l)},\qquad t=\frac{11}{20}.
\]
Thus \(4abz_l^2=l^2-h^2\) and \(z_c=\sin(\Delta/2)\).

\begin{lemma}[Phase chord]\label{lem:chord}
If \(M=9\), set \(J(l)=J_*(c)\). If \(M=17\), interpolate linearly
in \(l^2\) between \(J(c)=J_*(c)\) and \(J(t)=t\), and then set
\(J(l)=t\) for \(l\ge t\). Any completable face as in
Lemma~\ref{lem:phase} satisfies
\begin{equation}\label{eq:chord-phase}
 \lambda\le l+\sqrt{lJ(l)}\,|1-e^{iF}|,\qquad
 J(l)>\tfrac12,\qquad J(l)/l<2 .
\end{equation}
\end{lemma}

\begin{proof}
Throughout this and the next subsection the following bounds
suffice for all the scalar inequalities. Enclose
\(\pi/4=2\arctan(1/3)+\arctan(1/7)\) between alternating sums
through degrees \(15,17\). On \([0,2\pi/3]\) take alternating sums
through degrees \(14,12\), respectively, for lower and upper bounds
on \(\cos x\) and \(\sin x/x\), and round both endpoints of each
square root outwards to multiples of \(10^{-9}\), checking by
squaring. These bounds give \(1/2<J_*(c)<1<2c\) in both cases.
Also, at seventeen, \(J_*(t)<t<J_*(c)\), and the slope of \(J\)
as a function of \(l^2\) has absolute value less than \(7\).

With \(m=rs,\ H=\sqrt{(1-r^2)(1-s^2)}\) and \(\lambda=m+H\)
as before, it suffices by~\eqref{eq:volume} to show
\begin{equation}\label{eq:chord-test}
 \mathcal V(l,r,s)+l^2+m^2-H^2
 \le m\left(2l-\frac{(\lambda-l)_+^2}{J(l)}\right)
\end{equation}
subject to \(\gamma(l)+\gamma(r)+\gamma(s)\le\pi\) and all moduli being at least \(c\). For the left-hand side is at least \(2lm\cos F\), and \(|1-e^{iF}|^2=2(1-\cos F)\).

\stage{Reduction to the boundary}
The right-hand side is the infimum over \(\xi\ge0\) of
\[
 m\{2l+2\xi(l-H)+J(l)\xi^2\}-2\xi m^2 .
\]
Fix the arms. Since \(J\) is piecewise affine in \(l^2\), the expression above is concave in this variable on each piece, while the left-hand side is convex by~\eqref{eq:volume}. So only angular equality, \(l=c\) and, at seventeen, \(l=t\) need checking.

Next fix \(l,H\). Since \(H\le b<3/4\) and \(2l>(H-l)_+^2/J(l)\), the term in braces is positive, making the right-hand side concave in \(m^2\). For convexity on the left, single out \(l\) in~\eqref{eq:foci}. The squared distances are \((1+y)^2-y(1-r^2)/(ab)\) and its analogue for \(s\). Their sum and product are affine in \(m^2\), since \(r^2+s^2=1+m^2-H^2\) and \(r^2s^2=m^2\). The square of the sum of distances is the sum of the squared distances plus twice the square root of their product. This is concave and enters with a minus sign before taking the supremum.

The squared arm moduli are roots of a quadratic, their sum and product given by the two identities above. Thus \(m^2\) can increase or decrease if the arms are distinct, both exceed \(c\) and the angular inequality is strict. Take the endpoints of the component containing the current value of \(m^2\). The feasible set is compact since each arm is at most \(h/c<1\). If \(r=s\), then \(\lambda=1\) makes the right-hand side affine in \(r^2\), while the left-hand side is convex. So up to symmetry we may further assume angular equality or \(s=c\).

\stage{Angular equality}
Here \(\mathcal V=0\). With \(\sigma=\gamma(r)\) and \(\tau=\gamma(s)\), half-angle addition gives
\[
 H=4ab\cos(\sigma/2)\cos(\tau/2),\quad
 z_l=\cos((\sigma+\tau)/2),\quad m^2-H^2=l^2-2Hz_l .
\]
Since \(l^2-z_l^2=h^2(1-z_l^2)>0\), we have \(|H-l|<m<H+l\). Thus the least \(J\) consistent with~\eqref{eq:chord-test} is
\[
 \frac{m(\lambda-l)}{H+l-m}
 =\frac{m(\lambda-z_l)}{l+z_l}
 =\frac{\lambda^2-2z_l\lambda+l^2}{2(l+z_l)}
 \le J_*(l),
\]
since \(z_l<l<\lambda\le1\), with equality in the bound for equal arms. In \(J_*(l)=(1-z_l)\{1-2ab(1+z_l)\}/(l+z_l)\) both numerator factors and the reciprocal of the denominator are positive, decreasing and convex in \(l^2\). The same holds for their product, and comparison at the endpoints gives \(J_*\le J\).

\stage{One tight arm}
With \(s=c\) and \(J=J(l)\), apply~\eqref{eq:foci}, singling out \(r\). For the square of the sum of distances we use the lower bound
\[
 a^2 b\big(D_\Delta(y)+D_{\gamma(l)}(y)\big)^2\ge A+By+Cy^2 .
\]
If \(l=c\), the two distances are equal. If \(l=t\), apply the triangle inequality to \(e^{i\Delta}-y\) and \(1-ye^{-i\gamma(l)}\). Squaring gives
\[
\begin{array}{c|ccc}
 & A & B & C\\ \hline
 l=c &4a^2b&-4abh&4a^2b\\
 l=t &ab&\{\sqrt{(4a-1)(1-l^2)(l^2-h^2)}-(1-l^2)\}/2&a(1-l^2).
\end{array}
\]
Write \(U=U(r)=A-a(1-r^2)\ge0\) and \(v=1+z_c\). Apply the tangent inequality \(1/y\ge2v-v^2 y\) only to the reciprocal term in the expansion of \((1+1/y)(-U-By-Cy^2)\). The coefficient is nonpositive, so we obtain a quadratic upper bound in \(y\) whose maximum gives
\[
 \mathcal V(l,c,r)\le V(r):=
 \frac{(B+C-v^2U)^2}{4C}-B-(1+2v)U .
\]
Writing \(R(r)=\sqrt{1-r^2}\), it suffices by~\eqref{eq:chord-test}
to prove positivity of
\[
 P(r)=\frac Jr\{b-l^2-r^2+2lcr-V(r)\}
       -c\{cr+\sqrt b\,R(r)-l\}^2 .
\]

\stage{A supporting quadratic}
The factor \(1/r\) in \(P\) leaves only one cubic and one reciprocal
term outside the circle term. We can bound \(P\) below by a quadratic
coinciding with it at \(c\) and tangent to it at an interior point
(Figure~\ref{fig:polar-support}(a)). Indeed, up to a polynomial of
degree at most two, \(P\) is
\[
 -\frac{u}{r}-w r^3+2c\sqrt b\,(l-cr)R(r),\qquad
 u=J(V(0)+l^2-b),\qquad w=\frac{Jv^4a^2}{4C}.
\]
Choose \(q=1-z_l\) in \((c,1)\) and put \(D(r)=1-qr+R(q)R(r)\).
Let
\[
 K=\frac{P(c)-P(q)-(c-q)P'(q)}{(c-q)^2}.
\]
Now for \((M,l)=(9,c),(17,c),(17,t)\), direct calculation gives
\begin{equation}\label{eq:tight-arm}
\begin{aligned}
 u-cq^2w&>1/40, & (l-a)(1-q)-(l-c)D(c)&>1/50,\\
 P(q)&>1/10^4, & 4KP(q)-P'(q)^2&>1/10^5 .
\end{aligned}
\end{equation}
For example, one can use the scalar bounds above, together with
\(R'(q)=-q/R(q)\) and
\(V'(q)=-aq\{v^2(B+C-v^2U(q))/C+2(1+2v)\}\).

To see why it suffices to check these point values, use the
circle identity
\[
 R(r)-R(q)-R'(q)(r-q)=-\frac{(r-q)^2}{R(q)D(r)} .
\]
It follows that for \(r\ne q\) and some constant \(C_0\) independent
of \(r\),
\[
 \frac{P(r)-P(q)-P'(q)(r-q)}{(r-q)^2}
 =C_0-\frac{u}{rq^2}-wr
       -\frac{2c\sqrt b}{R(q)}\frac{l-cr}{D(r)} .
\]
The right-hand side has its minimum on \([c,1]\) at \(c\).
The two middle terms together increase from their value there
by \((r-c)(u/(crq^2)-w)\ge0\). Also
\((l-cr)D(c)\le(l-a)D(r)\) by concavity of \(D\) and the checks
at \(c,1\). So we get
\[
 P(r)\ge Q(r):=P(q)+P'(q)(r-q)+K(r-q)^2>0
\]
by~\eqref{eq:tight-arm}. This establishes the desired phase chord
bound.
\end{proof}

\subsection{The two short obstructions}

For each inner face set \(d=F-6(B-\pi/3)\). Thus
by~\eqref{eq:cartan-sum} the sum of the three \(d\)'s is at most
the outer phase \(\alpha\). We shall prove that if \(0<F\le D=7\pi/12\)
then
\[
 \begin{array}{ll}
 M=9  & d\ge5\pi/18,\\[2pt]
 M=17 & d>5\pi/26,\qquad d>19\pi/52-16(t-l)_+ .
 \end{array}
\]

\stage{One face}
Let \(A_l=\sqrt{J(l)/l}\). From \(\lambda\le1\)
and~\eqref{eq:chord-phase} we have \(B\le\min(U_l,G_l)\), where
\[
 \tan U_l(F)=\frac{1/l-\cos F}{\sin F},\qquad
 \tan G_l(F)=\frac{A_l+\sin(F/2)}{\cos(F/2)}
\]
define acute angles decreasing with \(l\). We use \(G_l\) up to
some phase \(f\), and \(U_l\) thereafter. With the factor \(6\)
chosen as above, the first bound on \(d\) decreases with the phase
and the second is concave in the phase. Indeed \(A_l^2<2\) gives
\[
 G_l'=\frac{1+A_l\sin(F/2)}{2(1+2A_l\sin(F/2)+A_l^2)}>\frac16,
 \qquad U_l''=\frac{l(1-l^2)\sin F}{(1+l^2-2l\cos F)^2}>0 .
\]
At \(l=c\), and also at \(l=t\) for seventeen, take the crossing \(2\sqrt{lJ(l)}\sin(f/2)=1-l\), so that \(0<f<\pi/3\). We check both bounds at the crossing and the second at \(D\). At \(D\), \(U_l(D)<w\) amounts to \(l\cos(D-w)>\cos w\). In particular we obtain \(U_c(D)<3\pi/8\) and \(U_t(D)<11\pi/30\), hence \(d>\pi/3\) and \(d>23\pi/60\), respectively.

\stage{The crossing at \(c\)}
For the first bound in each case reduce \(l\) to \(c\).
The crossing corresponds to equal arms with equality in the
angular inequality. Indeed, take \(\gamma(r)=\gamma(s)=(\pi-\Delta)/2\),
so that \(m+H=1\). In the triangle with sides \(c,m,H\) write
\[
 c e^{if}=m+H e^{2i\theta},\qquad 0<f<2\theta<\pi .
\]
Using the equality formula for \(J_*(c)\) we get
\(2cm(1-\cos f)=H^2-(m-c)^2=m(1-c)^2/J_*(c)\), as required.
Also \(1-ce^{if}=H(1-e^{2i\theta})\), so both angles equal \(\theta\).
By the cosine rule
\[
 \cos(2\theta-f)=z_c/c=\sin\Delta,\qquad
 f=2\theta-\pi/2+\Delta,\qquad
 \cos\theta=c\sin(\theta+\Delta),
\]
where the last equality follows by rotating through \(-\theta\).
It follows that \(d\ge3\pi/2+\Delta-4\theta\).
At nine, \(\sin(\pi/3+\Delta)=\cos(\Delta/2)\) gives
\(\theta=\pi/3\). At seventeen, \(\theta_*=17\pi/52+\Delta/4\)
satisfies \(c\sin(\theta_*+\Delta)>\cos\theta_*\), so
\(\theta<\theta_*\). These give the required bounds.

\stage{The crossing at \(t\) for seventeen}
Here \(G_t(F)=\pi/4+F/4\), and \(f=2\arcsin(9/22)\).
At \(f\) the bound is \(\pi/2-\arcsin(9/22)>19\pi/52\)
since \(\sin(7\pi/52)>9/22\). This establishes the second bound
for \(l\ge t\). For \(c\le l\le t\) keep the same value of \(f\).
At \(F=f,D\) we have \(|\partial_l U_l(F)|\le1/\sin F<2\).
For the other angle on \(c<l<t\), use \(J\ge l\) and the slope
bound in Lemma~\ref{lem:chord} to get
\[
 |(\log A_l)'|\le 7l/J+1/(2l)<8,\qquad
 \frac{\partial G_l(f)}{\partial\log A_l}
 =\frac{\cos(f/2)}{A_l+A_l^{-1}+2\sin(f/2)}
 \le\frac12\sqrt{\frac{13}{31}}<\frac13 .
\]
So the decrease in \(d\) is at most \(16(t-l)\).

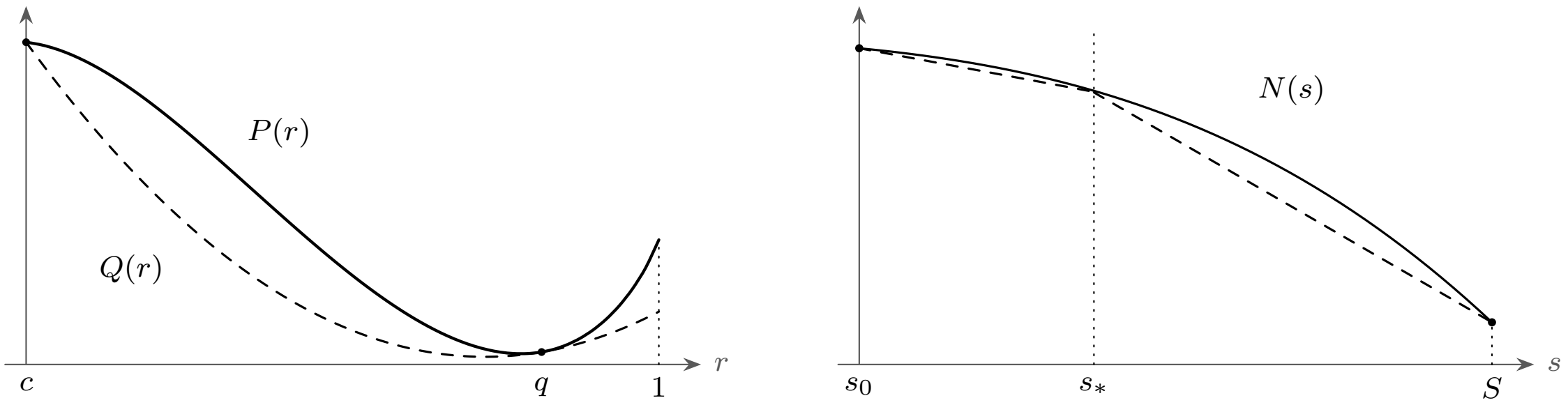
\begin{figure}[htbp]
\centering
\begin{tikzpicture}[x=1mm,y=1mm,font=\footnotesize,>=Stealth,
                    line cap=round,line join=round]
  \draw[->,black!65] (-2,0)--(64,0) node[right]{\(r\)};
  \draw[->,black!65] (0,0)--(0,34);
  \draw[semithick,dashed] plot[smooth] coordinates {(0.000,30.571) (1.250,28.881) (2.500,27.241) (3.750,25.649) (5.000,24.107) (6.250,22.614) (7.500,21.171) (8.750,19.777) (10.000,18.432) (11.250,17.136) (12.500,15.889) (13.750,14.692) (15.000,13.544) (16.250,12.445) (17.500,11.395) (18.750,10.395) (20.000,9.444) (21.250,8.542) (22.500,7.690) (23.750,6.886) (25.000,6.132) (26.250,5.427) (27.500,4.772) (28.750,4.165) (30.000,3.608) (31.250,3.100) (32.500,2.642) (33.750,2.232) (35.000,1.872) (36.250,1.561) (37.500,1.299) (38.750,1.087) (40.000,0.924) (41.250,0.810) (42.500,0.745) (43.750,0.730) (45.000,0.764) (46.250,0.847) (47.500,0.979) (48.750,1.160) (50.000,1.391) (51.250,1.671) (52.500,2.001) (53.750,2.379) (55.000,2.807) (56.250,3.284) (57.500,3.810) (58.750,4.386) (60.000,5.010)};
  \draw[thick] plot[smooth] coordinates {(0.000,30.571) (1.250,30.366) (2.500,30.041) (3.750,29.606) (5.000,29.071) (6.250,28.446) (7.500,27.740) (8.750,26.961) (10.000,26.118) (11.250,25.218) (12.500,24.269) (13.750,23.277) (15.000,22.249) (16.250,21.190) (17.500,20.108) (18.750,19.009) (20.000,17.896) (21.250,16.777) (22.500,15.657) (23.750,14.540) (25.000,13.432) (26.250,12.338) (27.500,11.263) (28.750,10.212) (30.000,9.191) (31.250,8.203) (32.500,7.255) (33.750,6.351) (35.000,5.497) (36.250,4.698) (37.500,3.960) (38.750,3.289) (40.000,2.691) (41.250,2.172) (42.500,1.740) (43.750,1.402) (45.000,1.165) (46.250,1.040) (47.500,1.035) (48.750,1.161) (50.000,1.431) (51.250,1.861) (52.500,2.465) (53.750,3.267) (55.000,4.293) (56.250,5.579) (57.500,7.177) (58.750,9.177) (60.000,11.829)};
  \draw[thin,dotted] (60,0)--(60,11.829);
  \node[below] at (0,0) {\(c\)};
  \node[below] at (60,0) {\(1\)};
  \node[below] at (48.880,0) {\(q\)};
  \fill (0,30.571) circle[radius=1.05pt];
  \fill (48.880,1.182) circle[radius=1.05pt];
  \node at (24,22) {\(P(r)\)};
  \node at (10,9) {\(Q(r)\)};
  \node at (30,-8) {(a) A quadratic below \(P\)};
  \begin{scope}[shift={(79,0)}]
\draw[->,black!65] (-2,0)--(64,0) node[right]{\(s\)};
    \draw[->,black!65] (0,0)--(0,34);
    \draw[dotted] (22.255,0)--(22.255,32);
    \draw[dotted] (60,0)--(60.000,4.000);
    \node[below] at (0,0) {\(s_0\)};
    \node[below] at (22.255,0) {\(s_*\)};
    \node[below] at (60,0) {\(S\)};
    \draw[semithick] plot coordinates {(0.000,30.000) (1.200,29.881) (2.400,29.754) (3.600,29.618) (4.800,29.471) (6.000,29.315) (7.200,29.148) (8.400,28.970) (9.600,28.781) (10.800,28.580) (12.000,28.366) (13.200,28.140) (14.400,27.900) (15.600,27.646) (16.800,27.378) (18.000,27.095) (19.200,26.797) (20.400,26.483) (21.600,26.153) (22.800,25.805) (24.000,25.441) (25.200,25.058) (26.400,24.657) (27.600,24.237) (28.800,23.798) (30.000,23.339) (31.200,22.860) (32.400,22.359) (33.600,21.837) (34.800,21.294) (36.000,20.728) (37.200,20.139) (38.400,19.527) (39.600,18.890) (40.800,18.230) (42.000,17.545) (43.200,16.834) (44.400,16.098) (45.600,15.336) (46.800,14.547) (48.000,13.731) (49.200,12.888) (50.400,12.017) (51.600,11.118) (52.800,10.190) (54.000,9.233) (55.200,8.246) (56.400,7.230) (57.600,6.184) (58.800,5.107) (60.000,4.000)};
    \draw[semithick,dashed] (0.000,30.000)--(22.255,25.867) (22.255,25.809)--(60.000,4.000);
    \fill (0.000,30.000) circle[radius=1.1pt];
    \fill (60.000,4.000) circle[radius=1.1pt];
    \node at (41,26) {\(N(s)\)};
    \node at (30,-8) {(b) Two linear lower bounds};

  \end{scope}
\end{tikzpicture}
\caption{Two comparisons in the proof for short rims.
In (a), for \(M=17,\ l=c\), the dashed quadratic agrees with \(P\)
at \(c\) and is tangent at \(q\).
In (b) the two dashed segments bound \(N\) from below on the
intervals to the left and right of \(s_*\), respectively.}

\label{fig:polar-support}
\end{figure}

\begin{theorem}[Seven and nine positions]\label{thm:short}
Every nonwheel has a modulus at most \(c_9\). A reduced extension
of \(W_7\) with four active positions has a modulus strictly less
than \(c_{17}\).
\end{theorem}
\begin{proof}
In the former case suppose all moduli exceed \(c=c_9\).
After reduction apply Lemmas~\ref{lem:extension} and~\ref{lem:block}.
Retaining the poles and rim indices \(0,1,L,L+1,L+2\), we have
odd gaps with only \(01\) marked, giving \(W_5\) with two active
positions. Renumber from \(0\) to \(4\) and take
\((x,y,v)=(x_0,x_1,x_3)\) in~\eqref{eq:fan}.
In the latter case suppose all moduli are at least \(c=c_{17}\).
Tighten the four active spokes as in Section~\ref{sec:activespokes},
and take \((x,y,v)=(x_0,x_3,x_5)\).

In both cases write \(\nu=\pi-|\phi(P,x,y)|\) for the supplement
of the absolute outer phase. With \(x,P,y\) in cyclic order, the
three phases at \(v\) are positive by Section~\ref{sec:turn}.
So by~\eqref{eq:fan}, \eqref{eq:cartan-sum} and~\eqref{eq:deficit} we have
\[
 \sum d_i\le\sum F_i=\pi-\nu,\qquad F_i\le\pi-\nu-3\Delta .
\]

\stage{At nine}
We have merely restricted to a subset of the rays. No spokes have been altered, so all three outer moduli are still strictly greater than the threshold.
This forces \(\nu>\pi/6\). Otherwise the outer Gram determinant would
be strictly less than \(1-3a-2c^3\cos(\pi/6)=0\), since
\(c^{-3}-3c^{-1}=\sqrt3\). So \(F_i<\pi/2\). The three lower
bounds \(5\pi/18\) contradict \(\sum d_i<5\pi/6\).

\stage{At seventeen}
Write \(l=|\ang xy|\), \(G=3\Delta\), \(Z=K_{03}\), so
\(le^{i\nu}=bZ-a\). By Proposition~\ref{cor:length} and the
odd-gap bound we may apply Theorem~\ref{thm:radial}.
Since \(\Arg Z\ge G\), we have
\[
 \nu\ge\Arg(be^{iG}-a)>\pi/4+1/90 .
\]
Indeed the argument decreases radially and increases along the
upper unit semicircle, and the imaginary part of \(be^{iG}-a\)
after rotation through \(-(\pi/4+1/90)\) is positive.
So \(F_i<3\pi/4-3\Delta<D\).
The first estimate \(d_i>5\pi/26\) gives \(\nu<11\pi/26\).
The second estimate applied to the face with opposite modulus \(l\)
then gives
\[
 \pi-\nu>2\cdot5\pi/26+19\pi/52-16(t-l)_+
           =3\pi/4-16(t-l)_+ .
\]
It remains to establish the incompatible bound
\begin{equation}\label{eq:turn-price}
 l> L(\nu):=t-(\nu-\pi/4)/16 .
\end{equation}

\stage{Two straight lines}
With the rotation bounds \(s_0=3G/2,\ S=2\pi/3\),
\eqref{eq:mean-step} gives some \(s\in[s_0,S]\) such that
\[
 l\cos(s-\nu)\ge N(s):=b\cos(3g(s/3))-a\cos s.
\]
It suffices to place two straight lines below \(N\), one starting
from each endpoint (Figure~\ref{fig:polar-support}(b)).
For this we first check concavity. Indeed, with
\(u=\cos(s/3),\ v=(c+au)/b\) the triple-angle formula gives
\[
 N=4bv^3-3c-4au^3,\quad N_u=12a(v^2-u^2),\quad
 N_{uu}=24a(av/b-u).
\]
Since \(3/4<u<v<1\) and \(a/b<1/2\), this is an increasing
concave function of \(u\), which is itself concave.

Take \(s_*=13/10\). For each row of the table use the endpoint
\(e\), the slope \(-p\) and the indicated end \(w\) of the range
for \(\nu\).
\[
\begin{array}{c|ccc}
 \text{range of }s & e & p & w \\ \hline
 {[s_0,s_*]} & s_0 & 1/28 & \pi/4+1/90 \\
 {[s_*,S]} & S   & 1/9  & 11\pi/26
\end{array}
\]
Substituting in the cubic and using the scalar bounds in the
proof of Lemma~\ref{lem:chord} gives in both rows
\[
 N(s_*)>N(e)-p(s_*-e),\qquad
 N(e)+p(e-w)-\frac{25p^2}{24}>L(w).
\]
Even the smaller of the two margins in the second comparison
exceeds \(1/(2\cdot10^4)\). The first comparison and concavity give
\(N(s)\ge N(e)-p(s-e)\). For \(|x|\le\pi/2\) we also have
\[
 px-\tfrac12(1-\cos x)\le 25p^2/24 .
\]
Indeed the maximum occurs at \(x=\arcsin(2p)<1/4\), where
\((1-\cos x)/2\ge6x^2/25\). Apply this with \(x=s-\nu\), which
lies in the indicated range by the bounds on \(s,\nu\).
Since \(l>1/2\) we get
\[
 l\ge N(e)+p(e-\nu)-25p^2/24>L(\nu).
\]
In the last comparison the difference is affine in \(\nu\)
and smallest at \(w\), because \(1/28<1/16<1/9\).

\end{proof}

\section{A chord of the pole line}\label{sec:poles}

What lower bound can we ensure for all ordinary squared spokes as we slide the pole along the projective line through \(P,Q\)? If only one pair is active, a balanced projection will control the loss at both points of contact and the gain elsewhere. If the interval of activity is longer, the chord between its endpoints will control both the number of steps and the amount by which we can improve the spokes.

Suppose \(P,Q\) are distinct rays and all pairwise moduli are at least \(c>1/2\). We may choose the phases of the two poles so that \(\ang PQ=R\in[c,1)\). For any other ray \(v\), define
\[
 p_v=|\ang Pv|^2,\qquad q_v=|\ang Qv|^2,\qquad
 J_v=\ang Pv\ang vQ-Ra.
\]
That is, \(J_v\) is the complex conjugate of the displacement in~\eqref{eq:slack} for \((x,y)=(P,Q)\) and bound \(a\). For \(|\xi|=1\) and \(0\le t\le1\), let \(M(t)=[P+t\xi Q]\) be represented by a unit vector. Then
\begin{equation}\label{eq:motion}
 |\ang{M(t)}v|^2-a=
 \frac{p_v-a+t^2(q_v-a)+2t\Re(\xi J_v)}{1+t^2+2tR\Re\xi}.
\end{equation}

Given a basis \(PQAB\), we say \(v\) is ordinary with respect to the contacts \(A,B\) if neither \(PQAv\) nor \(PQBv\) is a basis. So by Lemmas~\ref{lem:winding} and~\ref{lem:cone}, if \(\Arg J_A=\psi_1>0\) and \(\Arg J_B=-\psi_2<0\), then \(\psi_1+\psi_2>\pi\) and
\[
 \psi_1-\pi<\Arg J_v<\pi-\psi_2 .
\]
So in the coordinate \(z=\ol J/a\) all ordinary points lie in the
sector between \(-\ol J_A/a,-\ol J_B/a\) containing the positive
real axis and satisfy \(|R+z|=\sqrt{p_v q_v}/a\ge1\).
The two boundary rays meet the circle \(|R+z|=1\) at the endpoints
of a chord, and each ordinary point lies on its ray beyond this
chord, since \(0\) is inside the disk.

\stage{Choosing the direction}
Let \(C\) be a chord of a unit circle with center \(R\) or \(-R\), and suppose that the chord crosses the positive real axis. Write its supporting line as \(\Re(N\ol z)=h\), where \(|N|=1,\ h>0\). Then
\[
 \max_{|\xi|=1}\min_{z\in C}\frac{\Re(\xi\ol z)}{1+R\Re\xi}
                =\frac h{1+R\Re N}=:X .
\]
The dilates about zero of the unit disk centered at \(R\) first touch this line at \(z_*=X(R+N)\). This point lies on the chord. For a chord of the circle with center \(R\) this follows from \(X<1\) and convexity of the disk. For center \(-R\) the midpoint is \(-R+DN\), where \(D=h+R\Re N>h>X>0\) since \(\Re N>0\). So \(z_*\) lies between the point of intersection with the real axis and the midpoint. Testing at \(z_*\) gives the required upper bound, attained only for \(\xi=N\).

We shall apply this twice to~\eqref{eq:motion}. If both contacts are tight at each pole, take the chord with endpoints \(-\ol J_A/a,-\ol J_B/a\) on the circle with center \(R\). Its normal maximizes the smaller of the two losses at \(t=1\). For a whole interval of activity the ordinary chord of the circle with center \(-R\) gives the largest gain ensured by the sector and disk alone.

\subsection{The compression at two contacts}

Project the contacts and one ordinary ray onto the plane of the
poles. We consider first the case in which a weighted sum of the
three projected rank-one matrices is scalar.
A contraction reduces the general case to this one. To measure
its effect on the contacts we need the largest norm of a vector
in the plane having overlap of modulus one with both contacts.

\begin{lemma}[A balanced projection]\label{lem:three-columns}
Suppose \(A_1,A_2,v\) are unit vectors with all pairwise squared
moduli at least \(a>1/4\). Assume that their projections onto a
common complex plane, denoted by hats, are pairwise linearly
independent and satisfy
\[
 q_1\widehat A_1\widehat A_1^*+
 q_2\widehat A_2\widehat A_2^*+\widehat v\widehat v^*=T I,\qquad
 q_i>0,\quad q=q_1+q_2,\qquad T=a(1+q)<1.
\]
Define
\[
 \frac1K=\max\{\norm d^2:d\text{ in the plane},\
          |\ang d{A_1}|=|\ang d{A_2}|=1\}
\]
and put \(H=T-qK,\ U=1-K,\ V=1-H\).
Then \(C=(U-K)^2-a\ge0\) and
\begin{equation}\label{eq:shared-slack}
 a\le KH+(U-K-H/q)V+\sqrt{qKVC}.
\end{equation}
\end{lemma}

\begin{proof}
The Gram matrix of the projected columns, weighted by \(\sqrt{q_1},\sqrt{q_2},1\) respectively, is \(T(I-zz^*)\), where \(z\) is a unit kernel vector with all entries nonzero. Taking \(A_1,A_2,-v\) as the original columns and choosing their phases suitably, we may assume all entries of \(z\) are positive. So all off-diagonal entries of this Gram matrix are negative reals. As we shall verify immediately below, the square of the common first coordinate of the projected contacts is the reciprocal of the maximum squared norm in the lemma. With this understood, we write in real coordinates
\[
 \widehat A_i=(X,r_i),\qquad \widehat v=(x,y),\qquad
 D=-K-r_1r_2>0,\qquad \ell_i=Xx+r_i y>0.
\]
The real Gram matrix allows us to choose the first axis perpendicular to the difference of the projected contacts, with \(X>0\). For given complex overlaps with the contacts, the squared norm of the vector in the plane is the value of the inverse projected Gram form on these overlaps. Its off-diagonal entry is positive, so the maximum defining \(1/K\) occurs at equal phases. Thus \(X=\sqrt K\). The opposite signs of the \(r_i\) imply \(x>0\), and balance gives \(x^2=H\).

Write \(A_i=(X,n_i),\ v=(x,w)\) and put
\[
 f=r_1+r_2,\qquad E=n_1+n_2,\qquad p=x/X,\qquad Z=qK-y^2.
\]
We require a positive quantity depending only on \(a,q\).
Now \(H+qK=T=a(1+q)\), so with \(b=1-a\) we get
\[
 \mu=a-(U-H/q)(V-qK)=a-(1-2a)^2+ab(1-q)^2/q>0.
\]
The two weighted rows are orthogonal and each has squared norm
\(T\). In coordinates this gives
\[
 q_1r_1+q_2r_2=-py,\qquad q_1r_1^2+q_2r_2^2=T-y^2.
\]
Using \(r_i^2=fr_i+K+D\) in the second equation and substituting the first gives \(qD=H-y^2+pfy\). So
\[
 \ell_1\ell_2=DZ,\qquad
 D(qr_i^2-H)=\ell_i\{\ell_{3-i}+f(pr_i-y)\}.
\]
In particular \(0<Z\le qK\).

For each pair subtract the Cauchy--Schwarz inequality on the orthogonal complement of the plane from the squared modulus bound. For the pair of contacts and the two mixed pairs this gives, respectively,
\begin{equation}\label{eq:columns}
 C\ge Uf^2+D\norm E^2,\qquad
 2\ell_i\Re\ang{n_i}w\ge\mu-UZ+V(r_i^2-H/q).
\end{equation}
For the first inequality subtract
\(\lvert\ang{n_1}{n_2}-r_1r_2\rvert^2\le(U-r_1^2)(U-r_2^2)\)
from \(\lvert K+\ang{n_1}{n_2}\rvert^2\ge a\), and for the two
mixed inequalities use
\(|\ang{n_i}w-r_i y|^2\le(U-r_i^2)(V-y^2)\).

To bring \(E\) into the mixed estimates as well, multiply each
by \(qD/\ell_i\) and add. Putting
\(Vp t=V-qU+q\mu/Z\) gives
\[
 2qD\Re\ang Ew\ge Vpt(2Xx+fy)+Vf(pf-2y).
\]
Since \(Z\le qK\), the required estimate will follow from
\(KVpt\le\sqrt{qKVC}\). Indeed,
\(a-KH-(U-K-H/q)V=K(V-qU)+\mu\le KVpt\).
So we may suppose \(t>0\). Multiply the combined mixed estimate
by \(t\) and complete the square in \(E\) using~\eqref{eq:columns}.
Substitute \(qU=V+q\mu/Z-Vpt\), \(Xx=Kp\) and
\(qD=H-y^2+pfy\) to get
\[
 qC\ge qD\norm{E-tw}^2+VH t^2+V(f-ty)^2+(q\mu/Z)f^2 .
\]
Since \(p^2=H/K\), the term \(VH t^2\) alone gives
\(KVpt\le\sqrt{qKVC}\), as required.
\end{proof}

Assume that \(A,B\) are the unique pair completing \(P,Q\) to a basis. By Corollary~\ref{cor:contact} we can make all four cross moduli equal to \(c\) by choosing first \(P\) and then \(Q\) suitably on the line through them.

\begin{proposition}\label{prop:bisector}
Suppose that \(PQAB\) is a basis with all four cross moduli equal to \(c\), where \(1/2<c\le1/\sqrt3\). Then we can choose a unit complex number \(\xi\) in~\eqref{eq:motion} such that each contact loses \(z(t)\) in squared overlap, the loss increasing from zero to some \(\lambda\ge\delta\). For any ordinary ray \(v\) and \(0<t\le1\) we then have \(|\ang{M(t)}v|^2>a+z(t)/2\). At the end of the slide,
\begin{equation}\label{eq:affine}
 2N_v>\lambda+\delta,\qquad N_v=|\ang{M(1)}v|^2-a .
\end{equation}
\end{proposition}
\begin{proof}
Order the contacts so that \(R+J_A/a=e^{i\alpha}\) and \(R+J_B/a=e^{-i\beta}\), with \(0<\alpha,\beta<\pi\). Taking \(\xi=e^{i(\beta-\alpha)/2}\), we have
\[
 \Re(\xi J_A)=\Re(\xi J_B)
 =a\big(\cos((\alpha+\beta)/2)-R\Re\xi\big)<0,
\]
since \(-1\) is in the cone spanned by \(J_A,J_B\) and we have \(\Re\xi>0\). By~\eqref{eq:motion} the final squared overlap and the loss at either contact are therefore
\[
 K=a-\lambda=\frac{a(1+\cos((\alpha+\beta)/2))}{1+R\Re\xi}>0,\qquad
 z(t)=\frac{2t(1+R\Re\xi)\lambda}{1+t^2+2tR\Re\xi}.
\]
So in particular \(\lambda>0\) and \(z'(t)>0\) for \(t<1\).

\stage{Compression}
Put \(A_1=A,A_2=B\). Then for any ordinary ray \(v\) we may write \(J_v=-\sum u_jJ_{A_j}\) with \(u_j>0\) by the open sector condition. Put \(u=u_1+u_2\). The compression to \(\Pi=\Span(P,Q)\) of the quadratic form
\[
 F=vv^*+\sum u_j A_j A_j^*-a(1+u)I
\]
is positive semidefinite. For \(P^*FQ=0\), and the values at \(P,Q\) are \(p_v-a,q_v-a\ge0\). Also any unit vector in \(\Pi\cap v^\perp\) has squared overlap at most \(1-|\ang v{A_j}|^2\le b\) with each contact. So \(a(1+u)\le bu\), that is, \(u\ge a/(1-2a)>1/2\). Similarly, testing against \(M(t)\) we get \(|\ang{M(t)}v|^2-a\ge uz(t)\).

\stage{Equal contact moduli}
Write \(e=R\Re\xi\), \(M=M(1)\) and \(N=N_v\).
Recall that \(a\le1/3\) by Lemma~\ref{lem:six-bounds}.
The projected contacts are independent, since their overlaps
with \(P\) are equal in modulus but \(J_A\ne J_B\).
Consider vectors \(d=r_0P+r_1\xi Q\) with both contact moduli one.
Since \(\xi J_A,\xi J_B\) have equal real parts but distinct
imaginary parts, equality of the two squared moduli
implies that \(\ol{r_0}r_1\) is real. So after phasing we may take
\(r_0,r_1\) real. Expanding either squared modulus and using
\(\Re(\xi J_A)=-(1+e)\lambda\) gives
\[
             K\norm d^2+\lambda(r_0-r_1)^2=1.
\]
Thus the maximum squared norm is \(1/K\), attained at \(M/\sqrt K\). For any unit complex number \(\omega\) we can prescribe the phases of the two contact overlaps so that \(|\ang d{A-\omega B}|=2\). So \(\norm{A-\omega B}\ge2\sqrt K\), and hence \(c\le|\ang AB|\le1-2K\). In particular \(\lambda\ge\delta\).

\stage{Balancing the projection}
Assume \(2N\le\lambda+\delta\). Put \(\rho=N/\lambda\),
\(z=\rho-u\), \(L=\lambda z\) and \(T=a(1+u)\). Then
\[
 \tfrac12<a/(1-2a)\le u\le \rho\le1,\qquad
 0\le z<1/2,\qquad T>a.
\]
Here \(L\) is the excess of the gain over the lower bound obtained
by testing against \(M\). In particular
\[
 L=N-u\lambda=\ang M{FM}=\frac{p_v+q_v-2a}{2+2e}.
\]
We shall remove this excess by contracting the projections.
The key is to do so without increasing the gain or decreasing
the loss.

First note that the ordinary projection is linearly independent
of either contact projection. For if it were proportional to one,
then \(p_v=q_v=a(a+N)/K\), giving
\(L=a(N+\lambda)/(K(1+e))>(N+\lambda)/2\ge N\), which is impossible.

Let \(F_\Pi\) denote the compression of \(F\) to \(\Pi\).
Put \(C_\Pi=TI+F_\Pi\), the weighted sum of the projected rank-one
matrices. Apply the positive contraction \(B_0=(T C_\Pi^{-1})^{1/2}\)
to each of the three projections. Since \(B_0 C_\Pi B_0=TI\),
this balances them as in Lemma~\ref{lem:three-columns}, with
\(q_i=u_i\). We preserve all full inner products by using the
isometry \(y\mapsto(B_0y,(I-B_0^2)^{1/2}y)\) on the plane,
placing the second summand in new orthogonal directions.

Let \(k\) be the new value of \(K\) and put \(\ell=a-k\).
Then the new maximum squared norm is \(1/k=\max_d\norm{B_0^{-1}d}^2\)
over all original vectors \(d\) with both contact moduli one.
In particular \(k\le K\). Put \(s=|r_0-r_1|\). Since \(P^*FQ=0\)
and \(p_v+q_v-2a=2(1+e)L\), we have
\[
 K\ang d{Fd}
 \le2K(1+e)L\max(r_0^2,r_1^2)
 \le L(1+\sqrt a\,s)^2.
\]
Here the identity applied to \(d\) gives
\(\sqrt{K(1+e)/2}\,|r_0+r_1|\le1\). Also \(K(1+e)/2\le a\) and
\(2\max(|r_0|,|r_1|)=|r_0+r_1|+s\).
Since \(B_0^{-2}=I+F_\Pi/T\), completing the square in \(s\)
with \(T-az>0\) gives
\[
 TK\norm{B_0^{-1}d}^2
 \le T(1-\lambda s^2)+L(1+\sqrt a\,s)^2
 \le T\,\frac{T-Kz}{T-az}.
\]
Subtracting the middle expression from the last gives
\(\lambda((T-az)s-cz)^2/(T-az)\).
So the new loss is at least \(\lambda\) and the new gain \(u\ell\)
is at most \(N\). Indeed
\[
 \lambda\le\ell\le\frac{T\lambda}{T-Kz},\qquad
 N-u\ell\ge L\,\frac{T-\rho K}{T-Kz}\ge0 .
\]

\stage{The critical gain}
Apply~\eqref{eq:shared-slack} with \(K=k=a-\ell\), \(q=u\) and \(H=a+N'\),
where \(N'=q\ell\le N\le(\ell+\delta)/2\) and \(T\le 2a<1\).
Put \(d_0=1-2a\), \(g=c-\delta\) and \(V=1-H\).
Combining \(q\ge a/d_0\) with \(2q\ell\le\ell+\delta\) gives
\[
 \delta\le\ell\le\frac{\delta d_0}{4a-1}
       =\frac{(1+c)d_0}{2(1+2c)}<\frac3{16}.
\]
With \(\ell\) fixed, increase \(N'\) to \((\ell+\delta)/2\),
keeping \(q=N'/\ell\). Only the scalar inequality is needed at
this endpoint, so no realization there is required. Now
\(qV=N'(b-N')/\ell\) increases since \(N'\le\ell<a\le b/2\), while
\[
 A_0=a-kH-(1-2k-H/q)V
    =a-d_0^2+b(1-q)(a/q-\ell)-2kN'
\]
has derivative \(b(\ell-a/q^2)-2k\ell<0\) with respect to \(q\). So the scalar inequality continues to hold up to this endpoint. There \(q=(\ell+\delta)/(2\ell)\) and \(C=4(\ell-\delta)(g+\ell)\), so by AM--GM
\[
 \sqrt{qkVC}\le\frac{\ell-\delta}{\ell+\delta}\,kV
                     +2qN'(g+\ell).
\]
Subtracting this upper bound from \(A_0\) we get
\[
 \delta^2\left\{
   \frac{b/q-g/2}{\ell}-\frac{1+7c}{2(1+c)}\right\}>0 .
\]
For \(b/q-g/2\ge(1-\delta)/2>3/8\), and the last fraction is
less than two. This contradicts the lemma, so \(2N>\lambda+\delta\).

\end{proof}

\subsection{Comparing the rims at the end of the motion}

We now assume \(1/2<c\le c_{11}\) for the estimates that follow. Then
\[
 \tau=\frac{\delta}{a}=(1-\cos(\Delta/2))(1+2\cos(\Delta/2))
 <\frac{3\Delta^2}8<\frac1{32},
\]
where we have used \(\Delta\le\pi/11\) and \(\pi^2<10\).
Also \(a(1-\tau)=(1-c)/2<1/4\), so \(a<4/15\) and
\(a+4\delta<1/3\).

Set \(s_0=a-\delta\), extend \(\alpha\) by \(\alpha(s_0)=0\) and put \(F(s)=\alpha(s)^2/\Delta^2\). This function is increasing and concave on \([s_0,1/2)\). In fact \(b\tan^2(\alpha(s)/2)=4(s-s_0)(1-s_0-s)\) and \(u\mapsto(\arctan\sqrt u)^2\) has decreasing positive derivative. We shall use
\begin{equation}\label{eq:ordinary-angle}
 F(s)\ge
 \begin{cases}
 (s^2-s_0^2)/(2a\delta),&s_0\le s\le a,\\
 (1+\nu)(1-6\nu\tau/5),&s=a+\nu\delta\ge a .
 \end{cases}
\end{equation}
The first inequality follows by considering the chord to \((a,1)\), as \(s+s_0<2a\). For the second, note that monotonicity of \(\sin u/u\) gives
\[
 F(s)\ge\frac{\sin^2(\alpha(s)/2)}{\sin^2(\Delta/2)}
 =(1+\nu)\frac{c-(1+\nu)\delta}{c-\delta}\frac{ab}{s(1-s)} .
\]
Now \(s(1-s)\le ab+(1-2a)\nu\delta\), and \((1-u)/(1+v)\ge1-u-v\) if \(u,v\ge0\). Together with \(a/(c-\delta)+(1-2a)/b=1+\zeta/(1+2c)<6/5\), these bounds give the second inequality.

\begin{corollary}\label{cor:oneedge}
There is no reduced one-letter extension in the range~\eqref{eq:longrange} with all moduli at least \(c_M\) and \(L=2\) in~\eqref{eq:block}. Also, for \((M,m)=(11,9), (13,11)\) or \((17,13)\), no reduced nonwheel on \(m+3\) letters containing \(W_m\) can have all its moduli at least \(c_M\).
\end{corollary}
\begin{proof}
Let \(c=c_M\), \(j=m-2\). In the long case \(L=2\), so the active pair is the unique pair completing \(P,Q\) to a basis, and deleting the active pair leaves an ordinary \(j\)-rim. In the three short cases \(c_M\ge c_{17}\), so by Theorem~\ref{thm:short} there is no reduced extension of \(W_7\) with four active positions. Lemma~\ref{lem:twoextra} then gives the same unique completion and ordinary \(j\)-rim, together with an \(m\)-rim with just one contact.

\stage{The ordinary rim}
Tighten the four cross moduli and make the full slide of
Proposition~\ref{prop:bisector}. The ordinary rim persists throughout,
as its spoke bounds never fall below \(a\). At the endpoint let
\(k=\lambda/\delta\ge1\). Each ordinary squared spoke is then
strictly greater than
\[
                  a+\frac{k+1}{2}\delta .
\]
So by Corollary~\ref{cor:wheel}, if \(s\in[a,1/2)\) is a common
squared spoke bound on this rim, then \(j\alpha(s)\le\pi\).

In the long case we have \(M\ge19\), so \(\tau<1/60\). Thus \(\alpha(a+\delta)/\Delta\ge\sqrt{2(1-6\tau/5)}>7/5\) by~\eqref{eq:ordinary-angle}. But \(j/M>5/7\) by~\eqref{eq:longrange}, so this is impossible. For the short cases we have \(M/j\le11/7\) and \(\tau<1/32\). Hence
\[
  \frac{\alpha(a+7\delta/4)}{\Delta}
  \ge\sqrt{\frac{11}{4}(1-21\tau/10)}> \frac{11}7 .
\]
So we can rule out all but the short rims with \(1\le k<5/2\).

\stage{The rim with one contact}
The rim with one contact also persists throughout the slide.
At a loss \(z\le5\delta/2\), the product of the squared contact
spoke and an ordinary squared spoke is at least
\[
 (a-z)(a+z/2)\ge(a-5\delta/2)(a+5\delta/4)>s_0^2 .
\]
Since \(\sqrt{(1-r)(1-s)}\le1-\sqrt{rs}\) and \(1-2s_0=c\), the cut condition~\eqref{eq:cut} holds throughout the slide.

We would like bounds which are affine functions of \(k\) and stay in the range allowed by Theorem~\ref{thm:sharpsteps}. Interpolating the ordinary spoke bound linearly between \(a+\delta\) and \(a+3\delta/2\), we find that at the endpoint of the motion the contact and ordinary bounds are respectively
\begin{equation}\label{eq:soft-ends}
 r=a-k\delta,\qquad s=a+\frac{k+2}{3}\delta,\qquad 1\le k\le5/2 ,
\end{equation}
since \((k+2)/3\le(k+1)/2\). Also \(2s\cos(\pi/m)<c\), as
\[
 \frac{2s/c-1}{2c-1}\le1+\tfrac32(1+1/c)<\tfrac{11}2
 <(2M/m)^2<\frac{\sec(\pi/m)-1}{\sec(\Delta/2)-1}.
\]
Here we have used that \((\sec z-1)/z^2\) is increasing on
\((0,\pi/2)\), as one sees by integrating the increasing second
derivative of \(\sec z\) twice.

Let \(\mu=\sqrt{rs}\in(s_0,a]\). Then each mixed step costs at least
\(\alpha(\mu)\), as replacing \(\sqrt{(1-r)(1-s)}\) by \(1-\mu\)
increases the cosine of the step when \(\mu<c\). So, counting
both mixed steps, we have
\[
                 j\alpha(s)+2\alpha(\mu)\le\pi .
\]
The left-hand side is concave in \(k\), since the geometric mean and \(\alpha=\Delta\sqrt F\) are both increasing concave functions. At the two endpoints of~\eqref{eq:soft-ends} the estimates in~\eqref{eq:ordinary-angle} give
\[
 \begin{array}{c|cc}
 k&\alpha(s)/\Delta&\alpha(\mu)/\Delta\\ \hline
 1&\ge\sqrt{2(1-6\tau/5)}>11/8&\ge\sqrt{1-\tau}>15/16\\
 5/2&\ge\sqrt{(5/2)(1-9\tau/5)}>3/2&
      \ge\sqrt{1/2-19\tau/8}>1/2 .
 \end{array}
\]
Both rows give a total strictly greater than
\((11j+15)\Delta/8\ge\pi\), since \(3j/2+1\ge(11j+15)/8\)
for \(j\ge7\). This contradiction completes the proof.
\end{proof}

\subsection{The gain from a whole interval}\label{sec:interval-gain}

\begin{figure}[htbp]
\centering
\begin{tikzpicture}[x=1mm,y=1mm,font=\footnotesize,black,>=Stealth,
                    line cap=round,line join=round]
  \coordinate (Am) at (24,16);
  \coordinate (Ap) at (-4,12);
  \coordinate (Bm) at ({96/13},{64/13});
  \coordinate (Bp) at ({-32/5},{96/5});
  \draw[thin] (-33,0)--(33,0);
  \draw[semithick,dashed] (-12,0) circle[radius=20mm];
  \draw[semithick] (12,0) circle[radius=20mm];
  \draw[thick] (33,22) node[above] {\(\theta_-\)} -- (0,0)
     -- (-8,24) node[above] {\(\theta_+\)};
  \draw ({atan(2/3)}:5mm)
     arc[start angle={atan(2/3)},end angle={90+atan(1/3)},radius=5mm];
  \node at (3,9) {\(2\sigma\)};
  \fill (-12,0) circle[radius=1pt] node[below=2pt] {\(-R\)};
  \fill (0,0) circle[radius=1pt] node[below=2pt] {\(0\)};
  \fill (12,0) circle[radius=1pt] node[below=2pt] {\(R\)};
  \fill (Am) circle[radius=1pt] node[right=4pt] {\(A_-\)};
  \fill (Ap) circle[radius=1pt] node[left=2pt] {\(A_+\)};
  \draw[thin] (Bp)--(-13,23) node[left] {\(B_+\)};
  \draw[fill=white,thick] (Bm) circle[radius=1pt] node[right=4pt] {\(B_-\)};
  \draw[fill=white,thick] (Bp) circle[radius=1pt];
  \node at (0,-26) {(a) The two rays bounding \(I\)};

  \begin{scope}[shift={(85,0)}]
    \coordinate (C) at (-12,0);
    \coordinate (O) at (0,0);
    \coordinate (B) at ({96/13},{64/13});
    \coordinate (A) at (4,-12);
    \coordinate (H) at ({74/13},{-46/13});
    \draw[semithick,dashed] (C) circle[radius=20mm];
    \draw[thin] (B)--(O)--(A);
    \draw[very thick] (B)--(A);
    \coordinate (J) at ({80/13},{-16/13});
    \draw[thick,densely dotted] (O)--(J);
    \fill (J) circle[radius=1pt];
    \node[fill=white,inner sep=.4pt] at (3.4,1) {\(h\)};
    \draw[thick,->] (C)--(18,-6) node[right] {\(N\)};
    \draw (H)--++(-2,{2/5})--++({2/5},2)--++(2,{-2/5});
    \fill (C) circle[radius=1pt] node[above=2pt] {\(-R\)};
    \fill (O) circle[radius=1pt] node[above left=1pt] {\(0\)};
    \fill (H) circle[radius=1pt];
    \draw[fill=white,thick] (B) circle[radius=1pt] node[above right=1pt] {\(B_-\)};
    \fill (A) circle[radius=1pt] node[below right=1pt] {\(-A_+\)};
    \node at (-5,-4) {\(D\)};
    \node at (9,-10) {\(L\)};
    \node at (-5,-26) {(b) The ordinary chord and its normal};
  \end{scope}
\end{tikzpicture}
\caption{The two-circle lemma. In (a) the solid and dashed circles have
centers \(R\) and \(-R\), respectively. On each ray the distances from
\(0\) to \(A\) and \(B\) have product \(S^2\). The subscripts indicate the two ends of the interval. In (b) the normal \(N\)
points from \(-R\) toward the midpoint of the chord of length \(2L\).
The distances from \(-R\) and \(0\) to its line are \(D\) and \(h\),
respectively.}
\label{fig:two-circles-width}
\end{figure}
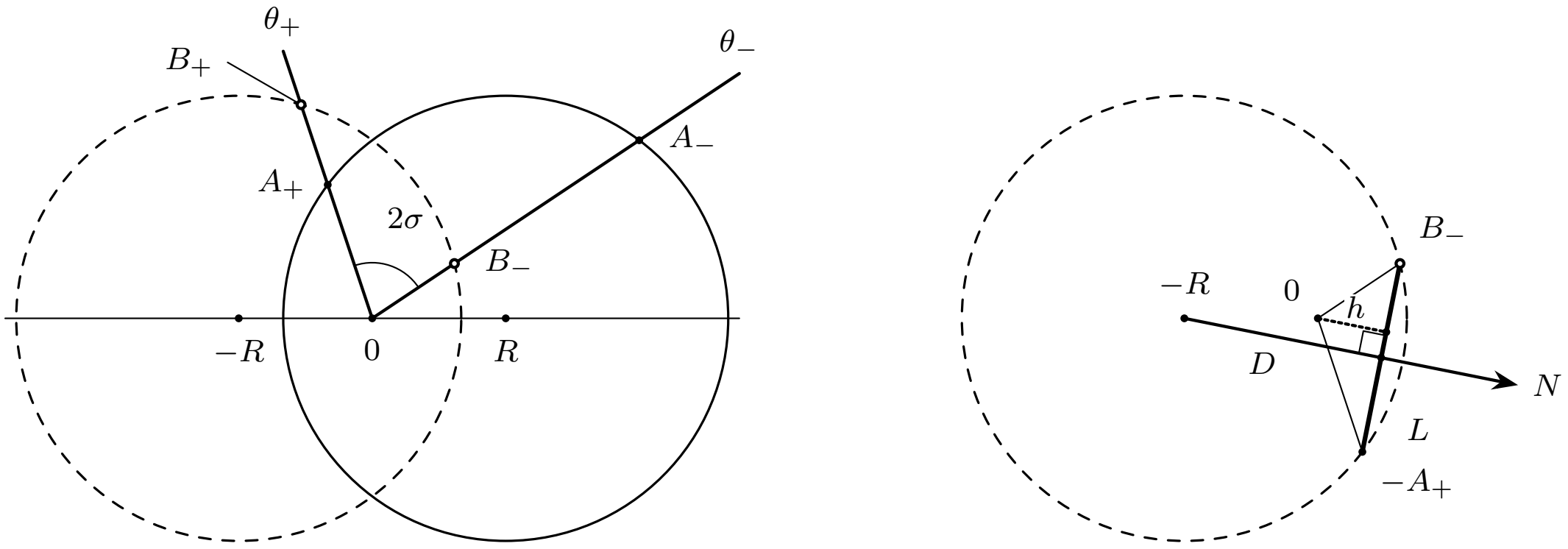

It is convenient to use two unit circles to measure the cost of
each step. A chord of one of them will determine the direction in
which to move the pole (see Figure~\ref{fig:two-circles-width}).

\par\Needspace{6\baselineskip}\smallskip
\noindent\textsc{Lemma} (Two circles).\enspace
\begingroup\itshape
Let \(0<R<1\) and \(S=\sqrt{1-R^2}\). Consider the ray from the
origin in direction \(e^{i\theta}\), \(0<\theta<\pi\).
The unit circles centered at \(R,-R\) meet this ray at distances
\(SU,S/U\) from the origin, respectively, where
\(S(U-1/U)=2R\cos\theta\) and \(U>0\).
Let \(I=[\theta_-,\theta_+]\subset(0,\pi)\) be an interval of
length \(2\sigma>0\), and put \(u=U(\theta_-)\),
\(v=1/U(\theta_+)\), \(p=uv\) and
\[
 Y_\pm(I)=\frac{1-p^{\pm1}+|1-p^{\pm1}e^{2i\sigma}|}{2}.
\]
For either sign, \(Y_\pm/(1-Y_\pm)\) divided by the length of
the interval increases if the interval is enlarged.
\par\endgroup
\begin{proof}
Put \(\alpha(\theta)=\arcsin(R\sin\theta)\) and let \(A\) be the
average of its values at the two endpoints. The radial equations
give the distances as stated, and also \(S(U+1/U)=2\cos\alpha\). So
\[
 \frac{p-1}{p+1}
 =\frac{R(\cos\theta_--\cos\theta_+)}{\cos\alpha(\theta_-)+\cos\alpha(\theta_+)}
 =\tan\sigma\tan A .
\]
Thus \(\sigma+A<\pi/2\) and hence
\(p=\cos(\sigma-A)/\cos(\sigma+A)>1\).
Writing \(x=\sin\sigma\), \(Y=Y_+\), \(Z=Y_-\), we get
\[
 Y_\pm=\frac{x(\cos\sigma\mp\sin A)}{\cos(\sigma\pm A)},\qquad
 \frac{Y_\pm}{1-Y_\pm}
 =\tan\sigma\,\tan\left(\frac\pi4+\frac{\sigma\mp A}2\right).
\]
In particular \(YZ=x^2\), \(p=(1-Y)/(1-Z)\) and \(0<Y<Z<1\).
Also \(\tan\sigma/\sigma\) increases if the interval is enlarged,
as does \(\sigma\mp A\) since \(|\alpha'|<1\).
\end{proof}

\begin{theorem}\label{thm:aggregate}
Consider a reduced extension as in~\eqref{eq:longrange} with \(2n\ge4\) active letters and all moduli at least \(c_M\). We can move the pole along the line through \(P,Q\) until every ordinary squared spoke exceeds \(a+5n\delta/6\). The ordinary wheel persists throughout, with all its squared spokes at least \(a\).
\end{theorem}
\begin{proof}
First tighten the active spokes at \(P\) as in Section~\ref{sec:activespokes}, keeping the poles and ordinary rays fixed. Number the active letters \(y_j=x_{j-1}\) for \(1\le j\le2n\). With \(S=\sqrt{1-R^2}\) and \(\eps_j=(-1)^{j+1}\) choose lifts
\[
 Q=RP+Se,\qquad y_j=cP-\eps_j\sqrt b\,d_j,\qquad
 \ang e{d_j}=\sqrt\zeta\,u_j e^{i\theta_j}.
\]
Here \(e,d_j\) are unit vectors orthogonal to \(P\), and \(u_j\ge0\).
Apart from a common sign and a shift of index, the \(d_j\) are
the normals of Section~\ref{sec:turn}, and in particular have the
same pairwise products.

We work with the same orientation as in that section. So for odd
\(j\) it is the pair \(y_j,y_{j+1}\) which is changed
in~\eqref{eq:block}. As \(\phi(P,y_j,y_{j+1})<0\), coherence in
\(PQy_jy_{j+1}\) gives \(\phi(P,Q,y_j)<0<\phi(P,Q,y_{j+1})\).
Thus
\[
 J_{y_j}=-\eps_j aSu_j e^{-i\theta_j},\qquad
 \sgn\Im J_{y_j}=\eps_j
\]
for all \(j\). So \(u_j>0\) and we can take \(0<\theta_j<\pi\). The argument of \(J_{y_j}\) is \(\pi-\theta_j\) if \(j\) is odd, and \(-\theta_j\) if \(j\) is even. Thus by~\eqref{eq:cone} and Lemma~\ref{lem:winding} the absolute differences of successive arguments are greater than \(\pi\) for changed pairs and less than \(\pi\) otherwise. In particular \(\theta_1<\cdots<\theta_{2n}\).

\stage{Counting the steps}
Recall that \(\tau=\delta/a\). We apply the two-circle lemma with
\(I=[\theta_1,\theta_{2n}]\). Write \(Y=Y_+(I)\), \(Z=Y_-(I)\),
\(x=\sin\sigma\), and let \(A\) be the average of the values of
\(\alpha(\theta)=\arcsin(R\sin\theta)\) at the two endpoints.
By the modulus bounds against \(Q\) we have
\(|R-\eps_j Su_j e^{i\theta_j}|\ge1\).
So \(U(\theta_j)^{\eps_j}\le u_j\le1/\sqrt\zeta<\sqrt3\).
As \(U\) decreases we conclude that \(1/\sqrt3<U<\sqrt3\)
throughout \(I\).

On each interval \(I_j=[\theta_j,\theta_{j+1}]\) put \(\mu=u_j u_{j+1}\).
Then by Cauchy--Schwarz on \(\Span(P,e)^\perp\) we have
\(\big|\ang{d_j}{d_{j+1}}-\zeta\mu e^{i|I_j|}\big|\le1-\zeta\mu\),
so the rim bound \(|a-b\ang{d_j}{d_{j+1}}|\ge c\) gives
\[
 2\tau=1+1/c-1/\zeta
 \le1-\mu+|1-\mu e^{i|I_j|}|\le2Y_{\eps_j}(I_j),
\]
using \(\mu\ge p(I_j)^{\eps_j}\) and the triangle inequality.
By the two-circle lemma each positive step takes up at least
the fraction \(\tau(1/Y-1)/(1-\tau)\) of the full interval,
and each negative step at least the analogous fraction with \(Z\).
Summing over the steps of both signs gives
\begin{equation}\label{eq:step-count}
 n(1/Y-1)+(n-1)(1/Z-1)\le 1/\tau-1 .
\end{equation}

\stage{The ordinary chord}
We use the radial bounds \(u=U(\theta_1)\), \(v=1/U(\theta_{2n})\)
at the two endpoints. Note that these may be smaller than the
actual coefficients \(u_1,u_{2n}\). Put \(p=uv\), \(d=(u-v)/2\)
and \(\bar u=(u+v)/2\), so \(\bar u^2=p+d^2<3\).
By~\eqref{eq:block} the extreme pair is changed, and neither
endpoint forms a changed pair with an ordinary letter. So in the
coordinate \(\ol J/a\) the bounding rays of the ordinary sector
meet the circle with center \(-R\) and radius one at
\[
 B_-=(S/u)e^{i\theta_-}=-R+e^{i(\theta_--\alpha(\theta_-))},
 \quad -A_+=-(S/v)e^{i\theta_+}=-R-e^{i(\theta_++\alpha(\theta_+))}.
\]
Their counterclockwise separations about \(0\) and about \(-R\)
are \(\pi+2\sigma\) and \(\pi+2(\sigma+A)\), both in the
interval \((\pi,2\pi)\). So \(0,-R\) lie on the same side of the
chord. Write \(h,D\) for their respective distances to the line
of the chord and \(N\) for the unit normal pointing from \(-R\)
towards the chord. Its half-length \(L\) satisfies
\[
 L=\cos(\sigma+A),\quad D=\sin(\sigma+A)=h+R\Re N,\quad
 L^2=S^2(\bar u^2-px^2)/p^2,\quad hL=S^2 x\cos\sigma/p ,
\]
by the cosine rule and a comparison of areas. Since the chord
comparison gives \(\Re(NJ_z)\ge ah\) for every ordinary \(z\),
taking \(\xi=N\) in~\eqref{eq:motion} preserves the squared bound
\(a\) and hence the wheel by~\eqref{eq:cut}. At \(t=1\) we gain
at least \(aX\), where \(X=h/(1+D-h)\).
As \(L/(1+D)=\tan\sigma(1-Z)/Z\), we get
\[
 \frac X{1+X}=\frac h{1+D}
 =\frac{px\cos\sigma}{\bar u^2-px^2}\frac{L}{1+D}
 =\frac{Y(1-Y)}{\bar u^2-px^2},
 \qquad \frac1X=\frac{\bar u^2}Y+\frac{d^2}{1-Y},
\]
using \(px^2=Y(p-1+Y)\).

\stage{What the chord says about the end projections}
By Proposition~\ref{cor:length}, \(G=(2n-1)\Delta<\pi/3\),
and so \(6n\le M+1\) by parity. Suppose now that
\[
 X\le5n\tau/6<\frac{25(M+1)}{48M^2}<1/32 ,
\]
where we have used \(M\ge19,\ \tau<3\Delta^2/8\) and \(\pi^2<10\).

We compare \(H=Y/X\) with the mean square of the radial bounds.
At \(\eta\), the midpoint of the interval, the bounds on \(U\)
give \(R|\cos\eta|<S/\sqrt3\). Now the radial equations give
\begin{equation}\label{eq:radii-seven}
 Sd(1+1/p)=2R\cos\eta\cos\sigma .
\end{equation}
So \(3d^2\le p(1-x^2)<2p(1-Y)\), since \(x^2=YZ>Y^2\).
By the chord identity \(H=p+d^2/(1-Y)<5p/3<5\).
In particular \(Y<5/32<1/2\), so
\[
 1<p\le H\le p+2d^2=\frac{u^2+v^2}2<3 .
\]
This controls both the angular width and the size of the projections
required to span it. We have \(Y<3/32<1/10\), and \(p\le H\) gives
\[
 x^2=YZ=Y\left(1-\frac{1-Y}p\right)
   \le X(H-1+Y)<2/27 .
\]
Thus \(w=2\sigma<\pi/3\). Also the two end coefficients have
mean square at least \(\zeta H>H/3\). Lemma~\ref{lem:curvedwidth}
applies by Proposition~\ref{cor:length} and the odd-gap bound.
Using \(X/G^2<5n/(16(2n-1)^2)\le5/72\) we get
\[
 \frac32\left(1-\frac{38}{33H}\right)
 <\frac{w^2}{G^2}
 \le\frac{4x^2}{(1-x^2)G^2}<\frac3{10}(H-1+Y).
\]

\stage{Using the count}
If \(H\le5/4\) then \(Y<1/20\) and so \(1-Z=(1-Y)/p>3/4\). By~\eqref{eq:step-count} we then have \(1/\tau>n/Y+2n-2\ge n/Y+n\), since \(n\ge2\). So \(H\ge6Y/(5n\tau)>6(1+Y)/5\). In all cases \(H>6/5\) and \(Y<\min(2H-12/5,1/10)\). Substituting this upper bound for \(Y\) reverses the inequality between the two outer expressions. The left-hand side is concave in \(H\) and the right-hand side is affine on each piece, so it suffices to test at \(6/5,5/4,3\). At these values the differences, after division by \(3/10\), are at least \(1/(9\cdot55)\), with minimum at \(6/5\).
\end{proof}

\subsection{The final comparison}\label{sec:final-comparison}
\begin{proof}[Proof of Theorem~\ref{thm:metric}]
For part~(i), the minimum modulus on any \(W_l\) is greater than
\(\cos(s/2)\) and at most \(c_l\) by Corollary~\ref{cor:wheel}.
So \(b_l<s\).

For part~(ii) all moduli strictly exceed \(c_M\). Theorem~\ref{thm:short} settles \(q=3,4\) because \(c_7>c_9\). Corollary~\ref{cor:oneedge} settles \(q=5\) with \(M=11\), and \(q=7,8\) with the common bound \(c_{17}\) since \(c_{15}>c_{17}\).

For \(q\ge9\), \(m=m_*\) lies in the range~\eqref{eq:longrange}. In fact, under the diameter hypothesis there is no nonwheel containing a wheel in this range. For otherwise, after reduction, the maximum rim length \(m\) still lies in this range by part~(i). By Lemmas~\ref{lem:extension} and~\ref{lem:block}, together with Corollary~\ref{cor:oneedge}, there is a reduced one-letter extension with \(2n\ge4\) active letters. The ordinary rim then has length \(r=M-k_0-2n\). By Theorem~\ref{thm:aggregate} we can slide the pole until all ordinary squared spokes are strictly greater than \(s'=a+5n\delta/6\). We saw in that proof that \(5n\tau/6<1/32\), so \(s'<1/2\) and~\eqref{eq:ordinary-angle} gives
\[
 \left(\frac{r\alpha(s')}{\pi}\right)^2>
 \frac{24}{25}\left(1+\frac{5n}6\right)
 \left(1-\frac{k_0+2n}{M}\right)^2.
\]
The right-hand side is log-concave in \(n\) on \([2,(M+1)/6]\). As \(3k_0\le6(M-11)/7<M-12\), we have \(3k_0\le M-13\). So at the two endpoints \(r/M\) is at least \(2/3\) and \((M+12)/(3M)\), respectively. Thus
\[
 \left(\frac{r\alpha(s')}{\pi}\right)^2>
 \frac{24}{25}\min\left\{\frac83\left(\frac23\right)^2,
 \frac{5(M+8)}{36}\left(\frac{M+12}{3M}\right)^2\right\}>1 .
\]
Indeed \((M+8)(1+12/M)^2>32+M+18^2/M\ge68\).

This contradicts Corollary~\ref{cor:wheel}.
\end{proof}

\section*{Use of AI}
Gemini 4 Neon and GPT 6 Astra were used in the early stages of the project. Starting from a list of candidate formulas suggested by R.~Zhao, the authors used AI to search for counterexamples to each. When one candidate resisted disproof, they asked the AI to attempt a proof, which yielded a very long and largely computational argument. After carefully checking it, R.~Zhao simplified the argument substantially---using several auxiliary results established as by-products of this process---to obtain a much shorter, entirely non-computational proof of the main result. Z.~Gan also contributed mathematical insights and helped write up and verify parts of the proof. All code and associated formalizations were written by S.~Yu, assisted by DeepSeek v4.1 Flash. The authors have verified all results, proofs, and text, and accept full responsibility for everything contained in this article.

\def\sectionname{}
{\linespread{1}\selectfont

}

\AddToHookNext{cmd/@setaddresses/after}{%
\par\vfill
{\centering
\begin{tikzpicture}[line join=miter,line cap=butt]
  \def\R{0.58}
  \pgfmathsetmacro{\r}{\R*cos(540/7)/cos(180/7)}
  \foreach \k in {0,...,6}{
    \pgfmathsetmacro{\a}{90 + \k*360/7}
    \pgfmathsetmacro{\aL}{\a + 180/7}
    \pgfmathsetmacro{\aR}{\a - 180/7}
    \fill[black!85] (0,0) -- (\a:\R) -- (\aL:\r) -- cycle;
    \fill[white]    (0,0) -- (\a:\R) -- (\aR:\r) -- cycle;
    \draw[black!90,line width=0.45pt] (0,0) -- (\a:\R) -- (\aL:\r) -- cycle;
    \draw[black!90,line width=0.45pt] (0,0) -- (\a:\R) -- (\aR:\r) -- cycle;
  }
\end{tikzpicture}\par
\vspace{1.1em}%
{\large\scshape
On the occasion of Ruiqi Zhao's birthday,\\
December 20, 2026.\par}}%
\vfill
}
\end{document}